\documentclass[11pt]{article}
\usepackage[utf8]{inputenc}
\usepackage[novbox]{pdfsync}   

\usepackage[a4paper,margin=2cm]{geometry}

\usepackage{amsmath,amssymb,amsthm,mathtools,bm,mathrsfs,bbm}
\usepackage{centernot}

\usepackage{graphicx,float,subcaption}
\usepackage{booktabs,longtable,threeparttable,array,multirow,colortbl}
\usepackage{enumitem}

\usepackage{xcolor,listings,tcolorbox}
\usepackage{algorithm,algorithmicx,algpseudocode}

\usepackage{tikz,tikz-cd,pgfplots}
\usetikzlibrary{graphs,decorations.pathmorphing,decorations.markings,
arrows.meta,automata,positioning}
\tikzcdset{every label/.append style = {font = \small}}
\pgfplotsset{compat=1.18}

\usepackage[version=4]{mhchem}

\usepackage{microtype}
\usepackage{lineno}
\usepackage{nomencl}
\makenomenclature

\usepackage{hyperref}
\usepackage{bookmark}
\expandafter\newif\csname ifglos\endcsname\glostrue
\usepackage[toc,sort=use]{glossaries}
\makeglossaries

\RequirePackage{etoolbox}
\usepackage{makecell}
\usepackage[novbox]{pdfsync}
\usepackage{amssymb, amsfonts,mathtools,bbm,eurosym,graphicx,latexsym, amsmath,amsthm,times,nccmath,url}
\usepackage{listings,verbatim,cases,tabularx}
\makeatletter
\@ifpackageloaded{hyperref}{}{%
  \@ifundefined{hyperrefpackage}{%
    \@ifundefined{AAdefNnohyperref}{\usepackage{hyperref}}{}%
  }{}%
}
\makeatother
\makeatletter
\AtBeginDocument{\@ifundefined{hypersetup}{}{\hypersetup{linktoc=all}}}
\makeatother
\usepackage{graphicx,float,fancybox}
\usepackage{epsfig,epstopdf,tikz}
\usepackage[sans]{dsfont}
\usetikzlibrary{positioning,arrows,arrows.meta,calc,shapes.geometric}
\colorlet{tfrcol}{blue!70!black}
\colorlet{asrcol}{purple!85!black}
\colorlet{dsrcol}{brown!75!black}
\tikzset{
 linarr/.style={thick,draw=tfrcol},
 catarr/.style={very thick,draw=tfrcol},
 asrarr/.style={thick,draw=asrcol},
 dsrarr/.style={thick,draw=dsrcol}}
\tikzset{
 freesp/.style={draw,ellipse,align=center,inner sep=2pt,
                minimum width=9mm,minimum height=7mm,font=\small},
 cousp/.style={freesp,double,double distance=.7pt}}

\lstdefinestyle{mathematica}{
 language=Mathematica,
 basicstyle=\small\ttfamily,
 backgroundcolor=\color{gray!10},
 frame=single,
 breaklines=true,
 commentstyle=\color{green!60!black},
 keywordstyle=\color{blue},
 stringstyle=\color{red},
 showstringspaces=false,
 tabsize=2
}
\usepackage{tcolorbox}
\newtcolorbox{keyresult}[1][]{
 colback=blue!5!white,
 colframe=blue!75!black,
 title=#1,
 fonttitle=\bfseries
}
\newtcolorbox{examplebox}[1][]{
 colback=green!5!white,
 colframe=green!75!black,
 title=#1,
 fonttitle=\bfseries
}

\makeatletter
\@ifundefined{theorem}   {\newtheorem{theorem}   {Theorem}}   {}
\@ifundefined{definition}{\newtheorem{definition}{Definition}} {}
\@ifundefined{open}      {}   {}
\@ifundefined{example}   {\newtheorem{example}   {Example}}   {}
\makeatother

\newcounter{tabcounter}
\newcounter{defcounter}

\newcounter{thmcounter}
\newcounter{excounter}
\newcounter{ascounter}
\newcounter{cjcounter}

\newcounter{figcounter}

\newglossarystyle{unifiedstyle}{%
  \setglossarystyle{list}%
  \renewcommand{\glossentry}[2]{%
    \edef\glscursec{\glsentryuseriii{##1}}%
    \ifx\glscursec\glslastsec\else
      \item[]\textbf{\S\,\glscursec\enspace\glsentryuseriv{##1}}%
      \global\let\glslastsec\glscursec
    \fi
    \item[\glsentryuserii{##1} \glsentryuseri{##1}:] ``\glossentryname{##1}'' \glsentrydesc{##1}%
  }%
}

\makeatletter
\def\@firstwordof#1 #2\relax{#1}
\def\@takethree#1#2#3#4\@nil{#1#2#3}

\NewDocumentCommand{\beXa}{s O{} O{} o}{%
  \def\@temparg{#2}%
  \ifx\@temparg\@empty
    \begin{example}%
  \else
    \let\@savedSecTitle\@currentsectionname%
    \refstepcounter{excounter}%
    \IfValueTF{#4}{%
      \edef\@exlblkey{#4}%
    }{%
      \edef\@exfirstword{\@firstwordof#2 \relax}%
      \edef\@exlblkey{%
        \expandafter\@takethree\@exfirstword\@empty\@empty\@empty\@nil}%
    }%
    \def\@tempshort{#3}%
    \ifx\@tempshort\@empty
      \expandafter\xdef\csname @xshort@\@exlblkey\endcsname{\@exlblkey}%
    \else
      \expandafter\def\csname @xshort@\@exlblkey\endcsname{#3}%
    \fi
    \IfBooleanTF{#1}{\let\@extag\@empty}{%
      \edef\@extag{\noexpand\ \noexpand\textup{[\noexpand\texttt{e:\@exlblkey}]}}}%
    \begin{example}[#2\ifshowkeys\@extag\fi]%
    \label{e:\@exlblkey}%
    \protected@write\@auxout{}{%
      \string\@thmtitle{e:\@exlblkey}{\unexpanded{#2}}}%
    \expanded{%
      \noexpand\newglossaryentry{e\theexcounter}{%
        name={\unexpanded{#2}%
          \IfBooleanF{#1}{ [\noexpand\texttt{e:\@exlblkey}]}},%
        sort={\theexample},%
        description={p.~\noexpand\pageref{e:\@exlblkey}},%
        user1={\theexample},%
        user2={Example},%
        user3={\thesection},%
        user4={\expandafter\unexpanded\expandafter{\@savedSecTitle}}%
      }%
    }%
    \protected@write\@auxout{}{\string\glsliveentry{e\theexcounter}}%
  \fi
}
\newcommand{\eeXa}{\end{example}}

\NewDocumentCommand{\beD}{s O{} O{} o}{%
  \def\@temparg{#2}%
  \ifx\@temparg\@empty
    \begin{definition}%
  \else
    \let\@savedSecTitle\@currentsectionname%
    \refstepcounter{defcounter}%
    \IfValueTF{#4}{%
      \edef\@deflblkey{#4}%
    }{%
      \edef\@deffirstword{\@firstwordof#2 \relax}%
      \edef\@deflblkey{%
        \expandafter\@takethree\@deffirstword\@empty\@empty\@empty\@nil}%
    }%
    \def\@tempshort{#3}%
    \ifx\@tempshort\@empty
      \expandafter\xdef\csname @dshort@\@deflblkey\endcsname{\@deflblkey}%
    \else
      \expandafter\def\csname @dshort@\@deflblkey\endcsname{#3}%
    \fi
    \IfBooleanTF{#1}{\let\@deftag\@empty}{%
      \edef\@deftag{\noexpand\ \noexpand\textup{[\noexpand\texttt{d:\@deflblkey}]}}}%
    \begin{definition}[#2\ifshowkeys\@deftag\fi]%
    \label{d:\@deflblkey}%
    \protected@write\@auxout{}{%
      \string\@thmtitle{d:\@deflblkey}{\unexpanded{#2}}}%
    \expanded{%
      \noexpand\newglossaryentry{d\thedefcounter}{%
        name={\unexpanded{#2}%
          \IfBooleanF{#1}{ [\noexpand\texttt{d:\@deflblkey}]}},%
        sort={\thedefinition},%
        description={p.~\noexpand\pageref{d:\@deflblkey}},%
        user1={\thedefinition},%
        user2={Definition},%
        user3={\thesection},%
        user4={\expandafter\unexpanded\expandafter{\@savedSecTitle}}%
      }%
    }%
    \protected@write\@auxout{}{\string\glsliveentry{d\thedefcounter}}%
  \fi
}
\newcommand{\eeD}{\end{definition}}

\newif\ifshowkeys \showkeystrue
\NewDocumentCommand{\beT}{s O{} O{} o}{%
  \def\@temparg{#2}%
  \ifx\@temparg\@empty
    \begin{theorem}%
  \else
    \let\@savedSecTitle\@currentsectionname%
    \refstepcounter{thmcounter}%
    \IfValueTF{#4}{%
      \edef\@thmlblkey{#4}%
    }{%
      \edef\@thmfirstword{\@firstwordof#2 \relax}%
      \edef\@thmlblkey{%
        \expandafter\@takethree\@thmfirstword\@empty\@empty\@empty\@nil}%
    }%
    \IfBooleanTF{#1}{\let\@thmtag\@empty}{%
      \edef\@thmtag{\noexpand\ \noexpand\textup{[\noexpand\texttt{t:\@thmlblkey}]}}}%
    \def\@tempshort{#3}%
    \ifx\@tempshort\@empty
      \expandafter\xdef\csname @tshort@\@thmlblkey\endcsname{\@thmlblkey}%
    \else
      \expandafter\def\csname @tshort@\@thmlblkey\endcsname{#3}%
    \fi
    \begin{theorem}[#2\ifshowkeys\@thmtag\fi]%
    \label{t:\@thmlblkey}%
    \protected@write\@auxout{}{%
      \string\@thmtitle{t:\@thmlblkey}{\unexpanded{#2}}}%
    \expanded{%
      \noexpand\newglossaryentry{t\thethmcounter}{%
        name={\unexpanded{#2}%
          \IfBooleanF{#1}{ [\noexpand\texttt{t:\@thmlblkey}]}},%
        sort={\thetheorem},%
        description={p.~\noexpand\pageref{t:\@thmlblkey}},%
        user1={\thetheorem},%
        user2={Theorem},%
        user3={\thesection},%
        user4={\expandafter\unexpanded\expandafter{\@savedSecTitle}}%
      }%
    }%
    \protected@write\@auxout{}{\string\glsliveentry{t\thethmcounter}}%
  \fi
}
\newcommand{\eeT}{\end{theorem}}

\newcommand{\xpart}[1]{\@ifundefined{r@part:glv}{}{\paragraph{Relation with Parts~I--II.}#1}}

\newcommand{\bookref}[3]{\@ifundefined{r@#1}{#3}{#2}}

\newcommand{\beAs}[1][]{%
  \def\@temparg{#1}%
  \ifx\@temparg\@empty
    \begin{assumption}%
  \else
    \let\@savedSecTitle\@currentsectionname%
    \refstepcounter{ascounter}%
    \begin{assumption}[#1]%
    \label{as:\theascounter}%
    \expanded{%
      \noexpand\newglossaryentry{as\theascounter}{%
        name={\unexpanded{#1}},%
        sort={\theascounter},%
        description={p.~\noexpand\pageref{as:\theascounter}},%
        user1={\theascounter},%
        user2={Assumption},%
        user3={\thesection},%
        user4={\expandafter\unexpanded\expandafter{\@savedSecTitle}}%
      }%
    }%
    \protected@write\@auxout{}{\string\glsliveentry{as\theascounter}}%
  \fi
}
\newcommand{\eeAs}{\end{assumption}}
\newcommand{\beCj}[1][]{%
  \def\@temparg{#1}%
  \ifx\@temparg\@empty
    \begin{conjecture}%
  \else
    \let\@savedSecTitle\@currentsectionname%
    \refstepcounter{cjcounter}%
    \begin{conjecture}[#1]%
    \label{cj:\thecjcounter}%
    \expanded{%
      \noexpand\newglossaryentry{cj\thecjcounter}{%
        name={\unexpanded{#1}},%
        sort={\thecjcounter},%
        description={p.~\noexpand\pageref{cj:\thecjcounter}},%
        user1={\thecjcounter},%
        user2={Conjecture},%
        user3={\thesection},%
        user4={\expandafter\unexpanded\expandafter{\@savedSecTitle}}%
      }%
    }%
    \protected@write\@auxout{}{\string\glsliveentry{cj\thecjcounter}}%
  \fi
}
\newcommand{\eeCj}{\end{conjecture}}
\newcommand{\@mkresult}[5]{%
  \expandafter\NewDocumentCommand\csname be#1\endcsname{s O{} O{} o}{%
    \def\@temparg{##2}%
    \ifx\@temparg\@empty
      \begin{#2}%
    \else
      \let\@savedSecTitle\@currentsectionname%
      \refstepcounter{#4}%
      \IfValueTF{##4}{%
        \edef\@relbl{##4}%
        \IfBooleanTF{##1}{\let\@retag\@empty}{%
          \edef\@retag{\noexpand\ \noexpand\textup{[\noexpand\texttt{#3:##4}]}}}%
      }{%
        \edef\@relbl{\arabic{#4}}%
        \let\@retag\@empty
      }%
      \def\@tempshort{##3}%
      \ifx\@tempshort\@empty
        \expandafter\xdef\csname @sshort@#3\@relbl\endcsname{\@relbl}%
      \else
        \expandafter\def\csname @sshort@#3\@relbl\endcsname{##3}%
      \fi
      \begin{#2}[##2\ifshowkeys\@retag\fi]%
      \edef\@tmplbl{#3:\@relbl}\expandafter\label\expandafter{\@tmplbl}%
      \expanded{%
        \noexpand\newglossaryentry{#3\csname the#4\endcsname}{%
          name={\unexpanded{##2}%
            \IfBooleanF{##1}{\IfValueT{##4}{ [\noexpand\texttt{#3:##4}]}}},%
          sort={\csname the#2\endcsname},%
          description={p.~\noexpand\pageref{#3:\@relbl}},%
          user1={\csname the#2\endcsname},%
          user2={#5},%
          user3={\thesection},%
          user4={\expandafter\unexpanded\expandafter{\@savedSecTitle}}%
        }%
      }%
      \protected@write\@auxout{}{\string\glsliveentry{#3\csname the#4\endcsname}}%
      \protected@write\@auxout{}{\string\@thmtitle{\@tmplbl}{\unexpanded{##2}}}%
    \fi
  }%
  \expandafter\newcommand\csname ee#1\endcsname{\end{#2}}%
}
\@mkresult{L}{lemma}{l}{lemcounter}{Lemma}
\@mkresult{R}{remark}{r}{remcounter}{Remark}
\@mkresult{C}{corollary}{c}{corcounter}{Corollary}
\@mkresult{P}{proposition}{p}{propcounter}{Proposition}
\@mkresult{O}{open}{o}{opcounter}{Problem}

\newcommand{\@currentsectionname}{}
\AtBeginDocument{%
  \let\@epidcrn@orig@refstepcounter\refstepcounter
  \renewcommand{\refstepcounter}[1]{%
    \@epidcrn@orig@refstepcounter{#1}%
    \ifstrequal{#1}{section}{\global\let\@currentsectionname\@currentlabelname}{}%
  }%
}

\newcommand{\beTa}[1][]{%
  \def\@temparg{#1}%
  \ifx\@temparg\@empty
    \begin{table}[htbp]%
  \else
    \let\@savedSecTitle\@currentsectionname%
    \refstepcounter{tabcounter}%
    \begin{table}[htbp]%
    \label{A:\thetabcounter}%
    \expanded{%
      \noexpand\newglossaryentry{A\thetabcounter}{%
        name={\unexpanded{#1}},%
        sort={\thetabcounter},%
        description={p.~\noexpand\pageref{A:\thetabcounter}},%
        user1={\thetabcounter},%
        user2={Table},%
        user3={\thesection},%
        user4={\expandafter\unexpanded\expandafter{\@savedSecTitle}}%
      }%
    }%
    \protected@write\@auxout{}{\string\glsliveentry{A\thetabcounter}}%
  \fi
}
\newcommand{\eeTa}{\end{table}}

\NewDocumentCommand{\beF}{O{} O{} o}{%
  \def\@temparg{#1}%
  \ifx\@temparg\@empty
    \begin{figure}[H]%
  \else
    \begin{figure}[H]%
    \let\@savedSecTitle\@currentsectionname%
    \refstepcounter{figcounter}%
    \label{fig:\thefigcounter}%
    \IfValueT{#3}{\label{f:#3}}%
    \expanded{%
      \noexpand\newglossaryentry{Fig\thefigcounter}{%
        name={\unexpanded{#1}},%
        sort={\thefigcounter},%
        description={p.~\noexpand\pageref{fig:\thefigcounter}},%
        user1={\thefigcounter},%
        user2={Figure},%
        user3={\thesection},%
        user4={\expandafter\unexpanded\expandafter{\@savedSecTitle}}%
      }%
    }%
    \protected@write\@auxout{}{\string\glsliveentry{Fig\thefigcounter}}%
  \fi
}
\newcommand{\eeF}{\end{figure}}
\makeatother
\makeatletter
\newcommand{\@glslive}{}
\newcommand{\@glsaddlive}[1]{\ifglsentryexists{#1}{\glsadd{#1}}{}}
\newcommand{\glsliveentry}[1]{\g@addto@macro\@glslive{\@glsaddlive{#1}}}
\makeatother
\makeatletter
\newcommand{\printboth}{%
  \@glslive  
  \printglossary[style=unifiedstyle, title={Definitions, Theorems, Examples and Open Problems}]%
}
\makeatother
\newcommand{\tref}[1]{%
  Thm~\ref{t:#1}(\ifcsname @tshort@#1\endcsname\csname @tshort@#1\endcsname\else#1\fi)%
}

\makeatletter
\newcommand{\@thmtitle}[2]{\global\@namedef{@tlong@#1}{#2}}
\newcommand{\nref}[1]{%
  \ref{#1}%
  \ifcsname @tlong@#1\endcsname
    \ ``\csname @tlong@#1\endcsname''%
  \fi
}
\newcommand{\nm}[1]{%
  \ifcsname @tlong@#1\endcsname
    \csname @tlong@#1\endcsname%
  \else
    \ref{#1}%
  \fi
}
\makeatother

\makeatletter
\@ifundefined{lemma}      {}      {}
\@ifundefined{proposition}{} {}
\@ifundefined{corollary}  {}  {}
\@ifundefined{conjecture} {\newtheorem{conjecture} {Conjecture}}  {}
\@ifundefined{remark}     {}     {}
\@ifundefined{question}   {\newtheorem{question}   {Question}}   {}
\@ifundefined{assumption} {\newtheorem{assumption} {Assumption}} {}
\@ifundefined{hypothesis} {} {}
\@ifundefined{fact}       {}       {}
\makeatother

\makeatletter
\providecommand{\citer}{%
  \@ifundefined{r@t:relayRF}%
    {\cite{AAHrel}}%
    {Theorem~\ref{t:relayRF} of \cite{AAHrel}}%
}
\providecommand{\citeR}{%
  \@ifundefined{r@t:Pstar}%
    {\cite{AAHRah}}%
    {Theorem~\ref{t:Pstar} of \cite{AAHRah}}%
}
\makeatother

\def\beQ{\begin{question}}\def\eeQ{\end{question}}
\def\beA{\begin{assumption}}\def\eeA{\end{assumption}}

\definecolor{funccolor}{RGB}{25,25,112}
\definecolor{desccolor}{RGB}{64,64,64}

\newcommand{\mF}{\mathcal F}

\newcommand{\mP}{\mathcal P}
\newcommand{\mR}{\mathcal R}
\newcommand{\mT}{\mathcal T}

\def\bep{\begin{pmatrix}}\def\eep{\end{pmatrix}}
\def\bev{\begin{vmatrix}}\def\eev{\end{vmatrix}}
\def\bea{\begin{eqnarray*}}\def\eea{\end{eqnarray*}}
\def\bc{\begin{cases}}\def\ec{\end{cases}}
\def\BEN{\begin{enumerate}}\def\EEN{\end{enumerate}}
\def\BI{\begin{itemize}}\def\EI{\end{itemize}}

\newcommand{\be}[1]{\begin{equation}\label{#1}}
\newcommand{\ee}{\end{equation}}
\newcommand{\beq}{\begin{eqnarray}}
\def\eeq{\end{eqnarray}}
\def\eqr{\eqref}\def\lbl{\label}

\def\b{\beta}

\newcommand{\rank}{\operatorname{rank}}

\newcommand{\R}{\mathbb{R}}  

\def\w{\omega}

\newcommand{\bff}[1]{{\mbox{\boldmath$#1$}}}
\newcommand\X{\boldsymbol{X}}

\newcommand{\bb}{\mathbf{b}}

\def\v1{\vec {\bff 1}}

\def\mF{\mathcal F}

\def\mP{\mathcal{P}}\def\mR{{\mathcal R}}
\def\mT{\mathcal{T}}

\long\def\symbolfootnote[#1]#2{%
\begingroup
\def\thefootnote{\fnsymbol{footnote}}\footnote[#1]{#2}%
\endgroup}

\def\comp{computation}

\def\Fr{Furthermore, }

\def\ssec{\subsection}

\newcommand\CRN{chemical reaction network}

\makeatletter
\newcommand{\ideaitem}[2]{%
  \expandafter\gdef\csname @idea@#1\endcsname{#2}%
  \item\hyperlink{idea:#1}{#2}}
\newcommand{\ideahead}[2][]{%
  \item\hypertarget{idea:#2}{}%
  \def\@ideatmp{#1}%
  \ifx\@ideatmp\@empty
    \@ifundefined{@idea@#2}{%
      \PackageWarning{preamble}{Idea #2 is used in Main Results but was never
        defined by \string\ideaitem\space in the abstract}%
      \textbf{[idea #2 undefined]}%
    }{\textbf{\begingroup\def\ideaterm##1##2{##2}\def\idearest##1{}\@nameuse{@idea@#2}\endgroup}}%
  \else
    \textbf{#1}%
  \fi}
\newcommand{\ideaterm}[2]{\hyperlink{#1}{#2}}
\newcommand{\idearest}[1]{#1}
\makeatother

\newif\ifshort \shortfalse

\newif\ifarxiv \arxivtrue
\newcommand{\arx}[1]{\ifarxiv#1\fi}

\newcommand{\arxalt}[2]{\ifarxiv#1\else#2\fi}

\newenvironment{frame}[2][]{\subsection{#2}}{}

\providecommand{\slidefont}[1]{}

\usepackage{adjustbox}
\usetikzlibrary{fit,backgrounds}

\makeatletter
\newcommand{\iflab}[2]{\@ifundefined{r@#1}{}{#2}}
\makeatother

\arxivtrue
\showkeysfalse
\hypersetup{hidelinks}
\title{\arxalt{Some mathematical methods for modelling cancer-cell
heterogeneity: reaction networks, minimal siphons lattice, and Okada-Mochizuki buffers}{A 17-Species
Reaction Network for TRAIL  apoptosis of two Competing Cancer-Cell Lineages:
minimal siphons lattice, Okada-Mochizuki buffers, permanence and Hopf bifurcations}}
\author{Florin Avram}
\date{November 2026}

\begin{document}
\maketitle

\begin{abstract}
This paper illustrates the utility of two recent \CRN\ methods
for the study of cancer models: these are the minimal siphons
lattice (a generalization of Lotka-Volterra models), and
Okada-Mochizuki buffers. Our case study is a 17-species reaction
network obtained by coupling
a TRAIL apoptosis module to a model of two competing cancer-cell
lineages, the coupling being caspase-dependent mortality.
We compute its minimal siphons, its nonnegative equilibria and the
reproduction functions of the two lineages, we give the conditions for
the existence and the explicit value
of a caspase-degradation threshold below which a lineage becomes
extinct in the model without cell-dependent TRAIL depletion, and we reduce local
stability to scalar conditions on the catalytic quiescence transitions.
A variance identity relating invasion exponents along resident
trajectories to those at resident equilibria establishes the
equivalence between strict mutual invasion and robust permanence
under positive treated net growth rates and molecular contraction.
The equilibrium invasion numbers are insensitive to ten of the transition
rates. Variation of one of them in two parameter families nevertheless
produces six supercritical Hopf bifurcations, four at coexistence and two
on the face where the second lineage is absent: stable coexistence
oscillations and oscillations stable within the resident face occur
while the four extinction and invasion numbers keep their values
and robust permanence holds throughout each family.
Each bifurcation is certified by exact rational interval
arithmetic, and a numerical continuation supports the connection
of the first pair of coexistence bifurcations by a branch of periodic
solutions.
An upstream activator--repressor circuit can regulate the oscillating
rate, so that transcription-factor inputs induce Hopf bifurcations
without moving any invasion threshold.
Weak cell-dependent TRAIL
depletion destroys the block-triangular structure; each hyperbolic
equilibrium nevertheless continues uniquely on the same face and keeps
its stability type, the four coexistence Hopf bifurcations persist, and
the strict invasion inequalities are preserved, while the coordinates of
the equilibria and the values of the invasion gaps change.
For arbitrary depletion, the equilibrium equations admit a scalar
reduction on each lineage support. Strong depletion can produce
bistability between tumour extinction and coexistence and, in an
explicit parameter family, exactly seven nonnegative equilibria.
Under molecular feedback, the resident invasion exponent admits
a variance--covariance identity.
The TRAIL module is analysed first on its own: molecular inventories
determine global convergence to boundary equilibria and provide
criteria for selecting the limiting siphon face. We establish exact
algebraic convergence rates for six depletion
configurations and exponential convergence for the seventh, a unique
positive caspase-degradation threshold for the FRET response whenever
such a threshold exists, and exact response asymptotics with respect
to ligand dose, c-FLIP abundance and observation time.
\ifarxiv
The extended version also studies equilibrium and transient sensitivities
in activator--repressor circuits and extinction, multistability,
Hopf bifurcations and diffusion thresholds in phenotype-structured
populations.
\fi
\end{abstract}
\tableofcontents

\section{Introduction}\lbl{s:field}

\ssec{How to classify the reactions entering cancer
models}
A general classification of reaction networks (RN) according to
the physical and biological meaning of their reactions remains an open
question; see \cite{MullerFlammStadler2022} for the distinction between
formal RN and chemically realizable RN.

Chemical reactions (CR), in the sense of the International Union
of Pure and Applied Chemistry (IUPAC) \cite{IUPACChemicalReaction},
are included among biomolecular reactions (BMR) when they occur
in biological systems \cite{PooleEtAl2022,Reactome2024}.
The intracellular models below are biochemical signalling networks
(BSN); see in particular the Reactome pathway for the tumour
necrosis factor-related apoptosis-inducing ligand (TRAIL)
\cite{ReactomeTRAIL}. Table~\ref{tab:reactionColours} classifies
biomolecular and population reactions (POR) by their stoichiometric
vectors and reaction representations.

\begin{table}[H]
\centering
{\small
\setlength{\tabcolsep}{4pt}
\resizebox{\linewidth}{!}{%
\begin{tabular}{llll}
\hline
St. column
& Reaction representation
& Biomolecular reactions
& Population reactions \\
\hline
$\gamma=e_j-e_i$
& $X_i\to X_j$
& \textcolor{tfrcol}{TRN} (trans./activation)/\textcolor{violet!80!black}{MER}(measurement)
& \textcolor{tfrcol}{PTR} (phenotype transition) \\
& $X_i+X_k\to X_j+X_k$
&
& \textcolor{tfrcol}{CPT}/\textcolor{tfrcol}{CIN}(catalyzed phenotype trans/inf) \\
& $X_i+X_j\to 2X_j$
&
& \textcolor{tfrcol}{AIN} (autocatalytic infection) \\
\hline
$\gamma=e_i$
& $0\to X_i$
& \textcolor{green!50!black}{Synthesis}
& \\
& $X_i\to 2X_i$
&
& \textcolor{green!50!black}{Cell division} \\
& $X_j\to X_j+X_i$
& \shortstack[l]{\textcolor{green!50!black}{Cat. production}/
\textcolor{violet!80!black}{MER} (measurement)}
& \\
\hline
$\gamma=-e_i$
& $X_i\to 0$
& \textcolor{orange!85!black}{Degradation}
& \textcolor{orange!85!black}{Cell death} \\
& $2X_i\to X_i$
&
& \textcolor{orange!85!black}{Intraspecific competition} \\
& $X_i+X_j\to X_j$
&
& \textcolor{orange!85!black}{Interspecific competition} \\[3pt]
\hline
$\gamma=e_k-e_i-ne_j$
& $X_i+nX_j\to X_k$
& \textcolor{asrcol}{Association}
& \\[3pt]
\hline
$\gamma=e_i+ne_j-e_k$
& $X_k\to X_i+nX_j$
& \textcolor{dsrcol}{Dissociation/activation}
& \\[3pt]
\hline
& Unspecified
& \multicolumn{2}{l}{\textcolor{gray}{Uncertain process}} \\
\hline
\end{tabular}}}
\caption{Classification and colour convention for reaction arrows
or bars in selected figures, organized by stoichiometric vector
$\gamma$ and reaction representation.
For biomolecular reactions we adapt the Reactome terminology
\cite{Reactome2024,ReactomePathwayBrowser,ReactomeDataModel,LeNovereEtAl2009}.
Each reaction contributes $\gamma v(x)$ to the ODE, where $v(x)$
is its rate function and $e_i$ denotes the $i$th unit vector.
In association and dissociation $n\ge1$ is an integer, so that
$T+3R\to Z_0$ and $Z_0+2P\to Z_1$ are both covered.
Population transfers (TFR) include phenotype transitions (PTR),
catalysed phenotype transitions (CPT), catalysed infections (CIN)
and autocatalytic infections (AIN).
Their respective mass-action rates are
$k_{ij}x_i$, $k_{ijk}x_ix_k$, $\beta x_ix_k$ and $\beta x_ix_j$.
Typical mass-action rates for intraspecific competition, interspecific
competition and individual mortality are $c_{ii}x_i^2$, $c_{ij}x_ix_j$
and $d_ix_i$, respectively \cite{Strobl,Piretto2018}.
Different indices designate distinct species.
\textcolor{tfrcol}{Blue} denotes transfers and molecular transitions,
with thicker arrows for catalysed and autocatalytic transfers
(CPT, CIN and AIN).
\textcolor{asrcol}{Purple} denotes association and
\textcolor{dsrcol}{brown} dissociation.
\textcolor{green!50!black}{Green} denotes production and
\textcolor{orange!85!black}{orange} removal.
\textcolor{violet!80!black}{Violet} takes precedence when a reaction
represents an experimental output (MER) \cite{RouxEtAl2015,Fiandaca26}.
\textcolor{gray}{Grey} denotes uncertain processes with unspecified
reaction representations.
In a bipartite figure every arrow carries the colour of its own
reaction; a bar shared by the two directions of a reversible pair is
black, since those two reactions have opposite stoichiometric types,
while an irreversible reaction colours its bar and all of its arrows
alike.
Experimentally supported mechanisms and hypothesized mechanisms (HYP)
are distinguished separately in the text.
Species colours may indicate mathematical structures such as
siphons and buffering subnetworks.}
\label{tab:reactionColours}
\end{table}

\medskip
\noindent\textbf{Some chemical reaction network (CRN) tools.}
A species set $\Sigma$ is a \emph{siphon} if every reaction
producing a species of $\Sigma$ has at least one reactant in
$\Sigma$. The corresponding coordinate face
$\mathcal F_\Sigma=\{x\geq0:x_i=0,\ i\in\Sigma\}$
is forward invariant when every reaction rate vanishes if one of its
reactant species is absent.
We use siphons to describe molecular depletion in intracellular
models and lineage extinction in population models.

For a specified reaction representation $\dot x=\Gamma v(x)$
and a species set $M$, select every reaction whose rate depends
on a species in $M$. The resulting pair of species and selected
reactions is \emph{output-complete}.
In the full-rank, no-conservation case its localization index is
\begin{equation}\label{eq:OM}
 \lambda_{\rm OM}(M)=\rank\Gamma_{R(M)}-|M|,
 \qquad
 R(M)=\{r:\partial_{x_j}v_r\not\equiv0\
 \text{for some }j\in M\}.
\end{equation}
An output-complete subnetwork with zero localization index is
an Okada--Mochizuki (OM) buffering structure.
At a regular equilibrium, the localization theorem establishes
the insensitivity of equilibrium coordinates outside $M$
to perturbations of the selected reaction rates
\cite{OM16,OM17}.
Conservation laws require the augmented formulation.
We also investigate parameter insensitivity along trajectories
when the equations admit an autonomous subsystem or an exact
aggregation.
We also use the next-generation matrix (NGM) method to express
spectral thresholds in molecular and population models.

\ssec{Models  and  biological motivations}
Experiments on clonal populations of human cancer cells exposed to
TRAIL have demonstrated that differences in the abundance and activity
of proteins regulating apoptosis contribute to variability in the
cellular response to treatment
\cite{Spencer2009TRAIL,RouxEtAl2015}.
Four biological considerations motivate the models studied here.
\begin{enumerate}
\item In TRAIL-treated cells, survival and death are associated with
      different caspase-8 activation dynamics. Roux et al.\
      \cite{RouxEtAl2015} identify a threshold in caspase activation,
      measured using F\"orster resonance energy transfer (FRET),
      a technique based on energy transfer between fluorescent labels
      to monitor caspase activity.
      Fiandaca et al.\ \cite{Fiandaca26} investigate a dose-dependent
      decision surface in the initial protein concentrations and
      degradation parameter.
      \arx{The receptor models of
      \cite{PereChavesRoux2020,PereOyarzunRouxChaves2023}
      describe alternative intracellular mechanisms of caspase activation.}
\item \arxalt{Cells within a clonal population can change their sensitivity to
      treatment. Peyre et al.\ \cite{Peyre25Switch} study transitions
      between states of drug sensitivity, and Rehman et al.\
      \cite{Rehman21DTP} investigate a reversible diapause-like state
      during chemotherapy. Such observations motivate population models
      with discrete or continuous phenotype variables, including the
      models of \cite{Guilberteau2025,Villa2025}.}{Rehman et al.\
      \cite{Rehman21DTP} investigate a reversible diapause-like state
      during chemotherapy. This motivates our assumption that cells
      of one lineage can leave the proliferating population and
      subsequently return to it. The particular six-state network
      introduced here is constructed to study buffering of invasion
      thresholds and Hopf bifurcations.}
\item \arx{Competition for epigenetic regulators can change the relative
      stability of epithelial, hybrid and mesenchymal phenotypes
      \cite{MAli_EMT_2022}. }The synthetic activator--repressor circuit
      of \cite{al2024competition} isolates competition for target and
      decoy binding sites and its effect on gene expression.
      We use its output to regulate one transition rate in the
      constructed six-state network.
\item Competition between cancer-cell populations can depend on
      treatment and environmental conditions, as shown by experiments
      in \cite{Keats2012Clonal,Kaznatcheev2019Games,Bacevic2017Competition,Freischel2021Competition}.
      Two-population models of competition and treatment response are
      studied in \cite{Strobl,Piretto2018}\arx{; see also \cite{Johnson21Resistance}}.
\end{enumerate}

\arxalt{We develop a tutorial on mathematical methods for studying these
models}{We study two reaction networks: the TRAIL receptor network of
Fiandaca et al.~\cite{Fiandaca26}, and a composite network for TRAIL
treatment and competition between cancer-cell lineages built on it}. Three questions
organize the analysis: which molecular species or
cell populations can disappear; which parameters determine thresholds
for extinction, persistence or response to treatment; and which
coordinates and thresholds are insensitive to changes in reaction
rates.
We begin with the intracellular receptor network
of Fiandaca et al.~\cite{Fiandaca26}, using molecular inventories,
comparison systems and asymptotic analysis. For Fiandaca's model we establish convergence to siphon-face equilibria,
criteria for the selection of the limiting face, exact convergence
rates (Theorem~\ref{t:faces}) and thresholds for the FRET response
(Theorem~\ref{t:TRAILresponse}).
The synthetic activator--repressor circuit of
Al-Radhawi et al.~\cite{al2024competition}, in which an activator and a
repressor compete for target and decoy sites, enters at the end as an
upstream regulator of one buffered transition rate of the composite
model.
The 17-species composite model couples the TRAIL network, with
constant supply of TRAIL, death receptors, procaspase-8 and c-FLIP,
and linear removal of all nine molecular species, to two competing
inherited lineages through caspase-dependent cell mortality. Only lineage~1 contains a constructed six-state network
of nonproliferating cell populations. Buffering of equilibrium
invasion thresholds connects the structural methods used here with
those of multi-strain mathematical epidemiology. We compute
the siphons, equilibria and transverse Jacobians, and derive extinction
and invasion thresholds. In the model without cell-dependent TRAIL
depletion and with sufficiently large molecular removal rate,
ten transition rates leave the invasion numbers and the
robust-permanence region unchanged (Theorem~\ref{t:composite}). In each of two explicit parameter
families, variation of one of these rates produces two supercritical
Hopf bifurcations at coexistence; in the first family there are also
two supercritical Hopf bifurcations on a resident face (Theorem~\ref{t:compositeBufferedHopf}).
The coexistence bifurcations and robust permanence persist under weak
cell-dependent TRAIL depletion. For arbitrary depletion coefficients,
the equilibria admit a scalar reduction; strong depletion can produce
bistability between tumour extinction and coexistence and, in an
explicit parameter family, seven nonnegative equilibria
(Theorem~\ref{t:compositeFeedback}). Finally, the activator--repressor
circuit regulates this same transition rate: transcription-factor
inputs can induce the bifurcations without changing the four
reproduction numbers. We study both a stationary-output coupling and
its 26-species dynamical extension, with stability relative to the
fixed site totals in the latter, under common transcription-factor
degradation rates.

\ifarxiv
The additional models are studied in \S\S\ref{s:Radhawi},
\ref{s:finite}, \ref{s:emt} and \ref{s:villa}.
For the activator--repressor circuit, Theorem~\ref{t:RadhawiSharp}
establishes equilibrium uniqueness and sharp input and decoy sensitivity
conditions for arbitrary positive degradation rates, and global
convergence for common degradation rates.
A common normalization lemma (Lemma~\ref{l:PhenotypeNormalization})
separates population size and phenotype composition.
Theorem~\ref{t:FiniteSpectral} characterizes extinction, limiting
composition and equilibria of finite phenotype-transition networks.
For Guilberteau's epithelial--mesenchymal transition (EMT) model,
Theorem~\ref{t:EMTentropyMult} studies an entropy-dependent extension
exhibiting arbitrary multistability and Hopf bifurcations.
For Villa's continuous-phenotype model, Theorems~\ref{t:GaussManyIntervals}
and~\ref{t:GaussZero} establish Gaussian convergence for positive diffusion,
sharp diffusion-threshold bounds and support-dependent thresholds
at zero diffusion, respectively.
\fi

The principal examples and mathematical questions addressed
in this paper are summarized in Table~\ref{tab:overview}, in the order
in which the examples are studied\arx{, with the additional models
below the rule}. \arx{The additional results are not required for the
proofs of the six principal theorems.}

\begin{table}[H]
\centering
\small
\setlength{\tabcolsep}{4pt}
\renewcommand{\arraystretch}{1.2}
\begin{tabular}{p{0.43\linewidth}p{0.48\linewidth}}
\toprule
Model and source & Mathematical questions and methods\\
\midrule
TRAIL signalling model of Fiandaca et al.\ \cite{Fiandaca26}
& Molecular depletion and FRET thresholds: inventory inequalities,
siphon-face selection and comparison systems.\\


Composite 17-species model of TRAIL signalling and two competing
lineages \cite{Strobl,Piretto2018}, with a constructed six-state
network in lineage~1; with and without cell-dependent TRAIL depletion
& Siphons, transverse Jacobians, caspase thresholds, invasion,
permanence, OM buffering, six Hopf bifurcations at fixed invasion
numbers, permanence under weak depletion, bistability under strong
depletion, equilibrium counts and gene regulation of bifurcations.\\
\ifarxiv
\midrule
\multicolumn{2}{l}{\it Additional models}\\
\midrule

Synthetic activator--repressor circuit of Al-Radhawi et al.\
\cite{al2024competition}
& Equilibrium uniqueness, global convergence for common degradation,
sharp input and decoy sensitivities, and reversal of transient output
orderings.\\

Finite phenotype-transition networks
& Extinction, limiting composition, equilibrium simplices and treatment
thresholds: normalization and reducible spectral blocks.\\

EMT model of Guilberteau et al.\ \cite{Guilberteau2025}
and entropy-dependent finite-state extension
& Normalization, equilibrium reduction, global convergence in specified
subclasses, arbitrary multistability and Hopf bifurcations.\\

Phenotype-structured population model of Villa et al.\ \cite{Villa2025}
& Gaussian convergence, sharp bounds on persistence intervals,
and support-dependent extinction thresholds without diffusion.\\
\fi
\bottomrule
\end{tabular}
\caption{The models and their mathematical questions and methods.}\lbl{tab:overview}
\end{table}

The first subsection of each model section introduces its equations
and reaction-network representation. The parameter-space classifications
summarize the regions for which the dynamical properties are established
and identify the remaining open problems. 
\section{Siphon-face selection and convergence rates in Fiandaca's TRAIL model and thresholds for Roux's FRET criterion}\lbl{s:trail}\lbl{s:TRAILopen}
Apoptosis is a physiological mechanism of cell death occurring
in both normal and cancer cells. Inducing apoptosis in resistant
cancer cells is an important objective of cancer therapy.
One of the pathways leading to apoptosis involves the activation
of caspase-8 ($C$).

The main four actors in the biochemical mechanisms of caspase-8 activation are procaspase-8 ($P$), the c-FLIP ($F$) regulator,  the TRAIL protein  $T$
(tumour necrosis factor-related apoptosis-inducing ligand), and the death receptors ($R$) to which TRAIL binds to.  Each of them corresponds to a minimal siphon \eqr{eq:TRAILsip}.
\Fr the assembly of $C$ involves
a death-inducing signalling complex (DISC), whose different
states are denoted by $Z_0,Z_1,Z_2,Z_3$.

In the experiments of \cite{RouxEtAl2015,Fiandaca26}, identical cultures of clonal
HeLa cancer cells were exposed to TRAIL concentrations of
25, 50 and 100 ng/ml. The cumulative observable FRET (F\"orster resonance energy transfer, measured by fluorescence microscopy
for each individual cell at five-minute intervals), and its maximal
 slope over an observation
interval $[0,\tau]$

\begin{equation}\label{eq:trail-criterion}
 Y(t)=Y(0)+\alpha_2\int_0^t C(s)\,ds, \quad
\sigma_\tau:=\max_{0\le t\le\tau}\dot Y(t)
=\alpha_2\max_{0\le t\le\tau}C(t),
\end{equation}
were obtained;
 cells were classified as sensitive if $\sigma_\tau>\theta_{\rm ref}$
and tolerant otherwise.

Despite their common genetic origin, cells exposed to the same TRAIL
dose exhibit different responses. Based on experimental data,
\cite{Fiandaca26} investigate the dose-dependent threshold surface
in the parameter space $(P(0),F(0),K_{\rm deg})$ separating sensitive
from tolerant cells. This surface is determined numerically in their
equation (15), approximated by two planes in equation (16), and
investigated analytically through the reduced system (11)--(12).

Part~\ref{it:FRETdegradation} of Theorem~\ref{t:TRAILresponse} complements these
results by proving that, whenever the response $\sigma_\tau$
at $K_{\rm deg}=0$ exceeds $\theta_{\rm ref}$,
there exists a unique critical value
$K_{\rm deg}^*=\kappa(T(0),P(0),F(0))$
of the degradation parameter, such that cells are sensitive
for $K_{\rm deg}<K_{\rm deg}^*$ and tolerant for
$K_{\rm deg}\ge K_{\rm deg}^*$.
The theorem also establishes the local Lipschitz continuity
of $\kappa$ for the full nonlinear system, with the remaining
parameters fixed and under the initial-condition assumptions
of the theorem.

We further complement the results of \cite{Fiandaca26}
by establishing global convergence to equilibria on siphon faces,
criteria for the selection of the limiting face and exact
convergence rates (Theorem~\ref{t:faces}),
as well as the nonmonotonicity and inverse-cubic asymptotics
of the FRET response with respect to the initial c-FLIP abundance
(part~\ref{it:FRETflip} of Theorem~\ref{t:TRAILresponse}), and its small-dose and large-dose
asymptotics (part~\ref{it:FRETdose} of the same theorem).
\subsection{The ten-species TRAIL reaction network and its equations}

\beF[The ten-species TRAIL receptor network of Fiandaca et al.]
\centering
\begin{minipage}[c]{0.60\linewidth}
\centering
\adjustbox{max width=\linewidth}{%
\begin{tikzpicture}[>=Latex,
  sp/.style={draw,rounded corners,align=center,minimum height=6.5mm,
             minimum width=8.5mm,font=\small},
  rx/.style={draw,fill=black,rectangle,minimum width=1.4mm,
             minimum height=3.6mm,inner sep=0pt},
  lab/.style={font=\scriptsize,align=center,inner sep=1.5pt}]
\node[freesp,fill=yellow!55!orange!35] (T)  at (-0.3, 0.0) {$T$};
\node[freesp,fill=orange!20]           (R)  at (-0.3, 2.0) {$3R$};
\node[sp,fill=blue!12]                 (Z0) at ( 3.3, 0.0) {$Z_0$};
\node[sp,fill=blue!12]                 (Z1) at ( 7.3, 0.0) {$Z_1$};
\node[sp,fill=blue!12]                 (Z2) at (11.3, 0.0) {$Z_2$};
\node[sp,fill=blue!12]                 (Z3) at ( 3.3,-3.4) {$Z_3$};
\node[freesp,fill=green!18]            (P)  at ( 5.3, 2.0) {$2P$};
\node[freesp,fill=green!18]            (F1) at ( 1.1,-1.7) {$3F$};
\node[freesp,fill=green!18]            (F2) at ( 9.3, 2.0) {$F$};
\node[cousp,fill=red!16]               (C)  at ( 9.3,-1.7) {$C$};
\node[sp,fill=violet!18]               (Y)  at ( 9.3,-4.9) {$Y$};
\node[font=\small]                     (O)  at (13.0,-4.2) {$\varnothing$};
\node[rx] (n1)  at ( 1.5, 0.0) {};
\node[rx] (n5)  at ( 5.3, 0.0) {};
\node[rx] (n8)  at ( 9.3, 0.0) {};
\node[rx] (n3)  at ( 3.3,-1.7) {};
\node[rx,draw=dsrcol,fill=dsrcol] (n7)  at ( 7.3,-1.7) {};
\node[rx,draw=tfrcol,fill=tfrcol,minimum width=2.4mm] (n10) at (11.3,-1.7) {};
\node[rx,draw=orange!85!black,fill=orange!85!black] (n11) at (11.3,-3.1) {};
\node[rx,draw=violet!80!black,fill=violet!80!black] (n12) at ( 9.3,-3.4) {};
\draw[->,asrarr] (T) to[bend left=9] (n1);
\draw[->,dsrarr] (n1) to[bend left=9] (T);
\draw[->,asrarr] (R) to[bend left=9] (n1);
\draw[->,dsrarr] (n1) to[bend left=9] (R);
\draw[->,asrarr] (n1) to[bend left=9] (Z0);
\draw[->,dsrarr] (Z0) to[bend left=9] (n1);
\node[lab,below] at (1.5,-0.30) {$1,2$};
\draw[->,asrarr] (Z0) to[bend left=9] (n5);
\draw[->,dsrarr] (n5) to[bend left=9] (Z0);
\draw[->,asrarr] (P) to[bend left=9] (n5);
\draw[->,dsrarr] (n5) to[bend left=9] (P);
\draw[->,asrarr] (n5) to[bend left=9] (Z1);
\draw[->,dsrarr] (Z1) to[bend left=9] (n5);
\node[lab,below] at (5.3,-0.30) {$3,4$};
\draw[->,asrarr] (Z1) to[bend left=9] (n8);
\draw[->,dsrarr] (n8) to[bend left=9] (Z1);
\draw[->,asrarr] (F2) to[bend left=9] (n8);
\draw[->,dsrarr] (n8) to[bend left=9] (F2);
\draw[->,asrarr] (n8) to[bend left=9] (Z2);
\draw[->,dsrarr] (Z2) to[bend left=9] (n8);
\node[lab,below] at (9.3,-0.30) {$5,6$};
\draw[->,asrarr] (Z0) to[bend left=9] (n3);
\draw[->,dsrarr] (n3) to[bend left=9] (Z0);
\draw[->,asrarr] (F1) to[bend left=9] (n3);
\draw[->,dsrarr] (n3) to[bend left=9] (F1);
\draw[->,asrarr] (n3) to[bend left=9] (Z3);
\draw[->,dsrarr] (Z3) to[bend left=9] (n3);
\node[lab,right] at (3.55,-1.70) {$7,8$};
\draw[->,dsrarr] (Z1)--(n7);
\draw[->,dsrarr] (n7) to[out=180,in=270] (Z0);
\draw[->,dsrarr] (n7)--(C);
\node[lab,below,text=dsrcol] at (7.3,-2.05) {$9$};
\draw[->,line width=1.6pt,tfrcol] (Z2)--(n10);
\draw[->,line width=1.6pt,tfrcol] (n10)--(C);
\node[lab,right,text=tfrcol] at (11.55,-1.7) {$10$};
\draw[->,thick,orange!85!black] (C)--(n11);
\draw[->,thick,orange!85!black] (n11)--(O);
\node[lab,right,text=orange!85!black] at (11.6,-2.95) {$11$};
\draw[->,thick,violet!80!black] (C)--(n12);
\draw[->,thick,violet!80!black] (n12)--(Y);
\node[lab,right,text=violet!80!black] at (9.55,-3.4) {$12$};
\end{tikzpicture}}
\end{minipage}\hfill
\begin{minipage}[c]{0.38\linewidth}
\centering
\adjustbox{max width=\linewidth}{$\scriptstyle
\begin{array}{rrcll}
\color{asrcol} 1&\color{asrcol}T+3R&\color{asrcol}\to
 &\color{asrcol}Z_0,&\color{asrcol}K_1\frac{TR^3}{\alpha_R+R^3}\\[2pt]
\color{dsrcol} 2&\color{dsrcol}Z_0&\color{dsrcol}\to
 &\color{dsrcol}T+3R,&\color{dsrcol}\bar K_1Z_0\\[2pt]
\color{asrcol} 3&\color{asrcol}Z_0+2P&\color{asrcol}\to
 &\color{asrcol}Z_1,&\color{asrcol}K_2Z_0P^2\\[2pt]
\color{dsrcol} 4&\color{dsrcol}Z_1&\color{dsrcol}\to
 &\color{dsrcol}Z_0+2P,&\color{dsrcol}\bar K_2Z_1\\[2pt]
\color{asrcol} 5&\color{asrcol}Z_1+F&\color{asrcol}\to
 &\color{asrcol}Z_2,&\color{asrcol}K_4Z_1F\\[2pt]
\color{dsrcol} 6&\color{dsrcol}Z_2&\color{dsrcol}\to
 &\color{dsrcol}Z_1+F,&\color{dsrcol}\bar K_4Z_2\\[2pt]
\color{asrcol} 7&\color{asrcol}Z_0+3F&\color{asrcol}\to
 &\color{asrcol}Z_3,&\color{asrcol}K_3Z_0F^3\\[2pt]
\color{dsrcol} 8&\color{dsrcol}Z_3&\color{dsrcol}\to
 &\color{dsrcol}Z_0+3F,&\color{dsrcol}\bar K_3Z_3\\[2pt]
\color{dsrcol} 9&\color{dsrcol}Z_1&\color{dsrcol}\to
 &\color{dsrcol}Z_0+C,&\color{dsrcol}\alpha_0Z_1\\[2pt]
\color{tfrcol}10&\color{tfrcol}Z_2&\color{tfrcol}\to
 &\color{tfrcol}C,&\color{tfrcol}\alpha_1Z_2\\[2pt]
\color{orange!85!black}11&\color{orange!85!black}C&\color{orange!85!black}\to
 &\color{orange!85!black}\varnothing,
 &\color{orange!85!black}K_{\rm deg}\frac{C}{a_C+C}\\[2pt]
\color{violet!80!black}12&\color{violet!80!black}C&\color{violet!80!black}\to
 &\color{violet!80!black}Y,&\color{violet!80!black}\alpha_2C
\end{array}$}
\medskip

{\footnotesize
\begin{tabular}{@{}ll@{}}
\fcolorbox{black}{yellow!55!orange!35}{\rule{0pt}{1.0ex}\rule{1.2ex}{0pt}} & controlled input species ($T$)\\[2pt]
\fcolorbox{black}{orange!20}{\rule{0pt}{1.0ex}\rule{1.2ex}{0pt}} & receptor/resource species ($R$)\\[2pt]
\fcolorbox{black}{green!18}{\rule{0pt}{1.0ex}\rule{1.2ex}{0pt}} & phenotype-setting species ($P,F$)\\[2pt]
\fcolorbox{black}{blue!12}{\rule{0pt}{1.0ex}\rule{1.2ex}{0pt}} & intermediate complexes ($Z_0$--$Z_3$)\\[2pt]
\fcolorbox{black}{red!16}{\rule{0pt}{1.0ex}\rule{1.2ex}{0pt}} & active caspase output ($C$)\\[2pt]
\fcolorbox{black}{violet!18}{\rule{0pt}{1.0ex}\rule{1.2ex}{0pt}} & measured FRET observable  ($Y$)
\end{tabular}}
\end{minipage}
\caption[Bipartite Volpert graph of the ten-species TRAIL receptor network]{The ten-species TRAIL receptor network of \cite{Fiandaca26}, with its twelve reactions and their rates beside it. The species colours now encode their modelling roles. The \textbf{yellow} input species $T$ represents the externally supplied TRAIL dose, hence the quantity that an experimenter or clinician may directly control. The \textbf{green} free species $P$ (procaspase-8) and $F$ (c-FLIP) are the molecular abundances whose initial values are natural candidates for a continuous phenotype variable, since they are precisely the intracellular quantities varied in the cell-to-cell response analysis of \cite{Fiandaca26}. The \textbf{red} species $C$ is the active caspase output, which is both the apoptosis-effector variable of the present model and the natural coupling variable for downstream population models. The \textbf{blue} species $Z_0,Z_1,Z_2,Z_3$ are effective receptor-associated intermediate complexes (DISC states), whereas the \textbf{violet} species $Y$ is the measured FRET observable. The free receptor $R$ is shown in \textbf{orange} to distinguish it from the controlled input $T$ and from the phenotype-setting species.

The model describes the response following a single administration of TRAIL and neglects subsequent protein synthesis ($\Lambda_T=\Lambda_R=\Lambda_P=\Lambda_F=0$). The complexes encode the successive receptor-associated states of the death-inducing signalling complex (DISC): $Z_0$ is formed by one TRAIL ligand and three receptors, $Z_1$ by adding two procaspase-8 molecules to $Z_0$, $Z_2$ by adding one c-FLIP molecule to $Z_1$, and $Z_3$ by adding three c-FLIP molecules to $Z_0$.

Reaction 12 is a measurement reaction (MER), representing the output equation $\dot Y=\alpha_2 C$ together with the corresponding removal term $-\alpha_2 C$ in the caspase equation. The stoichiometric column of reaction 10 is explicitly introduced as a modelling assumption in \cite{Fiandaca26}. Each filled bar represents either an irreversible reaction or a reversible pair. For a reversible pair, the primary direction is the one whose constant carries no bar; arrows run from its reactants into the bar and from the bar to its products. The four bars labelled by two numbers are reversible, and the barred reaction of each pair is obtained by reversing all three of its arrows. Such a bar is black because its two reactions have opposite stoichiometric types: \textcolor{asrcol}{association} into a complex and \textcolor{dsrcol}{dissociation} out of it, drawn in those two colours. An irreversible reaction instead carries one colour on its bar, on all of its arrows and on its number, namely the colour of its stoichiometric type: \textcolor{dsrcol}{brown} for the dissociation 9, \textcolor{tfrcol}{blue} for the transition 10, \textcolor{orange!85!black}{orange} for the removal 11 and \textcolor{violet!80!black}{violet} for the measurement 12. Reaction 10 is drawn with a thicker bar and thicker arrows than the other reactions, to mark that its stoichiometric column is a modelling assumption rather than an experimentally or numerically supported mechanism; the thickness carries no other meaning here. The reaction list repeats these reaction colours. A stoichiometric coefficient greater than $1$ is written inside the species box, as $3R$, $2P$ and $3F$, not on the arrow. The two boxes carrying $F$ represent the same species, drawn twice to keep the picture planar. The free species $T,R,P,F,C$ carry elliptical boxes, the complexes rounded rectangular ones, and the double rim of $C$ marks the active-caspase output.}\lbl{fig:trail}
\eeF

Unless otherwise specified, all reaction parameters are positive, among them the half-saturation
constant $a_C>0$ of the caspase degradation rate of reaction 11,
written $\alpha_{C8}$ in \cite{Fiandaca26}, and the half-saturation
constant $\alpha_R>0$ of the binding rate of reaction 1. We also allow $K_{\rm deg}=0$.

The full reaction representation is $\dot x=\Gamma v(x)$, with
$x=(T,R,Z_0,Z_1,Z_2,Z_3,P,F,C,Y)^\top$
and one column per reaction:
\begin{equation}\label{eq:TRAILfac}
\adjustbox{max width=\linewidth}{$\displaystyle
\Gamma=\begin{array}{r|rr|rr|rr|rr|rrrr}
   &K_1\tfrac{TR^3}{\alpha_R+R^3}&\bar K_1Z_0
   &K_2Z_0P^2&\bar K_2Z_1
   &K_4Z_1F&\bar K_4Z_2
   &K_3Z_0F^3&\bar K_3Z_3
   &\alpha_0Z_1&\alpha_1Z_2&K_{\rm deg}\tfrac{C}{a_C+C}&\alpha_2C\\\hline
T  &-1& 1& 0& 0& 0& 0& 0& 0& 0& 0& 0& 0\\
R  &-3& 3& 0& 0& 0& 0& 0& 0& 0& 0& 0& 0\\
Z_0& 1&-1&-1& 1& 0& 0&-1& 1& 1& 0& 0& 0\\
Z_1& 0& 0& 1&-1&-1& 1& 0& 0&-1& 0& 0& 0\\
Z_2& 0& 0& 0& 0& 1&-1& 0& 0& 0&-1& 0& 0\\
Z_3& 0& 0& 0& 0& 0& 0& 1&-1& 0& 0& 0& 0\\
P  & 0& 0&-2& 2& 0& 0& 0& 0& 0& 0& 0& 0\\
F  & 0& 0& 0& 0&-1& 1&-3& 3& 0& 0& 0& 0\\
C  & 0& 0& 0& 0& 0& 0& 0& 0& 1& 1&-1&-1\\
Y  & 0& 0& 0& 0& 0& 0& 0& 0& 0& 0& 0& 1
\end{array}$}
\end{equation}
the columns being headed by their rates, in the order of
Figure~\ref{fig:trail}.

\textbf{Four minimal siphons:}
\begin{equation}\label{eq:TRAILsip}
 \{T,Z_0,Z_1,Z_2,Z_3\},\qquad \{R,Z_0,Z_1,Z_2,Z_3\}, \qquad \{P,Z_1,Z_2\},\qquad \{F,Z_2,Z_3\},
 \end{equation}
denoted by $\mT,\mR,\mP,\mF$, respectively. Their faces in the eight core coordinates are denoted by $\mathcal F_T,\mathcal F_R,\mathcal F_P,\mathcal F_F$.

The system admits four nonincreasing molecular inventories:
\begin{equation}\label{eq:budgets}
\begin{aligned}
 Q_P&=P+2Z_1+2Z_2,
 &\dot Q_P&=-2\alpha_0Z_1-2\alpha_1Z_2,\\
 Q_T&=T+Z_0+Z_1+Z_2+Z_3,
 &\dot Q_T&=-\alpha_1Z_2,\\
 Q_R&=R/3+Z_0+Z_1+Z_2+Z_3,
 &\dot Q_R&=-\alpha_1Z_2,\\
 Q_F&=F+Z_2+3Z_3,
 &\dot Q_F&=-\alpha_1Z_2,
\end{aligned}
\end{equation}
and two independent linear conservation
laws, $R-3T=\eta$ and $Q_F-Q_T=Q_F(0)-Q_T(0)$.

\subsection{Global convergence, siphon-face selection and convergence rates}\lbl{s:TRAILpartition}

The first eight coordinates of the full system \eqref{eq:TRAILfac},
\[
 u=(T,R,Z_0,Z_1,Z_2,Z_3,P,F)^\top,
\]
form an autonomous core, since none of reactions 1--10 depends
on $C$ or $Y$. When convenient, we use the conservation law
\begin{equation}\label{eq:TRAIL}
 R=3T+\eta,\qquad \eta=R(0)-3T(0),
\end{equation}
to express the ligand binding rate as
\[
 K_1B(T),\qquad
 B(T)=\frac{T(3T+\eta)^3}{\alpha_R+(3T+\eta)^3}.
\]

\beL[Spectral abscissae of the transverse Jacobians on the TRAIL siphon faces][][facesTrans]
\label{r:facesTrans}
The transverse Jacobians of the eight-dimensional TRAIL core
satisfy
\[
 s(J^\perp_\mP)=s(J^\perp_\mR)=0,
 \qquad
 s(J^\perp_\mT)\begin{cases}
 <0,&\text{on }\operatorname{relint}\mathcal F_T,\\
 =0,&\text{on the relative boundary of }\mathcal F_T.
 \end{cases}
\]
\eeL
\begin{proof}
The three transverse Jacobians are Metzler.

On $\mathcal F_P$, with transverse variables $(P,Z_1,Z_2)$,
\[
 J^\perp_\mP=\begin{pmatrix}
  0&2\bar K_2&0\\
  0&-(\bar K_2+K_4F+\alpha_0)&\bar K_4\\
  0&K_4F&-(\bar K_4+\alpha_1)
 \end{pmatrix}.
\]
The first column vanishes, and the remaining diagonal block
is Hurwitz, since its column sums are strictly negative.

On $\mathcal F_R$, the cubic receptor binding rate implies
that the $R$ column vanishes. The remaining diagonal block,
corresponding to $(Z_0,Z_1,Z_2,Z_3)$, has nonpositive column
sums, with strictly negative sums at $Z_0$ and $Z_2$.
Since every complex has a directed path to $Z_0$, this
block is Hurwitz.

On $\mathcal F_T$, the identity $\dot Q_T=-\alpha_1Z_2$
gives
\[
 \mathbf1^\top J^\perp_\mT=-\alpha_1 e_{Z_2}^\top,
\]
hence $s(J^\perp_\mT)\le0$.
If $R,P,F>0$, the transverse block is irreducible,
and its positive right Perron vector $v$ gives
\[
 s(J^\perp_\mT)
 =-\frac{\alpha_1v_{Z_2}}{\mathbf1^\top v}<0.
\]
Otherwise, at least one of $R,P,F$ vanishes:
\begin{enumerate}
\item If $R=0$, the $T$ column vanishes.
\item If $P=0$, the block on $(T,Z_0,Z_3)$ is closed
and has zero column sums.
\item If $F=0$, the block on $(T,Z_0,Z_1,Z_3)$ is closed
and has zero column sums.
\end{enumerate}
In each case, zero is an eigenvalue, so $s(J^\perp_\mT)=0$.
\end{proof}

The output equations are
\begin{equation}\label{eq:TRAILoutput}
 \dot C=\alpha_0Z_1+\alpha_1Z_2
       -K_{\rm deg}\frac{C}{a_C+C}-\alpha_2C,
 \qquad \dot Y=\alpha_2C.
\end{equation}

\beT[Equilibria, global convergence, siphon-face selection and convergence rates of the TRAIL model][][faces]
\label{t:TRAILselect}\label{t:TRAILselectionContinuous}
\label{p:TRAILirreversibleSelection}\label{t:TRAILrates}
\label{p:TRAILpartition}\label{p:TRAILequiPart}
Write $D=T(0)$, $R_0=R(0)$, $P_0=P(0)$, $F_0=F(0)$, and
\[
 p=Q_P/2,\qquad L=\min\{Q_T,Q_R\},\qquad
 h=\bar K_4+\alpha_1,\qquad a=\frac{\alpha_1K_4}{h\alpha_0}.
\]
Use $p_0,L_0$ for the initial values of $p,L$. The limiting values, whose existence follows from the convergence part, are denoted by $p_\infty,L_\infty$, and the limiting core equilibrium by $u^*$. Assume positive core rates unless otherwise specified.
\begin{enumerate}
\item\label{it:TRAILequilibria} \textbf{Equilibrium families.}
Fix the two conserved quantities
$\eta=R(0)-3T(0)$ and $\xi=Q_F(0)-Q_T(0)$.
All nonnegative equilibria
satisfy $Z_1=Z_2=0$ and form the following three
one-parameter families on the siphon faces
$\mathcal  F_T,\mathcal  F_R,\mathcal  F_P$:
\begin{equation}\label{eq:TRAILfix}
\begin{aligned}
\mathcal  F_T:\quad
&T=0,\quad R=\eta,\quad F=\xi,\quad
 Z_0=Z_3=0,\quad P\ge0\ \text{free},\\
\mathcal  F_R:\quad
&T=-\eta/3,\quad R=0,\quad F=\xi-\eta/3,\quad
 Z_0=Z_3=0,\quad P\ge0\ \text{free},\\
\mathcal  F_P:\quad
&P=0,\quad R=3T+\eta,\quad
 Z_0=\frac{K_1TR^3}{\bar K_1(\alpha_R+R^3)},\\
&Z_3=\frac{K_3}{\bar K_3}Z_0F^3,\quad
 F+2\frac{K_3}{\bar K_3}Z_0F^3=T+Z_0+\xi,
 \quad T\ \text{free}.
\end{aligned}
\end{equation}
Put $T_{\min}=\max\{0,-\eta/3\}$ and define $Z_0(T)$ by
\eqref{eq:TRAILfix}, with $R=3T+\eta$.
In the third family the admissible values of $T$ form the half-line
$[T_{\rm low},\infty)$, where
\[
 T_{\rm low}=\begin{cases}
 T_{\min},&\xi\ge-T_{\min},\\
 T_*,&\xi<-T_{\min},
 \end{cases}
\]
and in the second case $T_*>T_{\min}$ is the unique root of
$T_*+Z_0(T_*)+\xi=0$. For each admissible $T$, the equation for $F$
in \eqref{eq:TRAILfix} determines a unique nonnegative root (it is
linear when $Z_0(T)=0$), and hence all remaining coordinates.
The equilibrium families are partitioned as follows:
\begin{enumerate}
\item If $\xi\ge-T_{\min}$, there are two distinct
one-parameter families, according to the sign of $\eta$:
\begin{enumerate}
\item If $\eta>0$, the families are on $\mathcal  F_T$
and $\mathcal  F_P$.
\item If $\eta<0$, the families are on $\mathcal  F_R$
and $\mathcal  F_P$.
\item If $\eta=0$, the families on $\mathcal  F_T$
and $\mathcal  F_R$ coincide, and the second family
is on $\mathcal  F_P$.
\end{enumerate}
In all three subcases, the two distinct families intersect
at exactly one equilibrium, characterized by $P=0$
and $T=T_{\min}$.

\item If $\xi<-T_{\min}$, there is only one
one-parameter family, on $\mathcal  F_P$, starting at
an equilibrium with $F=0$ and $T>T_{\min}$.
\end{enumerate}
Thus every core stoichiometric compatibility class contains
infinitely many equilibria, but no strictly positive equilibrium
of the core.

\item\label{it:TRAILconvergence} \textbf{Global convergence.}
Assume $K_1,\bar K_1,K_2,K_3,\bar K_3,\alpha_0,\alpha_1>0$, with all
other core reaction constants nonnegative and $\alpha_R>0$.
Every core solution with finite nonnegative initial state satisfies
$Z_1(t),Z_2(t)\to0$, and
\[
 \operatorname{dist}\bigl(u(t),
 \mathcal F_P\cup \mathcal F_T\cup \mathcal F_R\bigr)\longrightarrow0.
\]
Moreover the solution converges to a single equilibrium, determined by
the limits of the four inventories \eqref{eq:budgets}. In particular, $p_\infty,L_\infty$ exist and $p_\infty L_\infty=0$.

\item\label{it:TRAILbounds} \textbf{Sufficient conditions for face selection.}
Under the hypotheses of part~\ref{it:TRAILconvergence}:
\begin{enumerate}
\item If
\begin{equation}\label{eq:TRAILselect}
 Q_P(0)<2L_0,
\end{equation}
the limiting equilibrium belongs to $\mathcal F_P$ but not to $\mathcal F_T\cup \mathcal F_R$.
More generally $Q_P(0)<2Q_T(0)$ excludes $\mathcal F_T$, and
$Q_P(0)<2Q_R(0)$ excludes $\mathcal F_R$.
\item\label{it:TRAILretain} Let $U=Q_F-\alpha_1Z_2/h$. If $U(0)>0$, then
\begin{equation}\label{eq:TRAILflipretain}
 Q_F(\infty)\ge U(0)\exp(-aQ_P(0)/2)>0.
\end{equation}
In particular this also implies $F^*>0$.
If $\bar K_4>0$, the condition $U(0)>0$ holds for every
$Q_F(0)>0$.
\item\label{it:TRAILlower} Suppose the complexes are absent initially, $D,R_0,P_0,F_0>0$
and $K_4>0$, so $L_0=\min\{D,R_0/3\}$ and $a>0$.
If $F_0\le L_0$, the limiting equilibrium belongs to $\mathcal F_P$
but not $\mathcal F_T\cup \mathcal F_R$, for every $P_0$. If $F_0>L_0$, the same
conclusion follows from
\begin{equation}\label{eq:TRAILselectStrong}
 \frac{P_0}{2}< L_0+\frac1a\log\frac{F_0}{F_0-L_0},
\end{equation}
which is strictly weaker than \eqref{eq:TRAILselect} under the
initial conditions of this item, the complexes being absent at
time zero; \eqref{eq:TRAILselect} itself is stated for arbitrary
initial complexes.
The same face-selection conclusion holds at equality in
\eqref{eq:TRAILselectStrong}.
\item\label{it:TRAILupper} Under the hypotheses of the preceding item, assume in addition that all
core rates are positive and $F_0>L_0$. Put
$\mu=\min\{\bar K_3,\bar K_4\}$ and let $f_*>0$ be the unique root of
\begin{equation}\label{eq:TRAILflipLower}
 \mu(F_0-L_0-f)-3K_3L_0f^3-K_4L_0f=0.
\end{equation}
Then $F(t)\ge f_*$ for all $t\ge0$, and
\begin{equation}\label{eq:TRAILselectResidual}
 P^*> P_0-2L_0\left(1+\frac{1}{af_*}\right).
\end{equation}
In particular, $P_0/2\ge L_0(1+1/(af_*))$ ensures $P^*>0$.
When $P^*>0$, the limiting equilibrium belongs to the relative
interior of $\mathcal F_T$ if $\eta>0$, to the relative interior of
$\mathcal F_R$ if $\eta<0$, and to $\mathcal F_T\cap\mathcal F_R$
if $\eta=0$, with $F^*>0$.
\end{enumerate}

\item\label{it:TRAILcontinuity} \textbf{Continuity, finite-time criteria and simultaneous depletion.}
Assume initially positive free
amounts $D,R_0,P_0,F_0$, with absent initial complexes. For $F_0>L_0$ define
\[
 L_-=L_0+a^{-1}\log\frac{F_0}{F_0-L_0},\qquad
 L_+=L_0\left(1+\frac{1}{af_*}\right),
\]
where $f_*$ and $\mu$ are defined in the preceding part.
Still for $F_0>L_0$, put $c_0=F_0-L_0$,
let $f_1$ be the unique positive root of
\[
 \mu(F_0-f_1)=L_0\max\{3K_3f_1^3,K_4f_1\},
\]
and define
\begin{equation}\label{eq:TRAILsharperUpper}
 \widehat f=\min\{c_0,f_1\},\qquad
 \widehat L_+=L_0\left(1+\frac{1}{a\widehat f}\right).
\end{equation}
Then:
\begin{enumerate}
\item The maps from the initial free amounts and the positive core
rate constants to $(p_\infty,L_\infty)$ and to the limiting core
equilibrium are continuous, including at simultaneous depletion.
The inventories converge locally uniformly in these data.
\item For any constant $f>0$ such that $F(t)\ge f$ for all $t\ge0$,
put $b_f=1+1/(af)$. Such a constant exists, locally uniformly
in the data. The following finite-time criteria are necessary and
sufficient for the indicated limiting configurations:
\begin{equation}\label{eq:TRAILfiniteSelection}
\begin{aligned}
 L_\infty>0 &\quad\Longleftrightarrow\quad
      p(t)<L(t)\text{ for some }t\ge0,\\
 p_\infty>0 &\quad\Longleftrightarrow\quad
      p(t)>b_f L(t)\text{ for some }t\ge0,\\
 p_\infty=L_\infty=0 &\quad\Longleftrightarrow\quad
      L(t)\le p(t)\le b_f L(t)\text{ for all }t\ge0.
\end{aligned}
\end{equation}
\item If $F_0>L_0$, the improved bound $F(t)\ge\widehat f$ holds
with $\widehat f$ from \eqref{eq:TRAILsharperUpper}, and
\begin{equation}\label{eq:TRAILresidualSharper}
 P^*>P_0-2\widehat L_+,
 \qquad L_-<\widehat L_+<L_+.
\end{equation}
For fixed $D,R_0,F_0$ and positive core rates, the set
\[
 \mathcal S=\{p_0>0:p_\infty=L_\infty=0\}
\]
is nonempty and compact, contained in $(L_-,\widehat L_+)$.
For $p_0<\min\mathcal S$ only procaspase is depleted; for
$p_0>\max\mathcal S$ only the limiting ligand or receptor inventories
are depleted. When $\eta=0$, both ligand and receptor inventories
are depleted together. At every point of $\mathcal S$,
\begin{equation}\label{eq:TRAILcriticalEquilibrium}
 (P^*,T^*,R^*,F^*)=(0,\max\{-\eta/3,0\},
                     \max\{\eta,0\},F_0-L_0),\qquad Z_j^*=0\ (0\le j\le3).
\end{equation}
If $F_0\le L_0$, $\mathcal S$ is empty and only procaspase is depleted.
On the region $F_0>L_0$, the sets $\mathcal S$ have a closed graph
in the other data. If $\mathcal S$ at the limiting data is a singleton,
all nearby critical amounts converge to its unique element.
Consequently all seven nonempty subsets of $\{P,T,R\}$ occur as the set
of depleted free species among $P,T,R$, for suitable positive free initial
amounts and positive core rates.
\end{enumerate}

\item\label{it:TRAILdegenerate} \textbf{Exact threshold without c-FLIP sequestration and reverse capture.}
Keep the positive free initial amounts, absent initial complexes and
positive core rates of part~\ref{it:TRAILcontinuity}, except
that we consider separately the regimes $K_3=\bar K_4=0$
and $K_3,\bar K_4>0$. Assume $F_0>L_0$.
\begin{enumerate}
\item If $K_3=\bar K_4=0$, the exact procaspase threshold is
\begin{equation}\label{eq:TRAILexactDegenerate}
 p_c=L_0+\frac{\alpha_0}{K_4}\log\frac{F_0}{F_0-L_0}.
\end{equation}
For $p_0<p_c$ only procaspase is depleted, at $p_0=p_c$ simultaneous
depletion occurs, and for $p_0>p_c$ only the limiting ligand or receptor
inventories are depleted, with $P^*=2(p_0-p_c)$.
\item For positive $K_3,\bar K_4$, define
\[
 \varepsilon_F=\frac{3K_3L_0F_0^3}{\bar K_3}
                  +\frac{\bar K_4}{h}L_0,
 \qquad c_0=F_0-L_0.
\]
If $\varepsilon_F<c_0$, an additional upper bound for the
simultaneous-depletion set is
\begin{equation}\label{eq:TRAILweakSequestration}
 L_-<p_0<L_0+\frac{\log(F_0/c_0)}{a(1-\varepsilon_F/c_0)}
       =:L_{+,0},\qquad p_0\in\mathcal S.
\end{equation}
Moreover $p_0\ge L_{+,0}$ implies $P^*>0$.
For fixed other rates and initial amounts $D,R_0,F_0$, all points of
$\mathcal S$ converge to the threshold \eqref{eq:TRAILexactDegenerate}
as $(K_3,\bar K_4)\to(0,0)$ through positive values, in the sense that
$\sup_{p_0\in\mathcal S}|p_0-p_c|\to0$.
\end{enumerate}

\item\label{it:TRAILdecay} \textbf{Convergence rates on the siphon faces and their intersections.}
For $a_C,\alpha_2>0$, $K_{\rm deg}\ge0$, one has $C(t)\to0$ and
$Y(\infty)$ is finite. Put
\[
 \ell=\bar K_2+\alpha_0+\frac{\alpha_1K_4F^*}{h},\qquad
 \delta_C=\alpha_2+K_{\rm deg}/a_C.
\]
\begin{enumerate}
\item\label{it:TRAILrateP} If $u^*$ belongs to the relative interior of $\mathcal F_P$ and
$P(0)>0$, define
\[
 k_P=2K_2Z_0^*\frac{\alpha_0+\alpha_1K_4F^*/h}{\ell}>0.
\]
Then
\begin{equation}\label{eq:TRAILratesP}
 P(t)\sim\frac1{k_Pt},\qquad
 C(t)\sim\frac1{2k_P\delta_C t^2},\qquad
 Y(\infty)-Y(t)\sim\frac{\alpha_2}{2k_P\delta_C t}.
\end{equation}
Moreover,
$Z_1(t)/P(t)^2\to K_2Z_0^*/\ell$ and
$Z_2(t)/P(t)^2\to K_4F^*K_2Z_0^*/(h\ell)$.
\item\label{it:TRAILrateR} If $u^*$ belongs to the relative interior of $\mathcal F_R$ and
$R(0)>0$, define
\[
 b_R=\frac{K_1T^*}{\alpha_R},\qquad
 q_R^*=\frac{K_4F^*K_2(P^*)^2}{h\ell},\qquad
 k_R=\frac{3\alpha_1q_R^*b_R}{\bar K_1+\alpha_1q_R^*}>0.
\]
Then
\begin{equation}\label{eq:TRAILratesR}
 R(t)\sim(2k_Rt)^{-1/2},\qquad
 Z_0(t)\sim\frac{b_R}{\bar K_1+\alpha_1q_R^*}R(t)^3,
 \qquad Z_2(t)\sim q_R^*Z_0(t).
\end{equation}
In particular $C(t)=\Theta(t^{-3/2})$ and
$Y(\infty)-Y(t)=\Theta(t^{-1/2})$.
\item\label{it:TRAILrateT} If $u^*$ belongs to the relative interior of $\mathcal F_T$, the
core trajectory converges exponentially to $u^*$. The output
$C(t)$ and the tail $Y(\infty)-Y(t)$ also decay exponentially.
\item\label{it:TRAILrateIntersections} Suppose the free ligand, receptor, procaspase and c-FLIP
are initially positive (the complexes may be present). Assume $L(t)\to0$. Then $F^*>0$ by part~\ref{it:TRAILretain}.
Define
\[
 g=\frac{\alpha_1 K_4 F^*}{h},\qquad r_*=1+\frac{\alpha_0}{g},
 \qquad m=\begin{cases}1&\eta>0,\\3&\eta<0,\\4&\eta=0.\end{cases}
\]
If $P^*>0$ and $m=1$, part~\ref{it:TRAILrateT} applies. For $m=3,4$, define
\[
 b_*=\begin{cases}27K_1T^*/\alpha_R&m=3,\\27K_1/\alpha_R&m=4.\end{cases}
\]
If $P^*>0$ and $m=3$ or $4$, put
\[
 q_* =\frac{K_4F^*K_2(P^*)^2}{h\ell},\qquad
 k=\frac{\alpha_1 q_* b_*}{\bar K_1+\alpha_1 q_*},\quad n=m.
\]
If $P^*=0$, set $n=m+2$ and
\[
 \zeta=\begin{cases}
 \displaystyle\left(\frac{\bar K_1}{K_1 R^{*3}/(\alpha_R+R^{*3})}
      +1+\frac{K_3(F^*)^3}{\bar K_3}\right)^{-1}&m=1,\\[4pt]
 b_*/\bar K_1&m=3,4,
 \end{cases}
 \qquad k=\frac{4r_*^2g K_2\zeta}{\ell}.
\]
In this latter case $p(t)\sim r_*L(t)$, $P(t)\sim2r_* L(t)$ and
$Z_0(t)\sim\zeta L(t)^m$.
In all the algebraic cases of this item, $k>0$, $n>1$, and
\begin{equation}\label{eq:TRAILintersectionRates}
 \begin{aligned}
 L(t)&\sim [ (n-1)kt]^{-1/(n-1)},\\
 \alpha_1Z_2(t)&\sim kL(t)^n,\qquad
 \alpha_0Z_1(t)+\alpha_1Z_2(t)\sim r_*kL(t)^n,\\
 C(t)&\sim \frac{r_*k}{\delta_C}L(t)^n,\qquad
 Y(\infty)-Y(t)\sim\frac{\alpha_2r_*}{\delta_C}L(t).
 \end{aligned}
\end{equation}
Moreover, when $m=3$, $R(t)\sim3L(t)$; when $m=4$,
$T(t)\sim L(t)$ and $R(t)\sim3L(t)$. When $m=1$ and $P^*=0$,
$T(t)\sim(\bar K_1\zeta/a_*) L(t)$, where
$a_*=K_1R^{*3}/(\alpha_R+R^{*3})$.
\end{enumerate}
\end{enumerate}
\eeT
The proof is given in \S\ref{s:TRAILproofsCore}.

\medskip
\noindent\textbf{Classification of limiting siphon faces and decay rates.}
Assume positive core reaction rates, initially absent complexes and
$D=T(0),R_0=R(0),P_0=P(0),F_0=F(0)>0$.
Use the notation of Theorem~\ref{t:faces}.
For $F_0>L_0$ one has $L_-<\widehat L_+<L_+$. The following regions exhaust the
positive initial amounts. All trajectories converge to a single equilibrium,
with $F^*>0$.

\begin{center}
\small
\renewcommand{\arraystretch}{1.25}
\begin{tabular}{@{}p{.28\linewidth}p{.38\linewidth}p{.25\linewidth}@{}}
\toprule
Parameter region & Established limiting face & Open problems\\
\midrule
$F_0\le L_0$ & $\operatorname{relint}\mathcal F_P$ & None concerning face selection.\\
$F_0>L_0$, $p_0\le L_-$ & $\operatorname{relint}\mathcal F_P$ & None concerning face selection.\\
$F_0>L_0$, $L_-<p_0<\widehat L_+$ & Procaspase depletion alone, ligand/receptor depletion alone, or simultaneous depletion; all three occur. & Uniqueness of the simultaneous-depletion threshold.\\
$F_0>L_0$, $p_0\ge \widehat L_+$ & $P^*>0$; $\operatorname{relint}\mathcal F_T$ if $\eta>0$, $\operatorname{relint}\mathcal F_R$ if $\eta<0$, and $\mathcal F_T\cap \mathcal F_R$ if $\eta=0$. & None concerning face selection.\\
\bottomrule
\end{tabular}
\end{center}
Here relative interiors refer to the core coordinates. For each fixed
$D,R_0,F_0$ with $F_0>L_0$, the simultaneous-depletion set in the variable
$p_0$ is nonempty and compact, and lies in $(L_-,\widehat L_+)$.
The sign of $\eta$ determines which of $Q_T,Q_R$ can vanish, with both
vanishing when $\eta=0$ and $L_\infty=0$. The orders of the vanishing free
concentrations in the seven attainable limiting configurations are
as follows (the exponential entry is an upper decay bound):
\[
\begin{array}{c|c|c}
\text{vanishing inventories}&\text{order}&\text{decay of free concentrations}\\\hline
 Q_P&2&t^{-1}\\
 Q_T&1&\text{exponential}\\
 Q_R&3&t^{-1/2}\\
 Q_T,Q_R&4&t^{-1/3}\\
 Q_P,Q_T&3&t^{-1/2}\\
 Q_P,Q_R&5&t^{-1/4}\\
 Q_P,Q_T,Q_R&6&t^{-1/5}
\end{array}
\]

The face-selection regions and the seven attainable decay orders
follow from parts~\ref{it:TRAILbounds}, \ref{it:TRAILcontinuity}
and \ref{it:TRAILdecay} of Theorem~\ref{t:faces}.

\beO[Uniqueness of the simultaneous-depletion threshold][][TRAILfaces]
For fixed $D,R_0,F_0$ with $F_0>L_0$ and positive core rates,
Part~\ref{it:TRAILcontinuity} of Theorem~\ref{t:faces} gives a nonempty compact
set $\mathcal S$ of procaspase amounts $p_0=P_0/2$ leading to
simultaneous depletion, together with the exact finite-time
criteria \eqref{eq:TRAILfiniteSelection}. Part~\ref{it:TRAILdegenerate}
gives a unique explicit threshold at $K_3=\bar K_4=0$ and bounds
all points of $\mathcal S$ near this threshold for small positive
$K_3,\bar K_4$. Determine whether $\mathcal S$ is a singleton for
arbitrary positive rates and, if so, determine its differentiability
with respect to the other positive data. Continuity in the singleton
case already follows from part~\ref{it:TRAILcontinuity}.
Determine also the selection set and its regularity when exactly
one of $K_3,\bar K_4$ vanishes, and whether the exact threshold
can be continued uniquely away from the doubly degenerate case.
\eeO

\medskip
\noindent\textbf{Irreversible reactions and selection of equilibria.}
The eight-dimensional core has a continuum of equilibria even after
its two conservation laws are fixed. The active caspase $C$ is an
output, not a Lyapunov function for this core: its derivative can
have either sign. Instead the cumulative activation amounts
$A_j(t)=\alpha_j\int_0^t Z_{j+1}(s)\,ds$, $j=0,1$, give
\[
 p(t)=p_0-A_0(t)-A_1(t),\qquad
 L(t)=L_0-A_1(t),\qquad
 Q_F(t)=Q_F(0)-A_1(t).
\]
Their limits record which amounts were irreversibly consumed.
In particular, $A_0+A_1$ is the cumulative production of caspase,
while $p$ is its complementary nonincreasing inventory.
The limiting core equilibrium is determined by the terminal inventories,
not by the two conserved quantities alone. The cumulative output
$Y(\infty)$ also depends on the degradation history when $K_{\rm deg}>0$:
\[
 Y(\infty)-Y(0)=C(0)+p_0-p_\infty
       -K_{\rm deg}\int_0^\infty\frac{C(t)}{a_C+C(t)}\,dt.
\]
This follows by integrating the output and inventory equations.

Write $\Gamma_0$ for the eight core rows of reaction columns 1--8
and $\Gamma_1$ for those of columns 9--10. Then
$\operatorname{rank}\Gamma_0=4$ and
$\operatorname{rank}(\Gamma_0,\Gamma_1)=6$.
The four inventories in \eqref{eq:budgets} span
$\ker\Gamma_0^\top$, whereas two independent linear combinations
remain conserved by the full core. Thus the quotient
\[
 \ker\Gamma_0^\top/\ker\bigl((\Gamma_0,\Gamma_1)^\top\bigr)
\]
has dimension two. Representatives are $p$ and $Q_T$.
In general this dimension is the increase in stoichiometric rank
when the irreversible reactions are added; it need not equal the
dimension of the set of equilibria.

The strictly positive linear inventory $V=p+Q_T+Q_R+Q_F$ satisfies
$\dot V=-\alpha_0 Z_1-4\alpha_1 Z_2$. More generally, for a network
$\dot x=\Gamma_0v_0(x)+\Gamma_1v_1(x)$, suppose there is a vector
$w\gg0$ with $w^\top\Gamma_0=0$ and
$w^\top\Gamma_1\ll0$. With locally Lipschitz nonnegative rates
positive exactly when their reactants are present, $w^\top x$
bounds the nonnegative trajectories and its derivative is a negative
linear combination of the irreversible reaction rates. These rates
are integrable and uniformly continuous, hence tend to zero.
At every omega-limit point its zero set is a siphon: a complete
nonnegative orbit through the point has zero derivative at every
zero coordinate, excluding any reaction that produces that coordinate
with all its reactants present. Consequently the distance to the
union of siphon faces disabling all reactions of $\Gamma_1$ tends
to zero. This condition is checked by intersecting the siphons with
every reactant support of $\Gamma_1$. For TRAIL the inclusion-minimal
siphons satisfying it are $\mP,\mT,\mR$, not $\mF$ alone.
This argument establishes attraction to a union of faces, but
not convergence to a single equilibrium. The latter requires
analysis of the surviving dynamics, as in the two-dimensional
cooperative system in the proof of Theorem~\ref{t:faces}.

The structural separation of reversible and irreversible reaction
vectors and the localization of omega-limit sets on invariant faces
are related to the extended detailed-balance theory of Gorban and
Yablonsky (2011) and Gorban, Mirkes and Yablonsky (2013).\footnote{A.~N.~Gorban and G.~S.~Yablonsky, \emph{Extended detailed balance for systems with irreversible reactions}, Chemical Engineering Science 66 (2011), 5388--5399; A.~N.~Gorban, E.~M.~Mirkes and G.~S.~Yablonsky, \emph{Thermodynamics in the limit of irreversible reactions}, Physica A 392 (2013), 1318--1335.}
The separation condition in the former work is
$\operatorname{conv}\{\gamma_j:j\in\mathcal R_1\}\cap
\operatorname{im}\Gamma_0=\varnothing$; positivity of $w$ is an
additional requirement of the boundedness argument above.
Drainable and self-replicable siphons provide another related
structural approach \cite{deshpande--gopalkrishnan-2014}.
The selection of one limiting face and the continuity and rates of
depletion motivate the following questions.

\beO[Inventory Lyapunov functions and limiting siphon faces beyond TRAIL][][TRAILinventoryGeneral]
\begin{enumerate}
\item For networks decomposed into inventory-preserving and
irreversible reactions, characterize the cone
$\{w\ge0:w^\top\Gamma_0=0,\ w^\top\Gamma_1\le0\}$
and its strictly positive certificates by stoichiometric rank,
siphon supports and linear programming. Determine which of the
candidate limiting faces are attainable from positive initial data,
and under what conditions the terminal inventories uniquely determine
a globally attracting equilibrium of the surviving reversible subsystem.
In particular, determine when the quotient of conservation-law spaces
above controls the dimension of the equilibrium families, and when
it does not.
\item The two-inventory argument of Theorem~\ref{t:faces},
part~\ref{it:TRAILcontinuity}, applies whenever nonnegative,
nonincreasing $p,L$ satisfy $p_\infty L_\infty=0$ and
\[
 L(t)-L_\infty\le p(t)-p_\infty
     \le b[L(t)-L_\infty],\qquad b\ge1.
\]
Indeed these inequalities imply the finite-time tests in
\eqref{eq:TRAILfiniteSelection} (with $b_f=b$), and bound the
two remaining depletions by $\min(p,L)$ and $b\min(p,L)$,
respectively. Finite-time continuous dependence and a locally
bounded $b$ then imply continuity of the terminal inventories
and locally uniform convergence on compact parameter sets.
Find structural or kinetic hypotheses implying these tail inequalities
and complementarity in other networks. Extend the argument to three
or more competing inventories, characterizing the attainable zero
sets and continuity across their intersections.
\item Under simultaneous depletion, if $\dot L<0$ eventually,
$\dot p/\dot L\to r_*>0$ and
$-\dot L\sim k_0 L^m p^q$ with $k_0>0$, $m,q\ge0$, $m+q>1$,
then integration gives $p\sim r_*L$ and
\[
 L(t)\sim[(m+q-1)k_0r_*^qt]^{-1/(m+q-1)}.
\]
Determine conditions under which the stable linear filtering used
in \eqref{eq:TRAILslowfilter} gives these flux asymptotics directly
from reaction orders and the stable intermediate-complex block.
Extend the calculation to higher-dimensional critical transverse
blocks, several simultaneous depletions, and non-mass-action rate laws.
Distinguish kinetic orders from stoichiometric coefficients.
\item For a Markov jump network with the same stoichiometric
certificate, each irreversible jump decreases $w^\top X$ by at
least $c=\min_j(-w^\top\gamma_j)>0$, while all other jumps
preserve it. Thus the number of irreversible jumps is bounded
pathwise by $\lfloor w^\top X(0)/c\rfloor$. Determine the
terminal communicating classes within the finite inventory sublevel
sets (for integer counts), the effect of stoichiometric residues
on literal siphon depletion, and the large-system-size concentration
of limiting inventories and face-selection probabilities. Determine
how the deterministic nonlinear decay exponents are related to the
scales of the last depletion jumps.
\end{enumerate}
\eeO

\subsection{Bounds, thresholds and asymptotics of the TRAIL FRET responses}\lbl{s:TRAILbound}\lbl{s:TRAILsolutions}\lbl{s:TRAILasym}\lbl{s:TRAILcumulative}\lbl{s:TRAILapp}
In addition to the maximum slope $\sigma_\tau$ defined in
\eqref{eq:trail-criterion}, we use the cumulative response and the cumulative input
\[
 \mathcal Y_\tau=Y(\tau)-Y(0)=\alpha_2\int_0^\tau C(t)\,dt,
 \qquad S_{\rm in}(t)=\int_0^t I(s)\,ds,\quad I=\alpha_0Z_1+\alpha_1Z_2.
\]
The cumulative response is a model observable; we do not assume that
the experimental threshold for the maximum slope is also a threshold
for this observable. Conditions for monotonicity of integrated outputs
are studied in \cite{WafiOliveiraSontag2026}.
The equations for $(T,R,Z_0,Z_1,Z_2,Z_3,P,F)$ contain neither
$K_{\rm deg},a_C$ nor $\alpha_2$. Therefore, holding the upstream initial
state and all other parameters fixed,
\begin{equation}\label{eq:trailinsens}
 \frac{\partial u(t)}
 {\partial(K_{\rm deg},a_C,\alpha_2)}=0\qquad(t\ge0).
\end{equation}
The terminal set $\{C,Y\}$ is output-complete: only rates 11 and 12
depend on these variables, and their restricted stoichiometric columns
have rank two. This gives a zero value of the full-rank index formula; the full
network has conservation laws and a cumulative output, so the
regular steady-state localization theorem is not invoked here. The identity
\eqref{eq:trailinsens} holds along trajectories, independently of
steady-state localization theory.
The observable $\dot Y=\alpha_2C$ remains sensitive to the terminal
parameters.

A continuous phenotype is a real-valued trait or a vector of traits
assigned to a cell. In the TRAIL model one may take, for example,
$x=(R_0,P_0,F_0,K_{\rm deg})$, with the remaining rates fixed. These
coordinates include molecular abundances and a fitted kinetic parameter;
they need not all be directly measured protein concentrations.
Let $\mu$ be the probability distribution of these initial cell states.
The predicted sensitive fraction $S(D)$ is
\begin{equation}\label{eq:TRAILfraction}
 S(D)=\int\mathbf1_{\{\sigma_\tau(D,x)>\theta_{\rm ref}\}}\,\mu(dx).
\end{equation}
This formula retains the continuous distribution of cell states even
though the observed outcome has two classes.

\beT[Bounds, monotonicity, thresholds and asymptotics of the TRAIL FRET responses][][TRAILresponse]
\label{t:TRAILtol}\label{p:TRAILinput}\label{p:TRAILcompR}\label{p:fret}\label{t:TRAILglobalK}\label{p:TRAILfractionK}\label{p:TRAILmon}\label{p:TRAILKgraph}\label{p:TRAILglobalK}\label{t:TRAILcubic}\label{p:TRAILflipthreshold}\label{p:TRAILcubic}\label{t:TRAILsmallD}\label{t:TRAILlargeD}\label{p:TRAILcumFinite}\label{p:TRAILresponsePartition}\label{p:TRAILcumOrder}\label{t:TRAILcumFlip}\label{t:TRAILcumLong}
Fix $\tau>0$, $a_C,\alpha_2>0$, $K=K_{\rm deg}\ge0$ and positive core rates.
Unless otherwise specified, the complexes are absent initially and
$D=T(0)>0$, $R_0=R(0)>0$, $P_0=P(0)>0$, $F_0=F(0)\ge0$,
$C_0=C(0)=0$. Write $p_0=P_0/2$ and $L_0=\min\{D,R_0/3\}$
under these initial conditions. The response is regarded as a function
of the parameter being varied, with the other data fixed. The dose $D$ is an initial amount in the model; no conversion from an experimental dose unit is assumed.
\begin{enumerate}
\item\label{it:FRETcomparison} \textbf{Inventory and Metzler comparison bounds.}
\begin{enumerate}
\item\label{it:FRETinventory} For any nonnegative initial state, the procaspase inventory yields a first bound for the
FRET response. Set $H=C+Q_P/2=C+P/2+Z_1+Z_2$. Then
\begin{equation}\label{eq:H}
 \frac{d}{dt}(H+Y)=-K_{\rm deg}\frac{C}{a_C+C}\le0,
\end{equation}
so that, for every $t\ge0$,
\begin{equation}\label{eq:FRETbound}
 0\le Y(t)-Y(0)\le H(0),\qquad
 0\le\dot Y(t)\le\alpha_2H(0).
\end{equation}
In particular,
\begin{equation}\label{eq:tol}
 \alpha_2H(0)\le\theta_{\rm ref}
 \quad\Longrightarrow\quad\sigma_\tau\le\theta_{\rm ref}
 \quad\text{for every }\tau>0.
\end{equation}

\item\label{it:FRETmetzler} Allow $R_0=0$ and $C_0\ge0$ in the common initial conditions.
Put
\[
\begin{gathered}
 \underline P_\tau=\frac{P_0}{1+2K_2DP_0\tau}\quad(\tau<\infty),
 \qquad \underline P_\infty=0,\qquad f_-=(F_0-3D)_+,\\
 q_R=\frac{R_0^3}{\alpha_R+R_0^3},\qquad
 b_{\rm comp}=D\max\{K_1q_R,\bar K_3\}.
\end{gathered}
\]
Define
\begin{equation}\label{eq:TRAIL-compare-coefficients}
\begin{aligned}
 a_\tau&=\bar K_1+K_3f_-^3+K_2\underline P_\tau^2,
 &b&=\bar K_2+\alpha_0,&c&=K_2P_0^2,\\
 d&=\bar K_2+\alpha_0+K_4f_-,
 &e&=\bar K_4,&g&=K_4F_0,&h&=\bar K_4+\alpha_1,\\
 \delta&=d-eg/h,
 &\Delta_\tau&=a_\tau\delta-bc,&
 A_\tau&=\begin{pmatrix}-a_\tau&b&0\\c&-d&e\\0&g&-h\end{pmatrix}.
\end{aligned}
\end{equation}
Let $e_1=(1,0,0)^\top$ and $w=(0,\alpha_0,\alpha_1)^\top$.

Define the strictly increasing function
\[
 G_K(s)=\alpha_2s+K\frac{s}{a_C+s},\qquad s\ge0,
\]
and denote by $\rho_K(v)$ the nonnegative solution of
$G_K(\rho_K(v))=v$. Equivalently,
\begin{equation}\label{eq:TRAIL-rho}
 \rho_K(v)=\frac{v-K-\alpha_2a_C+
 \sqrt{(K+\alpha_2a_C-v)^2+4\alpha_2a_Cv}}{2\alpha_2}.
\end{equation}

For $z=(Z_0,Z_1,Z_2)^\top$ and
$I=\alpha_0Z_1+\alpha_1Z_2$, one has
\begin{equation}\label{eq:TRAIL-Metzler-comp}
 \dot z\le A_\tau z+b_{\rm comp}e_1\quad(0\le t\le\tau),\qquad
 0\le I(t)\le \max\{\alpha_0,\alpha_1\}\min\{D,P_0/2\}.
\end{equation}
For every observation time $\tau>0$ this gives
\begin{equation}\label{eq:TRAIL-finite-U}
 I(t)\le U_\tau:=\min\left\{
 \max\{\alpha_0,\alpha_1\}\min\{D,P_0/2\},
 \ b_{\rm comp}\,w^\top\int_0^\tau e^{A_\tau s}e_1\,ds\right\},
 \qquad 0\le t\le\tau.
\end{equation}
If $\delta>0$ and $\Delta_\infty>0$, then the all-time bound is
\begin{equation}\label{eq:TRAIL-U}
 I(t)\le U_\infty:=\min\left\{
 \max\{\alpha_0,\alpha_1\}\min\{D,P_0/2\},
 \frac{b_{\rm comp}c}{\Delta_\infty}\left(\alpha_0+\alpha_1\frac gh\right)
 \right\}.
\end{equation}
For fixed $D,R_0,P_0$ and positive $K_3,K_4,\alpha_1$,
the second term in \eqref{eq:TRAIL-U} is asymptotic, as $F_0\to\infty$,
to $b_{\rm comp}K_2P_0^2/(K_3F_0^3)$.
For the coefficients of \eqref{eq:TRAIL-compare-coefficients}, put
\[
 R_{\rm comp}(\tau)=\sqrt{\frac{bc}{a_\tau d}+\frac{eg}{dh}}.
\]
Then $s(A_\tau)<0$ if and only if $R_{\rm comp}(\tau)<1$,
with the analogous equalities and reversed inequalities at and above one.
In this case
\[
 \Delta_\tau=a_\tau d(1-R_{\rm comp}(\tau)^2),\qquad
 U_\tau\le\frac{b_{\rm comp}c(\alpha_0+\alpha_1g/h)}
 {a_\tau d(1-R_{\rm comp}(\tau)^2)}.
\]

For any $\tau>0$,
\begin{equation}\label{eq:TRAIL-new-slope}
 \sigma_\tau\le\alpha_2\min\left\{H(0),
 \max\{C_0,\rho_{K_{\rm deg}}(U_\tau)\}\right\}.
\end{equation}
Set $c_\theta=\theta_{\rm ref}/\alpha_2>0$.
The two inequalities
\begin{equation}\label{eq:TRAIL-K-sufficient}
 C_0\le c_\theta,\qquad
 K_{\rm deg}\ge\frac{a_C+c_\theta}{c_\theta}
 (U_\tau-\alpha_2c_\theta)_+
\end{equation}
ensure $\sigma_\tau\le\theta_{\rm ref}$.
If $\delta,\Delta_\infty>0$, the same assertion holds for every
$\tau$ with $U_\infty$ in place of $U_\tau$.

\end{enumerate}

\item\label{it:FRETdegradation} \textbf{Caspase degradation.} Write $C_K(t)$ for the solution at degradation rate $K$, and $\sigma_\tau(K)=\alpha_2\max_{[0,\tau]}C_K$. Other parameters and initial data are fixed.
\begin{enumerate}
\item\label{it:FRETKsensitivity} For arbitrary nonnegative initial core data and $C_0\ge0$,
\begin{equation}\label{eq:TRAIL-K-sensitivity}
 \partial_K C_K(t)=
 -\int_0^t\frac{C_K(s)}{a_C+C_K(s)}
 \exp\!\left(-\int_s^t
 \left[\alpha_2+\frac{Ka_C}{(a_C+C_K(r))^2}\right]dr\right)ds\le0.
\end{equation}
In particular $\sigma_\tau(K)$ is nonincreasing, and
\begin{equation}\label{eq:TRAIL-C-lower}
 C_K(t)\ge C_0e^{-(\alpha_2+K/a_C)t}
 +\int_0^t e^{-(\alpha_2+K/a_C)(t-s)}I(s)\,ds.
\end{equation}
\item\label{it:FRETKlarge} Under the common initial conditions, $\sigma_\tau(K)$ is strictly
decreasing and continuous on $[0,\infty)$ and
\begin{equation}\label{eq:TRAILlargeK}
 \sup_{0\le t\le\tau}|KC_K(t)-a_C I(t)|=O(K^{-1}),\qquad
 \sigma_\tau(K)=\frac{\alpha_2a_C\max_{[0,\tau]}I}{K}+O(K^{-2}).
\end{equation}
The cumulative response is also strictly decreasing in $K$ and satisfies
\[
 \mathcal Y_\tau(K)=\alpha_2a_C S_{\rm in}(\tau)/K+O(K^{-2}).
\]
\item\label{it:FRETKthreshold} For $0<\theta<\sigma_\tau(0)$ there exists a unique
$K_c=K_{\rm deg}^*>0$ with $\sigma_\tau(K_c)=\theta$. The response exceeds
$\theta$ precisely when $0\le K<K_c$. With $c_\theta=\theta/\alpha_2$,
\[
 0<K_c\le\frac{a_C+c_\theta}{c_\theta}(U_\tau-\theta),\qquad
 K_c(\theta)=\frac{\alpha_2a_C\max_{[0,\tau]}I}{\theta}+O(1)
 \quad(\theta\downarrow0).
\]
The condition $\max_{[0,\tau]}\int_0^t
 e^{-(\alpha_2+K/a_C)(t-s)}I(s)\,ds>c_\theta$ suffices for $K<K_c$.
If $\theta\ge\sigma_\tau(0)$, there is no positive degradation
threshold and every $K>0$ gives $\sigma_\tau(K)<\theta$.
\item\label{it:FRETKregularity} The threshold $K_c=\kappa(D,P_0,F_0)$ is locally Lipschitz
on the domain where $\sigma_\tau(0)>\theta$, with the other
parameters fixed (relative to $F_0\ge0$). No uniqueness or nondegeneracy of the maximizing
time is required for this assertion. If at the threshold the maximum
is attained at a unique $t_*\in(0,\tau)$ with $\ddot C(t_*)<0$,
then the graph is smooth near that point (with a local smooth
extension at $F_0=0$) and
\begin{equation}\label{eq:TRAILKgraph}
 \partial_K\sigma_\tau=\alpha_2\partial_K C_K(t_*)<0,
 \qquad \partial_q\kappa=-\frac{\partial_q\sigma_\tau}
 {\partial_K\sigma_\tau},\quad q\in\{D,P_0,F_0\}.
\end{equation}
\end{enumerate}

\item\label{it:FRETterminal} \textbf{Cumulative input ordering and the measurement rate.}
\begin{enumerate}
\item For two upstream trajectories, with inputs $I_1,I_2$, let
$C_1,C_2$ solve \eqref{eq:TRAILoutput} with the same terminal
parameters and zero initial conditions. Put
\[
 b(t)=\alpha_2+\frac{Ka_C}{(a_C+C_1(t))(a_C+C_2(t))},\qquad
 \Lambda(t)=\int_t^\tau\exp\left(-\int_t^s b(r)\,dr\right)ds.
\]
Then the difference of the cumulative outputs is
\begin{equation}\label{eq:TRAILcumOrder}
 \mathcal Y_{\tau,2}-\mathcal Y_{\tau,1}
 =\alpha_2\int_0^\tau\Lambda(t)(I_2-I_1)(t)\,dt
 =-\alpha_2\int_0^\tau\Lambda'(t)(S_{{\rm in},2}-S_{{\rm in},1})(t)\,dt.
\end{equation}
In particular, $S_{{\rm in},2}(t)\geq S_{{\rm in},1}(t)$ throughout $[0,\tau]$ implies
$\mathcal Y_{\tau,2}\geq\mathcal Y_{\tau,1}$ if $K=0$, or if
$\tau\leq(\alpha_2+K/a_C)^{-1}$. In either case the conclusion is
strict when the cumulative input inequality is strict somewhere
in $(0,\tau)$.
\item For fixed upstream data under the common assumptions, $\mathcal Y_\tau$ is strictly increasing
in $\alpha_2$, for every $\tau>0$, and strictly decreasing in $K$
by part~\ref{it:FRETKlarge}.
As $\alpha_2\to\infty$, with $K$ fixed, $\mathcal Y_\tau\to S_{\rm in}(\tau)$.
\item There exist positive $K$ and a time $\tau>0$ for which
$\alpha_2\mapsto\alpha_2 C(\tau)$ is nonmonotone, although
$\alpha_2\mapsto\mathcal Y_\tau$ is strictly increasing.
\end{enumerate}

\item\label{it:FRETflip} \textbf{Initial c-FLIP abundance on a fixed observation window.}
\begin{enumerate}
\item\label{it:FRETflipAsym} Write $F_0=N$.
\begin{enumerate}
\item\label{it:FRETflipLarge} As $N\to\infty$, define $T_*(0)=D$ by
\begin{equation}\label{eq:TRAILlimitT}
 \dot T_*=-K_1\frac{T_*R_*^3}{\alpha_R+R_*^3},\qquad
 R_*=R_0-3D+3T_*,\qquad Z_{3*}=D-T_*.
\end{equation}
Let $z_*(0)=c_*(0)=0$ solve
\begin{equation}\label{eq:TRAILlimitC}
\begin{aligned}
 \dot z_*&=\frac{K_2P_0^2}{K_3}
 \left(K_1\frac{T_*R_*^3}{\alpha_R+R_*^3}
       +\bar K_3Z_{3*}\right)-\alpha_1z_*,\\
 \dot c_*&=\alpha_1z_*
       -\left(\alpha_2+\frac{K_{\rm deg}}{a_C}\right)c_*.
\end{aligned}
\end{equation}
Uniformly on $[0,\tau]$,
\begin{equation}\label{eq:TRAILcubic}
 N^3Z_2(t)\longrightarrow z_*(t),\qquad
 N^3C(t)\longrightarrow c_*(t),\qquad
 N^3\sigma_\tau\longrightarrow
 \alpha_2\max_{0\le t\le\tau}c_*(t)>0.
\end{equation}
In particular $\sigma_\tau=\Theta(F_0^{-3})$ for every fixed
positive observation window. The coefficient is determined by the
three-dimensional limiting system \eqref{eq:TRAILlimitT}--\eqref{eq:TRAILlimitC}.
In fact, writing $J_\tau=\alpha_2\max_{[0,\tau]}c_*(t)$,
\begin{equation}\label{eq:TRAILcubicError}
 \|N^3 Z_2-z_*\|_\infty+\|N^3C-c_*\|_\infty=O(N^{-1}),
 \qquad \sigma_\tau(N)=J_\tau N^{-3}+O(N^{-4}).
\end{equation}
The same uniform estimate gives
\[
 \mathcal Y_\tau(N)=J_\tau^{\rm cum}N^{-3}+O(N^{-4}),
 \qquad J_\tau^{\rm cum}=\alpha_2\int_0^\tau c_*(t)\,dt>0.
\]
\item\label{it:FRETflipCross} For all sufficiently small $\theta>0$ there is a solution
of $\sigma_\tau(F_0)=\theta$ tending to infinity as
$\theta\downarrow0$. Every such diverging branch satisfies
\[
 F_{0,c}(\theta)=(J_\tau/\theta)^{1/3}+O(1).
\]
\item\label{it:FRETflipNonmono} For suitable strictly positive core rate constants, the
function $F_0\mapsto\sigma_\tau(F_0)$ is neither nonincreasing
nor nondecreasing. In fact there are $0<F_a<F_b$ with
$\sigma_\tau(F_a)<\sigma_\tau(F_b)$, and for every
$\theta\in(\sigma_\tau(F_a),\sigma_\tau(F_b))$ the equation
$\sigma_\tau(F_0)=\theta$ has at least two distinct positive
solutions. The response attains a maximum at a positive finite
abundance.
\item\label{it:FRETflipCumCross} For sufficiently small $\vartheta>0$, there is a solution of $\mathcal Y_\tau(F_0)=\vartheta$ tending to infinity as $\vartheta\downarrow0$, and every such branch satisfies $F_{0,c}(\vartheta)=(J_\tau^{\rm cum}/\vartheta)^{1/3}+O(1)$.
\end{enumerate}

\item\label{it:FRETflipShort} Put $b_0=K_1DR_0^3/(\alpha_R+R_0^3)$ and $p=K_2P_0^2$.
Uniformly for $F_0$ in any compact interval of $[0,\infty)$,
\begin{equation}\label{eq:TRAILcumTaylor}
 \partial_{F_0}\mathcal Y_\tau
 =\frac{\alpha_2p b_0}{120}
   \left[(\alpha_1-\alpha_0)K_4-3\alpha_0 K_3F_0^2\right]\tau^5
     +O(\tau^6)\qquad(\tau\downarrow0).
\end{equation}
Consequently:
\begin{enumerate}
\item If $\alpha_1>\alpha_0$, the cumulative response is nonmonotone
in $F_0$ for every sufficiently small positive $\tau$. There is a
strict local maximum at an abundance
\begin{equation}\label{eq:TRAILcumFlipMax}
 F_{\rm max}(\tau)=
 \sqrt{\frac{(\alpha_1-\alpha_0)K_4}{3\alpha_0K_3}}+O(\tau).
\end{equation}
On every fixed compact abundance interval containing the leading-order
maximum in its interior, this is the unique critical point for all
sufficiently small $\tau$.
\item If $\alpha_1\leq\alpha_0$, the cumulative response is strictly
decreasing on every fixed compact interval of positive abundances
for sufficiently small $\tau$. When the inequality is strict,
the interval may include zero.
\item For any prescribed $\tau>0$, there exist strictly positive
core rates such that $F_0\mapsto\mathcal Y_\tau$ is nonmonotone.
\end{enumerate}

\end{enumerate}

\item\label{it:FRETdose} \textbf{Small doses.} Fix $F_0>0$ and vary $D=T(0)\ge0$. Define
\[
 k=K_1\frac{R_0^3}{\alpha_R+R_0^3},\quad
 p=K_2P_0^2,\quad f=K_4F_0,\quad g=K_3F_0^3,\quad
 \ell=\alpha_2+K_{\rm deg}/a_C.
\]
Let $M$ be the Metzler matrix
\[
 M=\begin{pmatrix}
 -k&\bar K_1&0&0&0\\
 k&-\bar K_1-p-g&\bar K_2+\alpha_0&0&\bar K_3\\
 0&p&-\bar K_2-\alpha_0-f&\bar K_4&0\\
 0&0&f&-\bar K_4-\alpha_1&0\\
 0&g&0&0&-\bar K_3
 \end{pmatrix},\qquad
 w_0=(0,0,\alpha_0,\alpha_1,0)^\top.
\]
With $e_1=(1,0,0,0,0)^\top$, define
\begin{equation}\label{eq:TRAIL-dose-coeff}
 H_\tau=\alpha_2\max_{0\le t\le\tau}
 \int_0^t e^{-\ell(t-s)}w_0^\top e^{Ms}e_1\,ds>0.
\end{equation}
Then $\sigma_\tau(D)=DH_\tau+O(D^2)$ as $D\downarrow0$, and
\[
 \mathcal Y_\tau(D)=DH_\tau^{\rm cum}+O(D^2),\qquad
 H_\tau^{\rm cum}=\alpha_2\int_0^\tau\int_0^t
       e^{-\ell(t-s)}w_0^\top e^{Ms}e_1\,ds\,dt>0.
\]
The cumulative response is strictly increasing near zero.
Moreover, $\sigma_\tau$ is strictly increasing for all sufficiently
small $D\ge0$. For sufficiently small $\theta>0$ the equation
$\sigma_\tau(D)=\theta$ has a unique solution in a fixed neighbourhood
of zero, and
\begin{equation}\label{eq:TRAIL-dose-threshold}
 D_c(\theta)=\frac{\theta}{H_\tau}+O(\theta^2).
\end{equation}
For sufficiently small $\vartheta>0$, the equation $\mathcal Y_\tau(D)=\vartheta$ has a unique crossing near zero, with $D_c(\vartheta)=\vartheta/H_\tau^{\rm cum}+O(\vartheta^2)$.

\textbf{Large doses.} With the same fixed rates and initial data, let $D=T(0)\to\infty$.
Introduce $X=Z_0+R/3$. In the limit, let
$(X_*,Z_{1*},Z_{2*},Z_{3*},P_*,F_*,C_*)$ solve
\begin{equation}\label{eq:TRAILlargeD}
\begin{aligned}
 \dot X_*&=-K_3X_*F_*^3+\bar K_3Z_{3*}-K_2X_*P_*^2
                         +(\bar K_2+\alpha_0)Z_{1*},\\
 \dot Z_{1*}&=K_2X_*P_*^2-(\bar K_2+\alpha_0+K_4F_*)Z_{1*}
                         +\bar K_4Z_{2*},\\
 \dot Z_{2*}&=K_4Z_{1*}F_*-(\bar K_4+\alpha_1)Z_{2*},\\
 \dot Z_{3*}&=K_3X_*F_*^3-\bar K_3Z_{3*},\\
 \dot P_*&=-2K_2X_*P_*^2+2\bar K_2Z_{1*},\\
 \dot F_*&=-3K_3X_*F_*^3+3\bar K_3Z_{3*}-K_4Z_{1*}F_*
                          +\bar K_4Z_{2*},\\
 \dot C_*&=\alpha_0Z_{1*}+\alpha_1Z_{2*}
              -K_{\rm deg}\frac{C_*}{a_C+C_*}-\alpha_2 C_*.
\end{aligned}
\end{equation}
The initial conditions are $X_*(0)=R_0/3$, $P_*(0)=P_0$,
$F_*(0)=F_0$, and all the other coordinates zero.
The vector $(X,Z_1,Z_2,Z_3,P,F,C)$ of the full system converges to
this solution uniformly on $[0,\tau]$, with error $O(D^{-1/3})$.
In addition, $R(t)=O(D^{-1/3})$ uniformly on every $[\varepsilon,\tau]$
with $\varepsilon>0$. In particular,
\begin{equation}\label{eq:TRAILdoseSat}
 \sigma_\tau(D)=\sigma_{\tau,\infty}+O(D^{-1/3}),\qquad
 \sigma_{\tau,\infty}=\alpha_2\max_{[0,\tau]} C_*(t)>0.
\end{equation}
The cumulative response satisfies
\[
 \mathcal Y_\tau(D)=\alpha_2\int_0^\tau C_*(t)\,dt+O(D^{-1/3}).
\]
For any fixed $\theta<\sigma_{\tau,\infty}$ all sufficiently large
doses are sensitive according to the slope criterion; for
$\theta>\sigma_{\tau,\infty}$ all sufficiently large doses are tolerant.

\item\label{it:FRETlong} \textbf{Infinite observation window and the cubic time scale.}
Let $N=F_0$ and keep the remaining initial amounts and rates fixed.
Write $a=\alpha_1K_4/[\alpha_0(\bar K_4+\alpha_1)]$ as in
Theorem~\ref{t:faces}. Put $\chi=\alpha_2/(\alpha_2+K/a_C)$. Then:
\begin{enumerate}
\item The infinite-window output satisfies the identity
\begin{equation}\label{eq:TRAILcumInf}
 \mathcal Y_\infty=\chi\left[p_0-\frac{P^*}{2}
       +\frac K{a_C}\int_0^\infty\frac{C(t)^2}{a_C+C(t)}\,dt\right],
\end{equation}
where $P^*=\lim_{t\to\infty}P(t)$. In particular, if $K=0$ and
$p_0\leq L_0$, then $\mathcal Y_\infty=p_0$ for every $N\geq0$.
\item As $N\to\infty$,
\begin{equation}\label{eq:TRAILcumInfAsym}
 \mathcal Y_\infty(N)=
 \begin{cases}
 \chi p_0+O(N^{-3}),&p_0\leq L_0,\\
 \displaystyle\chi L_0\left(1+\frac1{aN}\right)+O(N^{-2}),&p_0>L_0.
 \end{cases}
\end{equation}
In particular the two limits do not commute:
\[
 \lim_{N\to\infty}\lim_{\tau\to\infty}\mathcal Y_\tau(N)
     =\chi\min\{p_0,L_0\}>0,
 \qquad
 \lim_{\tau\to\infty}\lim_{N\to\infty}\mathcal Y_\tau(N)=0.
\]
\item Put $s_N(v)=S_{\rm in}(N^3v)$ for $v\geq0$. Let $s$ solve
\begin{equation}\label{eq:TRAILcumSlow}
 \frac{ds}{dv}=\frac{4K_2\bar K_3}{K_3}(p_0-s)^2(L_0-s),
 \qquad s(0)=0.
\end{equation}
On every bounded interval $0\leq v\leq V$,
\begin{equation}\label{eq:TRAILcumSlowError}
 \sup_{0\leq v\leq V}\left(|s_N(v)-s(v)|+
       |\mathcal Y_{N^3v}(N)-\chi s(v)|\right)=O(N^{-3/4}).
\end{equation}
In particular, for every fixed $0<\vartheta<\chi\min\{p_0,L_0\}$,
the first time $t_\vartheta(N)$ at which $Y(t)-Y(0)=\vartheta$
exists for all sufficiently large $N$, and
\begin{equation}\label{eq:TRAILcumTime}
 t_\vartheta(N)=N^3\frac{K_3}{4K_2\bar K_3}
   \int_0^{\vartheta/\chi}\frac{dz}{(p_0-z)^2(L_0-z)}
   +O(N^{9/4}).
\end{equation}
\item If $K>0$ and $p_0\leq L_0$, there exist strictly positive core
rates for which the infinite-window response is nonmonotone in $N$.
For the same choice of rates the finite-window response is nonmonotone
for all sufficiently large observation times.
\end{enumerate}

\item\label{it:FRETpopulation} \textbf{Heterogeneous populations.}
For a heterogeneous population, write $x=(\zeta,K)$, where $\zeta$
collects the positive upstream initial amounts and rates other than
the dose, with $K=K_{\rm deg}$, and let $\nu$ be the
distribution of $\zeta$, which does not depend on $D$: the dose is
administered externally and is varied with $\nu$ held fixed.
Fix a compact dose interval in $(0,\infty)$ and assume that $\nu$
is supported on a compact set of strictly positive upstream parameters. Suppose the conditional
law of $K$ given $\zeta$ has a density $f(K\mid\zeta)$ bounded by $M$ uniformly in $\zeta$.
Define $k(D,\zeta)=K_c(D,\zeta)$ when $\sigma_\tau(D,\zeta,0)>\theta_{\rm ref}$,
and $k(D,\zeta)=0$ otherwise. Then
\[
 S(D)=\int\left(\int_0^{k(D,\zeta)} f(K\mid\zeta)\,dK\right)\nu(d\zeta),
 \qquad |S(D)-S(D')|\le ML|D-D'|,
\]
where $L$ is a uniform Lipschitz bound in dose for the extended
threshold on the compact set (for $D,D'$ in the same compact dose
interval). No monotonicity in dose is needed for this estimate.

\end{enumerate}
\eeT
The proof is given in \S\ref{s:TRAILproofsFRET}.

This spectral threshold concerns the comparison system, not the
experimental classification. The finite-time bound remains valid
when the comparison matrix is not Hurwitz. In particular, the
comparison threshold need not be crossed at an experimental threshold.

The comparison estimate $U_\infty=O(F_0^{-3})$ has the same power as the exact response asymptotic; the latter has a coefficient computed from the three-dimensional limiting system. Abundant c-FLIP therefore
suppresses the measured response at a definite rate, and the suppression is
cubic because the rate of reaction~$7$ is $K_3Z_0F^3$. Its kinetic
order, not the stoichiometric coefficient alone, determines the exponent.
The nonmonotonicity assertion is a realization result for the full
network with independent positive rates. It does not assert that
the experimentally fitted parameters of \cite{Fiandaca26} lie
in that regime.

The large-c-FLIP regime therefore distinguishes a small response
within a prescribed observation window from a small total response.
In particular, for a cumulative threshold below the limiting value
in \eqref{eq:TRAILcumInfAsym}, increasing c-FLIP can delay the crossing
by a time asymptotic to the explicit multiple of $F_0^3$ in
\eqref{eq:TRAILcumTime}. The limiting cumulative curve is determined
by $p_0,L_0$, the ratio $K_2\bar K_3/K_3$, and the terminal factor
$\chi$. For $K>0$ the nonlinear degradation law
also permits nonmonotone total output even in a region where all
procaspase is eventually consumed. Global ligand-dose monotonicity
for the cumulative response at arbitrary positive rates and observation
times remains to be determined.

\medskip
\noindent\textbf{Classification of FRET response regions.}
Assume positive core rates and positive initial free amounts
$D,R_0,P_0,F_0$, with initially absent complexes and $C(0)=0$.
Fix $\tau,\theta_{\rm ref},a_C,\alpha_2>0$.
Write $K=K_{\rm deg}\ge0$ and $S_0=\sigma_\tau(K=0)$.
The degradation parameter gives the following exhaustive partition
for fixed values of the other parameters:
\begin{center}
\small
\renewcommand{\arraystretch}{1.2}
\begin{tabular}{@{}p{.36\linewidth}p{.28\linewidth}p{.27\linewidth}@{}}
\toprule
Parameter region & Response classification & Threshold\\
\midrule
$S_0\le\theta_{\rm ref}$, $K\ge0$ & Tolerant & No positive threshold.\\
$S_0>\theta_{\rm ref}$, $0\le K<K_c$ & Sensitive & Unique $K_c>0$.\\
$S_0>\theta_{\rm ref}$, $K\ge K_c$ & Tolerant & $\sigma_\tau(K_c)=\theta_{\rm ref}$.\\
\bottomrule
\end{tabular}
\end{center}
The threshold $K_c$ is locally Lipschitz in the other initial amounts
on its positive domain. The following limits describe the response
when one parameter is varied with the others held fixed.
\begin{center}
\small
\renewcommand{\arraystretch}{1.2}
\begin{tabular}{@{}p{.23\linewidth}p{.31\linewidth}p{.37\linewidth}@{}}
\toprule
Regime & Leading response & Established threshold properties\\
\midrule
$D\downarrow0$ & $H_\tau D$ & Local unique crossing for small thresholds.\\
$D\to\infty$ & $\sigma_{\tau,\infty}>0$ & Eventual sensitivity if $\theta_{\rm ref}<\sigma_{\tau,\infty}$; eventual tolerance if $\theta_{\rm ref}>\sigma_{\tau,\infty}$.\\
$F_0\to\infty$ & $J_\tau F_0^{-3}$ & Eventual tolerance; multiple crossings possible for suitable rates.\\
$K\to\infty$ & $\alpha_2a_C\max_{[0,\tau]}I/K$ & Eventual tolerance; global single crossing on the positive threshold domain.\\
\bottomrule
\end{tabular}
\end{center}
Here $I=\alpha_0Z_1+\alpha_1Z_2$. The coefficient $H_\tau$ and the
saturation limit are specified in part~\ref{it:FRETdose} of Theorem~\ref{t:TRAILresponse},
and $J_\tau$ in part~\ref{it:FRETflip} of Theorem~\ref{t:TRAILresponse}. Global dose monotonicity,
the classification at $\theta_{\rm ref}=\sigma_{\tau,\infty}$
for large doses, and the number of c-FLIP thresholds for prescribed
rates remain open.

The two dose limits are exact results for the nonlinear equations:
linear onset at zero dose and saturation when ligand is abundant
relative to the fixed receptor inventory. They do not establish
global dose monotonicity. The large-dose limit keeps the observation
window and the initial receptor abundance fixed.

\beO[Determine the geometry of the finite-time response threshold][][TRAILsurface]
For initially absent complexes, investigate the level sets
\[
 \sigma_\tau(D,P_0,F_0,K_{\rm deg})
 =\alpha_2\max_{0\le t\le\tau}C(t)
 =\theta_{\rm ref},
\]
with the remaining parameters fixed.
Part~\ref{it:FRETdegradation} of Theorem~\ref{t:TRAILresponse} proves the global single-crossing
property with respect to $K_{\rm deg}$, and part~\ref{it:FRETdose} of Theorem~\ref{t:TRAILresponse}
gives local dose monotonicity. Part~\ref{it:FRETflip} of Theorem~\ref{t:TRAILresponse} shows that
monotonicity in $F_0$ fails for some positive independent rates.
Determine sufficient conditions on the independent rates for global
monotonicity in $D$, $P_0$ or $F_0$, and decide whether the fitted
parameters of \cite{Fiandaca26} lie in a nonmonotone regime. Establish conditions under which the
level set is a graph $F_0=\phi(D,P_0,K_{\rm deg})$, and determine its
regularity and possible folds.
\eeO

If, on a specified dose
interval, the sensitive set of each cell is of the form $D>D_c(x)$,
then $S(D)=\mathbb P(D_c(X)<D)$ is the left-continuous distribution function of $D_c(X)$ (the usual
right-continuous CDF agrees with it away from atoms). The existence of such
single-crossing dose thresholds must be checked; part~\ref{it:FRETdose} only provides a local result. For degradation, part~\ref{it:FRETdegradation} gives a global single-crossing result wherever a positive threshold exists.
For heterogeneous cells one can condition on the upstream parameters
and integrate their conditional degradation distributions below $K_c$.


The bounds use the independent reaction constants in \eqref{eq:TRAILfac}.
Comparing them numerically with the experimentally fitted separating
surface requires estimates of these rates and of the threshold in the
same time units; no equality between coefficients belonging to
different reaction columns is needed for the mathematical results.

\beO[Classify buffering structures and their parameter insensitivities][][TRAILbuffers]
Determine all output-complete subnetworks of
\eqref{eq:TRAILfac} having zero Okada--Mochizuki localization
index, using the twelve independent reaction rates. The index meant here is the full-rank expression
$\operatorname{rank}\Gamma_{R(M)}-|M|$, where $M$ is the species set
and $R(M)$ consists of all reactions with rates depending on species in
$M$. It is taken here as a combinatorial quantity of the subnetwork. The
core \eqref{eq:TRAILfac} carries conservation laws, so this quantity
is not the augmented localization index, which also accounts for the
conservation laws and cycles of the subnetwork; a second form of the problem asks the same question
for that index, and the two answers need not agree.
The terminal block $\{C,Y\}$ gives the trajectory insensitivity
\eqref{eq:trailinsens}. Determine whether additional proper
buffering structures exist for generic positive parameters,
and identify the corresponding insensitive concentrations
and fluxes. Since the experimentally relevant observable is
the finite-time quantity $\sigma_\tau$, distinguish equilibrium
localization from insensitivity along trajectories.
If no further nontrivial buffering structures exist, characterize
the smallest modifications of the reaction network that create
one while preserving its four minimal siphons.
\eeO

\beO[Threshold and output comparison for general caspase inputs][][TRAILgeneralOutput]
The proof of part~\ref{it:FRETdegradation} of
Theorem~\ref{t:TRAILresponse} uses only the scalar equation
\[
 \dot C=I(t;q)-\alpha_2 C-K\frac{C}{a_C+C},\qquad C(0)=0,
\]
with $I$ independent of $K$ and $\alpha_2$. For a nonnegative
continuous input positive on $(0,\tau]$, the maximum and integrated
responses are strictly decreasing in $K$; the maximum tends to zero
as $K\to\infty$. With locally Lipschitz dependence of the input on
$q$ in the uniform norm, the positive degradation threshold is
locally Lipschitz by the uniform strict sensitivity estimate.
For $I\in C^1$ with $I(0)=0$, the large-$K$ expansion in
\eqref{eq:TRAILlargeK} also holds. These conclusions therefore do not
require the TRAIL stoichiometry.
Determine conditions on a general removal function $G(C;K)$ and on
upstream inputs under which the corresponding strict threshold,
regularity, cumulative-input comparison and large-$K$ asymptotics
hold. In particular, characterize when cumulative-input ordering
implies cumulative-output ordering for arbitrary observation windows
with nonlinear degradation, and when terminal-parameter changes
preserve the input trajectory in networks without an explicitly
autonomous upstream block. Determine differentiability and higher regularity of the threshold
at changes of maximizing time and at the transition from a positive
to a zero degradation threshold. The strict sensitivity argument
also gives local Lipschitz continuity of the threshold extended by
zero at this transition, when the input depends locally Lipschitz
continuously on the upstream parameters.
\eeO

\beO[Obtain sharp bounds for the maximal response][][TRAILsharp]
The comparison matrix $A_\tau$ gives a sufficient tolerance region
through part~\ref{it:FRETcomparison} of Theorem~\ref{t:TRAILresponse}. Determine optimal upper and
lower bounds on $\sigma_\tau$ using only the initial inventories and
the independent reaction constants, valid at every $F_0$ and not only
in the large-c-FLIP regime of part~\ref{it:FRETflip} of Theorem~\ref{t:TRAILresponse}.
A further objective is to obtain useful bounds when
$\delta\le0$ or $\Delta_\infty\le0$, where the present all-time
Metzler comparison is unavailable.
\eeO

\subsection{Equilibrium support and global convergence with inputs and turnover}\lbl{s:TRAILturnover}

Inputs and removals need not preserve $R-3T$.

\beT[Siphons, equilibrium support and global convergence in TRAIL networks with inputs and turnover][][TRAILturnover]
\label{p:TRAILturnover}
Assume positive rate constants for the reactions of
Figure~\ref{fig:trail}. Add constant inputs $b_i\ge0$ and
removals $d_ix_i$, $d_i\ge0$, to that ten-species network.
\begin{enumerate}
\item The siphons of the modified network are precisely the original
siphons that contain no species $i$ with $b_i>0$; removals do not
change the siphons. The surviving minimal siphons are those among
$\mP,\mF,\mT,\mR$ disjoint from the input species.
\item Let $b\ne0$ and $d_{\min}=\min_i d_i>0$. Write $E$ for the
species with $b_i>0$ and $A$ for their reaction closure: the smallest
set containing $E$ such that all products of a reaction belong to
$A$ whenever all its reactants belong to $A$. There exists an equilibrium, and every equilibrium has positive
coordinates exactly in $A$. For sufficiently large $d_{\min}$ the
equilibrium is unique and attracts every nonnegative trajectory.
\item Both items hold verbatim for the nine-species network obtained
by omitting the FRET observable $Y$, with $\alpha_2C$ then acting as
a removal of $C$.
\end{enumerate}
\eeT
\begin{proof}
Inputs destroy precisely the invariant zero faces containing their
targets; linear removals vanish on their own zero faces. This gives
item 1.

The face where all species outside $A$ vanish is invariant and
contains the input. For the full ten-coordinate state, put
\[
 \omega=(1,1,4,6,7,7,1,1,1,1)^\top,
 \qquad S=\omega^\top x,\qquad b_*=\omega^\top b>0.
\]
All reversible reactions conserve $S$, and the remaining reactions
do not increase it. With arbitrary positive removal rates,
\[
 \dot S=b_*-\sum_i\omega_i d_i x_i-\alpha_0Z_1-6\alpha_1Z_2
       -K_{\rm deg}\frac{C}{a_C+C}\le b_*-d_{\min}S.
\]
Thus $\{x\ge0:S\le2b_*/d_{\min}\}$ is a compact invariant and absorbing
simplex, as is its intersection with the face supported on $A$.
An inward-pointing argument on that face gives an equilibrium.
Every input species is positive there. Since each reaction rate is
positive whenever all its reactants are positive, its support
contains the reaction closure $A$; by construction it is contained
in $A$.

To exclude equilibria outside this face, let $Q_X=q_X^\top x$
be one of the four core inventories in \eqref{eq:budgets}.
At any equilibrium,
\[
 0=q_X^\top b-\sum_i q_{X,i}d_i x_i-\ell_X,
 \qquad \ell_X\ge0,
\]
where $\ell_X$ is the corresponding irreversible loss.
Thus positivity of any coordinate in the inventory requires
$q_X^\top b>0$. If an input acts on any species in the support of
$Q_X$, the free species $X$ belongs to $A$: the reverse association
reactions successively release it from any such input complex.
Hence every positive free species at an equilibrium belongs to $A$.
If a complex is positive, all of its constituent free species are
positive, by the reverse reactions and nonnegativity at a zero
coordinate. Those free species then belong to $A$, and the forward
associations put the complex in $A$. Finally a positive $C$ requires
an input into $C$ or a positive $Z_1$ or $Z_2$, and a positive $Y$
requires an input into $Y$ or positive $C$. Thus every positive
coordinate belongs to $A$. Conversely the support of any equilibrium
contains the inputs and is closed under the reactions, so it contains
$A$. This proves the asserted support characterization.

Write the unforced field as $f_0(x)$ and set
\[
 L=\sup_{x\ge0,\;\omega^\top x\le2b_*}
       \|Df_0(x)\|_{1,\omega}<\infty.
\]
For $d_{\min}>\max\{1,L\}$, the absorbing simplex is contained
in the fixed simplex defining $L$. The weighted $1$-norm matrix
measure of $Df_0(x)-\operatorname{diag}(d_i)$ is bounded above
by $L-d_{\min}$. Hence differences of solutions in the absorbing
simplex contract at rate at least $d_{\min}-L$.
The equilibrium is therefore unique and globally attracting.

For item 3, delete the last coordinate of $\omega$, which is the one
of $Y$. The reaction producing $Y$ from $C$ preserved $S$; without
$Y$ it removes weight, so $\dot S\le b_*-d_{\min}S$ still holds and every
step above is unchanged. The core support argument and that for $C$ are unchanged.
Omitting $Y$ changes no minimal siphon among the remaining species;
reaction~12 is now a removal of $C$.
\end{proof}

\beO[TRAIL equilibria under weak or partially absent turnover][][TRAILperturb]
Theorem~\ref{t:TRAILturnover} determines the equilibrium support
for arbitrary strictly positive removal rates, with uniqueness and
global convergence for sufficiently large $d_{\min}$.
Determine whether uniqueness and convergence persist for arbitrary
positive $d_i$, and find sharper, possibly componentwise, contraction
or other stability conditions. For inputs and removals acting on
selected species, with some $d_i=0$, determine boundedness, the
boundary and positive equilibria and their stability. Determine which
members of the equilibrium families in \eqref{eq:TRAILfix} can be
selected in the simultaneous small-input and small-removal limits,
including at intersections of the siphon faces. Investigate which
parameter-insensitivity relations persist, and whether equilibrium
estimates yield useful bounds on $\sigma_\tau$. For the corresponding
Markov jump model, determine conditions for positive recurrence,
stationary-law concentration and convergence to terminal classes as
turnover tends to zero.
\eeO

\section{A 17-species composite model of TRAIL signalling
and competing cancer-cell lineages}
\label{sec:composite}
The 17-species composite reaction network below couples the TRAIL
model of Figure~\ref{fig:trail}, with the FRET observable $Y$
omitted (it can be recovered from
$Y(t)-Y(0)=\alpha_2\int_0^t C(s)\,ds$), to a model of two competing cancer-cell lineages with
proliferating populations $X_1,X_2$. Models of competition
between two cancer-cell populations with different sensitivities
to treatment have been studied in
\cite{Delitala2016,Piretto2018,Strobl,ViossatNoble2021,Gallagher2025}.

Following the approach of \cite{Aldridge2011}, we introduce
constant supply rates for $T,R,P,F$ and linear degradation
rates for all nine molecular species.

Let $X_1,X_2$ denote the populations of dividing cells in the
two lineages. Let $d$ denote the prescribed treatment intensity and $m_i^0(d)$
the mortality rate of proliferating cells of lineage $i$ in the
absence of active caspase-8. We assume that this mortality rate
increases with the concentration $C$ of active caspase-8, by the
saturating law \eqref{eq:compositeMortality} below, whose
parameters $\gamma_i,k_i$
allow the two lineages to differ in their sensitivity to
caspase-8. Part~\ref{it:compositeCaspase} of Theorem~\ref{t:composite} determines
the corresponding thresholds for lineage extinction.

\subsection{The composite reaction network and its equations}

\begin{figure}[H]
\centering
\resizebox{0.82\linewidth}{!}{%
\begin{tikzpicture}[>=Latex,
 sp/.style={draw,rounded corners,minimum width=8.5mm,minimum height=6.5mm,
            align=center,font=\small},
 rx/.style={draw,rectangle,minimum width=1.4mm,minimum height=3.6mm,
            inner sep=0pt},
 lab/.style={font=\scriptsize,inner sep=1.5pt},
 as/.style={->,thick,asrcol}, ds/.style={->,thick,dsrcol},
 tr/.style={->,thick,tfrcol}, cat/.style={->,very thick,tfrcol},
 prod/.style={->,thick,green!50!black}, loss/.style={->,thick,orange!85!black},
 dep/.style={->,dotted,thick,orange!85!black},
 hyp/.style={dotted,very thick,red!70!black},
 zero/.style={font=\scriptsize,inner sep=1pt}]
\node[freesp,fill=orange!16] (T) at (-.3,0) {$T$};
\node[freesp,fill=orange!16] (R) at (-.3,2) {$R$};
\node[sp,fill=blue!12] (Z0) at (3.3,0) {$Z_0$};
\node[sp,fill=blue!12] (Z1) at (7.3,0) {$Z_1$};
\node[sp,fill=blue!12] (Z2) at (11.3,0) {$Z_2$};
\node[sp,fill=blue!12] (Z3) at (3.3,-3.2) {$Z_3$};
\node[freesp,fill=green!16] (P) at (5.3,2) {$P$};
\node[freesp,fill=green!16] (F) at (9.3,2) {$F$};
\node[freesp,fill=green!16] (Fc) at (1.1,-1.6) {$F$};
\node[cousp,fill=red!16] (Cas) at (9.3,-2.3) {$C$};
\node[rx] (r1) at (1.5,0) {};
\node[rx] (r3) at (5.3,0) {};
\node[rx] (r5) at (9.3,0) {};
\node[rx] (r7) at (3.3,-1.6) {};
\foreach \s/\r in {T/r1,R/r1,Z0/r3,P/r3,Z1/r5,F/r5,Z0/r7,Fc/r7}{
 \draw[as] (\s) to[bend left=9] (\r);
 \draw[ds] (\r) to[bend left=9] (\s);
}
\foreach \r/\s in {r1/Z0,r3/Z1,r5/Z2,r7/Z3}{
 \draw[as] (\r) to[bend left=9] (\s);
 \draw[ds] (\s) to[bend left=9] (\r);
}
\node[lab] at (.36,1.02) {$3$};
\node[lab] at (5.60,1.0) {$2$};
\node[lab] at (2.18,-1.37) {$3$};
\node[lab,below] at (1.5,-.28) {$1,2$};
\node[lab,below] at (5.3,-.28) {$3,4$};
\node[lab,below] at (9.3,-.28) {$5,6$};
\node[lab,right] at (3.52,-1.6) {$7,8$};
\node[rx,draw=dsrcol,fill=dsrcol] (r9) at (7.3,-1.65) {};
\node[rx,draw=tfrcol,fill=tfrcol,minimum width=2.4mm] (r10) at (11.3,-1.5) {};
\draw[ds] (Z1)--(r9);
\draw[ds] (r9) to[out=180,in=-40] (Z0);
\draw[ds] (r9)--node[below,sloped,lab]{$\alpha_0Z_1$}(Cas);
\draw[->,line width=1.6pt,tfrcol] (Z2)--(r10);
\draw[->,line width=1.6pt,tfrcol]
 (r10)--node[above,sloped,lab]{$\alpha_1Z_2$}(Cas);
\node[zero] (iT) at (-1.6,0) {$0$};
\draw[prod] (iT)--node[above,lab]{$b_T$}(T);
\foreach \s/\xx/\bb in {R/-.3/b_R,P/5.3/b_P,F/9.3/b_F}{
 \node[zero] (i\s) at (\xx,3.15) {$0$};
 \draw[prod] (i\s)--node[right,lab]{$\bb$}(\s);
}
\foreach \s/\xx/\yy in {R/-1.6/2,P/4.0/2,F/10.6/2,Z0/3.3/1.1,Z1/7.3/1.1,Z2/12.55/0,Z3/3.3/-4.2}{
 \node[zero] (o\s) at (\xx,\yy) {$0$};
 \draw[loss] (\s)--(o\s);
}
\node[zero] (oT) at (-1.6,-1.1) {$0$};
\draw[loss] (T)--coordinate[pos=.34](lossTa)coordinate[pos=.70](lossTb)
 node[above,sloped,lab]{$\ell_T$}(oT);
\node[zero] (oCas) at (12.55,-2.3) {$0$};
\draw[loss] (Cas)--node[below,lab]{$\ell_C$}(oCas);
\node[sp,fill=blue!8] (X1) at (10,-7.4) {$X_1$};
\node[sp,fill=red!12,draw=red!70!black] (X2) at (10,-11.9) {$X_2$};
\node[sp,fill=blue!15,draw=blue!70!black] (B1) at (7,-5.6) {$B_1$};
\node[sp,fill=blue!15,draw=blue!70!black] (B2) at (4.5,-5.6) {$B_2$};
\node[sp,fill=blue!15,draw=blue!70!black] (A1) at (2,-5.6) {$A_1$};
\node[sp,fill=orange!25,draw=orange!85!black] (C1) at (7,-9.2) {$C_1$};
\node[sp,fill=orange!25,draw=orange!85!black] (C2) at (4.5,-9.2) {$C_2$};
\node[sp,fill=blue!15,draw=blue!70!black] (A2) at (2,-9.2) {$A_2$};
\draw[tr] (X1) to[out=145,in=0] node[above,sloped,lab]{$q_B$}(B1);
\draw[tr] (X1) to[out=-145,in=0] node[below,sloped,lab]{$q_C$}(C1);
\draw[tr] (B1) to[bend right=12] node[above,lab]{$b_{12}$}(B2);
\draw[tr] (B2) to[bend right=12] node[below,lab]{$b_{21}$}(B1);
\draw[tr] (C1) to[bend right=12] node[above,lab]{$c_{12}$}(C2);
\draw[tr] (C2) to[bend right=12] node[below,lab]{$c_{21}$}(C1);
\draw[tr] (B1.north) to[out=135,in=45,looseness=.65] node[above,lab]{$b_1$}(A1.north);
\draw[tr] (B2)--node[above,lab]{$b_2$}(A1);
\draw[tr] (C1.south) to[out=-135,in=-45,looseness=.65] node[below,lab]{$c_1$}(A2.south);
\draw[tr] (C2)--node[below,lab]{$c_2$}(A2);
\draw[cat] (A1.south west) to[out=-130,in=130,looseness=.85]
 coordinate[midway](ap) node[left,lab]{$a_+$}(A2.north west);
\draw[cat] (A2.north east) to[out=50,in=-50,looseness=.85]
 coordinate[midway](am) node[right,lab]{$a_-$}(A1.south east);
\draw[tr] (A1.south east) to[out=-35,in=180,looseness=.75]
 node[above,lab,pos=.68]{$h_1$}(X1.170);
\draw[tr] (A2.north east) to[out=35,in=180,looseness=.75]
 node[below,lab,pos=.68]{$h_2$}(X1.190);
\draw[dep] (B2.south west) to[out=-135,in=0,looseness=1.1](ap);
\draw[dep] (C2.north west) to[out=135,in=-5](am);
\node[zero] (ix1) at (10,-5.7) {$0$};
\node[zero] (ix2) at (10,-10.6) {$0$};
\node[zero] (ox1) at (12.55,-7.4) {$0$};
\node[zero] (ox2) at (12.55,-11.9) {$0$};
\draw[prod,dashed] (ix1)--node[right,lab]{$\nu_1X_1$}(X1);
\draw[prod,dashed] (ix2)--node[right,lab]{$\nu_2X_2$}(X2);
\draw[loss] (X1)--coordinate[pos=.30](loss1a)coordinate[pos=.75](loss1b)node[below,lab]{$\ell_1$}(ox1);
\draw[loss] (X2)--coordinate[pos=.22](loss2a)coordinate[pos=.48](loss2b)coordinate[pos=.75](loss2c)node[below,lab]{$\ell_2$}(ox2);
\draw[->,dotted,thick,red!70!black] (X2.east) to[out=15,in=-55,looseness=.9](loss1b);
\draw[->,dotted,thick,blue!70!black] (X1.south east) to[out=-55,in=135,looseness=.9](loss2b);
\draw[dep] (C2.south) to[out=-85,in=180] (8.5,-12.65) -- (10.7,-12.65) -- (loss2a);
\draw[dep] (X2.south) to[out=-90,in=0]
 node[left,lab,pos=.55]{$\varepsilon_2$}(8.0,-13.6)
 -- (-2.6,-13.6) -- (-2.6,-1.95) to[out=90,in=-135] (lossTa);
\draw[dep] (X1.south east) to[out=-40,in=140]
 node[right,lab,pos=.9]{$\varepsilon_1$}(13.95,-8.9)
 -- (13.95,-15) -- (-3.2,-15) -- (-3.2,-2.55)
 to[out=90,in=-135] (lossTb);
\draw[hyp] (Cas.south)--(9.3,-3.65)--(13.45,-3.65)--(13.45,-11.25);
\draw[hyp,->] (13.45,-6.65)--(10.98,-6.65)--(loss1a);
\draw[hyp,->] (13.45,-11.25)--(11.9,-11.25)--(loss2c);
\node[lab,text=red!70!black,above] at (11.45,-3.65) {caspase-dependent mortality (HYP)};
\end{tikzpicture}}
\caption[The 17-species composite reaction network]{\small
The upper network retains reactions 1--10 of Figure~\ref{fig:trail},
with $0\to S$ at rate $b_S$ for $S=T,R,P,F$, and $S\to0$
at rate $\delta S$ for $S=R,P,F,Z_0,Z_1,Z_2,Z_3$.
The single removal arrow $C\to0$ has total rate
$\ell_C=(\alpha_2+\delta)C+K_{\rm deg}C/(a_C+C)$.
We study both the model with the cell-dependent TRAIL
depletion reactions $T+X_i\to X_i$ at rates
$\varepsilon_i TX_i$ ($i=1,2$), and the model without
these reactions.
The removal arrow for $T$ has total rate
$\ell_T=\delta T+T(\varepsilon_1X_1+\varepsilon_2X_2)$,
with $\varepsilon_1=\varepsilon_2=0$ in the triangular model.
The two dotted arrows labelled $\varepsilon_1,\varepsilon_2$ reach
that arrow from $X_1$ and $X_2$: they carry the only dependence of
the upper network on the cell populations.
We introduce also six hypothetical
cell populations $A_1,A_2,B_1,B_2,C_1,C_2$, in which cells
neither divide nor die. Cells enter these populations through
$X_1\to B_1$ and $X_1\to C_1$ and return to the proliferating
population through $A_1\to X_1$ and $A_2\to X_1$.
These states and their internal transitions are introduced
for mathematical purposes (and are not
biologically identifiable): in the model without cell-dependent
TRAIL depletion, that is for $\varepsilon_1=\varepsilon_2=0$,
Theorem~\ref{t:composite} establishes
that ten transition rates can be varied without changing the
invasion thresholds or the robust-permanence region.
Nevertheless, varying just one of these rates produces, in that
same model, six supercritical Hopf bifurcations in two explicit
parameter families (Theorem~\ref{t:compositeBufferedHopf}); of
these, the four at coexistence persist for small
$\varepsilon_1,\varepsilon_2>0$, by part~\ref{it:compositeBufferedHopf}(d) of that theorem.
The lower network contains the following reactions and rates.
\emph{Division and removal:}
$X_i\to2X_i$: $\nu_iX_i$;
$X_i\to0$: $m_i^0(d)X_i$;
$C+X_i\to C$: $\gamma_i CX_i/(k_i+C)$;
$2X_i\to X_i$: $\alpha_{ii}X_i^2$ ($i=1,2$);
$X_1+X_2\to X_2$: $\alpha_{12}X_1X_2$;
$X_1+X_2\to X_1$: $\alpha_{21}X_1X_2$;
$C_2+X_2\to C_2$: $\eta C_2X_2$.
Here $d$ is the prescribed treatment intensity and the total
removal fluxes are
$\ell_1=X_1(m_1^0(d)+\gamma_1 C/(k_1+C)+\alpha_{11}X_1+\alpha_{12}X_2)$,
$\ell_2=X_2(m_2^0(d)+\gamma_2 C/(k_2+C)+\alpha_{21}X_1+\alpha_{22}X_2+\eta C_2)$.
\emph{Transitions:}
$X_1\to B_1$: $q_BX_1$;
$X_1\to C_1$: $q_CX_1$;
$B_1\rightleftarrows B_2$: $b_{12}B_1,b_{21}B_2$;
$C_1\rightleftarrows C_2$: $c_{12}C_1,c_{21}C_2$;
$B_i\to A_1$: $b_iB_i$;
$C_i\to A_2$: $c_iC_i$;
$A_i\to X_1$: $h_iA_i$ ($i=1,2$);
$A_1\rightleftarrows A_2$: $u_+A_1,u_-A_2$;
$B_2+A_1\to B_2+A_2$: $\theta_B B_2A_1$;
$C_2+A_2\to C_2+A_1$: $\theta_C C_2A_2$.
The two transition fluxes are
$a_+=(u_++\theta_B B_2)A_1$ and
$a_-=(u_-+\theta_C C_2)A_2$.
Dashed arrows represent the net columns of the division reactions;
dotted arrows indicate rate dependencies. Each summand of a total
flux is represented by a separate stoichiometric column below.}
\label{fig:composite}
\end{figure}
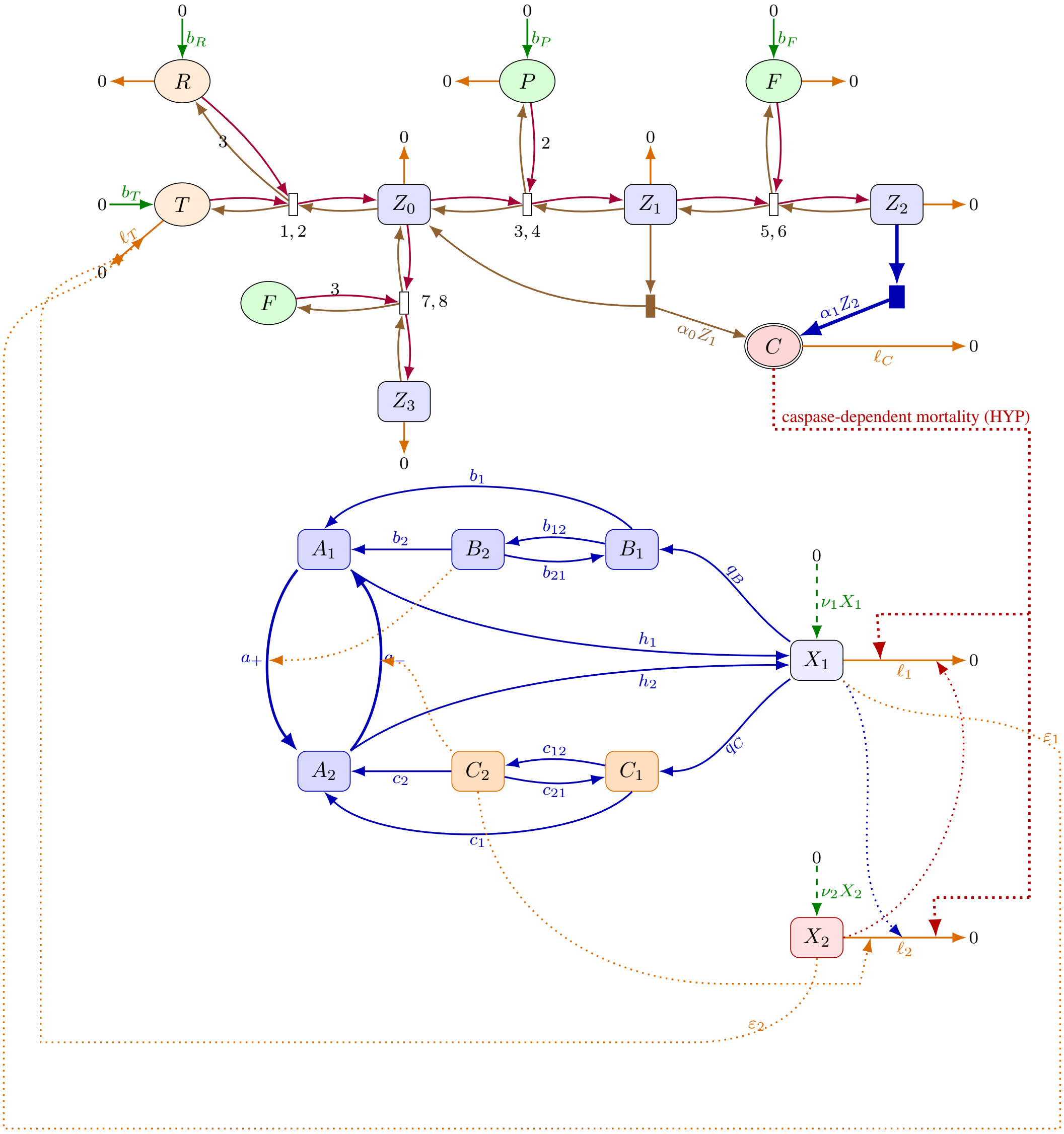

The state vectors of Figure~\ref{fig:composite} are
\[
 z=(T,R,Z_0,Z_1,Z_2,Z_3,P,F,C)^\top,\qquad
 x=(X_1,X_2,B_1,B_2,C_1,C_2,A_1,A_2)^\top.
\]
The six populations $B_1,B_2,C_1,C_2,A_1,A_2$ belong to
lineage~1; they neither divide nor die in this model and have no
experimentally identified biological counterparts.
The molecular variable $C$ represents a common intracellular
caspase-8 response for the two lineages. We assume positive
reaction parameters, except that $\theta_B,\theta_C\geq0$ and
$\varepsilon_1,\varepsilon_2\geq0$.
With $d$ the prescribed treatment intensity, define the mortality
and net growth rates of $X_i$ by
\begin{equation}
 m_i(C)=m_i^0(d)+\gamma_i\frac{C}{k_i+C},\qquad
 r_i(C)=\nu_i-m_i(C),\quad i=1,2,
 \label{eq:compositeMortality}
\end{equation}
where $m_i^0(d)$ is the mortality rate at $C=0$, $\gamma_i$ the
maximal caspase-dependent mortality increment and $k_i$ its
half-saturation constant. The supply rate $b_T$ may depend on $d$.

Let $\Gamma_{\rm TR}$ be the $9\times12$ matrix obtained from
\eqref{eq:TRAILfac} by deleting the $Y$ row, and let
$v_{\rm TR}(z)$ be the corresponding twelve reaction rates in
\eqref{eq:TRAILfac}, in the same order. Thus the last two
columns both represent $C\to0$, at rates
$K_{\rm deg}C/(a_C+C)$ and $\alpha_2 C$, respectively.
Define $f_{\rm TR}(z)=\Gamma_{\rm TR}v_{\rm TR}(z)$.
For the triangular model ($\varepsilon_1=\varepsilon_2=0$), the
molecular equations are
\begin{equation}
 \dot z=f_{\rm TR}(z)+b-\delta z,\qquad
 b=(b_T,b_R,0,0,0,0,b_P,b_F,0)^\top.
 \label{eq:compositeMolecular}
\end{equation}
The population equations are
\begin{equation}
\label{eq:compositePopulation}
\begin{aligned}
\dot X_1&=X_1(r_1-\alpha_{11}X_1-\alpha_{12}X_2-q_B-q_C)
                +h_1 A_1+h_2 A_2,\\
\dot X_2&=X_2(r_2-\alpha_{21}X_1-\alpha_{22}X_2-\eta C_2),\\
\dot B_1&=q_BX_1-(b_{12}+b_1)B_1+b_{21}B_2,\\
\dot B_2&=b_{12}B_1-(b_{21}+b_2)B_2,\\
\dot C_1&=q_CX_1-(c_{12}+c_1)C_1+c_{21}C_2,\\
\dot C_2&=c_{12}C_1-(c_{21}+c_2)C_2,\\
\dot A_1&=b_1B_1+b_2B_2-(u_++\theta_B B_2)A_1
          +(u_-+\theta_C C_2)A_2-h_1A_1,\\
\dot A_2&=c_1C_1+c_2C_2+(u_++\theta_B B_2)A_1
          -(u_-+\theta_C C_2)A_2-h_2A_2,
\end{aligned}
\end{equation}
where $r_i=r_i(C)$. Denoting the right-hand side of
\eqref{eq:compositePopulation} by $f_{\rm pop}$, we write
\begin{equation}
 \begin{aligned}
 \dot z&=f_{\rm TR}(z)+b-\delta z,\\
 \dot x&=f_{\rm pop}(x;r_1(C),r_2(C)).
 \end{aligned}
 \label{eq:compositeODE}
\end{equation}
For the model with cell-dependent TRAIL depletion, the only modification is
\[
 \dot z=f_{\rm TR}(z)+b-\delta z
       -T(\varepsilon_1X_1+\varepsilon_2X_2)e_T,
\]
where $e_T$ is the unit column for $T$ in the molecular coordinates.
Both systems are autonomous for constant $d$.

With $e_Z$ the unit column corresponding to species $Z$ in the
appropriate state vector, the population stoichiometric matrix is
$\Gamma_{\rm pop}=[\Gamma_0\mid\Gamma_B\mid\Gamma_C\mid\Gamma_A]$,
where
\[
\begin{aligned}
\Gamma_0={}&[e_{X_1},e_{X_2},-e_{X_1},-e_{X_2},
 -e_{X_1},-e_{X_2},-e_{X_1},-e_{X_2},-e_{X_2}],\\
\Gamma_B={}&[e_{B_1}-e_{X_1},e_{B_2}-e_{B_1},e_{B_1}-e_{B_2},
 e_{A_1}-e_{B_1},e_{A_1}-e_{B_2}],\\
\Gamma_C={}&[e_{C_1}-e_{X_1},e_{C_2}-e_{C_1},e_{C_1}-e_{C_2},
 e_{A_2}-e_{C_1},e_{A_2}-e_{C_2}],\\
\Gamma_A={}&[e_{A_2}-e_{A_1},e_{A_1}-e_{A_2},e_{A_2}-e_{A_1},
 e_{A_1}-e_{A_2},e_{X_1}-e_{A_1},e_{X_1}-e_{A_2}].
\end{aligned}
\]
The corresponding rate lists, with the two mortality contributions
combined for the population equations, are
\[
\begin{aligned}
v_0={}&(\nu_1X_1,\nu_2X_2,m_1(C)X_1,m_2(C)X_2,
 \alpha_{11}X_1^2,\alpha_{22}X_2^2,\\
 &\qquad\alpha_{12}X_1X_2,\alpha_{21}X_1X_2,\eta C_2X_2),\\
v_B={}&(q_BX_1,b_{12}B_1,b_{21}B_2,b_1B_1,b_2B_2),\\
v_C={}&(q_CX_1,c_{12}C_1,c_{21}C_2,c_1C_1,c_2C_2),\\
v_A={}&(u_+A_1,u_-A_2,\theta_B B_2A_1,\theta_C C_2A_2,h_1A_1,h_2A_2).
\end{aligned}
\]
Thus $\dot x=\Gamma_{\rm pop}v(C,x)$, where
$v=(v_0,v_B,v_C,v_A)^\top$ denotes the concatenated column vector.
For the full reaction representation define $v^{(0)}(x)$
by replacing $m_i(C)X_i$ in $v_0$ by $m_i^0(d)X_i$,
leaving all other entries of $v$ unchanged. Put
\[
 E=[e_T,e_R,e_P,e_F],\qquad
 D=[-e_{X_1},-e_{X_2}],\qquad
 w(C,x)=\begin{pmatrix}
 \gamma_1 CX_1/(k_1+C)\\
 \gamma_2 CX_2/(k_2+C)
 \end{pmatrix}.
\]
Here $E$ has nine rows, $E^\top b=(b_T,b_R,b_P,b_F)^\top$,
$D$ has eight rows.
The stoichiometric matrix without cell-dependent TRAIL depletion and its rate vector are
\begin{equation}\label{eq:compositeStoich}
 \Gamma_{17}=\begin{pmatrix}
 \Gamma_{\rm TR}&E&-I_9&0&0\\
 0&0&0&\Gamma_{\rm pop}&D
 \end{pmatrix},\qquad
 v_{17}(z,x)=\begin{pmatrix}
 v_{\rm TR}(z)\\
 E^\top b\\
 \delta z\\
 v^{(0)}(x)\\
 w(C,x)
 \end{pmatrix}.
\end{equation}
There are $12+4+9+25+2=52$ columns when both catalytic
transition rates are positive. In particular, the three
terms of $\ell_C$ correspond to three columns for $C\to0$.
The model with cell-dependent TRAIL depletion adds two columns
$\binom{-e_T}{0_8}$ with rates $\varepsilon_i TX_i$, $i=1,2$,
giving 54 columns when both depletion and both catalytic rates
are positive. Columns with identically zero rates may be deleted.
The molecular inputs and removals eliminate the molecular
conservation laws and exclude every molecular species from
any siphon of the composite network.

The equations and matrices follow from the reaction list in
Figure~\ref{fig:composite}. In particular,
\[
 \Gamma_{\rm pop}v(C,x)=\Gamma_{\rm pop}v^{(0)}(x)+Dw(C,x),
\]
so the two representations give the same population equations.
The columns of $-I_9$ rule out
nonzero linear conservation laws supported on the molecular
coordinates. Since the four input reactions have no reactants,
no siphon can contain $T,R,P,F$. Their reaction closure contains
$Z_0,Z_1,Z_2,Z_3,C$, so none of these species can belong to a
siphon either.

\subsection{Equilibria, extinction, permanence and local stability without cell-dependent TRAIL depletion}
\label{sec:compositeStability}

Put $N_1=X_1+B_1+B_2+C_1+C_2+A_1+A_2$. The population equations give
\begin{equation}\label{eq:compositeLineageBalance}
 \dot N_1=X_1(r_1(C)-\alpha_{11}X_1-\alpha_{12}X_2).
\end{equation}
The ten rate constants that will be shown to preserve the equilibrium
invasion thresholds are
\begin{equation}\label{eq:compositeTenRates}
 b_{12},b_{21},b_1,b_2,u_+,u_-,\theta_B,\theta_C,h_1,h_2.
\end{equation}

Put
\[
 \xi=\frac{q_Cc_{12}}
 {c_1(c_{21}+c_2)+c_{12}c_2},
 \qquad
 \widehat\alpha_{21}=\alpha_{21}+\eta\xi,
 \qquad
 \Delta=\alpha_{11}\alpha_{22}
        -\alpha_{12}\widehat\alpha_{21}.
\]

\beT[Equilibria, extinction, permanence and local stability of the triangular TRAIL--lineage model][][composite]
\label{p:compositeResidentCycleInvasion}
\label{p:compositeRepresentation}
\label{p:compositeCaspase}
\label{p:compositeStability}
Consider the composite model \eqref{eq:compositeODE} at constant treatment with
positive molecular inputs $b_T,b_R,b_P,b_F$, positive reaction constants
(with $\theta_B,\theta_C\geq0$ allowed), and $\varepsilon_1=\varepsilon_2=0$.
The following assertions hold.
\begin{enumerate}
\item \textbf{Siphons, equilibria, invasion and permanence.}\label{it:compositeTriangular}
The rank and siphon assertions in subitems (a)--(b), and the
stationary reconstruction and parameter-independence assertions in
subitems (c), (d) and (f), hold for arbitrary $\delta>0$ (at each
molecular equilibrium for the stationary assertions). For the global
convergence and permanence assertions and the reduction to a unique
molecular equilibrium, assume sufficiently large $\delta$.
\begin{enumerate}
\item For sufficiently large $\delta$, the molecular subsystem has a
unique positive equilibrium $z^*$ which attracts every nonnegative
molecular trajectory exponentially. For every $\delta>0$ the
stoichiometric matrix of the composite network has rank 17.

\item The minimal siphons of the composite network are
\[
 \Sigma_1=\{X_1,B_1,B_2,C_1,C_2,A_1,A_2\},
 \qquad
 \Sigma_2=\{X_2\}.
\]
The only other nonempty siphon is $\Sigma_1\cup\Sigma_2$.
In particular, the tumour-free face is the nine-dimensional
molecular state space.

\item At any molecular equilibrium $z^*$, put $r_i^*=\nu_i-m_i(C^*)$.
All the molecular coordinates of $z^*$ are positive. At least one such
molecular equilibrium exists for every $\delta>0$, and it is unique
under the molecular contraction hypothesis.
For each such $z^*$ the tumour-free equilibrium exists.
The lineage-$i$-only equilibrium exists precisely when $r_i^*>0$,
with proliferating population $p_i^*=r_i^*/\alpha_{ii}$.
The coexistence equilibria are determined by
\[
 \begin{pmatrix}
 \alpha_{11}&\alpha_{12}\\
 \widehat\alpha_{21}&\alpha_{22}
 \end{pmatrix}
 \begin{pmatrix}X_1^*\\X_2^*\end{pmatrix}
 =
 \begin{pmatrix}r_1^*\\r_2^*\end{pmatrix}.
\]
If $\Delta\ne0$, there are at most four distinct nonnegative
population equilibria for each molecular equilibrium; under the
molecular contraction hypothesis all full equilibria are isolated
and their total number is at most four.

\item The transverse Jacobian on the face $\mathcal F_{\Sigma_1}$
is the seven-dimensional Metzler matrix
\[
 J_1^\perp
 =Q+\bigl(r_1(C)-\alpha_{12}X_2\bigr)e_Xe_X^\top,
\]
where $e_X=(1,0,\ldots,0)^\top$ and, in the order
$(X_1,B_1,B_2,C_1,C_2,A_1,A_2)$,
\[
Q=
\begin{pmatrix}
-q_B-q_C&0&0&0&0&h_1&h_2\\
q_B&-b_{12}-b_1&b_{21}&0&0&0&0\\
0&b_{12}&-b_{21}-b_2&0&0&0&0\\
q_C&0&0&-c_{12}-c_1&c_{21}&0&0\\
0&0&0&c_{12}&-c_{21}-c_2&0&0\\
0&b_1&b_2&0&0&-h_1-u_+&u_-\\
0&0&0&c_1&c_2&u_+&-h_2-u_-
\end{pmatrix}.
\]
On the face $\mathcal F_{\Sigma_2}$, the transverse
Jacobian is the scalar
\[
 J_2^\perp=r_2(C)-\alpha_{21}X_1-\eta C_2.
\]
The corresponding reproduction functions are
\[
 R_1(C,X_2)=
 \frac{\nu_1}{m_1(C)+\alpha_{12}X_2},
 \qquad
 R_2(C,X_1,C_2)=
 \frac{\nu_2}{m_2(C)+\alpha_{21}X_1+\eta C_2}.
\]

\item If $r_1^*,r_2^*<0$, the tumour-free equilibrium
is globally asymptotically stable.
If $r_1^*,r_2^*>0$, robust permanence of the composite model,
with respect to small parameter perturbations within the model,
is equivalent to
\begin{equation}
 R_{1\mid2}=
 \frac{\nu_1}{m_1(C^*)+\alpha_{12}p_2^*}>1,
 \qquad
 R_{2\mid1}=
 \frac{\nu_2}{m_2(C^*)+\widehat\alpha_{21}p_1^*}>1.
 \label{eq:compositePermanence}
\end{equation}

\item The buffering subnetwork $\{A_1,A_2,B_1,B_2\}$
of the two-lineage model remains a buffering subnetwork of
the composite network. The ten rate constants in
\eqref{eq:compositeTenRates} leave the molecular equilibria, the
stationary proliferating coordinates, and the invasion numbers at
corresponding resident equilibria unchanged. Under the hypotheses of
subitem (e), including the positive treated net growth rates
$r_1^*,r_2^*>0$, they also leave the robust-permanence region
characterized by \eqref{eq:compositePermanence} unchanged.
\item Assume here the molecular contraction hypothesis of subitem (a).
The molecular block is then autonomous and globally exponentially
attracted to $z^*$, so every invariant probability measure of the
composite flow is carried by the slice $z=z^*$ and the caspase
concentration equals $C^*$ almost surely. If $r_1^*>0$, then for every
ergodic invariant probability measure $\mu$ on the lineage-1-only face
with lineage 1 present, the missing-lineage invasion exponent satisfies
\begin{equation}\label{eq:compositeResidentVariance}
 \Lambda_{2\mid1}(\mu)=r_2^*-\widehat\alpha_{21}p_1^*
 +\widehat\alpha_{21}
 \frac{\operatorname{Var}_{\mu}(X_1)}{\langle X_1\rangle_\mu}.
\end{equation}
Equality with the equilibrium exponent holds precisely for the point
mass at the resident equilibrium. In particular every nonconstant
positive resident periodic orbit has a strictly larger invasion exponent
than that equilibrium.
\end{enumerate}

\item \textbf{Caspase-degradation thresholds and lineage extinction.}\label{it:compositeCaspase}
Fix all parameters except $K_{\rm deg}\geq0$. For this part it is enough to assume that the eight-coordinate
upstream molecular subsystem has a unique positive globally attracting
equilibrium. Put
\[
 I^*=\alpha_0Z_1^*+\alpha_1Z_2^*,\qquad
 a=\alpha_2+\delta,\qquad
 g_i=\nu_i-m_i^0(d).
\]
The stationary caspase concentration satisfies
\[
 I^*=aC^*+K_{\rm deg}\frac{C^*}{a_C+C^*}.
\]
It is strictly decreasing with respect to $K_{\rm deg}$.
The tumour-free reproduction number of lineage $i$ is
\[
 R_{i|0}=\frac{\nu_i}
 {m_i^0(d)+\gamma_i C^*/(k_i+C^*)}.
\]
The following cases exhaust the parameter range:
\begin{enumerate}
\item If $g_i\leq0$, then $R_{i|0}<1$ for every finite
$K_{\rm deg}\geq0$.

\item If $g_i\geq\gamma_i$, then $R_{i|0}>1$ for every
$K_{\rm deg}\geq0$.

\item If $0<g_i<\gamma_i$, define the critical caspase
concentration
\[
 C_i^{\rm crit}=\frac{k_i g_i}{\gamma_i-g_i}.
\]
\begin{enumerate}
\item If $C_i^{\rm crit}<I^*/a$, there is a unique positive
degradation threshold
\begin{equation}
 K_{{\rm deg},i}^{\rm crit}
 =\frac{(I^*-aC_i^{\rm crit})(a_C+C_i^{\rm crit})}
 {C_i^{\rm crit}},
 \label{eq:compositeDegradation}
\end{equation}
such that
\[
 R_{i|0}
 \begin{cases}
 <1,&K_{\rm deg}<K_{{\rm deg},i}^{\rm crit},\\
 =1,&K_{\rm deg}=K_{{\rm deg},i}^{\rm crit},\\
 >1,&K_{\rm deg}>K_{{\rm deg},i}^{\rm crit}.
 \end{cases}
\]

\item If $C_i^{\rm crit}=I^*/a$, then $R_{i|0}=1$ at
$K_{\rm deg}=0$ and $R_{i|0}>1$ for $K_{\rm deg}>0$.

\item If $C_i^{\rm crit}>I^*/a$, then $R_{i|0}>1$ for
every $K_{\rm deg}\geq0$.
\end{enumerate}
\end{enumerate}
Whenever $R_{i|0}<1$, all populations belonging to lineage
$i$ converge to zero, irrespective of the presence of the
other lineage.

\item \textbf{Characteristic equations and local stability.}\label{it:compositeStability}
Assume the molecular contraction hypothesis of part~\ref{it:compositeTriangular}. The molecular block is Hurwitz, so local stability reduces to the population Jacobian.

At an equilibrium with $p=X_1^*>0$, write $y=X_2^*$ and set
\[
 B^*=(B_1^*,B_2^*)^\top,\quad
 C_q^*=(C_1^*,C_2^*)^\top,\quad
 A^*=(A_1^*,A_2^*)^\top,\quad h=(h_1,h_2)^\top.
\]
The subscript $q$ distinguishes the quiescent cell populations from
active caspase $C$. Define
\[
 H_B=\begin{pmatrix}-b_{12}-b_1&b_{21}\\b_{12}&-b_{21}-b_2\end{pmatrix},
 \qquad
 H_C=\begin{pmatrix}-c_{12}-c_1&c_{21}\\c_{12}&-c_{21}-c_2\end{pmatrix},
\]
\[
 U_+=u_++\theta_B B_2^*,\qquad U_-=u_-+\theta_C C_2^*,
\]
\[
 H_A=\begin{pmatrix}-h_1-U_+&U_-\\U_+&-h_2-U_-\end{pmatrix}.
\]
All three matrices are Hurwitz and Metzler. For $s\in\mathbb C$
with $\operatorname{Re}s\geq0$, put
\[
 G_B(s)=(sI-H_B)^{-1}q_Be_1,\qquad
 G_C(s)=(sI-H_C)^{-1}q_Ce_1,
\]
where $e_1=(1,0)^\top$, $e_2=(0,1)^\top$. Let
\begin{align*}
 K_0(s)&=h^\top(sI-H_A)^{-1}
 \left[e_1(b_1,b_2)G_B(s)+e_2(c_1,c_2)G_C(s)\right],\\
 K(s)&=K_0(s)+\frac{(h_2-h_1)s}{\det(sI-H_A)}
 \left[\theta_B A_1^*e_2^\top G_B(s)
       -\theta_C A_2^*e_2^\top G_C(s)\right],\\
 L(s)&=\alpha_{21}+\eta e_2^\top G_C(s).
\end{align*}
In particular $L(0)=\widehat\alpha_{21}$.
\begin{enumerate}
\item At the tumour-free equilibrium the two population blocks
are Hurwitz precisely when $r_1^*,r_2^*<0$. At the lineage-2-only
 equilibrium the full Jacobian is Hurwitz precisely when
$r_1^*-\alpha_{12}p_2^*<0$.
A positive value of any of the respective growth gaps gives instability;
a zero gap gives a zero eigenvalue.

\item At the lineage-1-only equilibrium, the tangential population
characteristic polynomial is
\begin{equation}
 D_H(s)\bigl[s+\alpha_{11}p+q_B+q_C-K(s)\bigr],
 \label{eq:compositeCharResident}
\end{equation}
where $D_H(s)=\det(sI-H_B)\det(sI-H_C)\det(sI-H_A)$.
The remaining population eigenvalue is
$r_2^*-\widehat\alpha_{21}p$.

\item At a positive coexistence equilibrium the population
characteristic polynomial is
\begin{equation}
 D_H(s)\left\{(s+\alpha_{22}y)
 [s+\alpha_{11}p+q_B+q_C-K(s)]
 -\alpha_{12}pyL(s)\right\}.
 \label{eq:compositeCharCoex}
\end{equation}
The rational expressions in \eqref{eq:compositeCharResident} and
\eqref{eq:compositeCharCoex} extend to polynomials after multiplication
by $D_H(s)$.

\item Define the nonnegative quantity
\begin{equation}
 \mathcal E=\frac{|h_2-h_1|
 (\theta_B A_1^* e_2^\top G_B(0)
 +\theta_C A_2^* e_2^\top G_C(0))}
 {h_1+h_2+U_++U_-}.
 \label{eq:compositeGain}
\end{equation}
The lineage-1-only equilibrium is tangentially exponentially stable if
$\mathcal E<\alpha_{11}p$, and fully locally exponentially stable if
also $r_2^*-\widehat\alpha_{21}p<0$.
A positive coexistence equilibrium is locally exponentially stable if
\begin{equation}
 \mathcal E<\frac{p\Delta}{\alpha_{22}}.
 \label{eq:compositeStableGain}
\end{equation}
If $\Delta<0$, a positive coexistence equilibrium has a positive
real eigenvalue. For $\Delta=0$, it has a zero eigenvalue.
\end{enumerate}
\end{enumerate}
\eeT

\begin{proof}
\medskip\noindent\textbf{Part 1. Siphons, equilibria, invasion and permanence.}\par
The existence and support assertions for arbitrary $\delta>0$, and
uniqueness and exponential convergence for sufficiently large $\delta$,
follow from Theorem~\ref{t:TRAILturnover}, applied to the nine-species
molecular network without the FRET observable. All nine molecular
species belong to the reaction closure of the four input species;
thus every molecular equilibrium is positive.

The molecular removal columns span the nine-dimensional
molecular space. In the population module every species has
a directed transition path to a proliferating state with
a death reaction. The corresponding stoichiometric columns
span the eight-dimensional population space.
Thus the full stoichiometric matrix has rank 17.

The positive molecular inputs and their reaction closure
exclude molecular species from every siphon. The additional
caspase-dependent mortality reactions produce no population
species. The positive linear phenotype transitions form a strongly connected
graph on $\Sigma_1$, so every siphon meeting it contains the whole set.
Every reaction producing $X_2$ requires $X_2$ as a reactant. Both
sets are siphons, proving the assertion.

For each molecular equilibrium $z^*$, whether or not the molecular
subsystem is contractive, the population equilibrium equations reduce to
\eqref{eq:compositePopulation} with constant treated net growth rates $r_i^*$.
Summing the lineage-1 equations and using the lineage-2 equation
at equilibrium gives the resident values $p_i^*$ and the two linear
coexistence equations. To reconstruct the internal coordinates, set
$B=(B_1,B_2)^\top$, $C_q=(C_1,C_2)^\top$, $A=(A_1,A_2)^\top$ and
\[
 H_B=\begin{pmatrix}-b_{12}-b_1&b_{21}\\b_{12}&-b_{21}-b_2\end{pmatrix},\qquad
 H_C=\begin{pmatrix}-c_{12}-c_1&c_{21}\\c_{12}&-c_{21}-c_2\end{pmatrix}.
\]
With $e_1=(1,0)^\top$, the stationary coordinates are
\[
 B=-q_BH_B^{-1}e_1X_1,\qquad C_q=-q_CH_C^{-1}e_1X_1,
 \qquad C_2=\xi X_1,
\]
\[
 A=-H_A^{-1}\binom{q_BX_1}{q_CX_1},\qquad
 H_A=\begin{pmatrix}-h_1-U_+&U_-\\U_+&-h_2-U_-\end{pmatrix},
 \quad U_+=u_++\theta_BB_2,\quad U_-=u_-+\theta_CC_2.
\]
The three matrices are Hurwitz and Metzler by their strictly negative
column sums. These formulas yield unique internal coordinates for
any equilibrium proliferating densities, and give $h_1A_1+h_2A_2
=(q_B+q_C)X_1$. Each positive single-lineage equilibrium is regular
on its population face: a kernel vector of the resident Jacobian at
$E_1$ satisfies $-r_1^*\,dX_1=0$ by differentiation of
\eqref{eq:compositeLineageBalance}; the three nonsingular internal
blocks then give zero variations. At $E_2$ the resident Jacobian
is $-r_2^*$.

The full Jacobian has the block-triangular form
\[
 J(z,x)=
 \begin{pmatrix}
 Df_{\rm TR}(z)-\delta I_9&0\\
 D_zf_{\rm pop}&D_xf_{\rm pop}
 \end{pmatrix}.
\]
Under the molecular contraction hypothesis the molecular block at
equilibrium is Hurwitz. For arbitrary positive turnover, restriction
to the siphon faces gives the two transverse
blocks displayed above. For lineage 1 the next-generation splitting is
$F_1=\nu_1 e_Xe_X^\top$,
$V_1=-Q+(m_1(C)+\alpha_{12}X_2)e_Xe_X^\top$.
The matrix $-V_1$ is Hurwitz, since $Q$ is conservative and every
state has a transition path to the loss at $X_1$. Multiplication of
$\mathbf1^\top V_1=(m_1(C)+\alpha_{12}X_2)e_X^\top$ by $V_1^{-1}e_X$
gives the formula for $R_1$; the lineage-2 splitting is scalar.

For bounded growth rates, the weighted cell inventory
\begin{equation}\label{eq:compositeCellInventory}
 L_x=X_1+X_2+2(A_1+A_2)+3(B_1+B_2+C_1+C_2)
\end{equation}
satisfies
\[
\begin{aligned}
 \dot L_x\le{}&X_1(r_1(C)+2q_B+2q_C-\alpha_{11}X_1)
 +X_2(r_2(C)-\alpha_{22}X_2)\\
 &-h_1A_1-h_2A_2-b_1B_1-b_2B_2-c_1C_1-c_2C_2.
\end{aligned}
\]
Thus $\dot L_x\le K-\epsilon L_x$ for suitable constants $K,\epsilon>0$,
locally uniform in the parameters. When both $r_i^*<0$, both growth
rates are eventually bounded above by a negative constant.
Logistic comparison gives $X_2\to0$, and
\eqref{eq:compositeLineageBalance} gives $\int_0^\infty X_1(t)\,dt<\infty$.
Bounded derivatives imply $X_1\to0$, and the stable $B,C_q$ filters
and the $A$ equations (with column sums $-h_1,-h_2$) imply that all
six internal populations tend to zero. The tumour-free Jacobian is
Hurwitz by the transverse growth gaps and molecular contraction.

For permanence, every invariant probability measure on the
lineage-extinction boundary is supported on $z=z^*$,
since the molecular subsystem converges globally to $z^*$.
Assume $r_1^*,r_2^*>0$. On the lineage-1-only face at $z=z^*$,
the irreducible Metzler linearization at extinction has positive spectral
abscissa. Its positive left Perron vector gives a strictly positive
logarithmic growth bound for the weighted lineage total whenever that
total is sufficiently small. The common absorbing bound and comparison
with a fixed irreducible Metzler lower bound for the transition matrix
then bound every coordinate of a present resident lineage away from zero.
For any positive lineage-1 resident ergodic measure $\mu$, integration
of \eqref{eq:compositeLineageBalance} and the linear $C_q$ equations gives
\begin{equation}\label{eq:compositeResidentAverages}
 \langle X_1^2\rangle_\mu=p_1^*\langle X_1\rangle_\mu,\qquad
 \langle C_2\rangle_\mu=\xi\langle X_1\rangle_\mu,\qquad
 0<\langle X_1\rangle_\mu\le p_1^*.
\end{equation}
The last inequality follows from Jensen's inequality. Subtracting the equilibrium exponent from $\Lambda_{2\mid1}(\mu)=r_2^*-\widehat\alpha_{21}\langle X_1\rangle_\mu$ and using $\langle X_1^2\rangle_\mu=p_1^*\langle X_1\rangle_\mu$ proves \eqref{eq:compositeResidentVariance}. For a periodic orbit $\mu$ is its normalized time measure. Therefore
\[
 \Lambda_{2\mid1}(\mu)=r_2^*-\widehat\alpha_{21}\langle X_1\rangle_\mu
 \ge r_2^*-\widehat\alpha_{21}p_1^*.
\]
Equality requires zero variance of $X_1$, hence $X_1=p_1^*$ on almost
all complete resident orbits; the stable internal equations then force
the stationary state. On the other resident face the only positive
ergodic measure is the point mass at the logistic equilibrium $E_2$.
Every present lineage has zero principal exponent, since its actual
structured trajectory is bounded above and away from zero. At the
 tumour-free equilibrium both exponents are positive. Consequently strict
mutual invasion implies a positive sum of exponents on every ergodic
boundary measure, with a uniform positive margin. The coefficient
matrices of the lineage equations are Metzler with fixed irreducible
positive transition graphs, and the compact absorbing estimates persist
under small parameter perturbations. The structured-population permanence
criterion of \cite{HS10} gives robust permanence of the lineage totals;
the positive transition comparison gives permanence of every population
coordinate.
Conversely, if an invasion exponent is negative at a resident equilibrium,
the transverse block is Hurwitz. The local strong stable manifold of
that equilibrium projects submersively onto the transverse space (the
nonstable generalized eigenspaces project to zero). It therefore contains
points with all population coordinates positive whose trajectories converge
to the boundary. If the exponent is zero, an arbitrarily small reduction
of the missing lineage's division rate makes it negative without changing
the resident. Both arguments can be made on $z=z^*$, excluding robust
permanence in the full model.

Finally, the output completion of $\{A_1,A_2,B_1,B_2\}$ consists
of the four $B$ transitions, four $A$ interconversions (including
the catalytic reactions), and the two returns to $X_1$. These columns
have rank four: they are supported on the four selected coordinates and
$X_1$, have zero column sums there, and the paths to $X_1$ span a
four-dimensional subspace. Thus the localization index is zero (for
vanishing catalytic rates the remaining columns still have rank four).
The equilibrium formulas above show directly that $X_1^*,X_2^*,C_2^*$
and both invasion numbers are independent of the ten constants in
\eqref{eq:compositeTenRates}; hence so is the robust-permanence region.

\medskip\noindent\textbf{Part 2. Caspase-degradation thresholds.}\par
The upstream TRAIL equations are independent of $C$
and $K_{\rm deg}$, so $I^*$ is constant under the parameter
variation. Implicit differentiation gives
\[
 \frac{\partial C^*}{\partial K_{\rm deg}}
 =-\frac{C^*/(a_C+C^*)}
 {a+K_{\rm deg}a_C/(a_C+C^*)^2}<0.
\]
Moreover $C^*=I^*/a$ at $K_{\rm deg}=0$ and
$C^*\to0$ as $K_{\rm deg}\to\infty$.
Since
\[
 0<\frac{\gamma_i C^*}{k_i+C^*}<\gamma_i,
\]
the first two cases follow immediately.
For $0<g_i<\gamma_i$, solving $\nu_i=m_i(C^*)$
yields $C_i^{\rm crit}$, and substitution into the stationary
caspase equation gives \eqref{eq:compositeDegradation}.
The three subcases follow from the strict decrease of $C^*$
with respect to $K_{\rm deg}$.

Finally, convergence of the upstream molecular subsystem
and scalar comparison in the caspase equation give
$C(t)\to C^*$. If $R_{i|0}<1$, there exist $\epsilon>0$
and $t_0$ such that $r_i(C(t))\leq-\epsilon$ for $t\geq t_0$.
For lineage~2, the population equation directly gives
$\dot X_2\leq-\epsilon X_2$.
For lineage~1, the absorbing estimate
\eqref{eq:compositeCellInventory} and the total population balance
\eqref{eq:compositeLineageBalance} give
\[
 \dot N_1\leq-\epsilon X_1,\qquad t\geq t_0.
\]
Thus $X_1$ is integrable. Since its derivative is bounded,
$X_1(t)\to0$. The stable linear equations for
$(B_1,B_2)$ and $(C_1,C_2)$, forced by $q_BX_1$ and $q_CX_1$,
then imply convergence of these four populations to zero. Finally,
\[
 \frac{d}{dt}(A_1+A_2)
 \leq b_1B_1+b_2B_2+c_1C_1+c_2C_2
       -\min(h_1,h_2)(A_1+A_2),
\]
which implies $A_1(t),A_2(t)\to0$.
The matrix $Q$ of Theorem~\ref{t:composite} is not used here: it
records the transition rates at lineage-1 extinction, while away from
that face the catalytic transitions contribute further
state-dependent terms, so a comparison with the constant matrix
$Q-\epsilon e_Xe_X^\top$ would not be justified.

\medskip\noindent\textbf{Part 3. Characteristic equations and local stability.}\par
The first assertion follows from the transverse Metzler blocks of
Theorem~\ref{t:composite} and the scalar logistic equation on the
lineage-2-only face. The sign of the spectral abscissa of the
lineage-1 block is the sign of the corresponding growth gap,
by the next-generation splitting.

For a perturbation with time dependence $e^{st}$, let $v$ and $w$
be its proliferating coordinates in lineages 1 and 2. Elimination
of the $B$ and $C_q$ equations gives perturbations $G_B(s)v$ and
$G_C(s)v$. The perturbation of the $A$ equation has forcing
\begin{align*}
 &e_1(b_1,b_2)G_B(s)v+e_2(c_1,c_2)G_C(s)v\\
 &\quad +(e_2-e_1)
 \left[\theta_B A_1^*e_2^\top G_B(s)
      -\theta_C A_2^*e_2^\top G_C(s)\right]v.
\end{align*}
The resulting variation of the total return flux $h^\top A$ is
$K(s)v$, since direct inversion gives
\[
 h^\top(sI-H_A)^{-1}(e_2-e_1)
 =\frac{(h_2-h_1)s}{\det(sI-H_A)}.
\]
The equilibrium balance makes the derivative of the $X_1$ equation
with respect to $X_1$ equal to $-\alpha_{11}p-q_B-q_C$.
The two remaining equations at coexistence therefore are
\[
 \begin{pmatrix}
 s+\alpha_{11}p+q_B+q_C-K(s)&\alpha_{12}p\\
 yL(s)&s+\alpha_{22}y
 \end{pmatrix}\begin{pmatrix}v\\w\end{pmatrix}=0.
\]
Taking the Schur complement of the six internal coordinates proves
both characteristic formulas; they hold as polynomial identities.

For $\operatorname{Re}s\geq0$, the positive semigroup representation
of the three resolvents gives
\[
 |G_B(s)|\leq G_B(0),\quad |G_C(s)|\leq G_C(0),\quad
 |K_0(s)|\leq K_0(0)=q_B+q_C.
\]
The last equality follows from the column sums of $H_A,H_B,H_C$,
which express conservation of cells during internal transitions.
Write $\det(sI-H_A)=s^2+as+b$, where
$a=h_1+h_2+U_++U_->0$ and $b>0$. For $s\ne0$ in the closed right
half-plane, $\operatorname{Re}(s+a+b/s)\geq a$, so
$|s/\det(sI-H_A)|\leq1/a$. The same bound holds at $s=0$.
Consequently
\[
 |K(s)|\leq q_B+q_C+\mathcal E,\qquad
 |L(s)|\leq\widehat\alpha_{21}.
\]
The first stability condition excludes every root of
\eqref{eq:compositeCharResident} in the closed right half-plane.
For coexistence, if \eqref{eq:compositeStableGain} holds, then
\begin{align*}
 |s+\alpha_{22}y|\,|s+\alpha_{11}p+q_B+q_C-K(s)|
 &\geq \alpha_{22}y(\alpha_{11}p-\mathcal E)\\
 &>\alpha_{12}py\widehat\alpha_{21}
 \geq |\alpha_{12}pyL(s)|.
\end{align*}
This excludes roots of \eqref{eq:compositeCharCoex} in the same
half-plane. At $s=0$, the expression in braces in that equation
is $py\Delta$, since $K(0)=q_B+q_C$. It tends to $+\infty$ along
the positive real axis, with no poles there, which proves the final
claims.
\end{proof}

Condition \eqref{eq:compositeStableGain} is explicit in the resident
or coexistence coordinates and the transition rates. The two catalytic terms in $K(s)$ vanish at $s=0$ for arbitrary
return rates. This explains why they may change the spectrum without
changing the invasion thresholds or the proliferating equilibrium
coordinates. If $h_1=h_2$, they vanish at every frequency. In this case,
or when both catalytic rates vanish, $\mathcal E=0$, and the condition
for coexistence reduces to $\Delta>0$.

\medskip
\noindent\textbf{The resident variance identity for other structured populations.}
The calculation of \eqref{eq:compositeResidentVariance} uses only the
aggregate resident balance and the stationary averages of the variables
entering the missing-lineage growth rate. More generally, suppose that a
resident model has a nonnegative proliferating coordinate $X$, a total
population $N$ satisfying $\dot N=X(r-aX)$, with $r,a>0$, and a vector
$q$ satisfying $\dot q=Hq+bX$, where $H$ is Hurwitz. Suppose the
missing population has scalar per capita growth rate $g-cX-\ell^\top q$,
with $c\ge0$, $\ell\ge0$, and $-H^{-1}b\ge0$. For every compactly
supported resident invariant probability measure $\mu$ with
$\langle X\rangle_\mu>0$, put $\widehat c=c-\ell^\top H^{-1}b$.
Integration of the two balance equations gives
\[
 \langle X^2\rangle_\mu=\frac r a\langle X\rangle_\mu,
 \qquad \langle q\rangle_\mu=-H^{-1}b\langle X\rangle_\mu.
\]
Consequently, its missing-lineage invasion exponent, understood as the
$\mu$-averaged invasion rate
$\Lambda(\mu)=\int(g-cX-\ell^\top q)\,d\mu$, is
\begin{equation}\label{eq:structuredResidentVariance}
 \Lambda(\mu)=g-\widehat c\frac r a
 +\widehat c\frac{\operatorname{Var}_\mu(X)}{\langle X\rangle_\mu}.
\end{equation}
For ergodic $\mu$ this average is the almost sure invasion exponent.
For a nonergodic measure it is the $\mu$-average of the exponents of
its ergodic components, and only that average obeys the identity.
If a positive resident equilibrium exists, its invasion exponent is
$g-\widehat c r/a$. Thus it minimizes the invasion exponent over the
indicated measures. If $\widehat c>0$, equality requires $X$ to be
constant $\mu$-almost surely; identification of the entire measure
with an equilibrium requires additional information about the
internal dynamics. In the present model the stable internal equations
provide this information. Formula \eqref{eq:structuredResidentVariance}
does not depend on the number of internal population coordinates.

\beO[Extend the resident variance identity to structured competing populations][][structuredVariance]
Identify other reaction-network population models, including multi-strain
infection models, admitting an aggregate balance and a linear input--output
relation of the above form. Determine when the equilibrium invasion
inequalities then characterize robust permanence, using invasion exponents
on all resident invariant measures. In particular, determine which
conservative internal transitions may be replaced by nonlinear transitions
without changing the identities for the resident averages, and how the
identities change when nonproliferating populations have positive death
rates or also contribute to competition. For a structured missing lineage,
find conditions under which its principal Lyapunov exponent admits an
analogous comparison with the exponent at the resident equilibrium.
\eeO

\subsection{Equilibria, stability and permanence under cell-dependent TRAIL depletion}
\label{sec:compositeStrongUptake}
\label{sec:compositeFeedback}
\label{sec:compositeUptakePermanence}

The molecular variables in the original composite model represent a
reference molecular response per cell, not the total molecular content
of the tumour. Thus a positive reference molecular equilibrium is
compatible with extinction of the cell populations. A limitation of
that model is the absence of feedback from the populations to this
response. We introduce two hypothetical effective TRAIL depletion
reactions, without adding species:
\[
 T+X_1\longrightarrow X_1,\quad v_1=\varepsilon_1TX_1,
 \qquad
 T+X_2\longrightarrow X_2,\quad v_2=\varepsilon_2TX_2.
\]
The rates $\varepsilon_i\geq0$ describe the reduction in effective
ligand availability due to the proliferating populations. They would
have to be calibrated to the units of the molecular and population
variables. The only modified equation of \eqref{eq:compositeODE} is
\begin{equation}
 \dot T=(f_{\rm TR}(z))_T+b_T-\delta T
       -T(\varepsilon_1X_1+\varepsilon_2X_2).
 \label{eq:compositeUptake}
\end{equation}
The original triangular model is retained as the case
$\varepsilon_1=\varepsilon_2=0$.

\beT[Equilibria, stability and permanence under cell-dependent TRAIL depletion][][compositeFeedback]
\label{p:compositeScalarEquilibria}
\label{t:compositeUptakePermanence}
\label{t:compositeStrongUptake}
\label{p:compositeUptakeFolds}
Consider the model \eqref{eq:compositeUptake} at constant treatment with positive molecular inputs,
positive reaction constants (with $\theta_B,\theta_C\geq0$ allowed),
$\delta>0$ and $\varepsilon_i\ge0$. Additional hypotheses are specified in the relevant parts.
\begin{enumerate}
\item \textbf{Scalar stationary reduction for arbitrary turnover and depletion.}\label{it:compositeScalarEquilibria}
Assume $\Delta\ne0$ when both lineages are present.
For $w\ge0$ put
\[
 \kappa_F=\frac{K_4}{\bar K_4+\alpha_1+\delta},\qquad
 a(F)=\bar K_2+\alpha_0+\delta+\kappa_F(\alpha_1+\delta)F.
\]
For every $w$, define $P=P(w,F)$ as the unique positive solution of
\begin{equation}\label{eq:compositeStationaryP}
 b_P=\delta P+2K_2wP^2\left(1-\frac{\bar K_2}{a(F)}\right),
\end{equation}
and set
\[
 Z_1=\frac{K_2wP^2}{a(F)},\qquad
 Z_2=\kappa_F FZ_1,\qquad
 Z_3=\frac{K_3wF^3}{\bar K_3+\delta}.
\]
The equation
\begin{equation}\label{eq:compositeStationaryF}
 b_F=\delta F+3\delta Z_3+(\delta+\alpha_1)Z_2
\end{equation}
has exactly one positive solution $F=F(w)$. All these coordinates,
with $Z_0=w$, and the solution $C=C(w)$ of
\[
 (\alpha_2+\delta)C+K_{\rm deg}\frac{C}{a_C+C}
 =\alpha_0Z_1+\alpha_1Z_2
\]
are real analytic in $w\ge0$ (with a local extension at zero).
Define
\begin{equation}\label{eq:compositeScalarFunctions}
\begin{aligned}
 \mathcal L_{\rm mol}(w)&=\delta(w+Z_1+Z_2+Z_3)+\alpha_1Z_2,\\
 R(w)&=(b_R-3\mathcal L_{\rm mol}(w))/\delta,\\
 H(w)&=\frac{(\bar K_1 w+\mathcal L_{\rm mol}(w))(\alpha_R+R(w)^3)}{K_1R(w)^3}
 \qquad(R(w)>0).
\end{aligned}
\end{equation}
Let $S\subseteq\{1,2\}$ denote the set of lineages present. Define
$X^S(w)=(X_1^S(w),X_2^S(w))$ as follows: set the absent coordinates
 to zero; for a single resident $i$ set $X_i^S=r_i(C(w))/\alpha_{ii}$;
for $S=\{1,2\}$ solve the two-dimensional linear equilibrium system
of Theorem~\ref{t:composite} with $r_i^*$ replaced by $r_i(C(w))$.
Admissibility requires $w>0$, $R(w)>0$ and $X_i^S(w)>0$ for $i\in S$.
Then:
\begin{enumerate}
\item The equilibria with support $S$ are in bijection with the
admissible roots of
\begin{equation}\label{eq:compositeScalarRoot}
 b_T=\mathcal B_S(w):=\mathcal L_{\rm mol}(w)+H(w)
 \left(\delta+\sum_{i\in S}\varepsilon_iX_i^S(w)\right).
\end{equation}
At such a root $T=H(w)$; the six internal cell coordinates of a
present lineage 1 are reconstructed by the stationary $B,C_q,A$
equations of the population model.
\item A root is regular on its population face if and only if
$\mathcal B_S'(w)\ne0$. At a critical root the tangential Jacobian
has a one-dimensional kernel. Thus a nondegenerate extremum of
$\mathcal B_S$ gives a fold of the equilibrium curve under variation
of $b_T$ with all other coefficients fixed. A dynamical saddle-node
additionally requires a simple zero eigenvalue and no other
imaginary-axis eigenvalues.
\item The molecular coordinates, proliferating coordinates and
invasion numbers on every resident equilibrium branch are independent
of the ten buffered transition rates in \eqref{eq:compositeTenRates},
for arbitrary depletion. This is an equality of the sets of stationary
values, also when the scalar equation has multiple roots.
\end{enumerate}

\item \textbf{Weak depletion: continuation, stability and invasion sensitivities.}\label{it:compositeFeedback}
Assume the molecular contraction hypothesis of Theorem~\ref{t:composite} for the weak-depletion assertions. The rank and siphon assertion holds for arbitrary positive turnover.
\begin{enumerate}
\item For arbitrary nonnegative depletion rates, the stoichiometric rank
is 17 and the minimal siphons remain $\Sigma_1,\Sigma_2$. If
$\Delta\ne0$ and all zero-depletion equilibria are hyperbolic, then for
sufficiently small depletion each equilibrium continues uniquely on the same
face, retains its stability type (the number of eigenvalues in each
open half-plane), and no additional nonnegative equilibria occur.
The tumour-free equilibrium is unchanged.

\item At any equilibrium of the modified model, let $M$ and $D$ be
its molecular and population diagonal Jacobian blocks, and set
\[
 \ell_{\rm up}=\varepsilon_1e_{X_1}+\varepsilon_2e_{X_2},\qquad
 b=-\sum_{i=1}^2 X_i^*m_i'(C^*)e_{X_i}.
\]
Here $\ell_{\rm up},b\in\mathbb R^8$, and $e_T,e_C\in\mathbb R^9$ denote the
molecular coordinate vectors. If $M,D$ are Hurwitz, a sufficient
condition for local exponential stability of the full equilibrium is
\begin{equation}
 T^*\sup_{\omega\in\mathbb R}
 \left|e_C^\top(i\omega I-M)^{-1}e_T\right|
 \left|\ell_{\rm up}^\top(i\omega I-D)^{-1}b\right|<1.
 \label{eq:compositeFeedbackGain}
\end{equation}
In particular, the molecular and population modules each enter
this condition through a scalar resolvent function.

\item At an existing lineage-only equilibrium of the zero-depletion model,
let $C_{b_T}$ denote the derivative of the stationary caspase
concentration with respect to the constant ligand input in the model
without depletion. At the lineage-$i$-only equilibrium,
\[
 \left.\frac{\partial C^*}{\partial\varepsilon_i}\right|_{\varepsilon=0}
 =-T^*p_i^* C_{b_T},\qquad
 C_{b_T}=-e_C^\top M_0^{-1}e_T,
\]
where $M_0=Df_{\rm TR}(z^*)-\delta I_9$.
In particular, for the invasion growth gaps
$g_{2\mid1}=r_2(C^*)-\widehat\alpha_{21}X_1^*$ and
$g_{1\mid2}=r_1(C^*)-\alpha_{12}X_2^*$, the first-order effects are
\begin{align*}
 \left.\partial_{\varepsilon_1}g_{2\mid1}\right|_0
 &=T^*p_1^* C_{b_T}
 \left[m_2'(C^*)-\frac{\widehat\alpha_{21}}{\alpha_{11}}m_1'(C^*)\right],\\
 \left.\partial_{\varepsilon_2}g_{1\mid2}\right|_0
 &=T^*p_2^* C_{b_T}
 \left[m_1'(C^*)-\frac{\alpha_{12}}{\alpha_{22}}m_2'(C^*)\right].
\end{align*}
The sign of each gap still determines the sign of the corresponding
transverse spectral abscissa.
\end{enumerate}

\item \textbf{Uniform persistence and robust permanence.}\label{it:compositeUptakePermanence}
Assume the molecular contraction
hypotheses of Theorem~\ref{t:composite}, and strict mutual invasion
in the model without depletion. Then for all sufficiently small
nonnegative depletion rates $\varepsilon_1,\varepsilon_2$, the two
lineages are robustly permanent, under small parameter perturbations
within the model. The bound on depletion can be chosen uniformly when
$\theta_B$ ranges over a compact subset of $(0,\infty)$ and the
remaining parameters are fixed.

More generally, suppose all trajectories enter a common compact
absorbing region and eventually have net growth rates bounded by
positive constants $r_i^-\le r_i(C(t))\le r_i^+$. For initial conditions containing both lineages, a sufficient
condition for uniform persistence of both is
\begin{equation}\label{eq:compositeUptakePersistenceCriterion}
 r_1^->\frac{\alpha_{12}r_2^+}{\alpha_{22}},\qquad
 r_2^->\frac{\widehat\alpha_{21}r_1^+}{\alpha_{11}}.
\end{equation}
If the bounds and strict inequalities persist on a parameter
neighbourhood, the persistence conclusion is robust on that
neighbourhood.

\item \textbf{Strong-depletion bistability.}\label{it:compositeStrongUptake}
For this and the following part, let $\varepsilon_i=\lambda\rho_i$ with
$\rho_i>0$ and $\lambda\ge0$. Fix all molecular and population
parameters other than the depletion intensity $\lambda$. Denote the
zero-depletion tumour-free molecular equilibrium by $z^0$ and put
$w_0=Z_0^0$, $C^0=C(w_0)$. Write
\[
 r_i^0=\nu_i-m_i^0(d)=r_i(0),\qquad
 \mathcal B_0(w)=\mathcal L_{\rm mol}(w)+\delta H(w),\qquad
 E_S(w)=\sum_{i\in S}\rho_i X_i^S(w).
\]
The equilibrium at $w=0$ of the auxiliary stationary equations
has $P=b_P/\delta$, $F=b_F/\delta$, $R=b_R/\delta$, and zero
complexes and caspase. In particular
\begin{equation}\label{eq:compositeSmallW}
 H(0)=C(0)=0,\qquad H'(0)>0,\qquad C'(0)>0.
\end{equation}

Assume the molecular contraction hypothesis of Theorem~\ref{t:composite},
$r_1(C^0),r_2(C^0)<0$, and that the autonomous population model with
net growth rates $r_i^0$ has a locally exponentially stable positive
coexistence equilibrium $x^{\rm b}$ with $\Delta>0$.
Then:
\begin{enumerate}
\item The tumour-free equilibrium $(z^0,0)$ is locally exponentially
stable for every $\lambda\ge0$, and globally asymptotically stable
for all sufficiently small $\lambda\ge0$.
\item For sufficiently large $\lambda$ there is also a locally
exponentially stable positive coexistence equilibrium. Along this
branch $x^*\to x^{\rm b}$ and
\begin{equation}\label{eq:compositeStrongLimit}
\begin{aligned}
 &(R^*,P^*,F^*)\longrightarrow (b_R,b_P,b_F)/\delta,\\
 &\lambda T^*\longrightarrow b_T/E_{\rm b},\qquad
 \lambda C^*\longrightarrow
 \frac{b_TC'(0)}{E_{\rm b}H'(0)},\\
 &Z_j^*=O(\lambda^{-1})\quad(0\le j\le3),
 \qquad E_{\rm b}=\rho_1 X_1^{\rm b}+\rho_2 X_2^{\rm b}.
\end{aligned}
\end{equation}
Thus tumour extinction and coexistence have disjoint nonempty
open attraction basins at the same constant treatment.
\item More generally, each positive resident equilibrium of the
baseline population model gives a strong-depletion equilibrium on its
own face with the same limits, using its own baseline depletion
$E_{\rm b}>0$. If its tangential baseline Jacobian is Hurwitz,
its continuation is locally exponentially stable on that face.
The invasion gaps on these resident branches converge to the baseline
invasion gaps computed with $r_i=r_i^0$.
\end{enumerate}

\item \textbf{Support-specific depletion thresholds and folds.}\label{it:compositeUptakeFolds}
Assume the hypotheses of part~\ref{it:compositeStrongUptake}.
For a nonempty support $S$ define the scalar depletion curve
\begin{equation}\label{eq:compositeUptakeCurve}
 \lambda_S(w)=\frac{b_T-\mathcal B_0(w)}{H(w)E_S(w)}.
\end{equation}
Then every positive-depletion equilibrium with support $S$ is obtained
from $\lambda=\lambda_S(w)$ with $0<w<w_0$ and all present
$X_i^S(w)>0$.
\begin{enumerate}
\item For each single-resident support let $(0,w_i)$ be the
first interval of positivity of $r_i(C(w))$.
There is a positive minimum of $\lambda_{\{i\}}$ on $(0,w_i)$.
Above this minimum there are at least two resident equilibria in
that interval; for sufficiently large $\lambda$ there are exactly
two there, both regular on the resident face. The equilibrium
with $w\to w_i$ has a positive real tangential eigenvalue.
\item There exist admissible mortality parameters for which the
full model has exactly seven nonnegative equilibria for sufficiently
large depletion. More precisely, keep the baseline rates $r_i^0>0$
and choose
\begin{equation}\label{eq:compositeCommonMortality}
 k_1=k_2=k>0,\qquad \gamma_i=2r_i^0,
 \qquad r_i(C)=r_i^0\frac{k-C}{k+C}.
\end{equation}
For all sufficiently small $k$ each of the three nonempty
supports has a single nondegenerate minimum depletion
$\lambda_S^{\rm crit}$. Put $E_S^0=\sum_{i\in S}\rho_iX_i^{S,0}$,
where $X^{S,0}$ is the baseline equilibrium on that support.
Then
\begin{equation}\label{eq:compositeCriticalUptake}
 \lambda_S^{\rm crit}=\frac{\mathcal L(k)}{E_S^0},\qquad
 \mathcal L(k)=\frac{b_TC'(0)}{kH'(0)}(3+2\sqrt2)+O(1).
\end{equation}
The number of equilibria on support $S$ is zero, one or two
according as $\lambda$ is below, equal to or above this threshold.
The equilibrium at equality is a nondegenerate fold of the
stationary equations. For sufficiently large depletion, on the
coexistence support the small-$w$ branch is locally exponentially
stable and the large-$w$ branch has a positive real eigenvalue.
In addition the tumour-free equilibrium is locally exponentially
stable; all four resident equilibria are transversely unstable
if the baseline invasion gaps are strictly positive.
\item The folds in subitem (b) can be realized as nondegenerate dynamical
saddle-node bifurcations on all three support faces with strictly
positive population parameters. More precisely, fix $r_i^0>0$,
$\alpha_{ii}>0$, $\rho_i>0$ and positive internal transition and
return rates other than $q_B,q_C$. Choose
$q_B,q_C,\alpha_{12},\alpha_{21},\eta$ sufficiently small and positive,
and then $k$ sufficiently small. At the fold on each face, the
zero eigenvalue is simple and all other tangential eigenvalues
have negative real parts. Just above each threshold the small-$w$
equilibrium is exponentially stable on its face and the large-$w$
equilibrium has one positive tangential eigenvalue and all other
tangential eigenvalues in the open left half-plane.
\end{enumerate}
\end{enumerate}
\eeT

\begin{proof}
\medskip\noindent\textbf{Part 1. Scalar stationary reduction.}\par
The stationary $Z_2,Z_3,Z_1$ equations, in that order, give the
three complex formulas. Substitution in the stationary $P$ equation
gives \eqref{eq:compositeStationaryP}. Its right-hand side is strictly
increasing in $P$, starts at zero and tends to infinity. For $w>0$,
$P(w,F)$ decreases with $F$. To prove uniqueness in the c-FLIP
balance, write
\[
 Z_2=\frac{\kappa_F F}{2(a(F)-\bar K_2)}(b_P-\delta P).
\]
Both factors on the right are nonnegative and increasing with $F$,
the first strictly increasing, since $a(F)-\bar K_2$ is affine with
positive intercept. The second is strictly positive for $w>0$.
Also $Z_3$ increases with $F$. Hence the right-hand side of
\eqref{eq:compositeStationaryF} increases strictly from zero to
infinity, including when $w=0$. The derivative of each scalar
stationary balance with respect to the coordinate it determines is
nonzero, proving analyticity by the implicit function theorem.
The same argument applies to the caspase equation.

The open ligand and receptor inventory balances, with
$Q_T=T+Z_0+Z_1+Z_2+Z_3$ and
$Q_R=R/3+Z_0+Z_1+Z_2+Z_3$, give
\[
 b_T=(\delta+\varepsilon_1X_1+\varepsilon_2X_2)T+\mathcal L_{\rm mol}(w),
 \qquad b_R/3=\delta R/3+\mathcal L_{\rm mol}(w).
\]
The sum of the four stationary complex equations is
$K_1TR^3/(\alpha_R+R^3)-\bar K_1w-\mathcal L_{\rm mol}(w)=0$, giving $T=H(w)$.
Every molecular coordinate is positive at equilibrium by reaction
closure of the four input species. The population balance and the
linear internal transition equations give $X^S$ and the remaining
coordinates. Conversely, these equations reconstruct every stationary
equation from an admissible root.

For regularity, replace the original molecular stationary equations
for $T,R,Z_0$ by the ligand and receptor inventory equations and
the sum of the four complex equations; keep the other six equations.
Use the stationary c-FLIP inventory in place of its original free
species equation. These are invertible row operations. Eliminate
$Z_2,Z_3,Z_1,P,F,C,R,T$ in the order used above, keeping $w$ fixed;
the elimination pivots are nonzero. In the population equations
eliminate the internal coordinates using the Hurwitz matrices
$H_B,H_C,H_A$, replace the $X_1$ equation by the total lineage-1
balance when that lineage is present, and divide the present
population balances by their positive proliferating coordinates.
The final population pivot is $\alpha_{ii}$ or the nonsingular
competition matrix with determinant $\Delta$. On the specified
face, the only remaining stationary equation is
$b_T-\mathcal B_S(w)=0$. Its derivative is the scalar Schur
complement of the eliminated equations. The resulting Jacobian
has full rank except when that derivative vanishes, in which
case its rank drops by exactly one. A nondegenerate extremum
therefore gives the asserted equilibrium fold.

Finally $\mathcal B_S$, $X^S$ and $C_2^*=\xi X_1^S$ are independent
of the ten rates. Substitution in the reproduction functions of
Theorem~\ref{t:composite} proves the last assertion.

\medskip\noindent\textbf{Part 2. Continuation, stability and invasion sensitivities.}\par
The added reactions have column $-e_T$ in the molecular coordinates,
so the rank is unchanged. No new reaction produces a population
species, and the molecular input closure is unchanged. This proves
the siphon assertion. The invariant lineage faces and the implicit
function theorem give the local equilibrium branches within the
original faces. Positive coordinates stay positive, and continuity
of the eigenvalues preserves the stability type.

All equilibria of the modified system lie in a common compact set
for bounded depletion parameters: the weighted molecular inventory
estimate of Theorem~\ref{t:TRAILturnover} is improved by the
extra ligand removal, and the population estimate from \eqref{eq:compositeCellInventory}
holds with the upper bounds
$r_i(C)\leq\nu_i$. If additional equilibria existed for depletion rates
tending to zero, a subsequence would converge to an equilibrium of
the original system, contradicting local uniqueness. At population
extinction the two additional rates vanish identically, giving the
unchanged tumour-free equilibrium.

The full Jacobian now has the form
\[
 J=\begin{pmatrix}M&-T^*e_T\ell_{\rm up}^\top\\be_C^\top&D\end{pmatrix}.
\]
For $s$ outside the spectra of $M,D$, the Schur complement and
matrix determinant lemma give
\begin{align*}
 \det(sI-J)={}&\det(sI-M)\det(sI-D)\\
 &\times\left[1+T^*
 e_C^\top(sI-M)^{-1}e_T\,
 \ell_{\rm up}^\top(sI-D)^{-1}b\right].
\end{align*}
When both diagonal blocks are Hurwitz, the scalar product in brackets
minus one is analytic on the closed right half-plane and tends to zero
at infinity. The maximum-modulus principle on right half-disks and
\eqref{eq:compositeFeedbackGain} exclude zeros there.

For the derivatives at zero depletion, the resident branch exists locally
by regularity on its face (proved in Theorem~\ref{t:composite}) and
invertibility of the molecular block. Differentiate the molecular
stationary equation. The product $\varepsilon_i TX_i$ contributes
only $T^*p_i^*$ to its derivative at zero, yielding
$M_0\partial_{\varepsilon_i}z^*=T^*p_i^* e_T$. The displayed caspase
identity follows. The resident population balances continue to give
$X_i^*=r_i(C^*)/\alpha_{ii}$ and $C_2^*=\xi X_1^*$ whenever lineage 1
is resident. Differentiating the two invasion gaps proves the
remaining formulas. The missing-lineage equations have no linear
dependence on the resident perturbations, so the transverse blocks
remain those of Theorem~\ref{t:composite}, evaluated at the modified
resident equilibrium.

\medskip\noindent\textbf{Part 3. Uniform persistence and robust permanence.}\par
First we establish the bounds for the weak-depletion problem. The
weighted molecular inventory used in Theorem~\ref{t:TRAILturnover}
still satisfies its original upper differential inequality because
depletion adds only a nonpositive term. The weighted cell inventory in
\eqref{eq:compositeCellInventory} also satisfies a common
absorbing estimate, with the upper bounds $r_i(C)\le\nu_i$. The
catalysed transitions cancel in this estimate. In particular these
bounds do not deteriorate as $\theta_B$ varies over a compact interval.
Let $z^*$ denote the unperturbed molecular equilibrium and let $k>0$
be its contraction rate on the common absorbing molecular simplex.
After entry into the absorbing region, the difference between the
perturbed molecular trajectory and $z^*$ satisfies
\[
 D^+\|z-z^*\|_{1,\omega}
 \le -k\|z-z^*\|_{1,\omega}
       +M(\varepsilon_1+\varepsilon_2),
\]
where $M$ bounds the weighted ligand-removal term there. This follows
by applying the contraction estimate to the original molecular field
and then bounding the additional depletion term. Hence
\begin{equation}\label{eq:compositeUptakeMolecularBound}
 \limsup_{t\to\infty}\|z(t)-z^*\|_{1,\omega}
 \le M(\varepsilon_1+\varepsilon_2)/k.
\end{equation}
The mortality functions are Lipschitz on the absorbing molecular
simplex. Strict mutual invasion at zero depletion permits fixed
$r_i^-<r_i(C^*)<r_i^+$, all positive, satisfying
\eqref{eq:compositeUptakePersistenceCriterion}. For sufficiently
small depletion, \eqref{eq:compositeUptakeMolecularBound} implies these
growth bounds eventually. The strict estimates can be made uniform
on a small parameter neighbourhood; the positive molecular equilibrium
also gives eventual positive lower bounds on each molecular coordinate
by taking depletion sufficiently small.

We now prove the more general persistence criterion. Logistic
comparison yields $\limsup X_2\le r_2^+/\alpha_{22}$. The first
inequality of \eqref{eq:compositeUptakePersistenceCriterion} ensures
that the irreducible Metzler matrix of the lineage-1 linearization at
extinction, with $r_1=r_1^-$ and $X_2=r_2^+/\alpha_{22}+\epsilon$,
has positive spectral abscissa for sufficiently small $\epsilon>0$.
For its positive left Perron vector, the corresponding weighted
lineage-1 total has strictly positive logarithmic growth whenever
it is sufficiently small and the eventual bounds hold. The quadratic
catalytic terms are of order two in the lineage-1 coordinates and
therefore do not affect this local repulsion estimate. Comparison
with a fixed irreducible Metzler lower bound on the absorbing region
propagates the resulting uniform positive lower bound to every
coordinate of lineage 1.

For lineage 2 put $p^+=r_1^+/\alpha_{11}$ and let $M_1$ bound
$N_1=X_1+B_1+B_2+C_1+C_2+A_1+A_2$. After the eventual growth
bounds hold,
\[
 \dot N_1\le r_1^+X_1-\alpha_{11}X_1^2
           \le -r_1^+(X_1-p^+),
\]
where the second inequality uses $(X_1-p^+)^2\ge0$.
Integration gives, for every subsequent interval $[s,t]$,
\[
 \int_s^t X_1(v)\,dv\le p^+(t-s)+M_1/r_1^+.
\]
The linear $C_q=(C_1,C_2)^\top$ equations give
\[
 \int_s^t C_2(v)\,dv
 =\xi\int_s^t X_1(v)\,dv
  +e_2^\top H_C^{-1}(C_q(t)-C_q(s)).
\]
The endpoint term is uniformly bounded. Consequently the coefficient
$g(t)=r_2(C(t))-\alpha_{21}X_1(t)-\eta C_2(t)$ satisfies
\[
 \int_s^t g(v)\,dv\ge \gamma_0(t-s)-K,
 \qquad \gamma_0=r_2^--\widehat\alpha_{21}p^+>0,
\]
with a common finite constant $K$. Solving the scalar linear equation
for $1/X_2$ gives
\[
 \limsup_{t\to\infty}X_2(t)^{-1}
 \le \alpha_{22}e^K/\gamma_0.
\]
All inequalities are strict and all constants can be chosen locally
uniformly in the parameters. This proves robust permanence for
small depletion and proves the general criterion for the two lineages.

\medskip\noindent\textbf{Part 4. Strong-depletion bistability.}\par
At $w=0$, $Z_1'(0)=K_2(b_P/\delta)^2/a(b_F/\delta)>0$,
$Z_2'(0)=\kappa_F(b_F/\delta)Z_1'(0)$, and $Z_3'(0)>0$;
substitution in the equations above gives the two derivative signs.

At population extinction the depletion reactions vanish, and the
population-to-molecular coupling is the only possibly nonzero
mixed block of the Jacobian. The molecular block is Hurwitz and
both population transverse blocks are Hurwitz by the negative
growth gaps. This gives local exponential stability for every
$\lambda$. The compact absorbing estimates used in
part~\ref{it:compositeUptakePermanence} are independent of
$\lambda$: depletion only decreases the weighted molecular inventory,
and $r_i(C)\le\nu_i$ in the cell inventory estimate.
The contraction bound \eqref{eq:compositeUptakeMolecularBound}
therefore implies that for all sufficiently small $\lambda$ both
net growth rates are eventually bounded above by strictly negative
constants. Logistic comparison gives $X_2\to0$. The total lineage-1
balance gives $\int_0^\infty X_1(t)\,dt<\infty$, hence $X_1\to0$
by bounded derivatives. The stable $B,C_q$ equations and the balance
for $A_1+A_2$ imply that the other six cell coordinates converge to
zero. The depletion forcing tends to zero, so the molecular contraction
estimate gives $z\to z^0$. Together with local stability this proves
global asymptotic stability for small depletion.

For the strong-depletion limit put $\epsilon=1/\lambda$ and
$T=\epsilon\tau$. Use the stationary equations, with the ligand
equation in the form
\[
 0=(f_{\rm TR})_T(\epsilon\tau,\ldots)+b_T-\delta\epsilon\tau
       -\tau(\rho_1X_1+\rho_2X_2).
\]
At $\epsilon=0$ the equations have the solution
$\tau=b_T/E_{\rm b}$, $R=b_R/\delta$, $P=b_P/\delta$,
$F=b_F/\delta$, $Z_j=C=0$, and $x=x^{\rm b}$.
The stationary Jacobian in $(\tau,\text{remaining coordinates})$
is block triangular: the $\tau$ pivot is $-E_{\rm b}$ and the
remaining block is the zero-ligand molecular Jacobian coupled
triangularly to the baseline population Jacobian.

To see that the zero-ligand molecular block (with $T$ omitted)
is Hurwitz, the four complex coordinates have a Metzler block
with column sums at most $-\delta$. At zero complexes their
linearized equations have no dependence on $R,P,F$. The free
species have diagonal losses $-\delta$, and the caspase loss
has derivative $-(\alpha_2+\delta+K_{\rm deg}/a_C)$. These blocks
are triangular after permutation. Thus the stationary Jacobian
is invertible. For single-resident branches, invertibility of
the baseline resident Jacobian on its face follows from
the proof of Theorem~\ref{t:composite}, without requiring stability.
The implicit function theorem gives a smooth equilibrium branch
for small positive $\epsilon$. Its free molecular and present
population coordinates stay positive. The stationary formulas of part~\ref{it:compositeScalarEquilibria}
give positivity
of the complexes (the complex-sum balance has a positive
coefficient multiplying $w$) and of caspase. They also give
$H(w)=T$, so \eqref{eq:compositeSmallW} yields
\eqref{eq:compositeStrongLimit}.

In the original, unscaled coordinates, with $T$ first, the
Jacobian along the branch has the form
\[
 J_\lambda=\begin{pmatrix}
 -\lambda E_{\rm b}+O(1)&O(1)\\ O(1)&J_{\rm slow}+o(1)
 \end{pmatrix},
\]
where $J_{\rm slow}$ is the triangular zero-ligand molecular
and baseline population block just described. The off-diagonal
blocks are bounded because $\lambda T^*=O(1)$ and the other
parameters are fixed. The Schur complement, or the characteristic
polynomial divided by $\lambda E_{\rm b}$, gives convergence
of the bounded eigenvalues to the eigenvalues of $J_{\rm slow}$,
with multiplicities. The remaining eigenvalue is real and
$-\lambda E_{\rm b}+O(1)$ (use the trace after counting the bounded
roots). This proves the stability assertions. The limits of the
resident invasion gaps follow by substitution into the transverse
blocks, which keep their form at arbitrary depletion.

\medskip\noindent\textbf{Part 5. Support-specific depletion thresholds and folds.}\par
The set $\{w\ge0:R(w)>0\}$ has a first interval containing zero.
Its right endpoint is finite since $\mathcal L_{\rm mol}(w)\ge\delta w$. At any
positive endpoint where $R=0$, $H$ diverges to infinity. Since
$\mathcal B_0(0)=0$ and $\mathcal B_0(w)=b_T$ has exactly one
admissible root $w_0$ by molecular uniqueness, $w_0$ belongs to
this first interval. Continuity and divergence at its endpoint
show that $\mathcal B_0(w)<b_T$ exactly for $0\le w<w_0$ within
that interval. Any other component of $R>0$ has a positive
endpoint at which $H\to\infty$; there $\mathcal B_0>b_T$
throughout, since otherwise there would be another root.
At a positive-depletion equilibrium $H E_S>0$, so
\eqref{eq:compositeScalarRoot} gives exactly
\eqref{eq:compositeUptakeCurve} on $0<w<w_0$.

For a single resident, $r_i(0)>0$ and $r_i(C(w_0))<0$
imply $0<w_i<w_0$ with $r_i(C(w_i))=0$. The numerator of
\eqref{eq:compositeUptakeCurve} is positive on $[0,w_i]$.
The denominator vanishes at both endpoints and is positive in
the interior. The curve tends to infinity at both ends and
has a positive minimum. Analyticity and \eqref{eq:compositeSmallW}
give $\lambda_{\{i\}}(w)\sim a_i/w$ at zero, and
$\lambda_{\{i\}}(w)\sim b_i/(w_i-w)^{m_i}$ at $w_i$ for positive
constants $a_i,b_i$ and an integer $m_i\ge1$ (the order of the
zero of the growth rate). The analytic factors multiplying
these singular terms have positive finite limits. Hence the
curve decreases near zero and increases near $w_i$; it is bounded
on every compact subinterval. This proves the root counts for
large depletion and regularity by the scalar Schur complement.

For the instability assertion, the elimination in
part~\ref{it:compositeScalarEquilibria} of Theorem~\ref{t:compositeFeedback} gives, at an equilibrium
on a fixed support face,
\begin{equation}\label{eq:compositeDetSign}
 \det(-J_{\rm face})=G_S(w,\lambda)\mathcal B_S'(w),
\end{equation}
where $G_S$ is continuous and nonzero on the first positivity
interval, including along the family $b_T=\mathcal B_S(w)$
with $\lambda\ge0$. This follows by multiplying the nonzero
elimination pivots and the determinants of the row operations.
The sign is positive: at $\lambda=0$ and $w$ close to zero,
$\mathcal B_0'(w)>0$, the molecular block is Hurwitz by the
zero-ligand calculation (with the additional scalar ligand loss
and its coupling to the complexes; their joint Metzler block
has column sums at most $-\delta$), and the determinant
of minus the baseline resident Jacobian is positive. For lineage 1
this last sign follows from the six Hurwitz internal modes and
the stationary Schur complement $-\alpha_{11}X_1^*$; for lineage 2
it is the scalar logistic derivative. On the coexistence support
the baseline Hurwitz hypothesis gives the same sign. The sign of
$G_S$ cannot change on the connected interval times $[0,\infty)$.
At a root of \eqref{eq:compositeUptakeCurve},
\[
 \mathcal B_S'(w)=-H(w)E_S(w)\lambda_S'(w).
\]
On an increasing part of the depletion curve, \eqref{eq:compositeDetSign}
is therefore negative. The real characteristic polynomial of
$J_{\rm face}$ is negative at zero and positive for large positive
spectral parameter, proving existence of a positive real eigenvalue.
This proves subitem (a), without assuming stability of the baseline
resident equilibrium.

For subitem (b), the mortality choice yields
$X^S(w)=\phi(C(w))X^{S,0}$ for all three supports, with
$\phi(C)=(k-C)/(k+C)$. The baseline coexistence coordinates are
positive by hypothesis, and both baseline resident densities are
positive. Since $C'(0)>0$ and $C(w)>0$ on $0<w\le w_0$, for
sufficiently small $k$ there is exactly one $w_k\in(0,w_0)$
with $C(w_k)=k$, and $C<k$ exactly on $[0,w_k)$.
Indeed $C$ is strictly increasing on a fixed neighbourhood of
zero and has a positive minimum on the complementary compact
subinterval of $[0,w_0]$. Consequently $(0,w_k)$ is the entire
admissible interval for each nonempty support. For small $k$
we also have $k<C^0$, so both growth gaps at extinction are
negative as required.

Use the coordinate $u=C(w)/k\in(0,1)$, with $w=w(k,u)$ obtained
from the local inverse of $C$. Then
\[
 kE_S^0\lambda_S(w(k,u))=A(k,u)\frac{1+u}{u(1-u)},\qquad
 A(k,u)=(b_T-\mathcal B_0(w))\frac{C(w)}{H(w)}.
\]
The ratio at zero is defined by continuity. The function $A$ is
smooth on a neighbourhood of $[0,k_0]\times[0,1]$ for sufficiently
small $k_0$, and $A(0,u)=b_TC'(0)/H'(0)>0$ is constant.
The sign of the derivative in $u$ equals that of
\[
 A(k,u)(u^2+2u-1)+A_u(k,u)(1+u)u(1-u).
\]
At $k=0$ this expression is strictly increasing with derivative
bounded away from zero, and has opposite signs at the two endpoints.
The same holds for all small positive $k$ by uniform $C^2$ convergence.
There is thus exactly one critical point, a nondegenerate minimum.
At $k=0$ it is $u=\sqrt2-1$, giving the minimum value
$3+2\sqrt2$ of $(1+u)/(u(1-u))$. The implicit function theorem
and the smoothness of $A$ give \eqref{eq:compositeCriticalUptake}.
Each curve has exactly two regular roots above its minimum, one
on either side, with a nondegenerate stationary fold at equality.
Since $\partial_\lambda(\mathcal B_S-b_T)=H E_S>0$, the fold is
also nondegenerate with respect to the depletion parameter.
No other equilibrium can occur by the scalar reduction. The
small-$w$ coexistence branch is the one in
part~\ref{it:compositeStrongUptake} of Theorem~\ref{t:compositeFeedback}; the large-$w$ branch is
unstable by \eqref{eq:compositeDetSign}. Finally at each resident
equilibrium both net growth rates and its proliferating density
are scaled by the same positive factor $\phi(C(w))$ from their
baseline values, so the missing-lineage growth gap has its
baseline sign. This proves the transverse assertion.
For subitem (c), consider first the limit
$q_B=q_C=\alpha_{12}=\alpha_{21}=\eta=0$; all these coefficients
will subsequently be made positive. Write $\ell=k\lambda$ and
rescale $T=k\widetilde T$, $Z_j=k\widetilde Z_j$, $C=k\widetilde C$,
leaving the other coordinates unchanged. Near each fold
$\ell$ tends to the strictly positive value given by
\eqref{eq:compositeCriticalUptake} multiplied by $k$.
The equation of $\widetilde T$ is fast:
\[
 k\dot{\widetilde T}=b_T-\ell E\widetilde T+O(k),\qquad
 E=\rho_1 X_1+\rho_2 X_2>0.
\]
All right-hand sides after multiplication of this equation by
$k$ extend smoothly to $k=0$ near the fold. Eliminate the fast
coordinate at $k=0$ using $\widetilde T=b_T/(\ell E)$.
The free species $R,P,F$ have independent linear losses $-\delta$
in the limiting slow system. With these free species fixed at their
limiting equilibrium, the four scaled complex coordinates and
$\widetilde C$ form a linear system driven by $\widetilde T$,
with a Hurwitz Metzler matrix and positive input into $\widetilde Z_0$.
This is the zero-ligand complex and caspase block of
Part~\ref{it:compositeStrongUptake} of Theorem~\ref{t:compositeFeedback}.
The quiescent coordinates on the lineage-1 face, when present,
have a Hurwitz triangular linearization independent of the
proliferating coordinates at $q_B=q_C=0$.
They may feed into the proliferating equation, but their equilibrium
values are zero in this limiting calculation.

After these Hurwitz blocks are put first, consider the remaining
block of the slow Jacobian on the scaled complexes, caspase and
present proliferating coordinates. With cross-competition absent,
its cell equations at the limiting equilibrium have the form
\[
 \dot X_i=X_i\left(r_i^0\frac{1-\widetilde C}{1+\widetilde C}
                      -\alpha_{ii}X_i\right).
\]
Changing the signs of the proliferating perturbation coordinates
makes this Jacobian irreducible Metzler: each cell coordinate
inhibits the fast ligand input, caspase inhibits each cell coordinate,
and the molecular paths connect ligand binding to caspase.
At the limiting minimum $u=\sqrt2-1$, differentiation of the
stationary curve with respect to $u=\widetilde C$ gives a null
vector, since $d\ell/du=0$ there. Its molecular coordinates
are strictly positive (the linear molecular equilibrium is
proportional to $u$), and its cell coordinates are strictly
negative before the sign change. The transformed null vector
is therefore strictly positive. Perron--Frobenius theory gives
a simple zero eigenvalue and strictly negative real parts of
all other eigenvalues in this block. The preceding Hurwitz
blocks give the same spectral conclusion for the entire
limiting slow Jacobian.

For small fixed positive $q_B,q_C,\alpha_{12},\alpha_{21},\eta$,
the limiting slow Jacobian and its equilibrium fold depend
continuously on these rates. The fold retains a zero eigenvalue
by differentiation of the limiting stationary curve; simplicity
and the remaining spectral separation persist. For small positive
$k$, the fast Jacobian has one eigenvalue $-\ell E/k+O(1)$ and
the bounded eigenvalues converge to those of the limiting slow
Jacobian. Indeed, in the scaled coordinates the fast row has blocks
$(-\ell E+O(k))/k$ and $B(k)/k$ with bounded $B(k)$; elimination
of that row in the characteristic matrix gives the Jacobian of
the slow system with the fast equilibrium substituted at $k=0$.
The exact fold still has a zero eigenvalue by
part~\ref{it:compositeScalarEquilibria} of Theorem~\ref{t:compositeFeedback}. It is therefore simple
with all other tangential eigenvalues in the open left half-plane.
The nonzero second derivative of the scalar equilibrium equation
and its nonzero parameter derivative $HE_S$ are the usual
saddle-node nondegeneracy conditions after elimination of the
complementary variables. Since the zero eigenvalue is simple,
they also hold for the center-manifold equation. The dynamical
saddle-node theorem, together with the determinant sign
\eqref{eq:compositeDetSign}, gives the two stability types
claimed in subitem (c).
\end{proof}

For example, choose $r_i^0=1$, $\nu_i=2$, $m_i^0(d)=1$,
$\alpha_{11}=\alpha_{22}=1$, $\alpha_{12}=\alpha_{21}=1/4$,
$\eta=1/4$, $q_C=c_{12}=c_{21}=c_1=c_2=1$, and $h_1=h_2>0$,
with all other transition rates positive. Then $\xi=1/3$,
$\widehat\alpha_{21}=1/3$ and $\Delta=11/12$. The baseline
coexistence equilibrium has proliferating densities $(9/11,8/11)$;
it is exponentially stable by part~\ref{it:compositeStability} of Theorem~\ref{t:composite}
(or its population calculation with equal return rates). For
$\rho_1=\rho_2=1$, $E_{\{1\}}^0=E_{\{2\}}^0=1$ and
$E_{\{1,2\}}^0=17/11$. Fix any positive molecular parameters and
inputs satisfying the large-turnover contraction hypothesis,
and choose the mortality law \eqref{eq:compositeCommonMortality}
with sufficiently small $k$. The coexistence threshold is exactly
$11/17$ of the common resident threshold. Away from the two
threshold values, the equilibrium counts are therefore $1,3,7$
in order of increasing depletion. In the strong-depletion regime the
four resident equilibria are transversely unstable, and the two
coexistence equilibria consist of a locally exponentially stable
one and an unstable one. The tumour-free equilibrium is stable
throughout. These are mathematical parameter choices, not a fit
to TRAIL data.

As a numerical illustration of these conclusions, use the last
population example with all unspecified transition rates, including
$h_1,h_2,\theta_B,\theta_C$, equal to one. In the molecular module take
all reaction constants, $\alpha_R,a_C$ and the four inputs equal to
one, and $\delta=20$. The weighted absorbing simplex has
$\omega^\top z\le 2\sum b_i/\delta=2/5$. Bounding the weighted
Jacobian norm by the sum of the weighted norms of the individual
reaction derivatives gives
\[
 \sup\|Df_{\rm TR}\|_{1,\omega}
 \le 8+\frac{11}{6}+\frac87+2
     +1.536+0.960+\frac{14}{15}+0.672<18<\delta.
\]
Thus the molecular contraction hypothesis holds. The tumour-free
caspase concentration is approximately $1.5370\cdot10^{-12}$.
Taking $k=C^0/100$ in \eqref{eq:compositeCommonMortality}, numerical
minimization of the depletion curves gives the coexistence threshold
$7511.8287$ and the common resident threshold $11609.1898$.
At $\lambda=100\cdot11609.1897518\ldots$, the following seven
stationary solutions are obtained:
\begin{center}
\small
\begin{tabular}{lrrr}
Support & $X_1^*$ & $X_2^*$ & $s(J)$\\ \hline
Tumour-free & 0 & 0 & $-0.158153$\\
Lineage 1, small $w$ & $0.996548$ & 0 & $0.664366$\\
Lineage 1, large $w$ & $0.001712$ & 0 & $0.109763$\\
Lineage 2, small $w$ & 0 & $0.996548$ & $0.181102$\\
Lineage 2, large $w$ & 0 & $0.001712$ & $0.462772$\\
Coexistence, small $w$ & $0.816356$ & $0.725649$ & $-0.123947$\\
Coexistence, large $w$ & $0.000905$ & $0.000804$ & $0.290124$\\
\end{tabular}
\end{center}
These numerical values are reproducible using
\texttt{StrongUptakeExample.py}. Stationary equations were solved
with 65-digit precision and residuals below $10^{-49}$ in the
scaled coordinates; the spectral abscissae are numerical, not
interval-certified. The example illustrates the analytical
construction; the numerical minimization alone is not a proof
of the absence of other roots at this particular value of $k$.

The scalar equations do not require solving the full stationary
system. A continuation calculation can first tabulate $P,F,C,\mathcal L_{\rm mol},H$
in $w$, reconstruct each admissible population support, and solve
\eqref{eq:compositeScalarRoot} or trace \eqref{eq:compositeUptakeCurve}.
At a stationary fold the scalar derivative vanishes; its dynamical
criticality can then be checked using the full characteristic
equation in part~\ref{it:compositeFeedback} of Theorem~\ref{t:compositeFeedback}. The preceding
results do not classify all periodic orbits or all attraction
basins for intermediate or strong depletion.

\medskip
\noindent\textbf{Scalar stationary reduction for a general single-input molecular module.}
The reduction in part~\ref{it:compositeScalarEquilibria} of
Theorem~\ref{t:compositeFeedback} can be separated from the TRAIL
kinetics. Consider a molecular field $f(z)+b_T e_T$ with scalar
input $b_T$ and molecular coordinates $T=e_T^\top z$, $C=e_C^\top z$.
Let the population field be $g(x,C)$ and introduce the feedback
$-e_T T\ell^\top x$, where $\ell\ge0$ selects the populations
consuming the ligand. On a regular molecular stationary branch
$z=z(\beta)$ of $f(z)+\beta e_T=0$, suppose the population stationary
solution on a fixed support $S$ can be written as $x=x^S(C)$,
with its tangential population Jacobian nonsingular. The coupled
stationary equation then reduces locally to
\begin{equation}\label{eq:generalCompositeScalarRoot}
 b_T=\beta+T(z(\beta))\ell^\top x^S(C(z(\beta))).
\end{equation}
Conversely each admissible root reconstructs a stationary solution.
The derivative of the right-hand side with respect to $\beta$
is nonzero exactly when the full tangential equilibrium Jacobian is
nonsingular: append $\beta$ as an unknown with the equation
$\beta=b_T-T\ell^\top x$ and eliminate the two regular stationary
blocks. The remaining scalar derivative is their Schur complement.
This argument applies locally even if the molecular input--output
map is multivalued globally. The parametrization by $w=Z_0$ in the
TRAIL model is stronger in that it does not require invertibility of
the molecular stationary Jacobian at fixed input.

\medskip
\noindent\textbf{Resident invasion exponents under cell-dependent depletion.}
On the lineage-1-only face the balance
\eqref{eq:compositeLineageBalance} and the linear $C_q$ equations
remain valid, but the caspase concentration need not be constant.
Let $\mu$ be a compactly supported resident invariant probability
measure with $\langle X_1\rangle_\mu>0$, and write
$\overline r_i=\langle r_i(C)\rangle_\mu$ and
$\operatorname{Cov}_\mu(r_1(C),X_1)=
\langle r_1(C)X_1\rangle_\mu-\overline r_1\langle X_1\rangle_\mu$.
The resident balance now gives
\[
 \alpha_{11}\langle X_1^2\rangle_\mu=
 \langle r_1(C)X_1\rangle_\mu,
 \qquad \langle C_2\rangle_\mu=\xi\langle X_1\rangle_\mu.
\]
Since the missing-lineage growth rate is scalar, its $\mu$-averaged
invasion rate
$\Lambda_{2\mid1}(\mu)=\int(r_2(C)-\alpha_{21}X_1-\eta C_2)\,d\mu$,
which for ergodic $\mu$ is the almost sure invasion exponent and
otherwise the average of the exponents of the ergodic components,
satisfies the exact identity
\begin{equation}\label{eq:compositeFeedbackVariance}
\begin{aligned}
 \Lambda_{2\mid1}(\mu)
 &=\overline r_2-\frac{\widehat\alpha_{21}}{\alpha_{11}}\overline r_1
 +\widehat\alpha_{21}
 \frac{\operatorname{Var}_\mu(X_1)
 -\operatorname{Cov}_\mu(r_1(C),X_1)/\alpha_{11}}
 {\langle X_1\rangle_\mu}.
\end{aligned}
\end{equation}
For zero depletion, the molecular convergence hypothesis makes
$r_i(C)=r_i^*$ almost surely under $\mu$ and
\eqref{eq:compositeFeedbackVariance} reduces to
\eqref{eq:compositeResidentVariance}. For positive depletion, neither
the covariance correction nor the difference between the mean growth
rates and the resident equilibrium growth rates has a prescribed sign
from the balance identities alone.

\beO[Equilibrium selection, folds and invasion under molecular feedback][][compositeFeedbackOpen]
\begin{enumerate}
\item For general molecular modules coupled to competing populations by
one input and one population-dependent removal flux, characterize the
stationary branches in \eqref{eq:generalCompositeScalarRoot}. Find
conditions for global parametrization, monotonicity of the scalar
stationary equation, uniqueness of its roots and bounds on the number
of support-specific equilibria. For the TRAIL model, determine whether
$\mathcal B_0$ can have several admissible roots at small turnover and
whether the depletion curves \eqref{eq:compositeUptakeCurve} may have
more than one local minimum outside the constructed mortality family.
Distinguish folds of the stationary equations from dynamical
saddle-node bifurcations using the tangential spectrum.
\item Use \eqref{eq:compositeFeedbackVariance} to obtain sufficient or
necessary invasion conditions valid beyond the weak-depletion regime.
For example, find hypotheses under which the covariance is bounded
above by $\alpha_{11}\operatorname{Var}_\mu(X_1)$, and under which the
mean growth contribution can be compared with the equilibrium growth
contribution. The invasion exponent of the missing structured lineage
on the lineage-2-only face also needs to be estimated. Determine
whether strict equilibrium mutual invasion is sufficient for robust
permanence at arbitrary depletion, or construct counterexamples.
\item Determine the stability of the stationary branches, the existence
of attracting periodic orbits and the basins of tumour extinction and
coexistence for intermediate and strong depletion. In particular,
identify the parameter ranges where the fold and Hopf loci meet or
where additional global bifurcations occur.
\end{enumerate}
\eeO

\subsection{Hopf bifurcations at fixed invasion thresholds and their transcriptional regulation}
\label{sec:compositeGeneHopf}
\label{sec:compositeBufferedHopf}
\label{sec:compositeAdditionalHopf}

The catalytic terms in $K(s)$ of part~\ref{it:compositeStability} of Theorem~\ref{t:composite}
vanish at $s=0$, but not necessarily at nonzero frequency. We exhibit
three equilibrium branches with two Hopf bifurcations each, varying
only the buffered rate $\theta_B$.

\beT[Hopf bifurcations at fixed invasion thresholds and their transcriptional regulation][][compositeBufferedHopf]
\label{p:compositeHopfUptake}
\label{p:compositeUptakeHopfPermanent}
\label{t:compositeAdditionalHopf}
\label{t:compositeGeneHopf}
\label{p:compositeGeneDynamic}
The following assertions concern the composite model, its weak-depletion extension and its coupling to an autonomous activator--repressor circuit.
\begin{enumerate}
\item \textbf{Six supercritical Hopf bifurcations and continuation under weak depletion.}\label{it:compositeBufferedHopf}
Assume the hypotheses of part~\ref{it:compositeTriangular} of
Theorem~\ref{t:composite}, including its molecular contraction
hypothesis: $\delta$ is large enough that the molecular subsystem has a
unique positive equilibrium $z^*$ attracting every nonnegative
molecular trajectory. That part also contains assertions valid for
arbitrary $\delta>0$, which are not enough here.
Subitems (a)--(c) concern zero TRAIL depletion; subitem (d) concerns small
positive depletion rates. In both parameter families below,
$\nu_1=\nu_2=4$ and $\theta_B=\theta>0$.
\begin{enumerate}
\item For the first family take $r_1^*=3/20$, $r_2^*=61/30$ and
\begin{equation}\label{eq:compositeHopfParameters}
\begin{aligned}
 &q_B=1,\quad q_C=100,\quad b_{12}=b_{21}=b_1=b_2=1,\\
 &c_{12}=c_{21}=c_1=c_2=100,\quad u_+=\frac1{10},\quad
 u_-=\frac1{100},\\
 &h_1=100,\quad h_2=\frac1{1000},\quad
 \theta_C=\frac{297}{100},\quad \theta_B=\theta>0,\\
 &\alpha_{11}=\frac1{10},\quad\alpha_{12}=\frac1{20},\quad
 \alpha_{21}=\alpha_{22}=1,\quad\eta=\frac1{10}.
\end{aligned}
\end{equation}
The unique coexistence equilibrium has $X_1^*=X_2^*=1$ and
$B^*=C_q^*=(2/3,1/3)^\top$. Its four reproduction numbers are
\[
 R_{1\mid0}=\frac{80}{77},\qquad R_{2\mid0}=\frac{120}{59},\qquad
 R_{1\mid2}=\frac{2400}{2371},\qquad R_{2\mid1}=\frac{240}{211}.
\]
Both the coexistence Jacobian and the tangential Jacobian at the
lineage-1-only equilibrium have exactly two imaginary-axis crossings
for positive $\theta$. The resident periodic orbits near its crossings
are transversely unstable in the full model.

\item For the second family take
\begin{equation}\label{eq:compositeModerateParameters}
\begin{aligned}
 &q_B=\frac12,\quad q_C=200,\quad b_{12}=b_{21}=b_1=b_2=3,\\
 &c_{12}=c_{21}=c_1=c_2=100,\quad u_+=u_-=\frac1{100},\\
 &h_1=1,\quad h_2=\frac3{2000},\quad \theta_C=\frac{2097}{200},\\
 &\alpha_{11}=\frac1{10},\quad \alpha_{12}=\frac1{100},\quad
 \alpha_{21}=\alpha_{22}=1,\quad\eta=\frac1{10},\\
 &r_1^*=\frac{11}{100},\qquad r_2^*=\frac{31}{15}.
\end{aligned}
\end{equation}
The unique coexistence equilibrium has $X_1^*=X_2^*=1$ and
\[
 R_{1\mid0}=\frac{400}{389},\qquad R_{2\mid0}=\frac{60}{29},\qquad
 R_{1\mid2}=\frac{3000}{2933},\qquad R_{2\mid1}=\frac{300}{233}.
\]
Its coexistence Jacobian also has exactly two imaginary-axis crossings
for positive $\theta$.

\item In both families all four reproduction numbers are constant in
$\theta$ and robust permanence holds for every $\theta>0$. In each
of the three Jacobians above, let $\theta_-<\theta_+$ be its crossing
values, given in Table~\ref{tab:compositeHopfCertificate}. It is Hurwitz
for $0<\theta<\theta_-$ and for $\theta>\theta_+$, and has exactly two
eigenvalues in the open right half-plane for $\theta_-<\theta<\theta_+$.
Both crossings are nondegenerate supercritical Hopf bifurcations.
Positive periodic solutions occur for $\theta$ just above $\theta_-$
and just below $\theta_+$; they are orbitally asymptotically stable in
the full system for coexistence, and on the invariant resident face
for the resident pair.
\item In either coexistence family of subitems (a)--(b),
introduce the two TRAIL depletion reactions of
\eqref{eq:compositeUptake}. For sufficiently small fixed positive
$\varepsilon_1,\varepsilon_2$, the two Hopf bifurcations persist at
nearby values $\theta_\pm(\varepsilon_1,\varepsilon_2)$ and remain
supercritical. On the locally continued resident branches the invasion
numbers are independent of $\theta$, and the strict mutual-invasion
inequalities persist near the bifurcations. Both bifurcations lie in
the interior of a robust-permanence region, and their nearby attracting
periodic solutions have all 17 coordinates positive.
\end{enumerate}

\item \textbf{Regulation by transcription-factor inputs.}\label{it:compositeGeneHopf}
We use the equilibrium output of the Al-Radhawi activator--repressor
circuit \cite{al2024competition} as an upstream regulator of the
catalysed population transition $A_1+B_2\to A_2+B_2$.
For completeness, write the free activator and repressor as $A_g,R_g$
and their equilibrium concentrations as $x_g=A_g^*$, $y_g=R_g^*$,
the conserved target and decoy site totals as $T_0,D_0$, and the four
inverse effective dissociation constants by $p,q,s,w>0$ (for target--activator,
target--repressor, decoy--activator and decoy--repressor binding, respectively).
Each effective dissociation constant is the ordinary dissociation rate
plus the corresponding bound-factor degradation rate, divided by the
association rate. The six factor degradation rates are denoted by
$\delta_A,\delta_R,\delta_{T_A},\delta_{T_R},\delta_{D_A},\delta_{D_R}>0$.
With $U=1+px_g+qy_g$, $V=1+sx_g+wy_g$, the equilibrium is determined by
\begin{equation}\label{eq:compositeGeneEquilibrium}
\begin{aligned}
 u_A&=\delta_A x_g+\delta_{T_A}T_0px_g/U+\delta_{D_A}D_0sx_g/V,\\
 u_R&=\delta_R y_g+\delta_{T_R}T_0qy_g/U+\delta_{D_R}D_0wy_g/V,\\
 Y_g^*&=\frac{T_0}{\gamma}\frac{\beta+\kappa px_g}{U},\qquad\kappa>\beta>0,\ \gamma>0.
\end{aligned}
\end{equation}
For positive inputs there is exactly one positive solution, smooth in the
inputs. Let $M$ denote the Jacobian of the first two right-hand sides
with respect to $(x_g,y_g)$. The output sensitivities are
\begin{align*}
 \partial_{u_A}Y_g^*&=\frac{T_0 H_A^\delta}{\gamma U^2\det M},\qquad
 \partial_{u_R}Y_g^*=\frac{T_0 H_R^\delta}{\gamma U^2\det M},\\
 H_A^\delta&=\delta_R p(\kappa-\beta+\kappa qy_g)
 +\delta_{T_R}\frac{T_0pq(\kappa-\beta)}{U}\\
 &\quad+\delta_{D_R}\frac{D_0w}{V^2}
 [p(\kappa-\beta)(1+sx_g)+qy_g(\kappa p-\beta s)],\\
 H_R^\delta&=-\delta_A q(\beta+\kappa px_g)
 -\delta_{T_A}\frac{T_0pq\beta}{U}\\
 &\quad+\delta_{D_A}\frac{D_0s}{V^2}
 [px_g((\kappa-\beta)w-\kappa q)-\beta q(1+wy_g)].
\end{align*}
In particular $\kappa p\ge\beta s$ guarantees positive activator
sensitivity, and $\kappa q\ge(\kappa-\beta)w$ guarantees negative
repressor sensitivity. The output $Y_g^*(u_A,u_R)$ is distinct from
the FRET observable. The additional modelling
hypothesis is
\begin{equation}\label{eq:compositeGeneTheta}
 \theta_B=\Phi(Y_g^*(u_A,u_R)),\qquad \Phi>0,\quad \Phi'>0,
\end{equation}
where $\Phi$ is smooth. The gene-regulation parameters affect no other
rate of the composite model. In this stationary-output formulation
there are still 17 dynamical species.

Use the first coexistence family in part~\ref{it:compositeBufferedHopf},
with zero cell-dependent depletion and the
regulation \eqref{eq:compositeGeneTheta}. Let $\theta_-<\theta_+$ be
its two Hopf thresholds. Then:
\begin{enumerate}
\item All four reproduction numbers and the two proliferating
coexistence densities are independent of $u_A,u_R$. Robust permanence
holds at every positive pair of inputs.

\item Fix one input and vary the other, denoted by $v$. If
$\Phi(Y_g^*(v_*))=\theta_\pm$ and $\partial_vY_g^*(v_*)\ne0$,
then $v_*$ is a supercritical Hopf bifurcation. If $s(\theta_B)$ denotes
the simple critical eigenvalue branch, its crossing speed is
\begin{equation}\label{eq:compositeGeneCrossing}
 \left.\frac{d}{dv}\operatorname{Re}s\right|_{v_*}
 =\left.\frac{d}{d\theta_B}\operatorname{Re}s\right|_{\theta_\pm}
   \Phi'(Y_g^*(v_*))\partial_vY_g^*(v_*).
\end{equation}
The two sufficient sign conditions following
\eqref{eq:compositeGeneEquilibrium} determine the crossing direction
when they hold. Otherwise the actual
derivative must be evaluated; a reversed sensitivity reverses the
crossing direction.

\item There exist positive gene-regulation parameters and a single
strictly increasing $\Phi$ for which varying $u_A$ gives both Hopf
bifurcations, in succession, at fixed $u_R$. There also exist positive
parameters for which increasing $u_A$ through a Hopf point restores
stability at $\theta_-$, due to a negative activator sensitivity.
\item Instead of the stationary coupling \eqref{eq:compositeGeneTheta},
append the autonomous nine-species circuit with state
\begin{equation}\label{eq:compositeGeneSpecies}
 z_g=(A_g,R_g,T_g,D_g,T_A,T_R,D_A,D_R,Y_g)^\top,
\end{equation}
the two free transcription factors, the two free sites, the four
factor--site complexes and the output, whose reactions and rates are
the ones specified in the proof of this part\arx{ and in
Figure~\ref{fig:RadhawiModel}}, and let
$\theta_B(t)=\Phi(Y_g(t))$. Fix its two positive site totals. Assume
common positive transcription-factor degradation rates and positive
binding, production and output degradation rates. Every Hopf
bifurcation described in subitem (b) persists in the
resulting 26-species model, relative to its 24-dimensional
compatibility class. Its positive periodic solutions near the
bifurcations are orbitally asymptotically stable in that class.
\end{enumerate}
\end{enumerate}
\eeT

\begin{proof}
\medskip\noindent\textbf{Part 1. Six supercritical Hopf bifurcations and continuation under weak depletion.}\par
For either family the required mortality rates are realizable by taking
$k_i=\gamma_i=1$ and $m_i^0(d)=4-r_i^*-C^*/(1+C^*)>0$ at the
chosen treatment. The equilibrium formulas of Theorem~\ref{t:composite} give
$(\xi,\widehat\alpha_{21},\Delta,p_1^*,p_2^*)$ equal to
$(1/3,31/30,29/600,3/2,61/30)$ for the first family and
$(2/3,16/15,67/750,11/10,31/15)$ for the second.
Substitution gives the stated coexistence densities and reproduction
numbers; Theorem~\ref{t:composite} gives robust permanence.

For all three cases use the following common calculation. Write
$p=X_1^*$, $y=X_2^*$ and denote the common rates within each of the
$B$ and $C_q$ pairs by $b$ and $c$, respectively. Then
\[
 B_2^*=\frac{q_Bp}{3b},\qquad C_2^*=\frac{q_Cp}{3c},\qquad
 U=u_++\theta B_2^*,\qquad V=u_-+\theta_C C_2^*.
\]
Writing $D_A=h_1h_2+h_1V+h_2U$, the stationary returns are
\begin{equation}\label{eq:compositeHopfA}
 A_1^*=\frac{p[(h_2+V)q_B+Vq_C]}{D_A},\qquad
 A_2^*=\frac{p[Uq_B+(h_1+U)q_C]}{D_A}.
\end{equation}
At coexistence the Jacobian in the order
$(X_1,X_2,B_1,B_2,C_1,C_2,A_1,A_2)$ is
\begin{equation}\label{eq:compositeHopfMatrix}
\resizebox{\linewidth}{!}{$\displaystyle
 J=\begin{pmatrix}
 -\alpha_{11}p-q_B-q_C&-\alpha_{12}p&0&0&0&0&h_1&h_2\\
 -\alpha_{21}y&-\alpha_{22}y&0&0&0&-\eta y&0&0\\
 q_B&0&-2b&b&0&0&0&0\\
 0&0&b&-2b&0&0&0&0\\
 q_C&0&0&0&-2c&c&0&0\\
 0&0&0&0&c&-2c&0&0\\
 0&0&b&b-\theta A_1^*&0&\theta_C A_2^*&-h_1-U&V\\
 0&0&0&\theta A_1^*&c&c-\theta_C A_2^*&U&-h_2-V
 \end{pmatrix}.$}
\end{equation}
For the resident tangential calculation delete its second row and
column, using $p=3/2$ and $y=0$. The transverse eigenvalue at the
original resident equilibrium is $29/60>0$.

For each matrix clear denominators in $\det(sI-J)$, writing
$P(s,\theta)=\sum_j a_j(\theta)s^j$ with positive leading coefficient
for $\theta\geq0$. Define
\[
 E(w,\theta)=\sum_j(-w)^j a_{2j}(\theta),\qquad
 O(w,\theta)=\sum_j(-w)^j a_{2j+1}(\theta),
\]
An imaginary eigenvalue $i\omega$ with $\omega>0$ requires
$E(\omega^2,\theta)=O(\omega^2,\theta)=0$, with absent coefficients
omitted in the sums.
For the original coexistence matrix the normalization is
$P(s,\theta)=600000(10\theta+3003003)\det(sI-J)$; its resultant
$\operatorname{Res}_w(E,O)$ factors as a positive constant times
$(10\theta+3003003)^2$, a positive-coefficient quadratic and a degree-ten
polynomial with coefficient signs $+,+,+,+,-,-,-,-,+,+,+$.
For the other two matrices the resultant factors as a nonzero constant,
the square of a positive-coefficient linear polynomial and a polynomial
of degree ten (resident) or twelve (second coexistence), with exactly
two coefficient sign changes. Thus in all cases Descartes' rule gives
at most two positive roots.

Exact rational root isolation locates one simple root at each crossing
in Table~\ref{tab:compositeHopfCertificate}. At each root the degree-one
subresultant $L_1(\theta)w+L_0(\theta)$ has $L_1(\theta)\ne0$ and gives
$w=-L_0/L_1>0$. Each $P(0,\theta)$ is positive for $\theta\geq0$
(in the original coexistence case it is $87000(10\theta+3003003)^2$).
The Routh first column is positive at $\theta=0$ and for the monic
quotient of the characteristic polynomial by $s^2+w$ at each crossing.
The latter test gives a simple imaginary pair and strictly stable
remaining tangential eigenvalues. The crossing speeds
\[
 \left.\frac{d}{d\theta}\operatorname{Re}s\right|_{s=i\omega}
 =\operatorname{Re}\left(-\frac{P_\theta(i\omega,\theta)}
 {P_s(i\omega,\theta)}\right)
\]
are positive at the first and negative at the second crossing. This
proves the stability classification over the entire parameter axis.

For the criticality calculation let $\mathcal H(v,w)$ denote the Hessian
bilinear form of the quadratic population vector field in the eight-coordinate order above.
Its only nonzero coordinates are
\begin{align*}
 \mathcal H_1(v,w)&=-2\alpha_{11}v_1w_1
 -\alpha_{12}(v_1w_2+v_2w_1),\\
 \mathcal H_2(v,w)&=-2\alpha_{22}v_2w_2
 -\alpha_{21}(v_1w_2+v_2w_1)-\eta(v_2w_6+v_6w_2),\\
 \mathcal H_7(v,w)&=-\theta(v_4w_7+v_7w_4)
 +\theta_C(v_6w_8+v_8w_6),\qquad
 \mathcal H_8=-\mathcal H_7.
\end{align*}
Choose the right eigenvector $q$ of $J$ for $i\omega$ with
$q_1=1$, and the left eigenvector row $\ell^\top$ for the same
eigenvalue normalized by $\ell^\top q=1$. The first Lyapunov
coefficient (with this normalization) is
\begin{align}
 l_1=\frac{1}{2\omega}\operatorname{Re}\bigl\{\ell^\top\bigl[
 &\mathcal H(\bar q,(2i\omega I-J)^{-1}\mathcal H(q,q))\nonumber\\
 &-2\mathcal H(q,J^{-1}\mathcal H(q,\bar q))\bigr]\bigr\}.
 \label{eq:compositeHopfLyapunov}
\end{align}
There is no cubic derivative term, since the population equations are
quadratic. For the resident calculation restrict the Hessian and matrix to the
seven tangential coordinates. The accompanying certificates isolate
the resultant roots to width $10^{-40}$ and evaluate the subresultants,
Routh recurrences, crossing speeds and linear solves in
\eqref{eq:compositeHopfLyapunov} using rational interval arithmetic.
All six Lyapunov coefficients are strictly negative.

\begin{table}[!htbp]
\centering\small
\resizebox{\linewidth}{!}{%
\begin{tabular}{lll}
\hline
Quantity & First crossing & Second crossing\\
\hline
$\theta$ & $(186.38129510071,186.38129510072)$
         & $(21673.25091467,21673.25091468)$\\
$\omega$ & $(2.85827579537,2.85827579538)$
         & $(4.19248317066,4.19248317068)$\\
$\operatorname{Re}s'(\theta)$ & $(0.00238228,0.00238229)$
         & $(-0.0000400045,-0.0000400043)$\\
$l_1$ & $(-0.588268,-0.588267)$ & $(-0.361208,-0.361206)$\\
\hline
\end{tabular}}
\par\medskip
\begin{tabular}{lrrrr}
\hline
Family and crossing & $\theta_B$ & $\omega$ & $\operatorname{Re}s'$ & $l_1$\\
\hline
Original resident, first &144.989968&2.983250&$3.346\,10^{-3}$&$-0.113985$\\
Original resident, second &22626.352818&4.199451&$-4.030\,10^{-5}$&$-0.122553$\\
Second coexistence, first &2188.697994&8.358074&$2.138\,10^{-4}$&$-0.105850$\\
Second coexistence, second &4884.574269&8.946801&$-1.084\,10^{-4}$&$-0.154601$\\
\hline
\end{tabular}
\caption{The original coexistence crossings (upper panel: rational
 enclosures) and the four other crossings (lower panel: rounded values).
 The programs \texttt{HopfCertificate.py} and
 \texttt{AdditionalHopfCertificate.py} certify the root counts, spectral
 separation, transversality and Lyapunov-coefficient signs by exact
 rational root isolation and interval arithmetic.}
\label{tab:compositeHopfCertificate}
\label{tab:compositeAdditionalHopf}
\end{table}

The Hopf theorem gives the local periodic solutions and their stability.
Since the molecular block is Hurwitz, the invariant manifold $z=z^*$
contains a local center manifold of each relevant tangential system.
Positivity follows from the positive equilibrium coordinates on that
manifold. For the original resident, the missing-lineage eigenvalue
$29/60>0$ gives transverse instability of its nearby cycles by
continuity of the scalar invasion exponent.

For subitem (d), at either coexistence Hopf point in either family,
the full equilibrium Jacobian is nonsingular:
the critical eigenvalues are $\pm i\omega$, with $\omega>0$, and all
other eigenvalues have negative real parts. The implicit function
theorem gives a smooth equilibrium branch in $(\theta,\varepsilon_1,
\varepsilon_2)$. The simple eigenvalue branch has nonzero derivative
of its real part with respect to $\theta$. A second application of
the implicit function theorem gives the nearby Hopf parameter surface.
The spectral separation and negative first Lyapunov coefficient
persist by continuity. The equilibrium equations for $z,X_1,X_2$ and
$C_2^*=\xi X_1^*$ are independent of the buffered rate $\theta$:
TRAIL depletion depends only on the two proliferating populations and
their stationary balances are unchanged. The resident equilibria
therefore have the same invariance with respect to $\theta$ as in
part~\ref{it:compositeScalarEquilibria}(c) of Theorem~\ref{t:compositeFeedback}. The invasion numbers, computed from
these resident states, remain independent of $\theta$; strict inequalities
persist for sufficiently small depletion by continuity.
Part~\ref{it:compositeUptakePermanence} of Theorem~\ref{t:compositeFeedback} applies uniformly on compact
positive $\theta$ intervals containing the two Hopf points. Positivity
of the periodic solutions follows by their proximity to coexistence.

\medskip\noindent\textbf{Part 2. Regulation by transcription-factor inputs.}\par
These equations follow from the four binding equilibria and the two
factor balances. For positive inputs there is exactly one positive
solution: the Jacobian $M$ of the first two right-hand sides is a
$Z$-matrix with $M(x_g,y_g)^\top\gg0$, hence a nonsingular $M$-matrix.
For each $x_g\ge0$ the second equation has a unique positive root $y_g$;
along this curve the first right-hand side increases from zero to
infinity, with derivative $\det M/M_{22}>0$. The solution is smooth
in the inputs.
Differentiation of the factor balances and the output gives the displayed
sensitivity formulas.

The reproduction functions and stationary proliferating coordinates
are independent of $\theta_B$ by part~\ref{it:compositeBufferedHopf}.
For each constant input, the population vector field is precisely a
member of that family. The equilibrium and first Lyapunov coefficient
at a crossing are therefore unchanged; differentiation of the simple
eigenvalue yields \eqref{eq:compositeGeneCrossing}.

For an explicit example, choose the four inverse effective
dissociation constants $(p,q,s,w)$ equal to one, all six
degradation rates equal to one, $T_0=D_0=\gamma=\beta=1$,
$\kappa=2$, and fix $u_R=1$. The equilibrium output increases
strictly with $u_A$. At $u_A=0$ it is smaller than one, and its limit
as $u_A\to\infty$ is two: the free activator tends to infinity,
while the free repressor stays bounded by its total supply.
Consequently the increasing map
\[
 \Phi(Y)=\theta_-\exp\{2\log(\theta_+/\theta_-)(Y-1)\}
\]
produces exactly one crossing of each threshold, at $Y_g^*=1$ and
$Y_g^*=3/2$, respectively. Both crossings are transversal.

For an example of a reversed crossing, take instead
\[
 p=q=w=1,\quad s=10,\quad D_0=100,\quad T_0=1,
 \quad \gamma=\beta=1,\quad \kappa=2,
\]
with the same unit degradation rates. Choose the inputs giving free
activator and repressor concentrations $x_g=1/10$, $y_g=1$:
\[
 u_A=\frac1{10}+\frac1{21}+\frac{100}{3},\qquad
 u_R=1+\frac{10}{21}+\frac{100}{3}.
\]
In \eqref{eq:compositeGeneEquilibrium}, $U=21/10$,
$V=3$, $Y_g^*=4/7$, and the numerator of the activator sensitivity is
\[
 H_A^\delta=3+\frac{10}{21}-\frac{200}{3}<0.
\]
All effective dissociation constants in these examples can be
realized by positive association and dissociation rates, for example
by setting each ordinary dissociation rate to one and its association
rate to twice the corresponding inverse effective constant.
Taking $\Phi(Y)=\theta_-\exp(Y-4/7)$ gives the reversed crossing
at $\theta_-$. The sign of $\partial_{u_A}Y_g^*$ is strictly negative
there, so increasing $u_A$ moves from the unstable to the stable
coexistence region. The gene-regulation coupling is hypothetical;
no identification of the transition $A_1\to A_2$ with a particular
experimentally established gene-regulation mechanism is assumed.

For the dynamical extension the nine circuit species are those of
\eqref{eq:compositeGeneSpecies}: the two free
factors, two free sites, four factor--site complexes and output $Y_g$.
Each factor has a constant input and a linear removal; a bound factor
has a linear removal releasing its site. Each of the four factor--site
binding pairs is reversible, and $\dot Y_g=\beta T_{\rm free}+\kappa T_A-\gamma Y_g$.
With common factor degradation $\bar\delta$, the total factor amounts
obey $\dot A_{\rm tot}=u_A-\bar\delta A_{\rm tot}$ and
$\dot R_{\rm tot}=u_R-\bar\delta R_{\rm tot}$. At their stationary
values the binding dynamics is the reversible binding network with the
four effective reverse rates, and its equilibrium is detailed balanced.
After elimination of the two conserved site totals, the circuit Jacobian
is block triangular in the two factor totals, four independent binding
coordinates and output. The diagonal blocks are $-\bar\delta I_2$, the
restriction of $-\Gamma_b W\Gamma_b^\top\operatorname{diag}(1/z_g^*)$
to the four-dimensional binding stoichiometric subspace, and $-\gamma$,
where $\Gamma_b$ contains the four independent binding columns, $W$ is
the positive diagonal matrix of balanced fluxes, and $z_g^*$ is the
positive binding equilibrium. The middle block is Hurwitz by diagonal
similarity to a negative definite operator on the transformed
stoichiometric subspace. Hence the seven-dimensional circuit Jacobian
is Hurwitz. Its invariant equilibrium manifold carries
exactly the stationary-output composite model. The full Jacobian is
block triangular, with the seven-dimensional Hurwitz block and the
17-dimensional composite block. The center manifold of a Hopf point
can therefore be taken within the invariant equilibrium manifold.
The crossing speed and first Lyapunov coefficient coincide with those
of the stationary-output model. The two conserved site totals give the 24-dimensional compatibility
class on which the stability assertion holds.
\end{proof}

The ratio $h_1/h_2$ decreases from $10^5$ in the first family to
$2000/3$ in the second. Both families use illustrative, unfitted
parameters.

\medskip
\noindent\textbf{Numerical continuation between the two coexistence Hopf points.}
For the first coexistence family \eqref{eq:compositeHopfParameters}, we also
continued the periodic solutions numerically. If $x^*(\theta)$ denotes
the positive population equilibrium, use relative deviations
$w_i=(x_i-x_i^*(\theta))/x_i^*(\theta)$, normalized time $v=t/\mathcal T$,
and solve the periodic boundary-value problem
\[
 w'(v)=\mathcal T\,g_\theta(w(v)),\qquad
 w(0)=w(1),\qquad (g_\theta(w(0)))_1=0,
\]
where $g_\theta$ is the population field in the relative coordinates.
The phase condition fixes a stationary value of $X_1$. Starting from
the critical eigenvectors at both Hopf points, we impose a small
nonzero initial $X_1$ deviation to obtain nontrivial cycles and then
use pseudo-arclength continuation in $(\log\theta,w_1(0))$.
The program \texttt{PeriodicContinuation.py} uses collocation with
adaptive mesh refinement. The two continuations reach the same
intermediate rate, with the following numerical values:
\[
 \theta=2011.235054,\qquad \mathcal T=1.867084,\qquad
 \min X_1=0.067081,\quad \max X_1=1.127871.
\]
The relative-coordinate solutions from the two directions agree to
about $7.2\,10^{-14}$ on a common evaluation grid, and the maximum
reported collocation residual is less than $2.0\,10^{-6}$ over the
recorded continuation. All computed orbits remain positive. At the
meeting rate the largest modulus of a nontrivial population Floquet
multiplier is approximately $0.999625$; integration of the variational
equation at twelve further distinct sampled rates gives moduli smaller
than one after removal of the neutral phase multiplier; the meeting
rate is the thirteenth sample recorded in
\texttt{FloquetSamples.csv}. The molecular block
contributes only stable multipliers. These computations provide
numerical evidence that the two local attracting branches connect.
They do not certify uniqueness of the periodic orbit, stability at
all intermediate parameter values, or absence of additional global
bifurcations. The large separation of some rates and the nearly neutral
Floquet multipliers call for validated continuation for such claims.
The continuation data and sampled multipliers accompany the numerical
program described in the supplementary material.

The stationary transcription-factor output calculation allows six
unequal positive factor degradation rates. The dynamical lifting to
the 26-species network proved above requires their equality. Likewise,
robust permanence concerns initial states containing both lineages;
the two resident-face Hopf bifurcations yield periodic solutions stable
on their face but transversely unstable in the full model.

\beO[Continuation and regulation of buffered Hopf bifurcations][][compositeHopfOpen]
\begin{enumerate}
\item Rigorously validate the periodic-orbit continuation between the
two coexistence Hopf points, including the Floquet multipliers on the
whole branch. Determine whether the attracting branches connect
without additional bifurcations and whether other periodic solutions
exist for intermediate values of $\theta_B$.
\item For the nine-species activator--repressor circuit with six
unequal factor degradation rates, determine when the stationary
circuit Jacobian is Hurwitz on its fixed-site compatibility class.
Under that condition the block-triangular lifting argument for the
Hopf bifurcations still applies. Establish conditions for global
convergence of the circuit and determine whether its output can
create further bifurcations when these conditions fail.
\item Determine which stationary and invasion invariances persist
when nonproliferating cells have positive mortality, or when the two
lineages have distinct molecular TRAIL responses. Study regulation of
procaspase or c-FLIP inputs by the activator--repressor circuit, for
which the reproduction numbers may change. Identify the corresponding
siphons and buffering subnetworks for each explicitly specified
reaction network.
\end{enumerate}
\eeO
\section{Main results and conclusions}

\subsection{Principal results}

Table~\ref{tab:scope} lists the six principal theorems of the TRAIL and composite models\arx{, followed by results for the additional models}. The TRAIL parameter-space partitions are
summarized after Theorems~\ref{t:faces} and
\ref{t:TRAILresponse}.
\arx{Further classifications are given in Theorems~\ref{t:FiniteSpectral},
\ref{t:EMTentropyMult}, \ref{t:GaussManyIntervals} and \ref{t:GaussZero}.}

\begingroup
\small
\setlength{\tabcolsep}{4pt}
\renewcommand{\arraystretch}{1.08}
\begin{longtable}{@{}p{0.20\linewidth}p{0.53\linewidth}p{0.21\linewidth}@{}}
\caption{Principal results of the TRAIL and composite models\arx{ and results for the additional models}.}
\lbl{tab:scope}\\
\toprule
Result & Main conclusion & Model\\
\midrule
\endfirsthead
\multicolumn{3}{l}{\small\itshape Table~\thetable\ (continued)}\\
\toprule
Result & Main conclusion & Model\\
\midrule
\endhead
\bottomrule
\endfoot
\endlastfoot
\multicolumn{3}{@{}l}{\emph{Principal results of the TRAIL and composite models}}\\
Theorem~\ref{t:faces} &
Equilibrium families, global convergence, finite-time face-selection criteria,
continuity, all seven depletion configurations, exact limiting threshold
and convergence rates. & TRAIL without turnover\\
Theorem~\ref{t:TRAILresponse} &
Inventory and Metzler bounds, terminal-parameter monotonicity,
unique degradation threshold, population response regularity,
nonmonotonicity in c-FLIP and exact asymptotics in dose,
c-FLIP and observation time. & TRAIL without turnover\\
Theorem~\ref{t:TRAILturnover} &
Siphons, equilibrium support and global convergence for sufficiently
large minimum molecular removal rate. & TRAIL with inputs and turnover\\
Theorem~\ref{t:composite} &
Two minimal siphons, equilibrium and invasion thresholds, caspase-degradation
thresholds, extinction, variance identity for resident invasion exponents,
robust permanence at strict mutual invasion, buffering and characteristic
stability conditions. & Composite model without depletion\\
Theorem~\ref{t:compositeFeedback} &
Scalar equilibrium equations for arbitrary turnover and depletion;
continuation, stability and permanence under weak depletion;
strong-depletion bistability, support-specific fold thresholds and
exactly seven equilibria in the constructed mortality family. & Composite model with depletion\\
Theorem~\ref{t:compositeBufferedHopf} &
Six supercritical Hopf bifurcations at fixed reproduction numbers
and permanence; coexistence bifurcations persist under weak depletion;
transcriptional regulation and the dynamical 26-species extension. & Composite model and gene-regulated extension\\
\ifarxiv
\midrule
\multicolumn{3}{@{}l}{\emph{Principal results of the additional models}}\\
Theorem~\ref{t:RadhawiSharp} &
Unique equilibrium for arbitrary positive degradation rates;
global convergence for common degradation; sharp input and decoy
sensitivities and transient sign reversal. & Al-Radhawi circuit\\
Theorem~\ref{t:FiniteSpectral} &
Reachable spectral blocks determine extinction and limiting composition;
critical decay $N(t)\sim(j+1)/(dt)$; equilibrium simplices, siphons,
buffering and spectral treatment thresholds. & Finite phenotype networks\\
Theorem~\ref{t:EMTentropyMult} &
Scalar equilibrium characterization, convergence in specified subclasses,
arbitrary multistability for increasing growth in the rank-one subclass,
and supercritical and subcritical Hopf bifurcations in three states.
& Entropy-dependent EMT extension\\
Theorem~\ref{t:GaussManyIntervals} &
Gaussian convergence for arbitrary integrable initial densities,
extinction thresholds and optimal diffusion; Fourier formula and sharp
bound of $k+1$ persistence intervals for $k$ positive Fourier frequencies;
finite and uniformly bounded interval counts at fixed dimensionless
mean growth for arbitrary periodic drift.
& Villa model, positive diffusion\\
Theorem~\ref{t:GaussZero} &
Support-dependent thresholds, critical decay, superexponential extinction
under nonzero mean drift, and the singular limit of the diffusion exponent.
& Villa model, zero diffusion\\
\midrule
Lemma~\ref{l:PhenotypeNormalization} &
Exact separation of normalized composition from total population under
uniform crowding. & Finite and continuous phenotype models\\
\fi
\bottomrule
\end{longtable}
\endgroup

\subsection{Dependencies between the results}

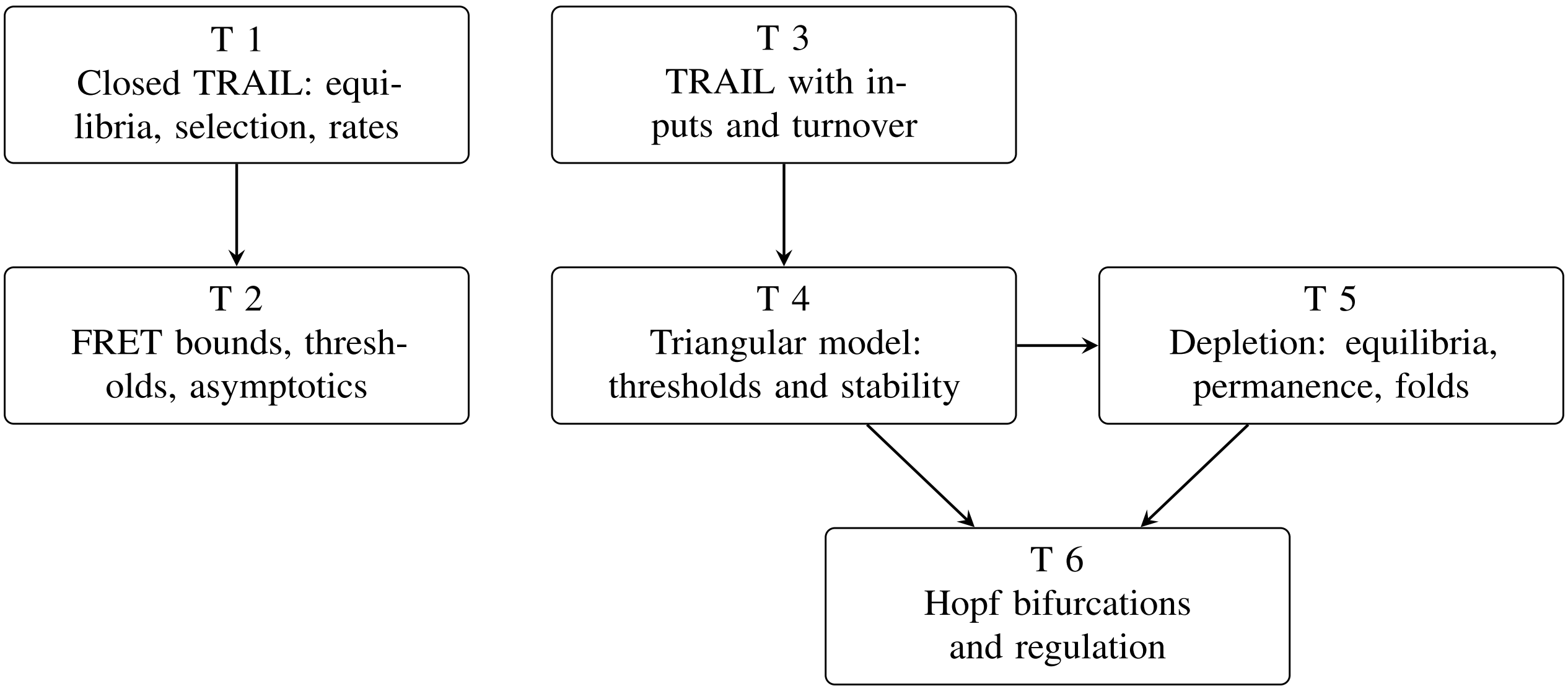
\begin{figure}[!htbp]
\centering
\begingroup
\tikzset{dep/.style={draw,rounded corners=2pt,align=center,font=\scriptsize,
 inner sep=3pt,minimum height=8mm},
 sumdep/.style={dep,fill=blue!7,draw=blue!60!black},
 proofdep/.style={->,>=stealth,semithick},
 summarydep/.style={->,>=stealth,dashed,blue!65!black}}
\resizebox{.98\linewidth}{!}{%
\begin{tikzpicture}[x=1cm,y=1cm,dep/.append style={text width=3.35cm,minimum height=12mm}]
\node[dep] (core) at (-4.2,0) {T~\ref{t:faces}\\Closed TRAIL: equilibria, selection, rates};
\node[dep] (response) at (-4.2,-2) {T~\ref{t:TRAILresponse}\\FRET bounds, thresholds, asymptotics};
\node[dep] (turn) at (0,0) {T~\ref{t:TRAILturnover}\\TRAIL with inputs and turnover};
\node[dep] (comp) at (0,-2) {T~\ref{t:composite}\\Triangular model: thresholds and stability};
\node[dep] (feed) at (4.2,-2) {T~\ref{t:compositeFeedback}\\Depletion: equilibria, permanence, folds};
\node[dep] (hopf) at (2.1,-4) {T~\ref{t:compositeBufferedHopf}\\Hopf bifurcations and regulation};
\draw[proofdep] (core)--(response);
\draw[proofdep] (turn)--(comp);
\draw[proofdep] (comp)--(feed);
\draw[proofdep] (comp)--(hopf);
\draw[proofdep] (feed)--(hopf);
\end{tikzpicture}}
\endgroup
\caption{Proof dependencies between the principal theorems.}
\label{fig:resultDependencies}\label{fig:resultDependenciesPopulation}
\end{figure}

Figure~\ref{fig:resultDependencies} shows the six principal theorems.
Arrows indicate use of one theorem in the proof of another.

\ifarxiv
Figure~\ref{fig:additionalDependencies} shows the five additional
principal theorems and their common normalization lemma.
The Al-Radhawi theorem is independent of the phenotype results;
the main text uses its own derivation of the circuit properties needed
for the Hopf construction. The positive-diffusion Fourier formula is
used for the zero-diffusion comparison.

\begin{figure}[!htbp]
\centering
\begingroup
\tikzset{dep/.style={draw,rounded corners=2pt,align=center,font=\scriptsize,
 inner sep=3pt,text width=3.35cm,minimum height=12mm},
 proofdep/.style={->,>=stealth,semithick}}
\resizebox{.98\linewidth}{!}{%
\begin{tikzpicture}[x=1cm,y=1cm]
\node[dep] (norm) at (0,0) {L~\ref{l:PhenotypeNormalization}\\Normalization and total size};
\node[dep] (rad) at (-4.2,0) {T~\ref{t:RadhawiSharp}\\Activator--repressor sensitivities};
\node[dep] (finite) at (-4.2,-2) {T~\ref{t:FiniteSpectral}\\Finite phenotype networks};
\node[dep] (emt) at (0,-2) {T~\ref{t:EMTentropyMult}\\Entropy-dependent EMT};
\node[dep] (gauss) at (4.2,-2) {T~\ref{t:GaussManyIntervals}\\Villa: positive diffusion};
\node[dep] (zero) at (4.2,-4) {T~\ref{t:GaussZero}\\Villa: zero diffusion};
\draw[proofdep] (norm)--(finite);
\draw[proofdep] (norm)--(emt);
\draw[proofdep] (norm)--(gauss);
\draw[proofdep] (gauss)--(zero) node[midway,left,font=\scriptsize]{singular limit};
\end{tikzpicture}}
\endgroup
\caption{Proof dependencies and common normalization in the additional
models. The zero-diffusion comparison also uses the normalization lemma.}
\label{fig:additionalDependencies}
\end{figure}
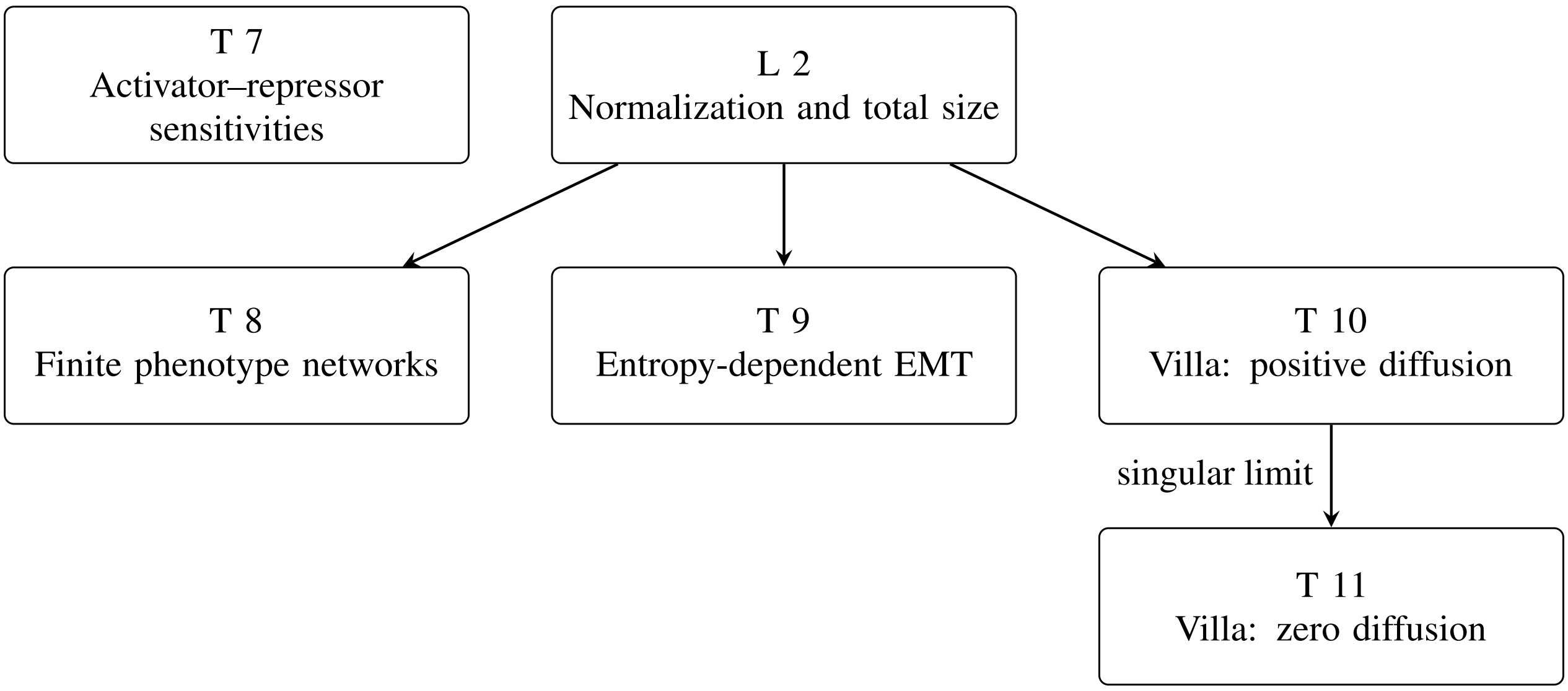
\fi

\clearpage

\subsection{Relation to previous work and mathematical implications}

The experiments and models of \cite{RouxEtAl2015,Fiandaca26} associate
cell fate with a threshold on the caspase response. For the TRAIL network,
the molecular inventories determine convergence and give conditions for
selection of a limiting siphon face (Theorem~\ref{t:faces}).
The exact decay laws distinguish the possible limiting depletion configurations.
For the maximum FRET slope over a fixed observation window, the analysis
of the full nonlinear system extends the approximate early-time
calculations of \cite[Equations (10)--(12)]{Fiandaca26} by deriving
response thresholds and asymptotic formulas. Theorem~\ref{t:TRAILresponse}, parts~\ref{it:FRETdegradation} and~\ref{it:FRETpopulation}, also relates individual degradation
thresholds to the regularity of population response curves.
On the cubic time scale $t=N^3v$, part~\ref{it:FRETlong} of Theorem~\ref{t:TRAILresponse} reduces the
cumulative response to the scalar equation \eqref{eq:TRAILcumSlow}, so that
large c-FLIP delays the response on the cubic time scale, and the
observation-time and c-FLIP limits do not commute.

\ifarxiv
For the synthetic activator--repressor circuit of \cite{al2024competition},
Theorem~\ref{t:RadhawiSharp} establishes uniqueness for arbitrary positive
degradation rates and global exponential convergence for common rates
(part~\ref{it:RadhawiKnown}). Its sharp input and decoy sensitivity results
(parts~\ref{it:RadhawiSharp} and~\ref{it:RadhawiDecoy}) do not require common
rates. In particular decoy sites can increase the output when activator
binding to the target is absent. Part~\ref{it:RadhawiTransient} shows that
short-time and equilibrium response signs can disagree and, under common
degradation, yield reversal of the ordering of output trajectories.

Lemma~\ref{l:PhenotypeNormalization} gives the common reduction of the
finite and continuous phenotype models. Theorem~\ref{t:FiniteSpectral}
relates extinction, limiting composition, critical decay and equilibrium
simplices to the Frobenius block structure; its treatment thresholds are
spectral. For the finite-state EMT model of \cite{Guilberteau2025},
normalized-composition insensitivity holds despite the positive OM index
of every proper nonempty species set. Theorem~\ref{t:EMTentropyMult}
extends the entropy-dependent setting of \cite{Guilberteau2025} by adding
a conservative transition matrix. The equilibrium and convergence
results in the specified subclasses apply to arbitrary finite dimension.
Arbitrary multistability is possible with increasing growth in the
rank-one redistribution subclass; both types of Hopf bifurcation are
possible in three states at fixed total density. Whether these phenomena
occur in the original model remains open.

For quadratic phenotype growth, Theorem~\ref{t:GaussManyIntervals}
extends the Gaussian invariant family used in \cite{Villa2025} to arbitrary
integrable initial densities. Its Fourier formula and sharp interval
bounds characterize the possible multiplicity of diffusion thresholds.
Theorem~\ref{t:GaussZero} shows that at zero diffusion the threshold can
depend on initial phenotype support. The critical coefficients $\kappa/t$
and $\kappa/(2t)$ for constant coefficients and positive and zero diffusion,
respectively, compare separately critical regimes under the stated
initial-density assumptions, not a limit with all other parameters fixed.
\fi
The population module of the composite model combines the competition
framework of \cite{Piretto2018,Strobl} with reversible quiescence in
lineage~1, motivated by \cite{Rehman21DTP}. The six-state transition
network is constructed to study buffering and bifurcations.
The localization theorem of Okada and Mochizuki \cite{OM16,OM17}
concerns equilibrium sensitivities, whereas the permanence criterion of
\cite{HS10} involves invasion exponents along boundary invariant measures.
Theorem~\ref{t:composite} connects the two calculations: for positive
treated net growth rates $r_1^*,r_2^*>0$, strict mutual invasion
characterizes robust permanence, and the ten rates of the buffering subnetwork preserve both
the invasion numbers and the permanence region. Proliferating densities
and invasion thresholds may thus remain fixed while total tumour density changes.

Theorem~\ref{t:composite} treats the triangular composite model.
Under molecular contraction the equilibrium and permanence calculations
reduce to the population module at the stationary caspase concentration.
Part~\ref{it:compositeCaspase} gives the explicit caspase-degradation
thresholds, and part~\ref{it:compositeStability} reduces the characteristic
equations by eliminating the internal transition blocks. The catalytic
contribution vanishes at zero frequency but can alter stability.
The variance identity in part~\ref{it:compositeTriangular} compares the
resident-equilibrium invasion exponent to the exponent along positive
resident ergodic measures. It is a special case of the general identity
\eqref{eq:structuredResidentVariance}, valid for any structured
population with an aggregate logistic balance and a Hurwitz linear
internal block, whatever the number of internal coordinates.

Theorem~\ref{t:compositeFeedback} reduces the equilibrium problem to a
scalar equation on each lineage support for arbitrary positive turnover
and nonnegative depletion. Under weak cell-dependent depletion, hyperbolic
equilibria continue, strict invasion inequalities and robust permanence
persist, and the invasion numbers on the resident branches remain
independent of the buffered transition rates. Strong depletion can produce
extinction--coexistence bistability; the constructed mortality family
has three support-specific fold thresholds and exactly seven nonnegative
equilibria above all three, with realizable nondegenerate dynamical
saddle-node bifurcations. Two further identities are not specific to
this network: the scalar reduction \eqref{eq:generalCompositeScalarRoot}
holds for any molecular module coupled to competing populations by one
input and one population-dependent removal flux, and the
variance--covariance identity \eqref{eq:compositeFeedbackVariance} gives
the averaged invasion rate at arbitrary depletion, the caspase
concentration no longer being constant.

Theorem~\ref{t:compositeBufferedHopf} constructs six supercritical Hopf
bifurcations, four at coexistence and two on the lineage-1 resident face,
while the four reproduction numbers and robust permanence remain fixed.
The coexistence Hopf points persist under weak cell-dependent depletion.
The numerical continuation supports a connecting branch between the first
pair of coexistence Hopf points; stability is checked at sampled rates,
not on the entire branch. Part~\ref{it:compositeGeneHopf} uses the
Al-Radhawi circuit to regulate the bifurcations at fixed invasion numbers;
a reversed input sensitivity reverses the crossing direction. This result
extends to the dynamical 26-species model on its 24-dimensional
compatibility class, for common transcription-factor degradation rates;
the dynamical lifting requires their equality, although the stationary
sensitivities do not. The composite couplings and the
parameters used for the Hopf examples are hypothetical and have not been
fitted to experimental data.

\subsection{Open problems}

The model-specific open problems accompany the parameter-space
partitions and the corresponding results. Further questions concern
extensions of the methods developed here:
\begin{enumerate}
\ifarxiv
\item \textbf{The role of FADD and caspase-10 in apoptosis.}
Extend Fiandaca's TRAIL network by incorporating explicitly
FADD and caspase-10, following the alternative activation
mechanisms of the EAICM models of \cite{PereChavesRoux2020}.
Determine how their initial abundances and recruitment rates
affect the FRET threshold $\sigma_\tau=\theta_{\rm ref}$,
and whether caspase feedback can produce multistability
in the extended network.

\item \textbf{Coupling intracellular EMT regulation to population dynamics.}
Study the intracellular miR-200--ZEB regulatory network driven
by SNAIL in the model of Guilberteau et al. \cite{Guilberteau2025}.
Determine its equilibrium and bifurcation structure and derive
from its dynamics transition rates between epithelial, hybrid
and mesenchymal cell populations. Investigate how these rates
affect extinction, coexistence and buffering of invasion thresholds
when the resulting phenotype-transition network is coupled
to competing cancer-cell lineages.
\item For phenotype-transition models, extend normalization and spectral
analysis to nonuniform competition and mortality depending on phenotype. For the entropy-dependent model, characterize the global
dynamics outside the established convergence subclasses, including
coexistence of stable equilibria and periodic orbits.
\item For continuous phenotypes, determine sharp bounds on the
number of persistence intervals for fixed dimensionless mean
growth $L=\overline a/\omega$, and extend the diffusion-threshold
analysis to nonconstant diffusion and selection strength.
\fi

\ifarxiv
\item For the synthetic activator--repressor circuit, decide whether
global convergence to the unique equilibrium persists for six arbitrary
positive degradation rates. The transcription-factor totals need not
satisfy \eqref{eq:RadhawiTotalODE}, but the two site totals remain conserved.
Theorem~\ref{t:RadhawiSharp} gives a unique positive equilibrium in
each positive site-total class.
\fi

\item For competing lineages, determine how inter-lineage conversion
and treatment schedules depending on tumour size affect invasion and
permanence, and identify experimentally supported transition subnetworks
with buffering properties. Measurements of phenotype composition and
total tumour size could test the predicted parameter insensitivities.

\item For the composite model, determine whether the branch joining the
coexistence Hopf points is orbitally stable throughout and whether it
undergoes secondary bifurcations. Extend the permanence and bifurcation
analysis beyond weak cell-dependent TRAIL depletion and to quiescent-cell mortality.
Study which results survive when molecular responses differ between
lineages. The new molecular and population couplings require experimental
calibration.
\end{enumerate} 
\section{Supplementary material}
\label{sec:supplement}

The computations behind the six Hopf bifurcations of
part~\ref{it:compositeBufferedHopf} of Theorem~\ref{t:compositeBufferedHopf}, the periodic continuation of
Section~\ref{sec:compositeBufferedHopf} and the strong-depletion
example of Section~\ref{sec:compositeStrongUptake} are collected in the
directory
\texttt{CompositeExtensionComputations}. The two certificates are exact;
the continuation and the strong-depletion example are numerical.

{\bf The two Hopf certificates.}
\texttt{HopfCertificate.py} treats the first coexistence family
\eqref{eq:compositeHopfParameters}. It builds the characteristic
polynomial of the coexistence Jacobian with rational entries, isolates
the positive roots of the resultant in $\theta_B$, and bounds the
crossing frequency $\omega$, the transversality derivative
$\operatorname{Re}s'$ and the first Lyapunov coefficient $l_1$ in
rational interval arithmetic with outward rounding. No floating-point
eigenvalue computation enters the certificate.
\texttt{AdditionalHopfCertificate.py} imports that interval arithmetic
and applies it to the second coexistence family and to the pair of
crossings on the invariant face where the second lineage is absent,
where the Jacobian reduces to the seven coordinates with $X_2$ omitted.
Together the two programs certify the root counts, the spectral
separation, the transversality and the signs of $l_1$ reported in
Table~\ref{tab:compositeHopfCertificate}. Both require Python~3 with
\texttt{sympy}.

{\bf The continuation program.}
\texttt{PeriodicContinuation.py} continues the periodic solutions
between the two Hopf points of the first coexistence family. It solves
the periodic boundary-value problem in the relative coordinates $w$ by
collocation with adaptive mesh refinement, starting from the critical
eigenvectors at either end, and advances by pseudo-arclength
continuation in $(\log\theta,w_1(0))$. It also integrates the
variational equation to obtain the Floquet multipliers at sampled
rates. It requires \texttt{numpy} and \texttt{scipy}, and it is not an
interval proof.

{\bf The strong-depletion example.}
\texttt{StrongUptakeExample.py} reproduces the seven stationary
solutions of Section~\ref{sec:compositeStrongUptake} at the depletion
rate above the three fold thresholds. It solves the molecular
stationary branch and the scalar depletion equation
\eqref{eq:compositeUptakeCurve} in 65-digit arithmetic, locates the
coexistence and single-lineage thresholds by minimizing the depletion
curves, and evaluates the residuals of the original stationary
equations, which stay below $10^{-49}$ in the scaled coordinates. The
spectral abscissae reported with the seven solutions are numerical
eigenvalues of the scaled Jacobian, so this program is an illustration
and not an interval certificate. It requires \texttt{mpmath} and
\texttt{numpy}.

{\bf The numerical data.}
\texttt{PeriodicContinuation.csv} records the $62$ continuation points
of the two branches: the branch label, the rate $\theta$, the period
$\mathcal T$, the extreme values of $X_1$, the smallest relative
coordinate, the largest collocation residual and the number of mesh
nodes. The smallest relative coordinate stays positive, so every
recorded orbit is positive.
\texttt{FloquetSamples.csv} records the $13$ sampled rates, namely the
twelve of Section~\ref{sec:compositeBufferedHopf} together with the meeting
rate, with the
error in the neutral phase multiplier and the largest modulus among the
remaining multipliers; the latter is smaller than one at every sample,
with a largest value of about $0.999625$ at the meeting rate.
These data support the connection of the two local branches
numerically; they do not certify uniqueness of the periodic orbit,
stability at every intermediate rate, or absence of further global
bifurcations.
\appendix
\section{Proofs for the deterministic TRAIL theorems}\lbl{s:TRAILproofs}

\subsection{Equilibria, convergence, face selection and convergence rates}\lbl{s:TRAILproofsCore}
\begin{proof}[Proof of Theorem~\ref{t:faces}]
\noindent\textit{Part~\ref{it:TRAILequilibria}: Equilibrium families.}
At an equilibrium, $\dot Q_P=0$ implies $Z_1=Z_2=0$. The $Z_1$ equation then gives $Z_0P^2=0$. If $P>0$, the $Z_0$ equation implies $TR^3=Z_3=0$. If $P=0$, the $T$ and $Z_3$ equations determine $Z_0,Z_3$ as in \eqref{eq:TRAILfix}. Conversely, each state in \eqref{eq:TRAILfix} satisfies all the core equilibrium equations.
The existence conditions for the families on $\mathcal  F_T$
and $\mathcal  F_R$ follow directly from \eqref{eq:TRAILfix}.
For the family on $\mathcal  F_P$, put
\[
 g(T)=T+\frac{K_1T(3T+\eta)^3}
 {\bar K_1(\alpha_R+(3T+\eta)^3)}+\xi.
\]
The function $g$ is strictly increasing on
$[T_{\min},\infty)$, with
$g(T_{\min})=T_{\min}+\xi$ and $g(T)\to\infty$.
Consequently, if $\xi\ge-T_{\min}$, the admissible
values of $T$ are precisely $T\ge T_{\min}$.
Otherwise, they are $T\ge T_*$, where $T_*>T_{\min}$
is the unique root of $g(T_*)=0$.

For each admissible $T$, the equation
\[
 F+2\frac{K_3}{\bar K_3}Z_0F^3=g(T)
\]
determines a unique nonnegative value of $F$, and hence
all the remaining equilibrium coordinates.
The intersection and endpoint assertions follow from
\eqref{eq:TRAILfix}.

\medskip
\noindent\textit{Part~\ref{it:TRAILconvergence}: Global convergence.}
\emph{Attraction to a union of siphon faces.}
The inventories \eqref{eq:budgets} bound all core variables. Since
$\int_0^\infty(\alpha_0Z_1+\alpha_1Z_2)\,dt<\infty$
and the derivatives are bounded, $Z_1,Z_2\to0$.
On a complete orbit in the omega-limit set, $Z_1=Z_2=0$.
The $Z_1$ equation gives $K_2Z_0P^2=0$. If $P=0$ the orbit
lies in $\mathcal F_P$. Otherwise $Z_0=0$, and the $Z_0$ equation gives
$K_1TR^3/(\alpha_R+R^3)+\bar K_3Z_3=0$. Thus $Z_3=0$ and $T=0$ or $R=0$.
Compactness proves convergence in distance to the stated union.

\emph{Convergence to a single equilibrium.}
The four inventories are nonincreasing and bounded below, hence
convergent, say $Q_P\to 2p_\infty$, $Q_T\to q_\infty$,
$Q_R\to r_\infty$ and $Q_F\to f_\infty$, and every point of the
omega-limit set carries these four values.

If $p_\infty>0$, then $P=2p_\infty>0$ on the omega-limit set, so the
first paragraph gives $Z_0=Z_3=0$ there, and the inventories leave
$T=q_\infty$, $R=3r_\infty$, $F=f_\infty$. Every coordinate is
determined, so the omega-limit set is a single equilibrium.

If $p_\infty=0$, the omega-limit set lies in $\mathcal F_P$, where
$P=Z_1=Z_2=0$. Put $w=Z_0+Z_3$ and $z=Z_3$. The inventory limits give
$T=q_\infty-w$, $R=3(r_\infty-w)$, $F=f_\infty-3z$ and $Z_0=w-z$, and
the surviving equations are exactly
\begin{equation}\label{eq:TRAILred}
\begin{aligned}
 \dot w&=K_1(q_\infty-w)
   \frac{27(r_\infty-w)^3}{\alpha_R+27(r_\infty-w)^3}
   -\bar K_1(w-z),\\
 \dot z&=K_3(w-z)(f_\infty-3z)^3-\bar K_3z,
\end{aligned}
\end{equation}
on the region
$0\le z\le w\le\min(q_\infty,r_\infty)$, $3z\le f_\infty$, which is
compact and forward invariant: at $w=z$ the difference increases, at
$z=0$ and at $w=q_\infty$ or $w=r_\infty$ the vector field points
inwards, and at $3z=f_\infty$ one has $\dot z=-\bar K_3z\le0$. The two
off-diagonal partial derivatives, $\bar K_1$ and
$K_3(f_\infty-3z)^3$, are nonnegative, so \eqref{eq:TRAILred} is
cooperative there.

Its equilibrium is unique. The first equation writes
$Z_0=w-z=K_1B(q_\infty-w)/\bar K_1$, with $B(q_\infty-w)$
nonincreasing in $w$ because both $q_\infty-w$ and $r_\infty-w$ decrease, so $Z_0$ is a decreasing
function of $w$. The second writes $z$ as an increasing function of
$Z_0$, since $K_3Z_0(f_\infty-3z)^3$ decreases and $\bar K_3z$
increases in $z$. Hence $w=Z_0+z$ equates an increasing function of
$w$ with a decreasing one, which has at most one solution.

The region has a least and a greatest point in the componentwise
order. For this cooperative system on the compact invariant region the
solutions issuing from them are monotone in $t$, and being bounded
they converge, necessarily to the unique equilibrium; comparison
squeezes every other solution between the two. This is the
extremal-equilibrium argument of \cite{AAthr}. Applied to the complete orbits of the omega-limit set, this
shows that the set reduces to that equilibrium: for any point of a
complete orbit, start the comparison at time $-s$ from the least and
greatest points of the region and let $s\to\infty$. The two comparison
solutions converge to the same equilibrium, uniformly squeezing the
point at time zero.
Since $Q_P=0$ on $\mathcal F_P$, $Q_T=0$ on $\mathcal F_T$
and $Q_R=0$ on $\mathcal F_R$, we have $p_\infty L_\infty=0$.

\medskip
\noindent\textit{Part~\ref{it:TRAILbounds}: Sufficient conditions for face selection.}
By \eqref{eq:budgets},
$(Q_P-2Q_T)'=(Q_P-2Q_R)'=-2\alpha_0Z_1\le0$.
Strict negativity of either difference excludes the corresponding
face, on which that difference is nonnegative. Part~\ref{it:TRAILconvergence}
then proves the first assertion.

Define the cumulative activation amounts
$A_0(t)=\alpha_0\int_0^t Z_1(s)\,ds$ and
$A_1(t)=\alpha_1\int_0^t Z_2(s)\,ds$. Their limits are finite, and
\[
 Q_P(t)=Q_P(0)-2(A_0(t)+A_1(t)),\quad
 Q_j(t)=Q_j(0)-A_1(t),\quad j=T,R,F.
\]
The $Z_2$ equation gives
\[
 \dot U=-\frac{\alpha_1K_4}{h}Z_1F\ge-a\alpha_0 Z_1U,
 \qquad U=F+3Z_3+\frac{\bar K_4}{h}Z_2\ge F.
\]
Hence $U(t)\ge U(0)e^{-aA_0(t)}$. Since $Z_2\to0$,
$Q_F(\infty)\ge U(0)e^{-aA_0(\infty)}$, which implies
\eqref{eq:TRAILflipretain}. At an equilibrium $F^*=0$ would force
$Z_3^*=0$ by the $Z_3$ equation and hence $Q_F(\infty)=0$.

For part~\ref{it:TRAILlower}, the limiting equilibrium could belong to $\mathcal F_T$ or $\mathcal F_R$
only if $A_1(\infty)=L_0$, since $A_1(\infty)\le L_0$.
For absent initial complexes, positivity of $T,R,P,F$ at finite
times and successive formation of $Z_0,Z_1,Z_3$ give
$Z_1,Z_3>0$ for $t>0$. Hence $U-F\ge3Z_3>0$, and
\[
(Ue^{aA_0})'=a\alpha_0Z_1(U-F)e^{aA_0}>0\qquad(t>0).
\]
Integrating over any fixed positive time interval and then passing
to infinity gives the strict inequality
$F_0-A_1(\infty)>F_0e^{-aA_0(\infty)}>0$.
If $F_0\le L_0$ this excludes $A_1(\infty)=L_0$.
If $F_0>L_0$ and $A_1(\infty)=L_0$, it requires
\[
 A_0(\infty)> a^{-1}\log\frac{F_0}{F_0-L_0},\qquad
 \frac{P_0}{2}\ge A_0(\infty)+L_0.
\]
This contradicts $P_0/2\le L_0+a^{-1}\log(F_0/(F_0-L_0))$.
Thus both ligand and receptor depletion faces are excluded,
including at equality in \eqref{eq:TRAILselectStrong}.

For part~\ref{it:TRAILupper}, the cumulative budgets give $Q_F(t)=F_0-A_1(t)\ge F_0-L_0$
and $Z_j(t)\le L_0$ for $j=0,1,2,3$, since each complex is bounded
by both ligand and receptor inventories. Consequently
\[
 \dot F\ge \mu(3Z_3+Z_2)-3K_3L_0 F^3-K_4L_0 F
 \ge \mu(F_0-L_0-F)-3K_3L_0 F^3-K_4L_0 F.
\]
The scalar field on the right is strictly decreasing on $[0,\infty)$,
positive at zero and negative at $F_0-L_0$. Its unique positive
zero is $f_*<F_0-L_0$. Scalar comparison gives $F\ge f_*$. Integration
of $\dot Z_2=K_4Z_1F-hZ_2$, using $Z_2(0)=Z_2(\infty)=0$, yields
\[
 A_1(\infty)=\frac{\alpha_1K_4}{h}\int_0^\infty Z_1F\,dt
 \ge af_* A_0(\infty).
\]
Since $F(0)=F_0>f_*$, continuity gives $F>f_*$ on an initial
interval on which $Z_1>0$. The displayed integral inequality is
therefore strict. As $A_1(\infty)\le L_0$ and
$P^*=P_0-2(A_0(\infty)+A_1(\infty))$,
the lower bound in \eqref{eq:TRAILselectResidual} is strict. When $P^*>0$, part~\ref{it:TRAILconvergence}
forces ligand or receptor depletion. The relation $R-3T=\eta$ and
the c-FLIP bound in part~\ref{it:TRAILretain} identify the stated limiting faces and their relative interiors.
The two sufficient criteria leave a region in which neither selection
conclusion is forced by these estimates.

\medskip
\noindent\textit{Part~\ref{it:TRAILcontinuity}: Continuity, finite-time criteria and simultaneous depletion.}
The inventory identities give $p'=-\alpha_0Z_1-\alpha_1Z_2$ and
$L'=-\alpha_1Z_2$. By part~\ref{it:TRAILconvergence}, $p_\infty L_\infty=0$.
We first obtain a positive lower bound on $F$ uniformly in a sufficiently
small compact neighbourhood of any positive initial amounts and rates.
The inequality for $U$ in part~\ref{it:TRAILbounds} gives
$Q_F(t)\ge U(t)\ge F_0e^{-ap_0}$. Choose a common positive lower bound
$q$ for this expression, a common upper bound $M$ for $L_0$,
a positive lower bound $\mu_0$ for $\min(\bar K_3,\bar K_4)$,
and upper bounds $K_3^+,K_4^+$ for $K_3,K_4$, respectively. The equation for $F$, and
$Z_0+Z_1\le L\le M$, imply that at $F=f<q$,
\[
 \dot F\ge \mu_0(q-f)-M\max\{3K_3^+f^3,K_4^+f\}.
\]
Choose $f>0$ sufficiently small that this is positive and that
$F(0)>f$ throughout the neighbourhood. Forward invariance gives
$F(t)\ge f$ for all $t\ge0$.

For each $t\ge0$, integrate the $Z_2$ equation from $t$ to infinity.
Since $Z_2(\infty)=0$, it gives
\[
 \frac{\alpha_1 K_4}{h}\int_t^\infty Z_1(s)F(s)\,ds
 =L(t)-L_\infty-\frac{\alpha_1}{h}Z_2(t).
\]
Using $F\ge f$ and integrating $p'$ yields the two-sided tail estimate
\begin{equation}\label{eq:TRAILtailInventory}
 L(t)-L_\infty\le p(t)-p_\infty
 \le b_f[L(t)-L_\infty]-\frac{\alpha_1 Z_2(t)}{haf}.
\end{equation}
In particular,
\[
 0\le L(t)-L_\infty\le\min\{p(t),L(t)\},\qquad
 0\le p(t)-p_\infty\le b_f\min\{p(t),L(t)\}.
\]
For any fixed data, $\min(p(t),L(t))\to0$. On a neighbourhood of
these data $b_f$ is bounded, and $p(t),L(t)$ depend continuously on
the data at each finite time. Taking $t$ sufficiently large and then
using this finite-time continuity proves continuity of the two limiting
inventories. The other limiting inventories follow from the conserved
differences $Q_T-L$, $Q_R-L$, and $Q_F-L$. Their convergence is also
locally uniform: on a compact set of positive data, the continuous
functions $\min(p(n),L(n))$ decrease pointwise to zero as the integer
$n\to\infty$, hence converge uniformly by Dini's theorem. The tail
estimates give the asserted uniform convergence. The limiting equilibrium
is uniquely determined by the limiting inventories and the rates,
by part~\ref{it:TRAILconvergence}. For a convergent sequence of data the
limiting equilibria are bounded by the initial inventories. Every
subsequential limit satisfies the limiting equilibrium equations
and has the limiting inventory values. Uniqueness proves continuity
of the equilibrium.

The first inequality of \eqref{eq:TRAILtailInventory} implies
$L_\infty\ge L(t)-p(t)$; the second implies
$p_\infty\ge p(t)-b_f L(t)$. Conversely, if one limiting inventory
is positive then the other is zero, so the corresponding strict
finite-time inequality holds for all sufficiently large $t$.
This proves \eqref{eq:TRAILfiniteSelection}.

For the improved upper bound, use $Q_F=c_0+L$ and the sharper
estimate $Z_0+Z_1\le L$ in the free-FLIP equation. With
$H(f)=\max(3K_3f^3,K_4f)$ we obtain
\[
 \dot F\ge\mu(c_0-F)+L[\mu-H(F)]
 \ge\min\{\mu(c_0-F),\,\mu(F_0-F)-L_0H(F)\}.
\]
Both scalar functions on the right are strictly decreasing and
have positive roots $c_0$ and $f_1$, respectively. Their minimum
has root $\widehat f=\min(c_0,f_1)$. Since $F_0>\widehat f$,
scalar comparison proves $F\ge\widehat f$. In fact $F>\widehat f$
on an initial interval, where $Z_1>0$ at positive times.
At the old root $f_*$ both scalar functions are strictly positive,
so $\widehat f>f_*$. As in part~\ref{it:TRAILbounds}, integration
of the $Z_2$ equation over $[0,\infty)$ gives
$A_1(\infty)>a\widehat f A_0(\infty)$, where $A_0,A_1$ are the cumulative
activation amounts defined there. Thus
$p_0-p_\infty=A_0(\infty)+A_1(\infty)<\widehat L_+$, which proves
the improved residual bound. The inequalities between the thresholds
follow from $\widehat f\le c_0$ and
$\log(F_0/c_0)<L_0/c_0$.

Now fix the other data with $F_0>L_0$. The continuous signed residual
$p_\infty-L_\infty$ is strictly negative at $p_0=L_-$ by
part~\ref{it:TRAILbounds}, and strictly positive at
$p_0=\widehat L_+$ by \eqref{eq:TRAILresidualSharper}.
The intermediate value theorem and $p_\infty L_\infty=0$ give a point
of simultaneous depletion. Continuity and the strict bounds give
compactness of $\mathcal S$ inside the stated interval. Before its
minimum and after its maximum the sign cannot change without another
zero. At simultaneous depletion the inventory relations give
\eqref{eq:TRAILcriticalEquilibrium}. The case $F_0\le L_0$ follows
from part~\ref{it:TRAILbounds}. Choosing $R_0>3D$, $R_0<3D$,
or $R_0=3D$ realizes respectively the three possible ligand/receptor
configurations, each with and without procaspase depletion. Together
with procaspase depletion alone this proves attainability of the seven
configurations. For convergent data in $F_0>L_0$, the continuous
bounds $L_-,\widehat L_+$ keep all simultaneous-depletion amounts
in a common compact subinterval of $(0,\infty)$. Continuity of
$(p_\infty,L_\infty)$ shows that every accumulation point of these
amounts belongs to the simultaneous-depletion set at the limiting data.
When this set is a singleton, compactness implies convergence to its
unique element.

\medskip
\noindent\textit{Part~\ref{it:TRAILdegenerate}: Exact threshold without c-FLIP sequestration and reverse capture.}
For the first subcase of part~\ref{it:TRAILdegenerate}, $Z_3=0$ identically and the proof of
part~\ref{it:TRAILconvergence} still applies: the $Z_3$ balance has the unique
solution $Z_3=0$ when $K_3=0$, and the other inventory arguments are
unchanged. We have $F'=-K_4Z_1F$, and hence, with the cumulative amounts
$A_0,A_1$ of part~\ref{it:TRAILbounds},
\[
 F^*=F_0e^{-K_4 A_0(\infty)/\alpha_0},\qquad
 A_1(\infty)=F_0-F^*,\qquad
 p_0-p_\infty=A_0(\infty)+A_1(\infty).
\]
Consequently $p_0-p_\infty=G(A_1(\infty))$ with
\[
 G(b)=b+\frac{\alpha_0}{K_4}\log\frac{F_0}{F_0-b},
 \qquad 0\le b\le L_0.
\]
This is strictly increasing, $G(0)=0$ and $G(L_0)=p_c$.
Since $L_\infty=L_0-A_1(\infty)$ and $p_\infty L_\infty=0$,
the three cases follow, including the residual formula.

For the second subcase, the budget and the $Z_3$ equation give
$F\le F_0$, $Z_0\le L_0$ and
$Z_3\le K_3 L_0 F_0^3/\bar K_3$. Thus
$0\le U-F=3Z_3+(\bar K_4/h)Z_2\le\varepsilon_F$.
Also $U=c_0+L-(\alpha_1/h)Z_2\ge c_0$, since $Z_2\le L$.
The exact differential identity for $U$ gives
\[
 \log\frac{F_0}{F_0-A_1(\infty)}
 =a\int_0^\infty\frac{F(t)}{U(t)}\,\alpha_0Z_1(t)\,dt
 >a(1-\varepsilon_F/c_0)A_0(\infty).
\]
The inequality is strict because $F/U=1$ initially and $Z_1>0$
at positive times in an initial interval. Since $A_1(\infty)\le L_0$,
we obtain $p_0-p_\infty=A_0(\infty)+A_1(\infty)<L_{+,0}$.
The lower bound in \eqref{eq:TRAILweakSequestration} is the lower selection bound (including equality) of part~\ref{it:TRAILbounds}. Finally
$\varepsilon_F\to0$ and $a\to K_4/\alpha_0$, so both endpoints of
\eqref{eq:TRAILweakSequestration} converge to $p_c$. Nonemptiness
of $\mathcal S$ for every positive pair of rates follows from
part~\ref{it:TRAILcontinuity}.

\medskip
\noindent\textit{Part~\ref{it:TRAILdecay}: Convergence rates on the siphon faces and their intersections.}
Put $I=\alpha_0Z_1+\alpha_1Z_2$. By part~\ref{it:TRAILconvergence}
$I(t)\to0$ and $I$ is integrable. The inequality
$\dot C\le I-\alpha_2 C$ implies $C(t)\to0$ and
\[
 \alpha_2\int_0^\infty C(t)\,dt\le C(0)+\int_0^\infty I(t)\,dt,
\]
so $Y(\infty)$ is finite.

We first record an estimate for a stable linear system driven by a
slowly vanishing coordinate. Suppose $\upsilon(t)>0$, $\upsilon(t)\to0$ and
$\dot \upsilon\ge-c \upsilon^m$ for some $c>0$, $m>1$. Let
$\dot z=A(t)z+b(t)\upsilon^m$, with $A(t)\to A_*$ Hurwitz,
$b(t)\to b_*$. The transition matrices satisfy
$\|\Psi(t,s)\|\le M e^{-\gamma(t-s)}$ for $t\ge s$ sufficiently
large, for some $M,\gamma>0$: this follows by using a quadratic
Lyapunov function for $A_*$ and taking $A(t)$ sufficiently close to it.
The differential inequality for $\upsilon$ gives a polynomial lower bound
$\upsilon(t)\ge c_0(1+t)^{-1/(m-1)}$. It also gives
\[
 \upsilon(t-v)^{1-m}\ge \upsilon(t)^{1-m}-(m-1)cv.
\]
For $0\le v\le H_t:=\upsilon(t)^{1-m}/(2(m-1)c)$ this implies
$\upsilon(t-v)\le 2^{1/(m-1)}\upsilon(t)$, whenever $t-v$ is in the interval
under consideration. Variation of constants, splitting its
integral at lag $H_t$, gives $z(t)=O(\upsilon(t)^m)$, since the remaining
exponential tail is $o(\upsilon(t)^m)$ for bounded $\upsilon,b$ and
$H_t\to\infty$. If additionally $\dot \upsilon=O(\upsilon^m)$, then
$\upsilon(t-v)/\upsilon(t)\to1$ for each fixed $v\ge0$. The transition matrix
$\Psi(t,t-v)$ converges to $e^{vA_*}$ for fixed $v$. Dominated
convergence on the bounded-ratio part of the integral and the
same exponential-tail estimate therefore give
\begin{equation}\label{eq:TRAILslowfilter}
 \frac{z(t)}{\upsilon(t)^m}\longrightarrow
 \int_0^\infty e^{vA_*}b_*\,dv=-A_*^{-1}b_*.
\end{equation}

For part~\ref{it:TRAILrateP}, use $\upsilon=P$, $m=2$, and $z=(Z_1,Z_2)^\top$.
The inequality $\dot P\ge-2K_2Z_0P^2$ ensures positivity and
the required lower differential bound. The equations for $z$ have
coefficient matrix
\[
 A(t)=\begin{pmatrix}
 -(\bar K_2+\alpha_0+K_4F(t))&\bar K_4\\
 K_4F(t)&-h
 \end{pmatrix},\qquad b(t)=(K_2Z_0(t),0)^\top.
\]
Its limit is Hurwitz by the strict column-sum test. The first
estimate gives $Z_1,Z_2=O(P^2)$, hence $\dot P=O(P^2)$.
Solving $-A_*^{-1}b_*$ in \eqref{eq:TRAILslowfilter} gives
$Z_1/P^2\to K_2Z_0^*/\ell$ and the stated ratio for $Z_2$.
Substitution into the $P$ equation yields
$\dot P/P^2\to-k_P$. Integrating $(1/P)'\to k_P$ proves the first
asymptotic. The activation input satisfies
$I/P^2\to k_P/2$. Apply \eqref{eq:TRAILslowfilter} to the output
equation with $\upsilon=P$, $m=2$ and scalar coefficient
$-\alpha_2-K_{\rm deg}/(a_C+C(t))\to-\delta_C$.
This proves the formula for $C$. The bound \eqref{eq:FRETbound} ensures
that $Y(\infty)$ exists; integration of the $C$ asymptotic gives
its tail in \eqref{eq:TRAILratesP}.

For part~\ref{it:TRAILrateR}, take $\upsilon=R$, $m=3$ and
$z=(Z_0,Z_1,Z_2,Z_3)^\top$. The complex equations are linear in $z$
with time-dependent coefficients depending on $P,F$ and input
$K_1TR^3/(\alpha_R+R^3)$ into $Z_0$. Their limiting matrix is
Metzler and Hurwitz by the loss-path argument in
Lemma~\ref{l:facesTrans}. The inequality
$\dot R\ge-3K_1TR^3/\alpha_R$ supplies the differential bound
for $\upsilon$. Thus $z=O(R^3)$ and $\dot R=O(R^3)$.
By \eqref{eq:TRAILslowfilter}, the rescaled complexes converge
to the stationary solution of the limiting linear system with
input $b_R$ into $Z_0$. Its second and third equations give
$z_1=K_2(P^*)^2z_0/\ell$ and $z_2=q_R^*z_0$; its fourth gives
$z_3=K_3(F^*)^3z_0/\bar K_3$. Summing the four equations gives
$b_R-\bar K_1z_0-\alpha_1z_2=0$. Consequently the $R$ equation
implies $\dot R/R^3\to-3\alpha_1q_R^*z_0=-k_R$.
Integration of $(R^{-2})'\to2k_R$ proves \eqref{eq:TRAILratesR}.
The input $I/R^3$ converges to the strictly positive constant
$\alpha_0z_1+\alpha_1z_2$; a further application of the scalar
filter proves the stated output orders.

For part~\ref{it:TRAILrateT}, the transverse variables $z=(T,Z_0,Z_1,Z_2,Z_3)^\top$
satisfy $\dot z=J^\perp_\mT(x^*)z+o(\|z\|)$ by invariance of
$\mathcal F_T$ and convergence of the core. The transverse matrix is
Hurwitz by Lemma~\ref{l:facesTrans}, so $z$ decays exponentially
by a quadratic Lyapunov estimate. The derivatives of $P,F,R$ are
$O(\|z\|)$ on the bounded trajectory. Integrating from $t$ to
infinity gives exponential convergence of the resident coordinates.
The stable output equation with exponentially decaying input then
gives exponential decay of $C$ and of its time integral from $t$
to infinity.

For part~\ref{it:TRAILrateIntersections} we use the following variant of \eqref{eq:TRAILslowfilter}.
If $r(t)>0$ is differentiable and $r'/r\ge-\varepsilon$ for all
sufficiently large $t$, for every $\varepsilon>0$, then a system
$\dot z=A(t)z+b(t)r(t)$ with $A(t)\to A_*$ Hurwitz and $b(t)\to b_*$
satisfies $z=O(r)$. If $r'/r\to0$, then $z/r\to-A_*^{-1}b_*$.
Indeed, for sufficiently large $s\le t$, $r(s)/r(t)\le e^{\varepsilon(t-s)}$.
Choose $\varepsilon<\gamma$ in the transition matrix bound above.
The initial term divided by $r(t)$ tends to zero and the normalized
integral is bounded by an integrable exponential. When $r'/r\to0$,
the ratio $r(t-v)/r(t)\to1$ for each fixed $v$, giving the limit by
dominated convergence. This version applies also to products of
slowly varying positive coordinates.

First consider $m=3$ or $4$, and write $\upsilon=\min\{T,R/3\}$.
The conservation law implies $\upsilon=R/3$ for $m=3$ and $\upsilon=T=R/3$
for $m=4$. Thus $L=\upsilon+\sum_{j=0}^3Z_j$. The binding input into
$Z_0$ is $b(t)\upsilon^m$ with $b(t)\to b_*>0$, and $\dot \upsilon\ge-c_1\upsilon^m$
for a constant $c_1>0$. The limiting matrix of the four-complex
system is Hurwitz even when $P^*=0$: its column sums are nonpositive,
there is a loss at $Z_0$ through $\bar K_1$, and each of the other
complexes has a directed path to a loss (through the reverse
reactions or activation). The first filter estimate gives
$Z_j=O(\upsilon^m)$, hence $\dot \upsilon=O(\upsilon^m)$, $L\sim \upsilon$ and
\[
 \frac{Z_0}{\upsilon^m}\to\frac{b_*}{\bar K_1+\alpha_1q_*},
 \qquad q_*=\frac{K_4F^*K_2(P^*)^2}{h\ell}.
\]
These identities follow by solving the four limiting linear
balance equations as in part~\ref{it:TRAILrateR}, including the case $q_*=0$.
If $P^*>0$, the same balance equations give
$\alpha_1 Z_2\sim kL^m$. If $P^*=0$, we need the smaller order
of $Z_1,Z_2$. Their exact two-dimensional equations are those
in part~\ref{it:TRAILrateP}, now with forcing $K_2(Z_0/\upsilon^m)\upsilon^mP^2$ into $Z_1$.
Since $\dot P\ge-2K_2 Z_0P^2$, the logarithmic derivative of
$\upsilon^mP^2$ is bounded below by a quantity tending to zero. The
variant of the filter estimate gives $Z_1,Z_2=O(\upsilon^mP^2)$ and
then $\dot P=O(\upsilon^mP^2)$. Therefore the logarithmic derivative
of $\upsilon^mP^2$ tends to zero and
\[
 \frac{Z_1}{L^mP^2}\to\frac{K_2\zeta}{\ell},\qquad
 \frac{Z_2}{L^mP^2}\to\frac{K_4F^*K_2\zeta}{h\ell},
 \qquad \zeta=b_*/\bar K_1.
\]
In this case $p\sim P/2$.

For $m=1$ and $P^*=0$, define $V=T+Z_0+Z_3=L-Z_1-Z_2$.
This inventory satisfies
\[
 \dot V=-K_2 Z_0P^2+(\bar K_2+\alpha_0)Z_1\ge-K_2P^2V.
\]
It is positive at all finite times, as is $P$. The logarithmic
derivative of $VP^2$ is bounded below by a quantity tending to
zero, since $\dot P\ge-2K_2Z_0P^2$. The stable two-complex filter,
with input $K_2(Z_0/V)VP^2$, gives $Z_1,Z_2=O(VP^2)$; the bound
part of the estimate uses only boundedness of the input coefficient.
Thus $L\sim V$, $p\sim P/2$, $\dot V/V=O(P^2)$ and
$\dot P/P=O(VP)$. The vector $(T,Z_0,Z_3)^\top/V$ satisfies an
asymptotically linear equation with a limiting conservative Metzler
matrix corresponding to the reversible transitions
$T\rightleftarrows Z_0\rightleftarrows Z_3$, with rates
$a_*,\bar K_1,K_3(F^*)^3,\bar K_3$. The error tends to zero:
the coupling to $Z_1,Z_2$ divided by $V$ is $O(P^2)$, as is
$\dot V/V$. The limiting matrix is irreducible, and on the
zero-sum subspace its restriction is Hurwitz. Variation of constants
on that subspace proves convergence of the normalized vector to
its stationary probability vector. Its $Z_0$ component is $\zeta$,
and its $T$ component is $\bar K_1\zeta/a_*$. Hence the same
limits for $Z_1/(L^mP^2)$ and $Z_2/(L^mP^2)$ follow with $m=1$,
by applying the filter limit to $VP^2$.

In every algebraic case above the ratio of the two activation
fluxes satisfies $I/(\alpha_1 Z_2)\to r_*$. Since $L'=-\alpha_1Z_2$,
if also $p\to0$, integration of $p'=-I$ from $t$ to infinity gives
$p/L\to r_*$. Consequently $P\sim2r_*L$ and the two-complex
limits give $\alpha_1Z_2\sim (4r_*^2gK_2\zeta/\ell)L^{m+2}$.
Together with the $P^*>0$ case this proves $L'\sim-kL^n$.
Integrating $(L^{1-n})'\to(n-1)k$ gives the first line of
\eqref{eq:TRAILintersectionRates}. Also $(L^n)'/L^n\to0$,
so the scalar filter limit applied to $C$ gives its stated
asymptotic. Finally, integration from $t$ to infinity, or comparison
of $C$ with $-r_* L'/\delta_C$, gives the tail of $Y$.
The free-coordinate formulas follow from $L\sim \upsilon$ when $m>1$
and from the normalized stationary vector when $m=1$.
For the table, part~\ref{it:TRAILconvergence} implies that at least one of
$p,L$ vanishes, and part~\ref{it:TRAILbounds} excludes c-FLIP
inventory depletion. If $p\to0$ but $L$ has a positive limit,
then the balance equations on $\mathcal F_P$ imply that $T^*,R^*,F^*,Z_0^*,Z_3^*>0$,
so part~\ref{it:TRAILrateP} applies. This exhausts the listed possibilities.
\end{proof}

\subsection{Proof of the FRET response theorem}\lbl{s:TRAILproofsFRET}
\begin{proof}[Proof of Theorem~\ref{t:TRAILresponse}]

\medskip
\noindent\textit{Part~\ref{it:FRETinventory}: Inventory bounds.}
Half the first identity in \eqref{eq:budgets} cancels the production
terms in $\dot C=\alpha_0Z_1+\alpha_1Z_2-v_{11}-v_{12}$.
Adding $\dot Y=v_{12}$ proves \eqref{eq:H}. The bounds follow from
$H\ge C\ge0$ and $Y$ nondecreasing.

\medskip
\noindent\textit{Part~\ref{it:FRETmetzler}: Metzler comparison.}
The inventories give $0\le T,Z_0,Z_1,Z_2,Z_3\le D$,
$P\le P_0$, and $R-3T=R_0-3D$, so $R\le R_0$.
Moreover, $\dot P\ge-2K_2DP^2$ yields
$P(t)\ge \underline P_\tau$ for $0\le t\le\tau$.
Since $Q_F-Q_T=F_0-D$, we also have
$F=F_0-D+T+Z_0+Z_1-2Z_3\ge F_0-3D$.
Consequently $f_-\le F\le F_0$. These estimates imply
\[
 v_1+v_8\le K_1q_RT+\bar K_3Z_3\le b_{\rm comp}.
\]
The first three complex equations give the Metzler comparison
\eqref{eq:TRAIL-Metzler-comp} on $[0,\tau]$. Also
$Z_1+Z_2\le\min\{D,P_0/2\}$, proving the elementary input cap.
Since $z(0)=0$ and $e^{A_\tau t}\ge0$,
$z(t)\le b_{\rm comp}\int_0^t e^{A_\tau s}e_1\,ds$.
This integral is componentwise nondecreasing in $t$, proving
\eqref{eq:TRAIL-finite-U}. Passing to $\tau=\infty$ gives
$a_\infty=\bar K_1+K_3f_-^3$. The conditions
$\delta,\Delta_\infty>0$ make $-A_\infty$ a nonsingular
$M$-matrix, and
\[
 -A_\infty^{-1}b_{\rm comp}e_1=\frac{b_{\rm comp}}{\Delta_\infty}
 \begin{pmatrix}\delta\\c\\gc/h\end{pmatrix},
\]
which proves \eqref{eq:TRAIL-U}. Finally,
$a_\infty\sim K_3F_0^3$,
$\delta\sim K_4\alpha_1F_0/h$, and
$\alpha_0+\alpha_1g/h\sim K_4\alpha_1F_0/h$.
Split $A_\tau=\mathcal F-\mathcal V$ with
$\mathcal V=\operatorname{Diag}(a_\tau,d,h)$ and $\mathcal F$ the
nonnegative off-diagonal part. The characteristic polynomial of
$\mathcal F\mathcal V^{-1}$ is
$\lambda(\lambda^2-bc/(a_\tau d)-eg/(dh))$.
The nonsingular $M$-matrix criterion gives the sign test.
The bound follows by extending the positive matrix-exponential integral
in \eqref{eq:TRAIL-finite-U} to infinity and using the inverse formula
above.

For $0\le t\le\tau$, the comparison estimate gives
$\dot C=I-G_{K_{\rm deg}}(C)\le U_\tau-G_{K_{\rm deg}}(C)$.
Scalar comparison yields
$C(t)\le\max\{C_0,\rho_{K_{\rm deg}}(U_\tau)\}$.
The inventory identity \eqref{eq:H} gives $C(t)\le H(0)$.
Finally \eqref{eq:TRAIL-K-sufficient} is precisely
$C_0\le c_\theta$ and $G_{K_{\rm deg}}(c_\theta)\ge U_\tau$.

\medskip
\noindent\textit{Part~\ref{it:FRETdegradation}: Degradation thresholds.}
The upstream variables and hence $I$ are independent of $K$.
Differentiating $\dot C=I-G_K(C)$ and solving the resulting scalar
linear sensitivity equation gives \eqref{eq:TRAIL-K-sensitivity}.
The lower bound follows from $KC/(a_C+C)\le(K/a_C)C$.

Under the hypotheses of part~\ref{it:FRETKlarge}, sequential formation of $Z_0,Z_1$
gives $I(t)>0$ and $C_K(t)>0$ for every $t>0$. Thus the sensitivity
is strictly negative for $t>0$. Evaluation at a maximizing time
for the larger of two degradation rates proves strict decrease
of the maximum. Continuity follows from continuous dependence
uniformly on the compact observation interval.
For the large-$K$ limit put $M=\max_{[0,\tau]} I>0$.
Scalar comparison gives $C_K\le\rho_K(M)=O(K^{-1})$:
for $K>M$, $G_K(C)\ge KC/(a_C+C)$ and its inverse at $M$
is bounded above by $a_CM/(K-M)$. Put $X=KC_K$. Then $X$ is
uniformly bounded and
\[
 \dot X=KI-\frac K{a_C}X+E_K(t),\qquad
 E_K(t)=-\alpha_2X+\frac{X^2}{a_C(a_C+X/K)}=O(1).
\]
The error $e=X-a_C I$ satisfies
$\dot e=-(K/a_C)e+E_K-a_C\dot I$, with $e(0)=0$ because
$I(0)=C_0=0$. Since $\dot I$ is bounded independently of $K$,
variation of constants gives $\|e\|_\infty=O(K^{-1})$.
Taking maxima proves \eqref{eq:TRAILlargeK}.

Strict monotonicity, continuity and the zero limit give the unique
crossing in part~\ref{it:FRETKthreshold}. Its upper bound follows from
\eqref{eq:TRAIL-K-sufficient}, and the lower test from
\eqref{eq:TRAIL-C-lower}. As $\theta\downarrow0$, $K_c\to\infty$;
substitution in \eqref{eq:TRAILlargeK} gives
$\theta K_c=\alpha_2a_CM+O(K_c^{-1})$, proving the inverse-response
asymptotic.

For part~\ref{it:FRETKregularity}, write $q=(D,P_0,F_0)$ and let $(q_*,K_*)$ be a
threshold point with $K_*>0$. Continuity of the crossing follows by
bracketing $K_*$ between two nearby rates at which the responses
lie strictly on opposite sides of $\theta$. All maximizing times
in a sufficiently small compact parameter neighborhood belong to
$[\varepsilon,\tau]$ for some $\varepsilon>0$, since $C(0)=0$
and the maximum at the reference point is positive.
On this compact time and parameter set, continuity and strict
negativity in \eqref{eq:TRAIL-K-sensitivity} give a constant
$m>0$ such that $\alpha_2\partial_K C_K(t;q)\le-m$.
Evaluating at a maximizing time for $K_2>K_1$ therefore gives
$\sigma_\tau(q,K_1)-\sigma_\tau(q,K_2)\ge m(K_2-K_1)$.
Smooth dependence of $C$ on $q$ gives a uniform Lipschitz constant
$L_q$ for $\alpha_2 C$, hence for its maximum. Comparing the
threshold equations for $q$ and $\tilde q$ now yields
$m|\kappa(q)-\kappa(\tilde q)|\le L_q\|q-\tilde q\|$.
Finally a unique nondegenerate interior maximum gives a locally
smooth maximizing time by the implicit-function theorem; uniqueness
and compactness exclude competing maxima outside its neighborhood.
The derivative of the maximum contains no maximizing-time term
because $\dot C(t_*)=0$. The implicit-function theorem applied to
$\sigma_\tau-\theta=0$ gives \eqref{eq:TRAILKgraph}.
The strict cumulative decrease follows by integrating the strict
sensitivity for $t>0$, and its expansion follows by integrating
\eqref{eq:TRAILlargeK}. All the arguments in this part apply at $F_0=0$ as well:
reaction~9 gives $I(t)>0$ for $t>0$, and $I(0)=0$.
Smooth dependence on initial conditions holds locally also in an
open extension of the parameter domain at $F_0=0$ on the finite
observation interval.

\medskip
\noindent\textit{Part~\ref{it:FRETterminal}: Cumulative input and measurement rate.}
For this part $K=K_{\rm deg}$ and $C_0=0$.
The difference $z=C_2-C_1$ satisfies $\dot z=I_2-I_1-b(t)z$.
Variation of constants, followed by integration in time and integration
by parts, gives \eqref{eq:TRAILcumOrder}. This is the finite-difference
version of the scalar output sensitivity formula of
\cite{WafiOliveiraSontag2026}. Since $\Lambda'=b\Lambda-1$,
$\Lambda'<0$ when $K=0$ (in this case
$\Lambda=(1-e^{-\alpha_2(\tau-t)})/\alpha_2$). Also,
$\Lambda(t)<\tau-t$ for $t<\tau$ and $b(t)\leq\alpha_2+K/a_C$,
which proves the short-window assertion.

For the dependence on $\alpha_2$, write $C_a,C_b$
for the solutions with measurement rates $0<a<b$. Scalar comparison
gives $C_b(t)<C_a(t)$ for $t>0$, since $I(t)>0$ there. Integrating
\eqref{eq:TRAILoutput} gives
\begin{equation}\label{eq:TRAILcumBalance}
 \mathcal Y_\tau=S_{\rm in}(\tau)-C(\tau)
          -K\int_0^\tau\frac{C(t)}{a_C+C(t)}\,dt.
\end{equation}
Both subtracted terms decrease when $\alpha_2$ increases, proving
strict increase of the cumulative response. Moreover,
$\sup_{[0,\tau]}C\leq\max_{[0,\tau]} I/\alpha_2$, so both terms
vanish in the large-$\alpha_2$ limit.

For the nonmonotonicity assertion, $I(0)=0$, $I(t)>0$ for $t>0$, and $I(t)\to0$
by Theorem~\ref{t:faces}. There is therefore a time $\tau>0$
with $I'(\tau)<0$. Choose $K>0$ sufficiently small that
$I'(\tau)+KI(\tau)/a_C<0$. For fixed $\tau>0$,
\[
 \alpha_2 C(\tau)=I(\tau)-\frac{I'(\tau)+KI(\tau)/a_C}{\alpha_2}
                   +O(\alpha_2^{-2})\qquad(\alpha_2\to\infty).
\]
Indeed, writing $\ell_C=\alpha_2+K/a_C$, the output equation is
$\dot C=I-\ell_CC+KC^2/[a_C(a_C+C)]$.
The last term is $O(\alpha_2^{-2})$ uniformly on $[0,\tau]$.
Two integrations by parts in the exponential convolution for the
linear equation give the displayed expansion, with an exponentially
small initial term. Thus $\alpha_2C(\tau)$ approaches $I(\tau)>0$
from above, whereas it tends to zero as $\alpha_2\downarrow0$
by $C\leq p_0$. This proves nonmonotonicity.

\medskip
\noindent\textit{Part~\ref{it:FRETflipAsym}: Fixed-window large c-FLIP and crossings.}
Write $N=F_0$. The inventories imply $N-3D\le F(t)\le N$,
$0\le Z_j(t)\le D$, and $P(t)\le P_0$. All estimates below are
uniform for $0\le t\le\tau$. For $N>3D$, the $Z_0$ equation yields
\[
 \dot Z_0\le K_1D+(\bar K_3+\bar K_2+\alpha_0)D
                  -K_3(N-3D)^3Z_0,
\]
so $Z_0=O(N^{-3})$. Setting $W=Z_1+Z_2$ gives
\[
 \dot W=K_2Z_0P^2-(\bar K_2+\alpha_0)Z_1-\alpha_1Z_2.
\]
Since the two loss coefficients are positive, $W=O(N^{-3})$.
The $Z_1$ equation then gives
\[
 \dot Z_1\le K_2P_0^2Z_0+\bar K_4Z_2-K_4(N-3D)Z_1,
\]
whence $Z_1=O(N^{-4})$. The $P$ and $C$ equations imply
$P=P_0+O(N^{-3})$ and $C=O(N^{-3})$.

From $\dot Q_T=-\alpha_1Z_2$ it follows that
$Z_3=D-T+O(N^{-3})$. The equation for $T$, together with
$R-3T=R_0-3D$, now gives $T=T_*+O(N^{-3})$ by Gronwall's
inequality. In particular, $Z_3=Z_{3*}+O(N^{-3})$ uniformly.
Using $\dot Z_3=K_3F^3Z_0-\bar K_3Z_3$ and
$(N/F)^3=1+O(N^{-1})$, we obtain, uniformly in $t$,
\[
 \int_0^t N^3Z_0(s)\,ds=
 \frac1{K_3}\left(Z_{3*}(t)
             +\bar K_3\int_0^t Z_{3*}(s)\,ds\right)+O(N^{-1}).
\]
Indeed, $\dot Z_3$ is uniformly bounded because $F^3Z_0=O(1)$.
Since $\dot Z_{3*}=K_1T_*R_*^3/(\alpha_R+R_*^3)$, the leading term has the
integrand in \eqref{eq:TRAILlimitC} divided by $K_2P_0^2$.
Finally, the identity
\[
 \dot Z_2=K_2Z_0P^2-(\bar K_2+\alpha_0)Z_1
                  -\alpha_1Z_2-\dot Z_1
\]
shows, by integration and Gronwall's inequality, that
$N^3Z_2=z_*+O(N^{-1})$ uniformly: the integrated source error is
$O(N^{-1})$, and $N^3Z_1=O(N^{-1})$. In the $C$ equation,
$N^3\alpha_0Z_1=O(N^{-1})$ and
\[
 N^3K_{\rm deg}\frac C{a_C+C}-\frac{K_{\rm deg}}{a_C}N^3C=O(N^{-3})
\]
uniformly, giving $N^3C=c_*+O(N^{-1})$. Since $D,R_0,P_0>0$,
$T_*(t),R_*(t)>0$ for finite $t$, and therefore
$z_*(t),c_*(t)>0$ for $t>0$. Uniform convergence proves the
last assertion of \eqref{eq:TRAILcubic} and the maximum error in
\eqref{eq:TRAILcubicError}.

For part~\ref{it:FRETflipCross}, the positive limit in \eqref{eq:TRAILcubic} gives, for
any $0<\varepsilon<1$ and sufficiently large $N$,
$(1-\varepsilon)J_\tau/N^3\le\sigma_\tau(N)\le
(1+\varepsilon)J_\tau/N^3$. For small $\theta$ the endpoints
$((1-2\varepsilon)J_\tau/\theta)^{1/3}$ and
$((1+2\varepsilon)J_\tau/\theta)^{1/3}$ (take $\varepsilon<1/2$)
lie in that regime and bracket a crossing by continuity. For any
diverging branch, \eqref{eq:TRAILcubicError} yields
$\theta N^3=J_\tau+O(N^{-1})$. Taking cube roots proves the stated
$O(1)$ error in the inverse asymptotic.

For part~\ref{it:FRETflipNonmono}, keep all constants except $\alpha_0$ positive and
first set $\alpha_0=0$. At $F_0=0$, the c-FLIP siphon is empty,
so $Z_2=0$ and $C(t)=0$. At any fixed $F_b>0$, sequential formation
of $Z_0,Z_1,Z_2$ implies $C(t)>0$ for $t>0$, because $\alpha_1>0$.
Continuity first gives $F_a\in(0,F_b)$ with a strictly smaller
response, and then preserves the strict inequality for all
sufficiently small positive $\alpha_0$. It also preserves
$\sigma_\tau(0)<\sigma_\tau(F_b)$ for those rates. Part~\ref{it:FRETflipLarge} applies
for each such fixed positive $\alpha_0$ and gives a zero response
limit at infinity. Continuity gives a crossing in $(F_a,F_b)$
and another in $(F_b,\infty)$ for every indicated $\theta$.
The maximum is attained in $(0,\infty)$ since its value exceeds
both the response at zero and the limit at infinity.

The large-abundance cumulative expansion, with its positive coefficient, gives existence by continuity and the stated inversion, by the same bracketing and cube-root argument as for the maximum-slope crossing.

\medskip
\noindent\textit{Part~\ref{it:FRETflipShort}: Short-time c-FLIP sensitivity.}
All derivatives below are evaluated at $t=0$. The initial conditions
give $\dot Z_0=b_0$, $\dot Z_1=\dot Z_2=\ddot Z_2=0$,
$\ddot Z_1=pb_0$, and $\dot P=\dot F=0$.
The only $F_0$-dependent term in $\ddot Z_0$ is $-K_3F_0^3b_0$.
Differentiating the equations for $Z_1,Z_2$ consequently gives
\[
 \partial_{F_0}Z_1^{(3)}=-pb_0(3K_3F_0^2+K_4),\qquad
 \partial_{F_0}Z_2^{(3)}=pb_0K_4.
\]
The derivatives of $I$ through order two are independent of $F_0$.
Thus $\partial_{F_0} C^{(4)}=\partial_{F_0}I^{(3)}$, and
$\partial_{F_0}Y^{(5)}=\alpha_2\partial_{F_0}I^{(3)}$.
Taylor expansion proves \eqref{eq:TRAILcumTaylor}, with the same
uniform expansion after differentiation in $F_0$. For
$\alpha_1>\alpha_0$, the leading coefficient has a simple positive
zero, with negative derivative there. The implicit-function theorem
applied to $\tau^{-5}\partial_{F_0}\mathcal Y_\tau$, extended
smoothly to $\tau=0$, proves \eqref{eq:TRAILcumFlipMax}.
The sign of the leading coefficient away from this zero gives the
remaining short-time assertions.

For the realization at prescribed $\tau$, use the construction in part~\ref{it:FRETflipAsym} of Theorem~\ref{t:TRAILresponse}:
first set $\alpha_0=0$. At $F_0=0$ the output vanishes, while at
any fixed $F_b>0$ it is positive for positive times. Continuity
provides $0<F_a<F_b$ with $\mathcal Y_\tau(F_a)<\mathcal Y_\tau(F_b)$,
and preserves this inequality for sufficiently small positive
$\alpha_0$. For each such choice of rates, the large-$F_0$ estimate
in that part gives $\mathcal Y_\tau\to0$, completing the proof.

\medskip
\noindent\textit{Part~\ref{it:FRETdose}: Small and large doses.}
\textbf{Small doses.} At $D=0$, the ligand, complexes and active caspase vanish identically,
while $R,P,F$ remain at their initial values. Differentiate the
ligand and four complex equations with respect to $D$ at zero.
Every derivative of a free molecular concentration in a reaction
rate is multiplied by a vanishing ligand or complex. The five
sensitivities therefore solve $\dot v=Mv$, $v(0)=e_1$.
The terminal sensitivity $c$ satisfies
$\dot c=w_0^\top v-\ell c$, $c(0)=0$.
Positivity and the path $T\to Z_0\to Z_1\to C$ give $c(t)>0$ for $t>0$.
Smooth dependence on the initial dose gives
$C(t,D)=Dc(t)+O(D^2)$ and $\partial_D C(t,D)=c(t)+O(D)$,
uniformly on $[0,\tau]$. Taking maxima proves the slope expansion. Integration gives the
cumulative expansion and $\partial_D\mathcal Y_\tau=H_\tau^{\rm cum}+O(D)$.
Since $c(0)=0$ and $\max c>0$, all maximizing times for sufficiently
small positive $D$ lie in the compact set
$\{t:c(t)\ge\max c/2\}$. On this set the dose derivative is strictly
positive for small $D$. Comparing the responses at a maximizing time
for the smaller dose proves strict monotonicity. The expansion and
continuity then give \eqref{eq:TRAIL-dose-threshold}.
The small-threshold cumulative crossing follows by strict local monotonicity and inversion of the cumulative expansion.

\textbf{Large doses.} The inventories bound $R,Z_j,P,F,C$ uniformly in $D$ because the
initial receptor, procaspase and c-FLIP inventories are independent
of $D$. In particular $0\le R\le R_0$, $Z_j\le R_0/3$ and
$T=D+(R-R_0)/3$. For large $D$, $T\ge D/2$.
The $R$ equation gives constants $c_1,c_2>0$, independent of $D$,
such that $\dot R\le-c_1DR^3+c_2$. Integration yields
$\int_0^\tau R(t)^3\,dt=O(D^{-1})$ and H\"older's inequality gives
$\int_0^\tau R(t)\,dt=O(D^{-1/3})$.
For the pointwise estimate, whenever $R\ge(2c_2/(c_1D))^{1/3}$,
one has $\dot R\le-c_1DR^3/2$. Integrating this scalar inequality
until the first crossing of that level (which cannot subsequently
be crossed upwards) gives the asserted uniform estimate away from zero.

Adding one third of the $R$ equation to the $Z_0$ equation cancels
the entire receptor-binding flux. The resulting equations for
$(X,Z_1,Z_2,Z_3,P,F,C)$ coincide with \eqref{eq:TRAILlargeD} except
that the factors $X_*$ in the reaction rates are replaced by
$X-R/3$. The limit system preserves nonnegativity and the corresponding
inventory bounds, including
$(X_*+Z_{1*}+Z_{2*}+Z_{3*})'=-\alpha_1Z_{2*}$, and hence is global.
On a common bounded region its vector field is Lipschitz, and the
error in the full transformed vector field is bounded by a constant
times $R(t)$. Both systems have identical transformed initial data.
Gronwall's inequality gives a uniform $O(\int_0^\tau R(t)\,dt)$ error.
This proves the stated convergence. Since $X_*(0),P_*(0)>0$,
$Z_{1*}$ is positive at small positive times and $C_*$ is positive
there as well. Taking maxima proves \eqref{eq:TRAILdoseSat}; integration gives the cumulative limit.
The two classification statements follow from its strict inequalities.

\medskip
\noindent\textit{Part~\ref{it:FRETlong}: Infinite window and cubic time scale.}
Use $a=\alpha_1K_4/[\alpha_0(\bar K_4+\alpha_1)]$, $\chi=\alpha_2/(\alpha_2+K/a_C)$, and $S_{\rm in}(t)=p_0-Q_P(t)/2$.
Integrate the terminal equation in the form
$\dot C=I-(\alpha_2+K/a_C)C+KC^2/[a_C(a_C+C)]$.
By Theorem~\ref{t:faces}, $C(t)\to0$ and $S_{\rm in}(\infty)=p_0-P^*/2$.
All integrals are finite since $\alpha_2\int_0^\infty C\leq p_0$.
This proves \eqref{eq:TRAILcumInf}. If $p_0<L_0$, procaspase
is completely depleted by part~\ref{it:TRAILbounds} of Theorem~\ref{t:faces}.
At equality, $P^*>0$ would force complete ligand or receptor depletion,
requiring $\alpha_1\int_0^\infty Z_2=L_0=p_0$, contrary to $\alpha_1\int_0^\infty Z_2\le S_{\rm in}(\infty)=p_0-P^*/2<p_0$. This argument includes $N=0$.

For the large-$N$ estimate put $W=Z_1+Z_2$ and
$A(t)=\alpha_0\int_0^t Z_1$, $B(t)=\alpha_1\int_0^t Z_2$,
so $S_{\rm in}=A+B$. The inventory bounds give $Z_j\leq L_0$,
$B\leq L_0$, $P\leq P_0$ and $N-4L_0\leq F\leq N$ for all
$t\geq0$. In particular the comparison estimates at the beginning
of the proof of part~\ref{it:FRETflipAsym} apply uniformly on the
whole half-line: $Z_0,W,C=O(N^{-3})$. To see this directly,
$\dot Z_0\leq M_0-K_3(N-4L_0)^3 Z_0$ with $M_0$ independent of $N,t$,
and $\dot W\leq K_2P_0^2 Z_0-m_0W$ with
$m_0=\min\{\bar K_2+\alpha_0,\alpha_1\}>0$. The terminal equation
then gives the asserted bound on $C$. Consequently
\[
 0\leq\int_0^\infty\frac{C^2}{a_C+C}\,dt
 \leq\frac{\sup_{t\geq0} C(t)}{a_C}\frac{p_0}{\alpha_2}
 =O(N^{-3}).
\]
Integration of the $Z_2$ equation from zero to infinity gives
$B(\infty)=a\alpha_0\int_0^\infty Z_1F\,dt$, whence
\[
 a(N-4L_0)A(\infty)\leq B(\infty)\leq aN A(\infty).
\]
If $p_0>L_0$, then for sufficiently large $N$,
$S_{\rm in}(\infty)\leq L_0[1+1/(a(N-4L_0))]<p_0$. Thus $P^*>0$ and
Theorem~\ref{t:faces} implies $B(\infty)=L_0$. The preceding
two-sided estimate gives
$A(\infty)=L_0/(aN)+O(N^{-2})$. If $p_0\leq L_0$,
$S_{\rm in}(\infty)=p_0$ as above. Substitution in \eqref{eq:TRAILcumInf}
proves \eqref{eq:TRAILcumInfAsym}. The finite-window limit follows
from part~\ref{it:FRETflipAsym}.

For the cubic time scale, fix $V>0$. All estimates below are uniform for
$0\leq v\leq V$; constants may depend on $V$ and the fixed parameters.
The preceding bounds imply
\[
 P(N^3v)=2(p_0-s_N(v))+O(N^{-3}),\qquad
 A(\infty)=O(N^{-1}),\qquad |\dot P|=O(N^{-3}).
\]
Set $m(t)=\min\{T(t),R(t)/3\}$. By the two ligand and receptor
inventories in \eqref{eq:budgets},
\[
 Z_3=L_0-B-m-Z_0-W=L_0-S_{\rm in}-m+O(N^{-1}).
\]
Integrating the $T$ equation in the system \eqref{eq:TRAILfac} gives
\[
 \int_0^{N^3V} K_1\frac{TR^3}{\alpha_R+R^3}\,dt
 =D-T(N^3V)+\bar K_1\int_0^{N^3V}Z_0(t)\,dt=O(1).
\]
Since $T\geq m$, $R\geq3m$ and $R\leq R_0$, the binding rate is
at least $27K_1m^4/(\alpha_R+R_0^3)$. Therefore
\[
 \int_0^V m(N^3u)^4\,du=O(N^{-3}),\qquad
 \int_0^V m(N^3u)\,du=O(N^{-3/4}),
\]
where the second estimate follows from H\"older's inequality.
Thus $Z_3(N^3u)$ differs from $L_0-s_N(u)$ by $O(N^{-3/4})$
in $L^1(0,V)$. This estimate includes the case $D=R_0/3$.

Integrating the equation for $W$ and using $W(0)=0$ yields
\[
 S_{\rm in}(t)=K_2\int_0^t P^2Z_0\,dr
               -\bar K_2\int_0^t Z_1\,dr-W(t).
\]
Here the second integral is $O(N^{-1})$ even on the whole half-line,
by the bound on $A(\infty)$. Using the $Z_3$ equation and the
uniform bound $F/N=1+O(N^{-1})$ gives, for $t=N^3v$,
\begin{align*}
 \int_0^t P^2Z_0\,dr
 &=\frac1{K_3N^3}\int_0^t P^2(\dot Z_3+\bar K_3Z_3)\,dr
       +O(N^{-1})\\
 &=\frac{\bar K_3}{K_3}\int_0^v P(N^3u)^2Z_3(N^3u)\,du
       +O(N^{-1}).
\end{align*}
For the first equality the error is bounded by a constant times
$N^{-1}\int_0^t P^2Z_0\,dr=O(N^{-1})$; in particular, no bound
on the total variation of $Z_3$ on the half-line is needed.
For the second, integration by parts gives
$\int_0^t P^2\dot Z_3\,dr=[P^2Z_3]_0^t-\int_0^t 2P\dot P Z_3\,dr=O(1)$,
since $Z_3$ is bounded and $\dot P=O(N^{-3})$.
Substitution of the estimates for $P$ and $Z_3$ now yields
\[
 s_N(v)=\frac{4K_2\bar K_3}{K_3}
    \int_0^v(p_0-s_N(u))^2(L_0-s_N(u))\,du+O(N^{-3/4}).
\]
The scalar field in \eqref{eq:TRAILcumSlow} is Lipschitz on $[0,p_0]$.
Its solution increases from zero to $\min\{p_0,L_0\}$, while
$0\leq s_N\leq p_0$. Gronwall's inequality gives the estimate
for $s_N-s$ in \eqref{eq:TRAILcumSlowError}.
The finite-time version of \eqref{eq:TRAILcumInf}, together with
$C=O(N^{-3})$ and the bound on the integral of $C^2/(a_C+C)$,
gives $\mathcal Y_t=\chi S_{\rm in}(t)+O(N^{-3})$ uniformly for $t\geq0$.
This proves the remaining estimate in \eqref{eq:TRAILcumSlowError}.

Let $v_\vartheta$ be the unique positive time with
$s(v_\vartheta)=\vartheta/\chi$. Since $s'(v_\vartheta)>0$,
strict increase of the output and uniform convergence on a compact
interval containing $v_\vartheta$ in its interior give
$t_\vartheta(N)/N^3=v_\vartheta+O(N^{-3/4})$.
Separating variables in \eqref{eq:TRAILcumSlow} gives the integral
in \eqref{eq:TRAILcumTime}.

For the nonmonotonicity of the infinite-window response, keep all constants except $\alpha_0$ fixed and positive,
and fix $F_b>0$. At $\alpha_0=0$ the corresponding trajectory has
$C(t)>0$ for $t>0$; by continuous dependence on a fixed positive time
interval, the integral of $C^2/(a_C+C)$ over that interval has a
positive lower bound for sufficiently small positive $\alpha_0$.
By \eqref{eq:TRAILcumInf}, $\mathcal Y_\infty(F_b)-\chi p_0$
is therefore bounded below by a positive constant. On the other hand,
$Z_2\leq Q_F\leq F_a$ implies, at an abundance $0<F_a<F_b$,
$C\leq(\alpha_0 L_0+\alpha_1 F_a)/\alpha_2$. The integral estimate
used above shows that $\mathcal Y_\infty(F_a)-\chi p_0$ can be
made arbitrarily small by choosing $\alpha_0,F_a>0$ sufficiently
small. Fix these choices. Equation \eqref{eq:TRAILcumInfAsym}
gives $\mathcal Y_\infty(N)\to\chi p_0$ as $N\to\infty$.
There is thus some $F_c>F_b$ with $\mathcal Y_\infty(F_c)$ also
strictly below $\mathcal Y_\infty(F_b)$. The two strict inequalities
persist for the finite-window responses at these three fixed abundances
for all sufficiently large $\tau$, by convergence of the integrals.

\medskip
\noindent\textit{Part~\ref{it:FRETpopulation}: Heterogeneous populations.}
Parts~\ref{it:FRETKlarge}--\ref{it:FRETKregularity} identify the sensitive degradation
values as $0\le K<k(D,\zeta)$ when the threshold is positive, and as
the empty set otherwise. Uniform boundedness of the upstream input
on the compact set and the tolerance bound give a common finite upper
bound for every positive $K_c$. Choose a common bound $K_{\rm max}$ strictly above every such
threshold. On the compact product of upstream parameters, doses and
$[0,K_{\rm max}]$, the response is continuous and strictly positive.
Since $C(0)=0$, all maximizing times lie in $[\varepsilon,\tau]$
for some common $\varepsilon>0$. Formula
\eqref{eq:TRAIL-K-sensitivity} gives a uniform bound
$\alpha_2\partial_K C_K(t)\le-m<0$ on this compact set of
parameters and times. Evaluating at a maximizing time for the
larger $K$ proves the corresponding strict slope bound for
$\sigma_\tau$. Let $B$ be a uniform Lipschitz bound in dose for
$\alpha_2 C_K(t)$, hence also for $\sigma_\tau$. If two extended
thresholds are positive, comparison of the threshold equations gives
$m|k(D,\zeta)-k(D',\zeta)|\le B|D-D'|$. If just one is positive,
the same inequality follows by comparing its threshold equation
with the inequality $\sigma_\tau(D',\zeta,0)\le\theta_{\rm ref}$
for the zero threshold (interchanging $D,D'$ if necessary).
Thus one may take $L=B/m$.
Integrating the conditional density
between the two threshold values proves the inequality.
\end{proof}
\ifarxiv
\section{Al-Radhawi's activator--repressor model: equilibrium and transient sensitivities}\lbl{s:Radhawi}

\subsection{The synthetic activator--repressor reaction network and its equations}

Al-Radhawi et al.~\cite{al2024competition} propose a synthetic gene-regulation
model motivated by the competition between epigenetic regulators during
epithelial--mesenchymal transition studied in \cite{MAli_EMT_2022}.
An activator $A_g$ and a repressor $R_g$ compete for target sites $T_g$ and
decoy sites $D_g$; the subscript $g$ marks the gene-regulation species,
keeping them distinct from the TRAIL ligand $T$, the death receptor $R$
and the FRET observable $Y$ of Figure~\ref{fig:trail}, and it is the
notation of the composite model in
\S\ref{sec:compositeGeneHopf}. The output protein $Y_g$ is produced by free target sites
at rate $\beta T_g$ and by activator-bound target sites at rate $\kappa T_A$,
with $\kappa>\beta>0$. Repressor-bound target sites do not produce $Y_g$.
Both transcription factors are supplied at constant rates. In the common-degradation case shown in the figure, they degrade at rate $\bar\delta$ per molecule, whether free or bound. Degradation of a
bound transcription factor releases the site but does not release the
transcription factor. The model describes a proposed synthetic circuit,
not the full mammalian gene-regulatory network underlying EMT.

\begin{figure}[!htbp]
\centering
\begin{tabular}{@{}c@{\hspace{1em}}c@{}}
\adjustbox{valign=c,max width=.47\linewidth}{%
\begin{tikzpicture}[>=Latex,x=1cm,y=1cm,
 sp/.style={draw,rounded corners,minimum height=6mm,minimum width=8mm,font=\small},
 as/.style={->,draw=asrcol},ds/.style={->,draw=dsrcol},
 tr/.style={->,draw=tfrcol},pr/.style={->,draw=green!50!black},
 rm/.style={->,draw=orange!85!black},lab/.style={font=\scriptsize}]
\node (za) at (0,1.65) {$0$};
\node[sp] (a) at (2.1,1.65) {$A_g$};
\node (zr) at (3.4,1.65) {$0$};
\node[sp] (r) at (5.5,1.65) {$R_g$};
\draw[pr] (za) to[bend left=22] node[above,lab]{$u_A$}(a);
\draw[rm] (a) to[bend left=22] node[below,lab]{$\bar\delta$}(za);
\draw[pr] (zr) to[bend left=22] node[above,lab]{$u_R$}(r);
\draw[rm] (r) to[bend left=22] node[below,lab]{$\bar\delta$}(zr);
\foreach \yy/\nm/\react/\comp/\site/\kp/\km in {
  0/ta/{A_g+T_g}/{T_A}/T_g/{t_a^+}/{t_a^-},
 -1.6/tr/{R_g+T_g}/{T_R}/T_g/{t_r^+}/{t_r^-},
 -3.2/da/{A_g+D_g}/{D_A}/D_g/{d_a^+}/{d_a^-},
 -4.8/dr/{R_g+D_g}/{D_R}/D_g/{d_r^+}/{d_r^-}}{
 \node[sp] (l\nm) at (0,\yy) {$\react$};
 \node[sp] (c\nm) at (2.8,\yy) {$\comp$};
 \node[sp] (s\nm) at (5.5,\yy) {$\site$};
 \draw[as] (l\nm) to[bend left=17] node[above,lab]{$\kp$}(c\nm);
 \draw[ds] (c\nm) to[bend left=17] node[below,lab]{$\km$}(l\nm);
 \draw[tr] (c\nm)--node[above,lab]{$\bar\delta$}(s\nm);
}
\node[sp] (pt) at (0,-6.45) {$T_A$};
\node[sp] (pty) at (2.8,-6.45) {$T_A+Y_g$};
\draw[pr] (pt)--node[above,lab]{$\kappa$}(pty);
\node[sp] (ft) at (0,-7.55) {$T_g$};
\node[sp] (fty) at (2.8,-7.55) {$T_g+Y_g$};
\draw[pr] (ft)--node[above,lab]{$\beta$}(fty);
\node[sp] (y) at (4.1,-7) {$Y_g$};
\node (zy) at (5.5,-7) {$0$};
\draw[rm] (y)--node[above,lab]{$\gamma$}(zy);
\end{tikzpicture}} &
\adjustbox{valign=c,max width=.50\linewidth}{%
$\begin{array}{r@{\quad}l@{\qquad}l}
 &\text{Reaction}&\text{Rate}\\\hline
\color{green!50!black}1&\color{green!50!black}0\to A_g&u_A\\
\color{orange!85!black}2&\color{orange!85!black}A_g\to0&\bar\delta A_g\\
\color{green!50!black}3&\color{green!50!black}0\to R_g&u_R\\
\color{orange!85!black}4&\color{orange!85!black}R_g\to0&\bar\delta R_g\\
\color{asrcol}5&\color{asrcol}A_g+T_g\to T_A&t_a^+A_gT_g\\
\color{dsrcol}6&\color{dsrcol}T_A\to A_g+T_g&t_a^-T_A\\
\color{tfrcol}7&\color{tfrcol}T_A\to T_g&\bar\delta T_A\\
\color{asrcol}8&\color{asrcol}R_g+T_g\to T_R&t_r^+R_gT_g\\
\color{dsrcol}9&\color{dsrcol}T_R\to R_g+T_g&t_r^-T_R\\
\color{tfrcol}10&\color{tfrcol}T_R\to T_g&\bar\delta T_R\\
\color{asrcol}11&\color{asrcol}A_g+D_g\to D_A&d_a^+A_gD_g\\
\color{dsrcol}12&\color{dsrcol}D_A\to A_g+D_g&d_a^-D_A\\
\color{tfrcol}13&\color{tfrcol}D_A\to D_g&\bar\delta D_A\\
\color{asrcol}14&\color{asrcol}R_g+D_g\to D_R&d_r^+R_gD_g\\
\color{dsrcol}15&\color{dsrcol}D_R\to R_g+D_g&d_r^-D_R\\
\color{tfrcol}16&\color{tfrcol}D_R\to D_g&\bar\delta D_R\\
\color{green!50!black}17&\color{green!50!black}T_A\to T_A+Y_g&\kappa T_A\\
\color{green!50!black}18&\color{green!50!black}T_g\to T_g+Y_g&\beta T_g\\
\color{orange!85!black}19&\color{orange!85!black}Y_g\to0&\gamma Y_g
\end{array}$}
\end{tabular}
\caption{The synthetic activator--repressor competition network of
\cite{al2024competition} and its 19 elementary reactions. Repeated species
labels in the graph refer to the same species. $T_A,T_R$ denote the
activator- and repressor-bound target sites, and $D_A,D_R$ the corresponding
decoy complexes. The blue arrows from complexes to free sites represent
degradation of the bound factor; their stoichiometric columns are those
of simple transitions. The green arrows in reactions 17 and 18 represent
production of the output protein.}
\label{fig:RadhawiModel}
\end{figure}

The equations of the model are
\begin{equation}\label{eq:RadhawiODE}
\begin{aligned}
\dot A_g&=u_A-\bar\delta A_g-t_a^+A_gT_g+t_a^-T_A-d_a^+A_gD_g+d_a^-D_A,\\
\dot R_g&=u_R-\bar\delta R_g-t_r^+R_gT_g+t_r^-T_R-d_r^+R_gD_g+d_r^-D_R,\\
\dot T_A&=t_a^+A_gT_g-(t_a^-+\bar\delta)T_A,\\
\dot T_R&=t_r^+R_gT_g-(t_r^-+\bar\delta)T_R,\\
\dot D_A&=d_a^+A_gD_g-(d_a^-+\bar\delta)D_A,\\
\dot D_R&=d_r^+R_gD_g-(d_r^-+\bar\delta)D_R,\\
\dot T_g&=-\dot T_A-\dot T_R,\qquad
\dot D_g=-\dot D_A-\dot D_R,\\
\dot Y_g&=\beta T_g+\kappa T_A-\gamma Y_g.
\end{aligned}
\end{equation}
In the species order $(A_g,R_g,T_g,D_g,T_A,T_R,D_A,D_R,Y_g)$ put
\[
 g_{ta}=e_{T_A}-e_{A_g}-e_{T_g},\quad g_{tr}=e_{T_R}-e_{R_g}-e_{T_g},\quad
 g_{da}=e_{D_A}-e_{A_g}-e_{D_g},\quad g_{dr}=e_{D_R}-e_{R_g}-e_{D_g}.
\]
The stoichiometric matrix, with columns in the order of Figure~\ref{fig:RadhawiModel}, is
\begin{align*}
\Gamma=[&e_{A_g},-e_{A_g},e_{R_g},-e_{R_g},\\
 &g_{ta},-g_{ta},e_{T_g}-e_{T_A},
 g_{tr},-g_{tr},e_{T_g}-e_{T_R},\\
 &g_{da},-g_{da},e_{D_g}-e_{D_A},
 g_{dr},-g_{dr},e_{D_g}-e_{D_R},e_{Y_g},e_{Y_g},-e_{Y_g}].
\end{align*}
Its rate vector is the ordered list in the figure. The two conserved
quantities and the two total transcription-factor concentrations are
\begin{equation}\label{eq:RadhawiTotals}
\begin{aligned}
T_0&=T_g+T_A+T_R, & D_0&=D_g+D_A+D_R,\\
A_{\mathrm{tot}}&=A_g+T_A+D_A,&R_{\mathrm{tot}}&=R_g+T_R+D_R.
\end{aligned}
\end{equation}
Throughout this section, the rate constants, inputs $u_A,u_R$, and
conserved totals $T_0,D_0$ are positive, with $\kappa>\beta>0$.
Al-Radhawi et al.~\cite{al2024competition} establish equilibrium uniqueness using injectivity and derive sensitivity formulas for equal degradation rates. We give a scalar equilibrium reduction and sharp sign conditions for independent degradation rates.

We allow six independent positive degradation rates $\delta_A,\delta_R$,
$\delta_{T_A},\delta_{T_R},\delta_{D_A},\delta_{D_R}$ for the free and
bound transcription factors. In Figure~\ref{fig:RadhawiModel} and
\eqref{eq:RadhawiODE}, replace $\bar\delta$ in each degradation
reaction or term by the rate of the species being degraded. The
reaction columns are unchanged. The site totals $T_0,D_0$ remain
constant, but the transcription-factor totals satisfy
\begin{align*}
 \dot A_{\mathrm{tot}}&=u_A-\delta_A A_g-\delta_{T_A}T_A-\delta_{D_A}D_A,\\
 \dot R_{\mathrm{tot}}&=u_R-\delta_R R_g-\delta_{T_R}T_R-\delta_{D_R}D_R.
\end{align*}
The effective dissociation constants are now
\[
 K_{ta}=\frac{t_a^-+\delta_{T_A}}{t_a^+},\quad
 K_{tr}=\frac{t_r^-+\delta_{T_R}}{t_r^+},\quad
 K_{da}=\frac{d_a^-+\delta_{D_A}}{d_a^+},\quad
 K_{dr}=\frac{d_r^-+\delta_{D_R}}{d_r^+}.
\]

\subsection{Equilibria, global convergence and output sensitivities}
\beT[Equilibria, global convergence and output sensitivities of the activator--repressor model][][RadhawiSharp]
\label{t:RadhawiUnequal}
\label{p:RadhawiKnown}
\label{p:RadhawiDecoy}
\label{p:RadhawiTransient}
Consider the model above with six positive degradation rates, and the positive inputs, site totals and other reaction constants specified there.
\begin{enumerate}
\item \textbf{Equilibrium reduction.} \label{it:RadhawiEquilibrium}
All nonnegative solutions are bounded, and each site-total class has exactly one nonnegative equilibrium,
which is positive. Put
\[
\begin{gathered}
p=K_{ta}^{-1},\quad q=K_{tr}^{-1},\quad
s=K_{da}^{-1},\quad w=K_{dr}^{-1},\\
x_g=A_g^*,\quad y_g=R_g^*,\quad U=1+px_g+qy_g,\quad V=1+sx_g+wy_g.
\end{gathered}
\]
The equilibrium is determined by
\begin{equation}\label{eq:RadhawiUnequalFree}
\begin{aligned}
 u_A&=\delta_A x_g+\delta_{T_A}T_0px_g/U+\delta_{D_A}D_0sx_g/V,\\
 u_R&=\delta_R y_g+\delta_{T_R}T_0qy_g/U+\delta_{D_R}D_0wy_g/V,\\
 Y_g^*&=\frac{T_0}{\gamma}\frac{\beta+\kappa px_g}{U}.
\end{aligned}
\end{equation}
The remaining equilibrium coordinates are $T_g^*=T_0/U$,
$D_g^*=D_0/V$, $T_A^*=px_gT_g^*$, $T_R^*=qy_gT_g^*$,
$D_A^*=sx_gD_g^*$ and $D_R^*=wy_gD_g^*$.
The equilibrium depends smoothly on the positive inputs and site totals,
and on the association and dissociation constants through the four
effective dissociation constants.
Denote the first two right-hand sides by $G_A(x_g,y_g),G_R(x_g,y_g)$.
Their Jacobian is the $Z$-matrix
\[
 M_\delta=\begin{pmatrix}m_A&-x_gB_A\\-y_gB_R&m_R\end{pmatrix},
\]
where
\begin{align*}
m_A&=\delta_A+\frac{\delta_{T_A}T_0p(1+qy_g)}{U^2}
                    +\frac{\delta_{D_A}D_0s(1+wy_g)}{V^2},\\
m_R&=\delta_R+\frac{\delta_{T_R}T_0q(1+px_g)}{U^2}
                    +\frac{\delta_{D_R}D_0w(1+sx_g)}{V^2},\\
B_A&=\frac{\delta_{T_A}T_0pq}{U^2}+\frac{\delta_{D_A}D_0sw}{V^2},\qquad
B_R=\frac{\delta_{T_R}T_0pq}{U^2}+\frac{\delta_{D_R}D_0sw}{V^2}.
\end{align*}
It is a nonsingular $M$-matrix, with $\Delta_\delta=\det M_\delta>0$.

\item \textbf{Equal degradation rates.} \label{it:RadhawiKnown}
If all six degradation rates equal $\bar\delta$, the following conclusions hold.
The total concentrations satisfy
\begin{equation}\label{eq:RadhawiTotalODE}
\dot A_{\mathrm{tot}}=u_A-\bar\delta A_{\mathrm{tot}},\qquad
\dot R_{\mathrm{tot}}=u_R-\bar\delta R_{\mathrm{tot}}.
\end{equation}
The equilibrium is locally exponentially stable relative to the
compatibility class and attracts every nonnegative initial condition
in that class exponentially.
At equilibrium,
\begin{equation}\label{eq:RadhawiEquilibrium}
\begin{aligned}
A_{\mathrm{tot}}^*&=u_A/\bar\delta,&R_{\mathrm{tot}}^*&=u_R/\bar\delta,\\
T_A^*&=A_g^*T_g^*/K_{ta},&T_R^*&=R_g^*T_g^*/K_{tr},\\
D_A^*&=A_g^*D_g^*/K_{da},&D_R^*&=R_g^*D_g^*/K_{dr},\\
Y_g^*&=(\beta T_g^*+\kappa T_A^*)/\gamma.
\end{aligned}
\end{equation}
Set $a=u_A/\bar\delta$, $b=u_R/\bar\delta$.
Equation \eqref{eq:RadhawiUnequalFree} reduces to
\begin{equation}\label{eq:RadhawiFree}
 a=x_g+T_0px_g/U+D_0sx_g/V,\qquad b=y_g+T_0qy_g/U+D_0wy_g/V,
 \qquad Y_g^*=\frac{T_0(\beta+\kappa px_g)}{\gamma U}.
\end{equation}
The equal-rate Jacobian and its determinant are
\begin{equation}\label{eq:RadhawiSensMatrix}
 M=M_\delta/\bar\delta=\begin{pmatrix}m_{11}&-x_gB\\-y_gB&m_{22}\end{pmatrix},
 \qquad \Delta=\det M,\qquad B=T_0pq/U^2+D_0sw/V^2.
\end{equation}
Here $m_{11}=m_A/\bar\delta$, $m_{22}=m_R/\bar\delta$.

\item \textbf{Sharp input sensitivity thresholds.} \label{it:RadhawiSharp}
The equilibrium input sensitivities are
\begin{equation}\label{eq:RadhawiSens}
 \partial_{u_A}Y_g^*=\frac{T_0H_A^\delta}{\gamma U^2\Delta_\delta},\qquad
 \partial_{u_R}Y_g^*=\frac{T_0H_R^\delta}{\gamma U^2\Delta_\delta}.
\end{equation}
where
\begin{align*}
H_A^{\delta}={}&\delta_R p(\kappa-\beta+\kappa qy_g)
 +\delta_{T_R}\frac{T_0pq(\kappa-\beta)}{U}\\
 &+\delta_{D_R}\frac{D_0w}{V^2}
 [p(\kappa-\beta)(1+sx_g)+qy_g(\kappa p-\beta s)],\\
H_R^{\delta}={}&-\delta_A q(\beta+\kappa px_g)
 -\delta_{T_A}\frac{T_0pq\beta}{U}\\
 &+\delta_{D_A}\frac{D_0s}{V^2}
 [px_g((\kappa-\beta)w-\kappa q)-\beta q(1+wy_g)].
\end{align*}
In particular, for fixed positive degradation and binding rates,
$\partial_{u_A}Y_g^*>0$ for every positive choice of inputs and site totals
if and only if
\begin{equation}\label{eq:RadhawiActivatorThreshold}
 K_{ta}\leq(\kappa/\beta)K_{da};
\end{equation}
$\partial_{u_R}Y_g^*<0$ for every such choice if and only if
\begin{equation}\label{eq:RadhawiRepressorThreshold}
 K_{tr}\leq[\kappa/(\kappa-\beta)]K_{dr}.
\end{equation}
Above either respective threshold, the opposite strict sign is
attainable by positive inputs and site totals. For fixed remaining
parameters, $\partial_{u_A}Y_g^*>0$ at sufficiently large $u_A$ and
$\partial_{u_R}Y_g^*<0$ at sufficiently large $u_R$.
Thus a reversed sensitivity at a finite input implies a nonmonotone
response as that input varies, with the other input and site totals fixed.
For common degradation, write $H_A=H_A^\delta/\bar\delta$ and
$H_R=H_R^\delta/\bar\delta$; \eqref{eq:RadhawiSens} gives the corresponding input sensitivities.

\item \textbf{Decoy sensitivity.} \label{it:RadhawiDecoy}
At fixed inputs and $T_0$, the sign of $\partial_{D_0}Y_g^*$ is the sign of
\begin{equation}\label{eq:RadhawiDecoySign}
\begin{aligned}
H_D^\delta={}&q(\beta+\kappa px_g)y_g
 (\delta_{D_R}wm_A+\delta_{D_A}sx_g B_R)\\
&-p(\kappa-\beta+\kappa qy_g)x_g
 (\delta_{D_A}sm_R+\delta_{D_R}wy_g B_A).
\end{aligned}
\end{equation}
In particular, when the association $A_g+T_g\to T_A$ is deleted
($p=0$, so $T_A^*=0$), the equilibrium is positive on the remaining
seven-species binding support and
\[
 \partial_{u_A}Y_g^*<0,\qquad \partial_{u_R}Y_g^*<0,\qquad
 \partial_{D_0}Y_g^*>0.
\]
For every fixed positive choice of the other parameters and inputs,
these three signs hold for all sufficiently small $p>0$, without
requiring equal degradation rates.

\item \textbf{Short- and long-time response signs.} \label{it:RadhawiTransient}
For fixed initial concentrations with $T_g(0)>0$, the sensitivities to
the constant inputs satisfy, as $t\downarrow0$,
\begin{equation}\label{eq:RadhawiShortTime}
\begin{aligned}
\partial_{u_A}Y_g(t)&=\frac{(\kappa-\beta)t_a^+ T_g(0)}{6}t^3+O(t^4),\\
\partial_{u_R}Y_g(t)&=-\frac{\beta t_r^+ T_g(0)}{6}t^3+O(t^4).
\end{aligned}
\end{equation}
If the initial decoy total $D_0$ varies through the free concentration
$D_g(0)$ alone, with all other initial concentrations fixed, then
\begin{equation}\label{eq:RadhawiDecoyTime}
\partial_{D_0}Y_g(t)=\frac{T_g(0)}6
\big[\beta t_r^+d_r^+R_g(0)-(\kappa-\beta)t_a^+d_a^+A_g(0)\big]t^3+O(t^4).
\end{equation}
Assume equal degradation rates for the following long-time assertions.
Suppose at a positive input the corresponding equilibrium sensitivity
has the sign opposite to that in \eqref{eq:RadhawiShortTime}. Then
there exist two arbitrarily close values of this input whose output
trajectories, started from the same initial concentrations, have opposite
strict orderings for small positive times and for all sufficiently large
times. The cumulative outputs $\int_0^t Y_g(s)\,ds$ likewise have opposite
orderings for small and for sufficiently large times.

\end{enumerate}
\eeT
\begin{proof}
\smallskip
\noindent\textit{Part 1: equilibrium reduction.} The total-factor equations give upper bounds by scalar comparison,
using the smallest of the three degradation rates of each factor.
Together with the site conservation laws and the output equation,
these bounds prove global existence and boundedness.
At any nonnegative equilibrium the positive inputs force $A_g,R_g>0$; the positive site totals and the complex balance equations force $T_g,D_g>0$.
At equilibrium the four complex equations give
$T_A^*=px_gT_g^*$, $T_R^*=qy_gT_g^*$, $D_A^*=sx_gD_g^*$ and $D_R^*=wy_gD_g^*$.
Eliminating $T_g^*,D_g^*$ with the site totals and using the total-factor
balance gives \eqref{eq:RadhawiUnequalFree}.

Differentiating $G_A,G_R$ gives the displayed matrix $M_\delta$.
For $x_g,y_g>0$ we have
\[
 M_\delta\binom{x_g}{y_g}=
 \begin{pmatrix}
 x_g(\delta_A+\delta_{T_A}T_0p/U^2+\delta_{D_A}D_0s/V^2)\\
 y_g(\delta_R+\delta_{T_R}T_0q/U^2+\delta_{D_R}D_0w/V^2)
 \end{pmatrix}\gg0.
\]
Hence $M_\delta$ is a nonsingular $M$-matrix and
$\Delta_\delta=\det M_\delta>0$. For fixed $x_g\geq0$, the equation
$G_R(x_g,y_g)=u_R$ has a unique positive root $y_g=y_g(x_g)$, since $G_R(x_g,0)=0$,
$\partial_{y_g}G_R=m_R>0$ and $G_R\geq\delta_R y_g$.
The function $G_A(x_g,y_g(x_g))$ starts at zero, tends to infinity since
$G_A\geq\delta_A x_g$, and has derivative $\Delta_\delta/m_R>0$ for
$x_g>0$. It therefore takes the value $u_A$ exactly once. Both free
concentrations, all four complexes and both free site concentrations
are positive, as is $Y_g^*$. Smooth dependence follows from
the implicit-function theorem and nonsingularity of $M_\delta$.

\smallskip
\noindent\textit{Part 2: equal degradation rates.} Summing the corresponding equations gives \eqref{eq:RadhawiTotalODE}.
(In the displayed inventory identities of \cite{al2024competition},
the free concentrations on the right-hand sides must be replaced by
the total concentrations, as is done in their subsequent calculations.)
Thus the four totals are bounded, the transcription-factor totals converge
exponentially to their indicated limits, and the scalar equation for $Y_g$ gives
boundedness of the entire solution.

Consider the reversible binding network on the first eight species,
with the same association constants and with the four dissociation
constants replaced by $t_a^-+\bar\delta,t_r^-+\bar\delta,
d_a^-+\bar\delta,d_r^-+\bar\delta$. Its four conserved totals are
$A_{\mathrm{tot}},R_{\mathrm{tot}},T_0,D_0$. With the first two fixed at their limiting values, the positive equilibrium
of part 1 satisfies the detailed-balance equations of this reversible
network. Conversely, these equations and the four totals give precisely
the equilibrium equations of part 1 with equal degradation rates. Thus the
detailed-balanced state in that class is unique.

Write $z$ for the eight binding species and $z^*$ for their equilibrium.
The original eight-dimensional field equals the modified reversible
field plus
\[
e_{A_g}(u_A-\bar\delta A_{\mathrm{tot}})
+e_{R_g}(u_R-\bar\delta R_{\mathrm{tot}}).
\]
Every binding species is bounded away from zero for all sufficiently
large times. Indeed, the free-factor equations imply scalar lower
bounds of the form $\dot A_g\ge u_A-MA_g$ and $\dot R_g\ge u_R-MR_g$
for a finite positive $M$. The free-site equations give
$\dot T_g\ge -MT_g+c(T_0-T_g)$ and $\dot D_g\ge -MD_g+c(D_0-D_g)$,
where $c>0$ is a lower bound for the effective reverse constants.
The complex equations then give positive lower bounds for the complexes.

For $V(z)=\sum_i[z_i\log(z_i/z_i^*)-z_i+z_i^*]$, detailed balance gives
\[
\dot V=-\sum_{j=1}^4(f_j-b_j)\log(f_j/b_j)
 +(u_A-\bar\delta A_{\mathrm{tot}})\log(A_g/A_g^*)
 +(u_R-\bar\delta R_{\mathrm{tot}})\log(R_g/R_g^*),
\]
where $f_j,b_j$ are the forward and effective backward binding rates.
The last two terms are absolutely integrable by the preceding bounds
and \eqref{eq:RadhawiTotalODE}. Since $V\ge0$, the nonnegative sum of
dissipation terms is integrable. It is uniformly continuous on the
ultimate compact positive region, so it tends to zero. Every limit
point therefore satisfies detailed balance and the limiting inventories,
which characterize $z^*$ uniquely. The equation for $Y_g$ gives its limit.

In coordinates consisting of the two variable totals, four independent
binding coordinates and $Y_g$, the equilibrium Jacobian is block triangular.
The diagonal blocks for the totals and $Y_g$ are $-\bar\delta I_2$ and
$-\gamma$. The binding block is similar to the restriction of
$-\Gamma_b W\Gamma_b^\top\operatorname{diag}(1/z^*)$ to the binding
stoichiometric subspace, where $\Gamma_b$ consists of the four independent
binding columns and $W$ is the positive diagonal matrix of balanced fluxes.
This restriction is Hurwitz by the detailed-balance quadratic form.
Local exponential stability and global convergence give exponential
convergence of each trajectory. 

\smallskip
\noindent\textit{Part 3: input sensitivities.} The output gradient is
\[
 \nabla_{(x_g,y_g)}Y_g^*=\frac{T_0}{\gamma U^2}
 (p(\kappa-\beta+\kappa qy_g),-q(\beta+\kappa px_g)).
\]
Implicit differentiation of \eqref{eq:RadhawiUnequalFree} gives
\eqref{eq:RadhawiSens}.
The two columns of
$M_\delta^{-1}$ are $\Delta_\delta^{-1}(m_R,y_gB_R)^\top$ and
$\Delta_\delta^{-1}(x_gB_A,m_A)^\top$. Multiplication and collection
of the target and decoy terms give the stated numerators.
The strict signs below or at the thresholds follow term by term,
since all degradation rates are positive. If $\kappa p-\beta s<0$,
choose $x_g,T_0>0$ and then $y_g$ sufficiently large that the bracket in
$H_A^\delta$ is negative. At these fixed free concentrations increase
$D_0$ until $H_A^\delta<0$; the two positive inputs are given by
\eqref{eq:RadhawiUnequalFree}. If $(\kappa-\beta)w-\kappa q>0$,
fix $y_g,T_0>0$, choose $x_g$ sufficiently large and then increase $D_0$
to obtain $H_R^\delta>0$. This proves both converses.
Finally, $u_A\leq\delta_A x_g+\delta_{T_A}T_0+\delta_{D_A}D_0$ and
$y_g\leq u_R/\delta_R$. Thus for fixed remaining parameters $x_g\to\infty$
as $u_A\to\infty$ while $y_g$ stays bounded, and the bracket in
$H_A^\delta$ is eventually positive. The analogous bounds on $y_g$
and $x_g$ prove eventual negativity of $H_R^\delta$.

\smallskip
\noindent\textit{Part 4: decoy sensitivity.} Differentiating \eqref{eq:RadhawiUnequalFree} at fixed inputs and $T_0$ gives
\[
 \binom{\partial_{D_0}x_g}{\partial_{D_0}y_g}
 =-\frac1V M_\delta^{-1}
 \binom{\delta_{D_A}sx_g}{\delta_{D_R}wy_g}.
\]
Multiplication by the output gradient gives \eqref{eq:RadhawiDecoySign}
with prefactor $T_0/(\gamma U^2 V\Delta_\delta)>0$.
For $p=0$ the same scalar equilibrium argument in part 1 applies;
$B_A=\delta_{D_A}D_0sw/V^2>0$ and
$B_R=\delta_{D_R}D_0sw/V^2>0$. Hence $M_\delta^{-1}\gg0$.
The output $Y_g^*=\beta T_0/[\gamma(1+qy_g)]$ decreases strictly with
$y_g$. The input derivatives of $y_g$ are strictly positive, and its
$D_0$ derivative is strictly negative. This gives the three asserted
signs. Smooth dependence at $p=0$ follows from the same nonsingular
Jacobian, so strictness gives the continuation for small positive $p$.
For common degradation rate $\bar\delta$, $H_D^\delta=\bar\delta^2 H_D$,
where
\[
 H_D=q(\beta+\kappa px_g)y_g(wm_{11}+sx_g B)
 -p(\kappa-\beta+\kappa qy_g)x_g(sm_{22}+wy_g B).
\]

\smallskip
\noindent\textit{Part 5: transient signs and reversal.} Use $T_g=T_0-T_A-T_R$ to write
$\dot Y_g=\beta T_0+(\kappa-\beta)T_A-\beta T_R-\gamma Y_g$.
The input derivatives of $Y_g(0),\dot Y_g(0),\ddot Y_g(0)$ vanish for fixed
initial concentrations. In $\ddot T_A(0)$ the $u_A$ coefficient is
$t_a^+ T_g(0)$, and in $\ddot T_R(0)$ the $u_R$ coefficient is
$t_r^+ T_g(0)$, with the other input coefficients zero. Taylor expansion
gives \eqref{eq:RadhawiShortTime}; the activator formula is the one
obtained in \cite{al2024competition}.
For the stated variation of $D_0$ the only relevant derivatives in
$\ddot T_A(0)$ and $\ddot T_R(0)$ come from $\dot A_g(0)$ and $\dot R_g(0)$,
respectively $-d_a^+A_g(0)$ and $-d_r^+R_g(0)$. This gives
\eqref{eq:RadhawiDecoyTime}, with the same coefficient as the decoy
transient calculation in \cite{al2024competition}.

Strictness and continuity of the equilibrium sensitivity give a small
input interval with reversed equilibrium ordering. The leading coefficients
in \eqref{eq:RadhawiShortTime} are independent of the input, and the
remainders are uniform on compact input intervals by smooth dependence
on parameters. Hence two distinct inputs in that interval have the
ordinary strict ordering at small positive times. Part 2
gives convergence to their distinct equilibria and hence the opposite
ordering for all sufficiently large times. Integration preserves the
initial strict ordering, whereas the difference of the cumulative
outputs divided by $t$ tends to the nonzero difference of equilibrium
outputs. Both continuous differences therefore vanish at some positive
finite time.
\end{proof}

The original network and the reversible network used in this proof have
different reaction representations. The replacement of the reverse
rates is valid for the binding dynamics on the invariant set
$A_{\mathrm{tot}}=u_A/\bar\delta$, $R_{\mathrm{tot}}=u_R/\bar\delta$;
away from this set the displayed exponentially decaying terms must be
included. In particular, it does not justify merging reactions 6 and 7
of Figure~\ref{fig:RadhawiModel}.

The activator condition in the positive-sensitivity
 direction is already implicit in \cite{al2024competition}; the converse
concerns realizability by suitable positive inventories and inputs.

The threshold inequalities thus survive arbitrary positive degradation
rates; the effective dissociation constants include the corresponding
bound-factor rates. The equilibrium sign conditions do not establish
global convergence. In particular, the autonomous total-factor
subsystem used in part~\ref{it:RadhawiKnown} of Theorem~\ref{t:RadhawiSharp} is no longer
available. Global attraction of the unique equilibrium for arbitrary
unequal degradation rates remains an open problem here.

This limit suppresses the direct target-binding reaction of the activator,
while retaining its synthesis and decoy binding. It differs from deletion
of the activator itself. The two signs concerning $u_A$ and $D_0$
recover the weak-target-binding regime of \cite{al2024competition}.

These calculations distinguish the initial response sign, the equilibrium
response sign, and the insensitivity studied in the preceding models.
They also give a reason to compare early and late measurements when
testing the proposed competition mechanism: the same increase of input
can have opposite effects at the two observation times. The sign
conditions concern this specified mass-action model and do not by
themselves establish the mechanism in mammalian EMT.
\section{Extinction, limiting composition and equilibria of finite phenotype-transition networks with uniform competition}\lbl{s:finite}

\subsection{The finite phenotype-transition model and its reaction network}

Consider the autonomous finite-bin readings of Figures~\ref{fig:villa}
and~\ref{fig:emt}, with phenotype densities $u_i$ and equations
\begin{equation}\label{eq:finitePhenotypeModel}
 \dot u=Au-d(\mathbf1^\top u)u,\qquad
 A=M+\operatorname{Diag}(r_i),\quad d>0,\quad
 u(0)\ge0,\quad u(0)\ne0.
\end{equation}
Here $M$ is a conservative Metzler transition matrix
($\mathbf1^\top M=0$), $r_i$ are signed net proliferation rates and
$N=\mathbf1^\top u$ is the total density. The elementary reactions
realizing these equations are $U_i\to U_j$ with rate $M_{ji}u_i$
for $i\ne j$ and $M_{ji}>0$, $U_i\to2U_i$ and $U_i\to0$
with rates $\nu_i u_i$ and $\mu_i u_i$, where $\nu_i-\mu_i=r_i$,
$2U_i\to U_i$ with rate $du_i^2$, and $U_i+U_j\to U_j$
with rate $du_iu_j$ for $i\ne j$. Thus uniform competition acts
on every phenotype with the same per-cell rate $dN$.
For $n$ phenotypes, let $e_i$ denote the $i$th unit column and let
$\mathcal E=\{(i,j):i\ne j,\ M_{ji}>0\}$. With a fixed ordering of
$\mathcal E$ and of the ordered pairs $i\ne j$, the stoichiometric
matrix and its ordered rate blocks are
\[
\begin{aligned}
\Gamma={}&\big[(e_j-e_i)_{(i,j)\in\mathcal E}\mid I_n\mid -I_n
 \mid -I_n\mid (-e_i)_{i\ne j}\big],\\
v={}&\big((M_{ji}u_i)_{(i,j)\in\mathcal E},(\nu_i u_i)_i,
 (\mu_i u_i)_i,(du_i^2)_i,(du_i u_j)_{i\ne j}\big)^\top.
\end{aligned}
\]
The repeated removal columns correspond to separate elementary reactions.

\begin{figure}[htbp]
\centering
\begin{tikzpicture}[>=stealth, x=1cm,y=1cm,
 state/.style={draw,rounded corners,minimum width=1.35cm,minimum height=0.8cm,align=center}]
\node[state,fill=blue!8] (u1) at (0,0) {$U_1$};
\node[state] (u2) at (3.4,0) {$U_2$};
\node[state,fill=blue!8] (u3) at (6.8,0) {$U_3$};
\draw[->,linarr] (u1) -- node[above] {$a$} (u2);
\draw[->,linarr] (u2) -- node[above] {$b$} (u3);
\node[above=5pt] at (u1.north) {$r_1=\ell+a$};
\node[above=5pt] at (u2.north) {$r_2=\ell-\delta+b$};
\node[above=5pt] at (u3.north) {$r_3=\ell$};
\node[below=4pt] at (u1.south) {$s_1=\ell$};
\node[below=4pt] at (u2.south) {$s_2=\ell-\delta$};
\node[below=4pt] at (u3.south) {$s_3=\ell$};
\end{tikzpicture}
\caption{Three-phenotype transition chain with $a,b>0$ and
$\delta\ge0$. The arrows show the linear phenotype transitions;
$r_i$ are the net proliferation rates before transition losses and
$s_i$ are the spectral abscissae of the singleton diagonal blocks.
Uniform competition at rate $dN$ per cell acts on all three species.
For $\delta>0$ the two blue blocks have maximal spectral abscissa,
with a subcritical block between them. For $\delta=0$ all three
blocks have the same spectral abscissa.}
\label{fig:finitePhenotypeChain}
\end{figure}
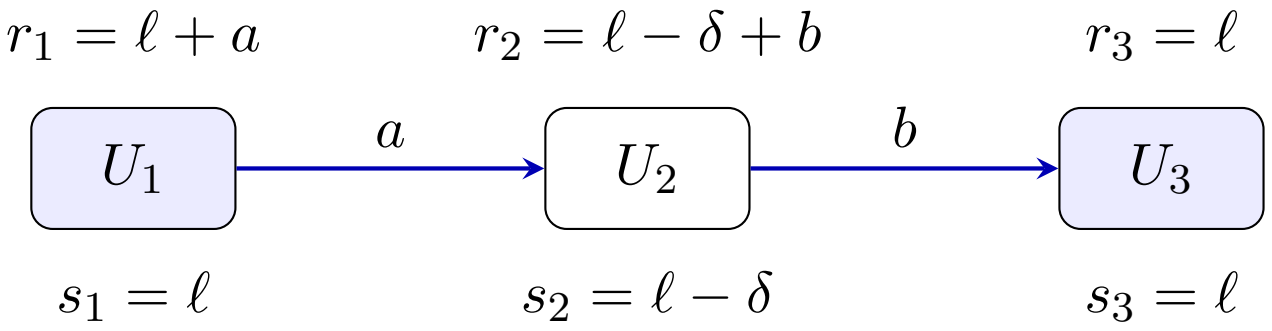

The condensation graph is obtained by contracting each strongly
connected component of the transition graph to a single vertex;
it is a directed acyclic graph. Each vertex $I$ corresponds to an
irreducible diagonal block $A_{II}$ (possibly a singleton), with
spectral abscissa $s_I=s(A_{II})$. The reachable blocks and the
number of maximal-abscissa blocks on a path determine both the
extinction threshold and the critical decay coefficient.
\beL[Uniform crowding separates phenotype composition from population size][][PhenotypeNormalization]
\label{p:PhenotypeNormalization}
\label{p:EMT}
\label{p:norm}
For a nonnegative vector or density $u$, let $N=\mathfrak m(u)>0$
be its mass (sum or integral). Suppose
\begin{equation}\label{eq:PhenotypeCommon}
 \dot u=\mathcal L(t,q)u-c(t,q)Nu,\qquad q=u/N,
\end{equation}
where $\mathcal L(t,q)$ is linear for fixed $(t,q)$, $c(t,q)\geq0$,
and neither depends on $N$. Assume well-defined mass derivatives,
locally integrable $g(t,q)=\mathfrak m(\mathcal L(t,q)q)$ and $c(t,q)$
along solutions, and uniqueness of the normalized evolution. Then
\begin{equation}\label{eq:PhenotypeNormalized}
 \dot q=\mathcal L(t,q)q-g(t,q)q,\qquad
 \dot N=g(t,q)N-c(t,q)N^2.
\end{equation}
With $G(t)=\int_0^t g(r,q(r))\,dr$, one has
\begin{equation}\label{eq:PhenotypeMass}
 N(t)=\frac{N(0)e^{G(t)}}{1+N(0)\int_0^t c(r,q(r))e^{G(r)}\,dr}.
\end{equation}
In particular $q$ is independent of the initial mass and of the
crowding coefficient, provided changing that coefficient leaves
$\mathcal L$ unchanged. If $\mathcal L=\mathcal L(t)$ and $c=c(t)$
are prescribed, let $z$ solve the linear equation with the same
initial data, with mass $M(t)=\mathfrak m(z(t))>0$. Then
\begin{equation}\label{eq:PhenotypeLinear}
 q(t)=z(t)/M(t),\qquad
 u(t)=\frac{z(t)}{1+\int_0^t c(r)M(r)\,dr}.
\end{equation}
\eeL
\begin{proof}
Apply $\mathfrak m$ to \eqref{eq:PhenotypeCommon} and differentiate
$u=Nq$ to obtain \eqref{eq:PhenotypeNormalized}. The scalar equation
for $1/N$ gives \eqref{eq:PhenotypeMass}. When the coefficients are
prescribed, differentiating $z/M$ gives the normalized equation,
and $M(t)=N(0)e^{G(t)}$; substitution proves \eqref{eq:PhenotypeLinear}.
\end{proof}
For \eqref{eq:finitePhenotypeModel}, $\mathcal L=A$ and $c=d$.
The continuous EMT and Villa models and the entropy-dependent extension
below also satisfy this normalization identity under their stated hypotheses.

\subsection{Siphons, spectral thresholds, limiting compositions and equilibria}
\beT[Equilibria, extinction, limiting composition and treatment thresholds in finite phenotype-transition networks][][FiniteSpectral]
\label{p:EMText}
\label{p:EMTred}
\label{p:FiniteEq}
\label{p:FiniteChain}
\label{p:FiniteTreatment}
\label{p:EMTpartition}
Consider \eqref{eq:finitePhenotypeModel} with $n$ phenotypes and the transition graph defined above.
\begin{enumerate}
\item \textbf{Siphons and buffering.} \label{it:FiniteStructure}
For the reaction representation of \eqref{eq:finitePhenotypeModel}, a
nonempty species set $\Sigma$ is a siphon if and only if no transition
of positive rate enters $\Sigma$ from its complement. The minimal siphons
are the source strongly connected components of the transition graph.
For every nonempty species set $\mathcal M$ the localization index is
$\lambda_{\rm OM}(\mathcal M)=n-|\mathcal M|$; hence only the empty set
and the full species set have zero index.

\item \textbf{Reachable spectral blocks and asymptotic regimes.} \label{it:FiniteAsymptotics}
Let $\mathcal A$ be the set of coordinates reachable from the support
of $u(0)$ in the directed graph of $M$ (including the initial support),
and put $\lambda=s(A_{\mathcal A\mathcal A})$.
\begin{enumerate}
\item The solution is
\[
 u(t)=\frac{e^{At}u(0)}{1+d\int_0^t\mathbf1^\top e^{As}u(0)\,ds}.
\]
There exist an integer $j\ge0$, a scalar $c>0$ and a nonnegative vector
$w$ with $\mathbf1^\top w=1$, supported on $\mathcal A$, such that
\begin{equation}\label{eq:EMTredAsymp}
 t^{-j}e^{-\lambda t}e^{At}u(0)\longrightarrow cw,
 \qquad Aw=\lambda w.
\end{equation}
The integer $j$ is determined by the condensation graph of the reachable
matrix: $j+1$ is the largest number of diagonal blocks of spectral
abscissa $\lambda$ along a directed block path (including paths consisting
of one block). Blocks of smaller spectral abscissa may occur between them.
The following three regions exhaust the parameter and initial-support
space. In all three, the normalized composition converges to $w$.
\begin{center}
\small
\begin{tabular}{p{0.14\linewidth}p{0.34\linewidth}p{0.40\linewidth}}
\toprule
Region & Total population $N=\mathbf1^\top u$ & Vector asymptotic\\
\midrule
$\lambda<0$ & $N(t)\sim ct^je^{\lambda t}/H_\infty$ &
$t^{-j}e^{-\lambda t}u(t)\to cw/H_\infty$\\
$\lambda=0$ & $N(t)\sim (j+1)/(dt)$ &
$t u(t)\to (j+1)w/d$\\
$\lambda>0$ & $N(t)\to\lambda/d$ &
$u(t)\to\lambda w/d$\\
\bottomrule
\end{tabular}
\end{center}
Here $H_\infty=1+d\int_0^\infty\mathbf1^\top e^{As}u(0)\,ds$
when $\lambda<0$. For each reachable block $I$, let $k_I$ be the
maximum number of blocks of spectral abscissa $\lambda$ along a path
ending at $I$, allowing the one-block path. Then $w_I\gg0$ precisely
when $k_I=j+1$; otherwise $w_I=0$.
\item If $A$ is irreducible, then $\lambda=s(A)$, $j=0$ and $w\gg0$
is the normalized right Perron vector. In particular the positive
equilibrium is unique whenever it exists, and all nonzero initial
populations converge to it when $\lambda>0$.
\end{enumerate}
At criticality $d\lim_{t\to\infty}tN(t)=j+1$ is an integer determined
by the reachable graph. In the reducible case the limiting composition
can depend on the initial support and on the initial proportions, and
$\lambda$ governs only the solutions issued from that support: for
$A=\operatorname{diag}(-1,1)$ and $u(0)=(1,0)^\top$ one has
$\lambda=-1$ and extinction, while the origin is unstable. Stability of
the origin in the whole nonnegative orthant is governed by $s(A)$, which
equals $\lambda$ exactly when every block is reachable.
Assume $A$ irreducible for the assertions that follow, so that
$\lambda=s(A)$.
The convergence of $u/N$ is then exponential. The
origin is locally exponentially stable for $\lambda<0$, globally
asymptotically stable for $\lambda=0$, and unstable for $\lambda>0$.
For $\lambda>0$ the positive equilibrium is locally exponentially stable
and attracts every nonzero population exponentially. Moreover
$\lambda=\sum_i r_i w_i$, so nonnegative net growth rates with at least
one strictly positive rate imply $\lambda>0$ in this irreducible case.

\item \textbf{Equilibrium simplices.} \label{it:FiniteEq}
Fix $\lambda>0$. Call a block
$I$ admissible at $\lambda$ if $s_I=\lambda$ and every distinct block
$J$ reachable from $I$ satisfies $s_J<\lambda$.
For each admissible block $I$ there is a unique nonnegative eigenvector
$w^{(I)}$ of $A$ at $\lambda$, normalized by
$\mathbf1^\top w^{(I)}=1$, whose support is exactly the union of $I$
and its downstream blocks. All equilibria of total density $\lambda/d$
are precisely
\[
 u^*=\frac{\lambda}{d}\sum_{I}\theta_I w^{(I)},
 \qquad \theta_I\ge0,\quad \sum_I\theta_I=1,
\]
where the sum ranges over the admissible blocks at $\lambda$.
In particular such equilibria exist exactly when there is an
admissible block at $\lambda$. They form a simplex of dimension one
less than the number of these blocks. The zero equilibrium and these
simplices, for the distinct positive block abscissae, exhaust the
nonnegative equilibria.

\item \textbf{Treatment thresholds.} \label{it:FiniteTreatment}
Let treatment change the net growth rates $r_i=r_i(D)$, with $M$ fixed. For a fixed nonzero initial
support let $\mathcal A$ be its reachable set. Then the extinction
threshold is $\lambda(D)=s(A_{\mathcal A\mathcal A}(D))=0$.
\begin{enumerate}
\item For differentiable rates, on each reachable block $I$,
choose left and right positive Perron vectors with $\pi_I^\top w_I=1$.
The block abscissa satisfies
\[
 s_I'(D)=\sum_{i\in I}\pi_i w_i r_i'(D).
\]
Consequently $\lambda(D)=\max_{I\subset\mathcal A}s_I(D)$ is
nonincreasing when every $r_i$ is nonincreasing. It is strictly
decreasing if all rates are nonincreasing and at least one rate in
each reachable block is strictly decreasing. At any treatment value
where the block functions are differentiable, the right and left
derivatives of $\lambda$ are respectively the maximum and minimum
of $s_I'(D)$ over blocks attaining $\lambda(D)$.
\item Choose $\gamma>0$ such that $r_i+\gamma\ge0$ on $\mathcal A$,
and put
\[
 V=\gamma I-M_{\mathcal A\mathcal A},\qquad
 F=\operatorname{Diag}(r_i+\gamma)_{i\in\mathcal A},\qquad
 R_{\mathcal A}=\rho(FV^{-1}).
\]
Then the signs of $\lambda$ and $R_{\mathcal A}-1$ agree.
The numerical reproduction number depends on the splitting,
while its threshold does not.
\end{enumerate}

\end{enumerate}
\eeT
\begin{proof}
\smallskip
\noindent\textit{Part 1.} Proliferation requires the proliferating phenotype, and removal creates
no species. Thus only incoming transitions can violate the siphon
condition. Every predecessor-closed set contains a source component;
each source component is itself predecessor-closed. For any nonempty
$\mathcal M$, choose $i\in\mathcal M$. The output completion contains
$-e_i$ from $du_i^2$ and $-e_j$ from each separate rate $du_j u_i$ for
$j\ne i$. These columns span $\mathbb R^n$, so \eqref{eq:OM} gives
$\lambda_{\rm OM}(\mathcal M)=n-|\mathcal M|$. This uses the elementary
competition reactions, not a new aggregated reaction representation.

\smallskip
\noindent\textit{Part 2.} The solution formula is \eqref{eq:PhenotypeLinear} with $z=e^{At}u(0)$ and $c=d$.
The reachable set is forward invariant, and the linear positive
semigroup has strictly positive coordinates on it for every $t>0$
(as follows by expanding the exponential after a diagonal shift).
Put its matrix in Frobenius block triangular form. Each irreducible
diagonal block, including singletons, has a real simple Perron root
and all its other eigenvalues have strictly smaller real part.
Consequently the only eigenvalue of the reachable matrix on the
line $\operatorname{Re}z=\lambda$ is $\lambda$. At least one block
with spectral abscissa $\lambda$ is populated at any positive time,
and its autonomous positive semigroup provides a positive lower bound
of order $e^{\lambda t}$ for that block's solution. Hence the coefficient
of the leading exponential in the Jordan expansion of the reachable
solution is nonzero. Its highest polynomial power $j$ has a nonzero
nonnegative coefficient vector by positivity of the solution.
The leading Jordan coefficient is an eigenvector at $\lambda$;
normalizing it gives \eqref{eq:EMTredAsymp}.
To determine $j$, start the linear solution at any positive time, when
all reachable coordinates are positive. For real $\zeta>\lambda$, its
Laplace transform is the resolvent applied to this vector. Block triangular
substitution writes it as a sum over directed block paths of products of
diagonal resolvents $(\zeta I-A_{ii})^{-1}$ and off-diagonal coupling blocks.
A critical diagonal block has a simple pole at $\lambda$ with strictly
positive Perron residue; a subcritical block has a finite strictly positive
resolvent there (including the singleton case). Each nonzero coupling block
is nonnegative. Thus a path with $k$ critical blocks contributes a pole
of order $k$ with a nonzero nonnegative leading coefficient. Positive
initial coordinates on every reachable block ensure that paths can start
at every such block. No terms of maximal pole order can cancel, so the
largest pole order is precisely the largest count of critical blocks along
a path. The transform of $t^je^{\lambda t}$ has pole order $j+1$, giving
the claimed graph characterization. Restricting the same path expansion
to the block row $I$ gives a pole of order $k_I$ if $k_I\ge1$, with a
strictly positive leading vector on that block: the leftmost diagonal
resolvent factor in each maximal path product has a strictly positive
residue or value at $\lambda$. If $k_I=0$, all paths ending there have
strictly smaller spectral abscissa. Thus the leading coefficient of
the block solution at the scale $t^je^{\lambda t}$ is strictly positive
exactly for $k_I=j+1$.
If $\lambda<0$ the integral in the denominator of the solution
converges; if $\lambda=0$ it is asymptotic to $ct^{j+1}/(j+1)$;
if $\lambda>0$ it is asymptotic to $ct^je^{\lambda t}/\lambda$.
Substitution proves all three conclusions of subitem (a).
For subitem (b), the Perron eigenvalue of an irreducible Metzler matrix
is simple and dominant, so $j=0$ and $w\gg0$. A positive equilibrium
must be a positive eigenvector of $A$ with eigenvalue
$d\mathbf1^\top u$, so its uniqueness follows from Perron theory.
In the irreducible case the simple dominant Perron eigenvalue gives
exponential convergence of the normalized trajectory. For $\lambda>0$
the exact solution formula gives exponential convergence of the mass.
The normalized Jacobian on the simplex has the nonprincipal eigenvalues
of $A$ shifted by $-\lambda$; the mass eigenvalue is $-\lambda$.
For $\lambda\le0$ the semigroup is bounded, so the exact solution gives
stability of the origin, with exponential decay if $\lambda<0$.
For $\lambda>0$ its linearization is $A$, which has a positive eigenvalue.
Multiplication of $Aw=\lambda w$ by $\mathbf1^\top$ gives the growth identity.

\smallskip
\noindent\textit{Part 3.} A nonzero equilibrium has $Aw=\lambda w$, where
$w=u^*/N^*$ and $\lambda=dN^*>0$. For a block $J$ the equation is
\[
 (\lambda I-A_{JJ})w_J=\sum_{I\to J} A_{JI}w_I.
\]
Here the sum is over direct predecessor blocks. A block meeting the
support of a nonnegative eigenvector is strictly positive, by
irreducibility of its diagonal block and nonnegativity of the incoming
terms. Its descendants are also strictly positive. If $\pi_J\gg0$
is the left Perron vector of $A_{JJ}$, multiplication gives
\[
 (\lambda-s_J)\pi_J^\top w_J
   =\sum_{I\to J}\pi_J^\top A_{JI}w_I.
\]
Thus a source block of the support has $s_J=\lambda$, and every
other block in the support has $s_J<\lambda$, since it receives a
nonzero input from a positive predecessor. Each source is therefore
admissible at $\lambda$.

Conversely, start with a positive Perron vector on any admissible
block $I$ and set all coordinates outside its descendants (and $I$
itself) to zero. On the descendants, solve the block equations in
topological order using the strictly positive inverses
$(\lambda I-A_{JJ})^{-1}$. This determines a strictly positive vector
on each descendant, uniquely up to the initial scalar factor on $I$.
Normalization gives $w^{(I)}$. Distinct admissible blocks cannot be
reachable from one another. Each $w^{(I)}$ is therefore zero on every
other admissible block. The normalized vectors are linearly independent.
Finally, specifying the Perron coefficients on the source blocks of
any nonnegative eigenvector determines all other coordinates by the
same block equations. Superposition and normalization give the stated
simplex representation. The equilibrium equation fixes the total
population at $\lambda/d$.

\smallskip
\noindent\textit{Part 4.} Each diagonal block is irreducible Metzler with a simple Perron
root; differentiating its eigenvalue equation gives the first formula.
The comparison and strict comparison properties of the Perron root
for irreducible Metzler matrices give the blockwise monotonicity.
Taking the maximum preserves strict decrease when each block
function strictly decreases. For the one-sided derivatives, expand
the finitely many active differentiable block functions at $D$;
all inactive blocks have a strictly positive gap at $D$ and do not
attain the maximum in a sufficiently small neighborhood. This gives
the claimed maximum and minimum of the active slopes.
The reachable set is closed under outgoing transitions, so its
transition matrix is conservative Metzler. Hence $V$ is a
nonsingular $M$-matrix and $A_{\mathcal A\mathcal A}=F-V$.
The next-generation spectral equivalence gives subitem (b).
\end{proof}

The reachable-block result identifies which of these equilibria is
selected from a given initial support when its maximal reachable
spectral abscissa is positive. In particular a block on which the
leading coefficient is positive must be downstream of a path with
$j+1$ maximal-abscissa blocks. The last maximal-abscissa block of such
a path is admissible at $\lambda$ within the full graph, since the
reachable set is closed under descendants and any additional block
of abscissa at least $\lambda$ would contradict maximality.

\medskip
\noindent\textbf{Example: the three-phenotype transition chain.}
For the network of Figure~\ref{fig:finitePhenotypeChain}, let
$u(0)\ne0$ and let $i_0$ be the smallest index with $u_{i_0}(0)>0$.
The maximal reachable spectral abscissa is $\ell$, and the following
integers $m=j+1$ give the critical decay coefficient:
\begin{center}
\small
\begin{tabular}{lccc}
\toprule
 & $i_0=1$ & $i_0=2$ & $i_0=3$\\
\midrule
$\delta>0$ & $2$ & $1$ & $1$\\
$\delta=0$ & $3$ & $2$ & $1$\\
\bottomrule
\end{tabular}
\end{center}
In every case $u/N\to e_3$, where $e_3$ is the third coordinate vector.
For $\ell<0$, the total density is asymptotic to a positive constant
times $t^{m-1}e^{\ell t}$; for $\ell=0$,
$tu(t)\to me_3/d$; for $\ell>0$, $u(t)\to\ell e_3/d$.
In particular the chain with $\delta>0$ and $i_0=1$ has critical decay
$N(t)\sim2/(dt)$ even though the two critical blocks are separated by
a strictly subcritical block.
The linear matrix is
\[
 A=\begin{pmatrix}
 \ell&0&0\\ a&\ell-\delta&0\\0&b&\ell
 \end{pmatrix}.
\]
Every nonzero initial support reaches block 3; counting maximal-abscissa
blocks in the reachable chain gives the displayed table. Block 3 is the
only block attaining the largest count, so Theorem~\ref{t:FiniteSpectral}, part~\ref{it:FiniteAsymptotics}
gives $w=e_3$ and the three population regimes.
For example, for $u(0)=e_1$ and $\delta>0$ the linear solution is
\[
 e^{At}e_1=e^{\ell t}
 \begin{pmatrix}
 1\\[2pt] a(1-e^{-\delta t})/\delta\\[2pt]
 \dfrac{ab}{\delta}\left(t-\dfrac{1-e^{-\delta t}}{\delta}\right)
 \end{pmatrix}.
\]
For $\delta=0$ the vector in parentheses becomes
$(1,at,abt^2/2)^\top$. Dividing by the scalar denominator of
Theorem~\ref{t:FiniteSpectral}, part~\ref{it:FiniteAsymptotics} gives the critical coefficients directly.
More generally, a directed chain of $m$ singleton blocks with equal
spectral abscissae zero, positive forward transition rates and
initial population in the first block realizes $N(t)\sim m/(dt)$.
Thus every positive integer critical coefficient $m/d$ is realizable
in a finite phenotype-transition network.

If the irreducible transition matrix also varies with treatment,
the additional derivative term is $\pi^\top M'(D)w$.
For a reducible matrix the corresponding block formula holds as long
as the block structure and reachable set are fixed. Signed net growth rates, for example after including linear treatment-induced mortality, permit an extinction threshold.

These results concern fixed-coefficient discretizations with uniform
competition. Multiple intracellular attractors can correspond to
several phenotype states, while fixed irreducible linear transitions
and uniform competition yield a unique positive population equilibrium
when $s(A)>0$. The equilibrium simplices of Theorem~\ref{t:FiniteSpectral}, part~\ref{it:FiniteEq}
show how reducibility changes this conclusion. Phenotype-dependent
competition or population-dependent transition rates require a different
analysis; the entropy-dependent transition model in \S\ref{s:emt} provides an
example with multiple strictly positive population equilibria.
\section{Guilberteau's EMT model and its entropy-dependent extension: spectral thresholds, arbitrary multistability and Hopf bifurcations}\lbl{s:emt}

\subsection{The EMT population balance and its reaction-network representation}

EMT denotes movement along a spectrum from epithelial (E) through hybrid
(E/M) to mesenchymal (M) cell states; the reverse process is MET (mesenchymal–epithelial transition).
Guilberteau et al.\ \cite{Guilberteau2025} start from mutually regulating
miR-200 and ZEB equations driven by SNAIL. Their simulations display
hysteresis, multiple stable regulatory states, and the effects of
epigenetic-memory and biochemical noise. For larger population computations
they reduce the intracellular field to a one-dimensional trait $x$ coupled to
an input $S$.

Their population balance, Figure~\ref{fig:emt}, combines drift,
state-dependent growth, and mutation or epimutation. In the basic
simulations, $d$ is phenotype-independent and $M(y,z)=r(z)K(y-z)$, with a
normalized Gaussian kernel $K$. The paper uses this structure to compare
different growth rates of E, E/M, and M states, as well as different noise
amplitudes. Below we also consider an entropy-dependent variant of the population
balance, to distinguish the effects of common growth and mutation frequency.

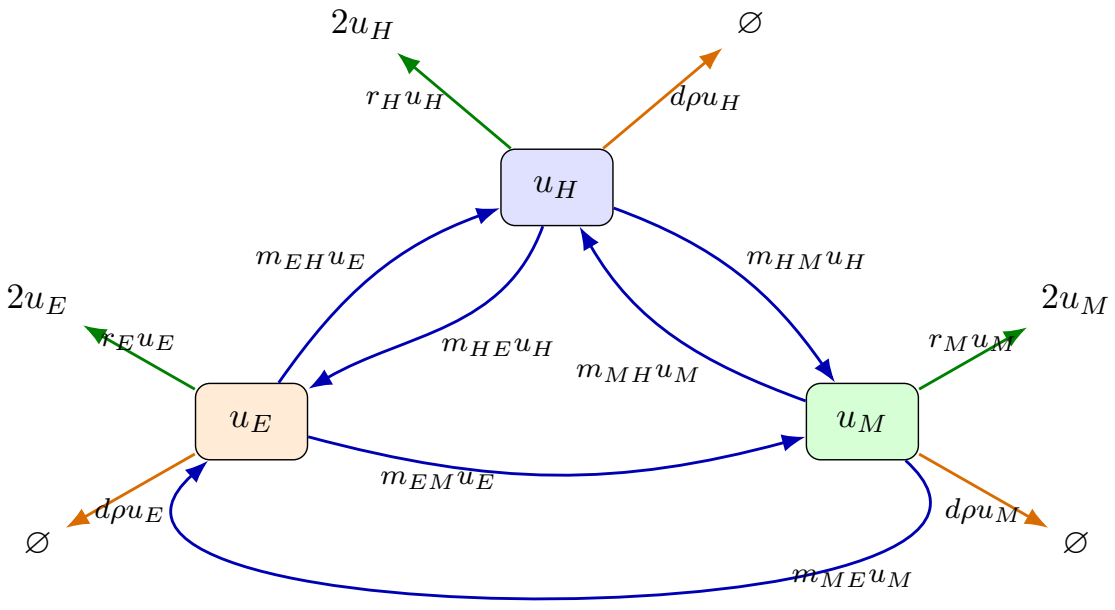
\beF[The EMT population balance of Guilberteau et al.\ and its three-state
reaction network]
\centering
\begin{minipage}[t]{0.44\linewidth}
\centering
\adjustbox{max width=\linewidth}{%
\begin{tikzpicture}[>=Latex,
  sp/.style={draw,rounded corners,minimum height=7.5mm,minimum width=11mm,
             font=\small},
  lab/.style={font=\scriptsize,inner sep=1.5pt}]
\node[sp,fill=orange!16] (E) at (0,0)   {$u_E$};
\node[sp,fill=blue!12]   (H) at (3,2.3) {$u_H$};
\node[sp,fill=green!16]  (M) at (6,0)   {$u_M$};
\node[font=\small] (iE) at (-2.1, 1.2) {$2u_E$};
\node[font=\small] (oE) at (-2.1,-1.2) {$\varnothing$};
\node[font=\small] (iH) at ( 1.1, 3.9) {$2u_H$};
\node[font=\small] (oH) at ( 4.9, 3.9) {$\varnothing$};
\node[font=\small] (iM) at ( 8.1, 1.2) {$2u_M$};
\node[font=\small] (oM) at ( 8.1,-1.2) {$\varnothing$};
\draw[->,thick,draw=green!50!black] (E)--node[above,lab]{$r_Eu_E$}(iE);
\draw[->,thick,draw=orange!85!black] (E)--node[below,lab]{$d\rho u_E$}(oE);
\draw[->,thick,draw=green!50!black] (H)--node[left,lab]{$r_Hu_H$}(iH);
\draw[->,thick,draw=orange!85!black] (H)--node[right,lab]{$d\rho u_H$}(oH);
\draw[->,thick,draw=green!50!black] (M)--node[above,lab]{$r_Mu_M$}(iM);
\draw[->,thick,draw=orange!85!black] (M)--node[below,lab]{$d\rho u_M$}(oM);
\draw[->,linarr] (E) to[out=55,in=200]  node[above left,lab]{$m_{EH}u_E$} (H);
\draw[->,linarr] (H) to[out=250,in=30]  node[pos=.55,below right,lab]{$m_{HE}u_H$} (E);
\draw[->,linarr] (H) to[out=-20,in=125] node[above right,lab]{$m_{HM}u_H$} (M);
\draw[->,linarr] (M) to[out=160,in=-60] node[pos=.35,below left,lab]{$m_{MH}u_M$} (H);
\draw[->,linarr] (E) to[out=-15,in=-165]
  node[pos=0.25,below,lab]{$m_{EM}u_E$} (M);
\draw[->,linarr] (M) to[out=-42,in=-138]
  node[pos=0.25,below,lab]{$m_{ME}u_M$} (E);
\end{tikzpicture}}

\smallskip
{\scriptsize Twelve edges for the twelve columns: three proliferation reactions, six
transitions, three crowding removals. With positive division rates and a full-support kernel, every
ordered pair of states carries an edge; no decay is omitted, since
$d\rho u_i$ is not linear in $u_i$ alone. Proliferation is $u_i\to2u_i$;
signed net growth requires a separate linear removal column.}
\end{minipage}\hfill
\begin{minipage}[t]{0.53\linewidth}
\centering
{\scriptsize\textbf{Stoichiometric matrix and rates} of the three-state
reading, $\dot x=\Gamma v(x)$, $x=(u_E,u_H,u_M)^\top$,
$\rho=u_E+u_H+u_M$; the three reversible transition pairs first, then the
proliferation reactions and the crowding removals.}

\smallskip
\adjustbox{max width=\linewidth}{$\scriptstyle
\Gamma=\begin{array}{r|rr|rr|rr|rrr|rrr}
&m_{EH}u_E&m_{HE}u_H&m_{HM}u_H&m_{MH}u_M&m_{EM}u_E&m_{ME}u_M
&r_Eu_E&r_Hu_H&r_Mu_M
&d\rho u_E&d\rho u_H&d\rho u_M\\\hline
u_E&-1& 1& 0& 0&-1& 1& 1& 0& 0&-1& 0& 0\\
u_H& 1&-1&-1& 1& 0& 0& 0& 1& 0& 0&-1& 0\\
u_M& 0& 0& 1&-1& 1&-1& 0& 0& 1& 0& 0&-1
\end{array}$}

\smallskip
{\scriptsize Each transition coefficient $m_{ij}$ is the sum of the
epimutation rate from $i$ to $j$ (a discretization of $r_iK(y_j-y_i)$) and, for neighbouring states, the drift
flux of $\nabla_y\cdot(Fu)$: these have the same column and merge into one.
The three crowding columns carry the same factor $d\rho$, which is why it
cancels from the normalized composition.}
\end{minipage}
\caption[The EMT population balance of Guilberteau et al.]{Three-state
reaction-network representation of the EMT population balance of
\cite{Guilberteau2025}, with epithelial, hybrid and mesenchymal classes
$u_E$, $u_H$ and $u_M$.}\lbl{fig:emt}
\eeF

The continuous population balance of \cite{Guilberteau2025} is
\[
 \begin{aligned}
 \partial_tu+\nabla_y\cdot(F(y)u)&=(r(y)-d\rho)u+\mathcal Ku,
 &\rho(t)&=\int u(t,y)\,\mathrm{d}y,\\
 (\mathcal Ku)(y)&=\int M(y,z)u(z)\,\mathrm{d}z
                    -u(y)\int M(z,y)\,\mathrm{d}z,
 &M(y,z)&=r(z)K(y-z),
 \end{aligned}
\]
with $K$ a normalized Gaussian kernel and $d$ phenotype-independent in the
basic simulations.

Let $\mathcal S=\{E,H,M\}$ denote the three phenotype classes of
Figure~\ref{fig:emt}, and let $L$ be the conservative Metzler transition
matrix, with $L_{ji}=m_{ij}$ for $j\ne i$. To allow treatment-induced
extinction, include linear death reactions $u_i\to\varnothing$ with
rates $\delta_i u_i$, $\delta_i\ge0$. The finite-state equations are
\begin{equation}\label{eq:EMTfinite}
 \dot u=Au-d(\mathbf1^\top u)u,\qquad
 A=L+\operatorname{Diag}(r_i-\delta_i),\qquad d>0.
\end{equation}
Here $r_i\ge0$ are division rates; the mutation coefficients remain
nonnegative and may depend on the division rates, not on the signed
net growth rates $r_i-\delta_i$. The original finite-state model
corresponds to $\delta_i=0$. Each additional death reaction has its
own stoichiometric column $-e_i$. Thus the full stoichiometric matrix
with linear deaths is obtained by adjoining $-I_3$ to the matrix of
Figure~\ref{fig:emt}, with rates $\delta_i u_i$ (zero-rate reactions
are deleted).
The finite-state model is \eqref{eq:finitePhenotypeModel} with net
proliferation rates $r_i-\delta_i$. Theorem~\ref{t:FiniteSpectral} gives
its spectral partition, equilibria and siphons. In the reaction representation of Figure~\ref{fig:emt}, the output completion of every nonempty set contains all three crowding columns, since each rate $d\rho u_i$ depends on every phenotype. Hence its localization index is also $3-|\mathcal M|$ for each nonempty species set $\mathcal M$.
For the continuous balance, Lemma~\ref{l:PhenotypeNormalization} gives
the following normalization, assuming conservative transport and mutation
and coefficients independent of total density and $d$.
Assume conservative mutation $\int\mathcal Ku\,\mathrm{d}y=0$, no boundary
loss, and that $F$, $r$, and $M$ are independent of $\rho$ and $d$. If
$q=u/\rho$ and $\rho(0)>0$, then
\begin{equation}\label{eq:EMTnorm}
 \begin{aligned}
 \partial_tq+\nabla_y\cdot(Fq)
   &=(r-\langle r\rangle_q)q+\mathcal Kq,\\
 \dot\rho&=\rho\langle r\rangle_q-d\rho^2.
 \end{aligned}
\end{equation}
Thus $q$, its E/E--M/M fractions and normalized moments are insensitive to
$d$ for identical normalized initial data. The same cancellation holds
in \eqref{eq:EMTfinite}, with net growth $r_i-\delta_i$.
There is a distinction between two types of insensitivity in the same model: the normalized
composition is invariant under changes of $d$ along trajectories, whereas
the original three-state reaction representation has no proper nonempty
OM buffer. At a positive equilibrium $u^*=\lambda w/d$, all absolute
phenotype densities vary with $d$.
In an entropy-dependent variant of the population balance,
$E(q)=-\int q\log q$ is a heterogeneity statistic, the growth $r(E)$
is common to all phenotypes, $d(E)=r(E)/K_c$, and the transition rate
has the form $M(y,z;E)=r(E)K(y-z)$. Under normalization of the kernel,
the equations of Figure~\ref{fig:emt} become
\begin{equation}\label{eq:entropy}
 \begin{aligned}
 \partial_tq+\nabla\cdot(Fq)&=r(E(q))(K*q-q),\\
 \dot\rho&=r(E(q))\rho\left(1-\rho/K_c\right).
 \end{aligned}
\end{equation}
By Lemma~\ref{l:PhenotypeNormalization}, these equations follow
with $g=r(E(q))$ and $c=r(E(q))/K_c$. This assumes a mass-preserving
convolution (for instance on $\R$); on a bounded phenotype domain
use the corresponding conservative integral operator. The dependence on $r(E)$
that remains is through the mutation frequency. If the mutation frequency
is fixed independently of $r$, the composition is insensitive to the
common growth function along trajectories.
For a finite-state analogue with $n\ge2$ states let $q$ belong to the probability simplex,
$E(q)=-\sum_i q_i\log q_i$ (with $0\log0=0$), let $D$ be a
conservative Metzler matrix of phenotype transitions independent of
division, and let $K$ be a strictly positive column-stochastic matrix.
The composition equation and total-population equation are
\begin{equation}\label{eq:EMTentropyfinite}
 \dot q=Dq+r(E(q))(K-I)q,\qquad
 \dot\rho=r(E(q))\rho(1-\rho/K_c).
\end{equation}
Here $D$ represents an additional conservative redistribution of cells.
For $\rho>0$, the corresponding equations in the original densities
are $\dot u=Du+r(E(u/\rho))(K-I)u+r(E(u/\rho))(1-\rho/K_c)u$.
The columns in Figure~\ref{fig:emt} apply, with transition rates
$(D_{ji}+r(E(q))K_{ji})u_i$ for $j\ne i$, proliferation rates
$r(E(q))u_i$, and crowding rates $r(E(q))\rho u_i/K_c$.
The rates extend continuously by zero at $u=0$ when $r$ is bounded.
In the following theorem $r$ is a positive continuously differentiable
function on the entropy interval $[0,\log n]$; hence it is bounded
above and away from zero. The simplex is invariant, and all its solutions are strictly positive
for $t>0$, by positivity of $K$ and the positive lower bound on $r$.
Existence follows from continuity and compactness of the simplex;
uniqueness follows from the Osgood modulus $C h(1+|\log h|)$ of
$E$ and hence of the composition vector field near its boundary.

\subsection{Equilibria, global convergence, multistability and Hopf bifurcations under entropy-dependent growth}
\beT[Equilibria, global convergence, multistability and Hopf bifurcations in entropy-dependent phenotype-transition models][][EMTentropyMult]
\label{p:EMTentropy}
\label{p:EMTentropyStab}
\label{t:EMTentropyHopf}
Consider the entropy-dependent systems \eqref{eq:entropy} and \eqref{eq:EMTentropyfinite} with $K_c>0$ and positive initial total population. For the finite-state model take $n\ge2$ and the positive $C^1$ growth function and transition matrices specified above; the Hopf part requires smooth growth functions and $n=3$. The entropy interval $[0,\log n]$ and the bounds it yields concern \eqref{eq:EMTentropyfinite} only: the differential entropy of \eqref{eq:entropy} may be negative, unbounded or undefined. For the continuous model the assertions are therefore conditional on a given global solution along which $E(q(t))$ is finite, with $r$ positive and continuously differentiable on its attained range; they assert no well-posedness for \eqref{eq:entropy}.
\begin{enumerate}
\item \textbf{Total population and normalization.} \label{it:EMTentropyMass}
Assume $r(E(q(t)))\ge0$ along a global solution of either composition equation, with the drift field in \eqref{eq:entropy} prescribed independently of $K_c$ and $\rho(0)$. Put
$H(t)=\int_0^t r(E(q(s)))\,\mathrm ds$. Then
\[
 \rho(t)=\frac{K_c}{1+(K_c/\rho(0)-1)e^{-H(t)}}.
\]
If $H(t)\to\infty$, then $\rho(t)\to K_c$; if $H(t)\to H_\infty<\infty$,
the same formula with $H_\infty$ gives the limiting population.
If $r(E(q(t)))\ge r_->0$, convergence to $K_c$ is exponential.
If the normalized evolution is unique, its composition is independent
of $K_c$ and $\rho(0)$ given its initial condition.

\item \textbf{Equilibrium selection, convergence and multistability.} \label{it:EMTentropyEquilibria}
For the $n$-state system \eqref{eq:EMTentropyfinite}, let $w(a)$
be the normalized stationary vector of $D+a(K-I)$, $a>0$.
\begin{enumerate}
\item Positive population equilibria are in bijection with the solutions
$a>0$ of
\begin{equation}\label{eq:EMTentropyfix}
 a=r(E(w(a))).
\end{equation}
Their total density is $K_c$ and their normalized composition is $w(a)$.
\item If $D$ and $K$ have a common stationary probability vector $\pi\gg0$,
i.e. $D\pi=0$ and $K\pi=\pi$, there is a unique positive population
equilibrium $K_c\pi$, which attracts every nonzero population
exponentially.
\item For $D=\kappa(w_0\mathbf1^\top-I)$ and $K=\pi\mathbf1^\top$,
where $w_0\gg0$ is a probability vector, $\pi=\mathbf1/n$, $w_0\ne\pi$ and $\kappa>0$,
every trajectory with positive initial total population converges to a
single positive equilibrium, for every positive $C^1$ function $r$.
If $r$ is nonincreasing, this equilibrium is unique and globally
exponentially attracting (with constants allowed to depend on the initial
state).
\item For every integer $m\ge1$, there are matrices of the rank-one form in subitem (c) and a smooth
positive, strictly increasing function $r$ for which
\eqref{eq:EMTentropyfinite} has exactly $2m-1$ positive population
equilibria, of which $m$ are locally exponentially stable and the other
$m-1$ are unstable. All these equilibria have total density $K_c$.
\end{enumerate}

\item \textbf{Composition Jacobian and stability.} \label{it:EMTentropyStab}
In \eqref{eq:EMTentropyfinite}, let $a_*>0$ solve
\eqref{eq:EMTentropyfix}, and write $q_*=w(a_*)$.
Let $Z=\{z:\mathbf1^\top z=0\}$ and define
\[
 B=\left.(D+a_*(K-I))\right|_Z,\qquad
 v=(K-I)q_*,\qquad
 g=\left.D E(q_*)\right|_Z,
 \qquad \mathcal H(a)=a-r(E(w(a))).
\]
Here $g$ is the row differential of entropy on $Z$. Put
$\zeta=r'(E(q_*))$. The composition Jacobian on the zero-sum
space $Z$ is $J_q=B+\zeta vg$ and satisfies
\begin{equation}\label{eq:EMTentropyStab}
 \det J_q=\det B\,\mathcal H'(a_*),\qquad
 \operatorname{tr}J_q=\operatorname{tr}B+\zeta gv.
\end{equation}
In every dimension, $\mathcal H'(a_*)=0$ gives a zero composition
eigenvalue, and $\mathcal H'(a_*)<0$ gives a positive real eigenvalue.
For $n=2$, local exponential stability is equivalent to
$\mathcal H'(a_*)>0$. For $n=3$, $K_cq_*$ is locally exponentially stable if and only if
$\mathcal H'(a_*)>0$ and $\operatorname{tr}B+\zeta gv<0$.
If $\mathcal H'(a_*)<0$, the equilibrium has a positive and a negative
composition eigenvalue and is unstable. If $\mathcal H'(a_*)>0$
and $\operatorname{tr}B+\zeta gv>0$, it is also unstable.
For $n=3$, a zero trace with $\mathcal H'(a_*)>0$ gives a pair of purely
imaginary composition eigenvalues.

\item \textbf{Hopf bifurcations in three states.} \label{it:EMTentropyHopf}
For $n=3$, fix $D,K$ as in \eqref{eq:EMTentropyfinite}, and fix $a_*>0$.
Set $q_*=w(a_*)$, $E_*=E(q_*)$, and define $B,v,g$ as in
part 3. Consider smooth positive strictly
increasing growth functions satisfying $r(E_*)=a_*$, so that
$q_*$ remains an equilibrium as the growth function varies.
\begin{enumerate}
\item A pair of nonzero purely imaginary composition eigenvalues is
possible in this class if and only if
\begin{equation}\label{eq:EMTHopfCriterion}
 gv>0,\qquad
 1+\zeta_H gB^{-1}v>0,
 \qquad \zeta_H=-\frac{\operatorname{tr}B}{gv}.
\end{equation}
In this case there exist smooth one-parameter families of such growth
functions giving a nondegenerate supercritical Hopf bifurcation, and
other families giving a nondegenerate subcritical Hopf bifurcation,
at $r'(E_*)=\zeta_H$. The eigenvalues cross from negative to positive
real part as $r'(E_*)$ increases. The periodic populations have
$\rho(t)=K_c$ identically and nonconstant phenotype proportions.
The supercritical periodic orbits are locally orbitally asymptotically
stable in the full population system.
\item The conditions \eqref{eq:EMTHopfCriterion} are attainable with
strictly positive rates for all six directed phenotype transitions,
both in $D$ and in $K-I$. For example, take
\begin{equation}\label{eq:EMTHopfExample}
 \begin{gathered}
 q_*=\tfrac17(4,2,1)^\top,\qquad a_*=1,\qquad
 v=\varepsilon(-8,11,-3)^\top,\qquad \varepsilon=1/100,\\
 G=q_*\mathbf1^\top-I+
 \begin{pmatrix}-2/3&4/3&0\\2/3&-4/3&0\\0&0&0\end{pmatrix},\\
 p=q_*+2v,\qquad K=\tfrac12(I+p\mathbf1^\top),\qquad
 D=G-(K-I).
 \end{gathered}
\end{equation}
The critical slope and the composition eigenvalues there are
\[
 \zeta_H=\frac{80}{\log 2},\qquad
 \lambda_\pm=\pm i\sqrt7.
\]
\end{enumerate}

\end{enumerate}
\eeT
\begin{proof}
\smallskip
\noindent\textit{Part 1.} Use \eqref{eq:PhenotypeMass} with $G=H$ and $c=H'/K_c$:
the denominator is $1+\rho(0)(e^{H(t)}-1)/K_c$.
The limiting statements and insensitivity follow.

\smallskip
\noindent\textit{Part 2 (subitems a--d).} For subitem (a), positivity of $K$ gives irreducibility of $D+a(K-I)$.
Its column sums vanish, so its unique normalized stationary vector is
strictly positive. At a positive population equilibrium the scalar
population equation gives $\rho=K_c$. Substitution of
$a=r(E(q))$ into the composition equation yields \eqref{eq:EMTentropyfix},
and every solution of that equation reconstructs an equilibrium.

For subitem (b), the difference $q-\pi$ satisfies the linear time-dependent
equation $\dot z=(D+r(E(q(t)))(K-I))z$ with $\mathbf1^\top z=0$.
Write $k_0=\min_{ij}K_{ij}>0$ and choose $r_->0$ such that $r\ge r_-$.
The matrix $G(t)=D+r(E(q(t)))(K-I)$ decomposes as
\[
 G(t)=r_-k_0(\mathbf1\mathbf1^\top-nI)+\widetilde G(t),
\]
where $\widetilde G(t)$ is conservative and Metzler, since every
off-diagonal entry of $G(t)$ is at least $r_-k_0$. On the zero-sum
subspace the first matrix acts as $-nr_-k_0 I$. The evolution of the
remaining conservative Metzler system preserves nonnegativity and mass,
so its induced $\ell^1$ norm is one. Consequently
$\|q(t)-\pi\|_1\le e^{-nr_-k_0t}\|q(0)-\pi\|_1$.
Part 1 gives exponential convergence of $\rho$.

For subitem (c), use the specified rank-one matrices with $w_0\gg0$,
$\pi=\mathbf1/n$ and $w_0\ne\pi$. The normalized equation becomes
\[
 \dot q=\kappa(w_0-q)+r(E(q))(\pi-q).
\]
Every stationary composition lies on the open segment
$q(z)=(1-z)w_0+z\pi$, $0<z<1$. On this invariant segment the equation is
\begin{equation}\label{eq:EMTentropyScalar}
 \dot z=(1-z)\left[r(E(q(z)))-\frac{\kappa z}{1-z}\right].
\end{equation}
The function $h(z)=E(q(z))$ is smooth and strictly increasing for
$0<z<1$: strict concavity of entropy and its unique maximum at $\pi$
imply $h'(z)\ge (h(1)-h(z))/(1-z)>0$.
Write $q=w_0+z(\pi-w_0)+e$, where $e$ lies in a fixed complementary
subspace of the zero-sum space to $\operatorname{span}(\pi-w_0)$. For an arbitrary initial
composition the equations are
\[
 \dot e=-(\kappa+r(E(q)))e,\qquad
 \dot z=-\kappa z+r(E(q))(1-z).
\]
The first equation gives exponential decay of $e$. Since
$0<r_-\le r\le r_+$, scalar comparison in the second equation shows
that $z$ eventually belongs to a compact subinterval of $(0,1)$
(first, $z\le0$ implies $\dot z\ge r_-$, and $z\ge1$ implies
$\dot z\le-\kappa$):
its limiting lower and upper bounds are
$r_-/(\kappa+r_-)$ and $r_+/(\kappa+r_+)$, respectively. Both $q(z)$
and $q$ then stay in a compact subset of the interior of the simplex.
Entropy and $r$ are Lipschitz there. Consequently
\[
 \dot z=f(z)+\epsilon(t),\qquad
 f(z)=-\kappa z+r(h(z))(1-z),\qquad
 |\epsilon(t)|\le C e^{-ct}
\]
for some $C,c>0$ and all sufficiently large $t$.
The function $V(z)=-\int_0^z f(s)\,\mathrm ds$ satisfies
$\dot V\le -f(z)^2/2+\epsilon(t)^2/2$. Boundedness of $V$ and
integrability of $\epsilon^2$ imply $\int^\infty f(z(t))^2\,\mathrm dt<\infty$.
Since $z'$ is bounded and $f$ is Lipschitz on the compact interval,
$f(z(t))\to0$. The omega-limit set of $z$ is therefore a closed interval
of zeros of $f$. If it contained two distinct points, choose a closed
interval of positive length strictly between them. The trajectory would
traverse that interval infinitely often, where $\dot z=\epsilon(t)$;
each traversal would consume at least its length from the integral of
$|\epsilon|$. This contradicts integrability. Thus $z$ converges to a
single zero of $f$, even if the equilibrium set is infinite.
Exponential convergence of $\rho$ to $K_c$ follows from part 1.

If $r$ is nonincreasing, the bracket in \eqref{eq:EMTentropyScalar}
is strictly decreasing, since $h$ is increasing and $T$ is strictly
increasing. It crosses zero once, with strictly negative derivative
there. The scalar and transverse eigenvalues at the resulting
equilibrium, and the total-density eigenvalue, are strictly negative.
Global convergence and local exponential stability give the claimed
exponential attraction for each initial state.

For subitem (d), fix the rank-one matrices in subitem (c).
Choose $0<a_0<a<z_1<\cdots<z_{2m-1}<b<b_0<1$. On $[a,b]$
set
\[
 r(h(z))=\frac{\kappa z}{1-z}
             -\varepsilon\prod_{j=1}^{2m-1}(z-z_j).
\]
Write $T(z)=\kappa z/(1-z)$ and
$P(z)=\prod_{j=1}^{2m-1}(z-z_j)$. For sufficiently small
$\varepsilon>0$, $T-\varepsilon P$ is positive with strictly positive
derivative on $[a_0,b_0]$. Extend the function $R(z)=r(h(z))$
from $[a,b]$ by prescribing its derivative to be
$\chi(z)(T'(z)-\varepsilon P'(z))$ on $[a_0,a]$ and $[b,b_0]$,
where $0\le\chi\le1$ is smooth, equals one near $a,b$ and
vanishes near $a_0,b_0$. Continue $R$ constantly outside these
intervals, using its values at $a_0,b_0$. On both interpolation intervals
$P'(z)>0$ (all factors have the same sign, and each summand of $P'$
is a product of an even number of factors). Hence $0\le R'(z)<T'(z)$
there. Since $R(a)>T(a)$ and $R(b)<T(b)$, integration gives
$R(z)>T(z)$ for $0\le z<a$ and $R(z)<T(z)$ for $b<z<1$.
In particular the extension remains positive. The smooth inverse of
$h$ on $(a_0,b_0)$ and the constant extensions define a smooth positive
nondecreasing function $r$ on the whole entropy interval, including
entropy values below $h(0)$. The function on the right of
\eqref{eq:EMTentropyScalar} has precisely the $2m-1$ prescribed simple
zeros, is positive at $z=0$, negative at $z=1$, and has alternating
signs between the zeros.

Finally replace $r(E)$ by $r(E)+\gamma E$ for a sufficiently small
$\gamma>0$. This makes $r'(E)>0$ everywhere. The scalar vector field
on $[0,1]$ changes by $\gamma(1-z)h(z)$, which is small in $C^1$.
Each simple zero persists uniquely in a small neighbourhood, with
unchanged derivative sign; on the compact complement the original
vector field is bounded away from zero. The number of equilibria and
their stability signs are therefore preserved. Denote the slightly
shifted roots again by $z_j$.

In the coordinates $(z,e)$ above, the linearization at the equilibria is
triangular in $(z,e)$, with the scalar derivative of
\eqref{eq:EMTentropyScalar} and strictly negative transverse eigenvalues.
The scalar derivative is negative at odd-indexed roots and positive at
even-indexed roots. In the full population system the additional eigenvalue
is $-r(E(q))<0$ at $\rho=K_c$. This gives the asserted equilibrium count
and stability.

\smallskip
\noindent\textit{Part 3.} The irreducible conservative matrix $D+a(K-I)$ has a simple zero
eigenvalue and its restriction to $Z$ is Hurwitz. Its stationary vector
is smooth in $a>0$, as follows by differentiating the stationary
equations with the mass normalization, or by the implicit-function theorem.
Differentiating at $a_*$ gives $Bw'(a_*)=-v$. The derivative of the
composition field on $Z$ is $B+\zeta vg$. The determinant lemma gives
\[
 \det J_q=\det B(1+\zeta gB^{-1}v)
         =\det B(1-\zeta gw'(a_*))
         =\det B\,\mathcal H'(a_*).
\]
The trace identity follows from $\operatorname{tr}(vg)=gv$.
Since $B$ is Hurwitz, $\det(-B)>0$; if $\mathcal H'(a_*)<0$,
then $\det(-J_q)<0$, so the real polynomial $\det(sI-J_q)$
has a positive real root. Equality gives a zero root. For $n=2$ the
composition space has dimension one, yielding the asserted stability
criterion. For $n=3$, since $B$ is a real two-dimensional Hurwitz matrix, $\det B>0$.
The two-dimensional Hurwitz criterion and the signs of the characteristic
polynomial give the assertions on the composition eigenvalues.
In $(q,\rho)$ coordinates the full Jacobian is block triangular with
additional eigenvalue $-a_*<0$, proving the stability statements.

\smallskip
\noindent\textit{Part 4 (subitems a--b).} For subitem (a), use the Jacobian identities of
part 3. Since $B$ is Hurwitz,
$\operatorname{tr}B<0$ and $\det B>0$. At an increasing growth
function the slope $\zeta=r'(E_*)$ is nonnegative. The trace vanishes
at such a slope precisely when $gv>0$ and $\zeta=\zeta_H$.
At that value the determinant is
\[
 \Omega^2=\det B(1+\zeta_H gB^{-1}v),
\]
which must be positive for a nonzero imaginary pair. In particular
$\zeta_H>0$ and $g\ne0$. At the crossing, the derivative of the real
part of either eigenvalue with respect to $\zeta$ is $gv/2>0$.

It remains to ensure nondegeneracy and determine the possible signs
of the cubic coefficient, while keeping the growth function positive
and strictly increasing on the whole entropy interval. For $\zeta>0$
near $\zeta_H$ and $\gamma\in\R$, put
\[
 k=\zeta/a_*,\qquad
 \beta=\frac{\gamma/a_*+k^3}{2k},\qquad
 r_{\zeta,\gamma}(E)=a_*\exp\left(
       \int_0^{E-E_*} k\exp(-ks+\beta s^2)\,\mathrm ds\right).
\]
These functions are smooth, positive, and have strictly positive
first derivative. Direct differentiation gives
\[
 r_{\zeta,\gamma}(E_*)=a_*,\quad
 r'_{\zeta,\gamma}(E_*)=\zeta,\quad
 r''_{\zeta,\gamma}(E_*)=0,\quad
 r'''_{\zeta,\gamma}(E_*)=\gamma.
\]
Thus changing $\gamma$ at the critical slope leaves the linear and
quadratic terms of the composition field unchanged. Its cubic term
changes by $(\Delta\gamma/6)v(gz)^3$, where $z=q-q_*$ belongs to $Z$.

Choose real linear coordinates $z=Ty$ on $Z$ in which the critical
linearization has matrix
$\left(\begin{smallmatrix}0&-\Omega\\\Omega&0\end{smallmatrix}\right)$,
and write $\widetilde v=T^{-1}v$, $\widetilde g=gT$. In polar
coordinates $y=su(\theta)$, $u(\theta)=(\cos\theta,\sin\theta)^\top$,
the change of the cubic term in the radial equation is
$(\Delta\gamma/6)s^3(u^\top\widetilde v)(\widetilde gu)^3$.
The linear angular speed is $\Omega$. The quadratic terms are
unchanged, and their contribution to the quadratic coefficient of
the radial return map integrates to zero over a revolution, by oddness
under $u\mapsto-u$. Hence, writing the return map at the critical
slope as $s\mapsto s+\ell(\gamma)s^3+O(s^4)$, the change in its
cubic coefficient is
\begin{align*}
 \ell(\gamma)-\ell(0)
 &=\frac{\gamma}{6\Omega}\int_0^{2\pi}
       (u^\top\widetilde v)(\widetilde gu)^3\,\mathrm d\theta\\
 &=\frac{\pi\gamma}{8\Omega}(gv)\|\widetilde g\|^2.
\end{align*}
Indeed, the second identity follows by rotating the coordinates so
that $\widetilde g$ is parallel to the first coordinate axis and
integrating $\cos^4\theta$ and $\sin\theta\cos^3\theta$.
Terms involving the angular perturbation and the quadratic radial
term contribute only a $\gamma$-independent quantity to this cubic
coefficient. The coefficient of $\gamma$ is strictly positive.
Choosing $\gamma$ sufficiently negative or sufficiently positive
therefore gives, respectively, a negative or a positive nonzero
cubic coefficient. The nondegenerate Hopf theorem, with the positive
crossing speed above, yields stable periodic orbits for
$\zeta>\zeta_H$ in the first case and unstable periodic orbits for
$\zeta<\zeta_H$ in the second case, for slopes sufficiently close to
$\zeta_H$. These conclusions are local near $q_*$.

The plane $\rho=K_c$ is invariant. Along a composition periodic orbit
of period $T_0$, the additional population multiplier is
$\exp(-\int_0^{T_0}r(E(q(t)))\,\mathrm dt)<1$. This proves the claimed
stability in the full system. Part 1 also
shows that $\rho=K_c$ is necessary on every positive periodic orbit.

For subitem (b), the matrix $G$ is conservative and Metzler, and $Gq_*=0$.
In \eqref{eq:EMTHopfExample}, $p\gg0$, $\mathbf1^\top p=1$,
so $K$ is strictly positive and column-stochastic, and
$(K-I)q_*=v$. For $i\ne j$,
$D_{ij}\ge (q_*)_i/2-v_i>0$; also $\mathbf1^\top D=0$.
Thus $D$ has the required transition rates and
$D+(K-I)=G$. On $Z$ use the basis $f=(1,-1,0)^\top$,
$h=(2,1,-3)^\top$. Then $Gf=-3f$, $Gh=-h$,
$v=\varepsilon(-10f+h)$ and
$gf=-\log2$, $gh=-5\log2$. In this basis
\[
 J_q=\begin{pmatrix}-3&0\\0&-1\end{pmatrix}
       +\zeta\varepsilon\log 2
         \begin{pmatrix}10&50\\-1&-5\end{pmatrix}.
\]
Consequently its trace is $-4+5\zeta\varepsilon\log2$ and its
determinant is $3+5\zeta\varepsilon\log2$. At the stated critical
slope the trace is zero and the determinant is $7$, as required.
\end{proof}

The intracellular miR-200/ZEB system and its population balance require
separate localization calculations: a coupling graph alone does not
determine the OM index of an intracellular reaction representation.
Moreover, selection in the population equation may change a trait
distribution even when that trait has autonomous single-cell dynamics.

Subitems (c) and (d) of part 2 of Theorem~\ref{t:EMTentropyMult} concern a constructed
finite-state variant of the entropy-dependent model, with the specified
redistribution matrices. Even a strictly increasing common growth function
can generate arbitrarily many stable compositions with the same total
population size. For the rank-one matrices of part 2(c), every nonzero population converges to an equilibrium. Whether the drift field and parameter choices of
\cite{Guilberteau2025} exhibit such multistability remains open.

Part 4 establishes periodic phenotype
redistribution at constant total population size in the finite-state
entropy-dependent extension. Together with part 2, it shows that positive increasing
entropy-dependent growth can produce either multiple stable stationary
compositions or stable periodic compositions, depending on the
transition matrices. These constructions use freely chosen finite-state
transition matrices and growth functions. Whether the particular
coefficients of \cite{Guilberteau2025} permit a Hopf bifurcation remains
open.
\section{Gaussian limits and diffusion thresholds in Villa's phenotype-structured resistance model with quadratic growth}\lbl{s:villa}

\subsection{The phenotype-structured PDE and its finite-volume reaction network}

A phenotype variable $x$ can represent a continuous degree of resistance,
receptor expression, or metabolic adaptation. The density $p(t,x)$ gives the
number of cells per unit phenotype. Villa et al.\ \cite{Villa2025} study
the reaction--advection--diffusion equation
\begin{equation}\label{eq:VillaPDE}
 \partial_t p=\beta(t)\partial_{xx}p-\partial_x(V(t,x)p)
 +\left(f(t,x)-\frac{N(t)}{\kappa}\right)p,
 \qquad N(t)=\int_\Omega p(t,x)\,\mathrm{d}x.
\end{equation}
Here $p\ge0$, $\kappa>0$ is constant, $\beta(t)\ge0$, and $f$ and $V$ denote
phenotype-dependent net growth and drift. We impose no-flux boundary
conditions when $\Omega$ is bounded.
For the three-bin approximation of Figure~\ref{fig:villa}, with $N=p_1+p_2+p_3$,
the population equations are
\[
 \begin{aligned}
 \dot p_1&=(f_1-N/\kappa-a_1)p_1+b_1p_2,\\
 \dot p_2&=a_1p_1+(f_2-N/\kappa-b_1-a_2)p_2+b_2p_3,\\
 \dot p_3&=a_2p_2+(f_3-N/\kappa-b_2)p_3.
 \end{aligned}
\]
For signed $f_i$, put $f_i^+=\max(f_i,0)$ and $f_i^-=\max(-f_i,0)$.
The growth and linear removal columns are respectively $e_i,-e_i$,
with rates $f_i^+p_i,f_i^-p_i$. Each nearest-neighbour hop can likewise
be represented by separate diffusion and drift reactions with the same
stoichiometric column and their respective nonnegative rates. The crowding
removal column for bin $i$ is $-e_i$, with rate $p_iN/\kappa$.

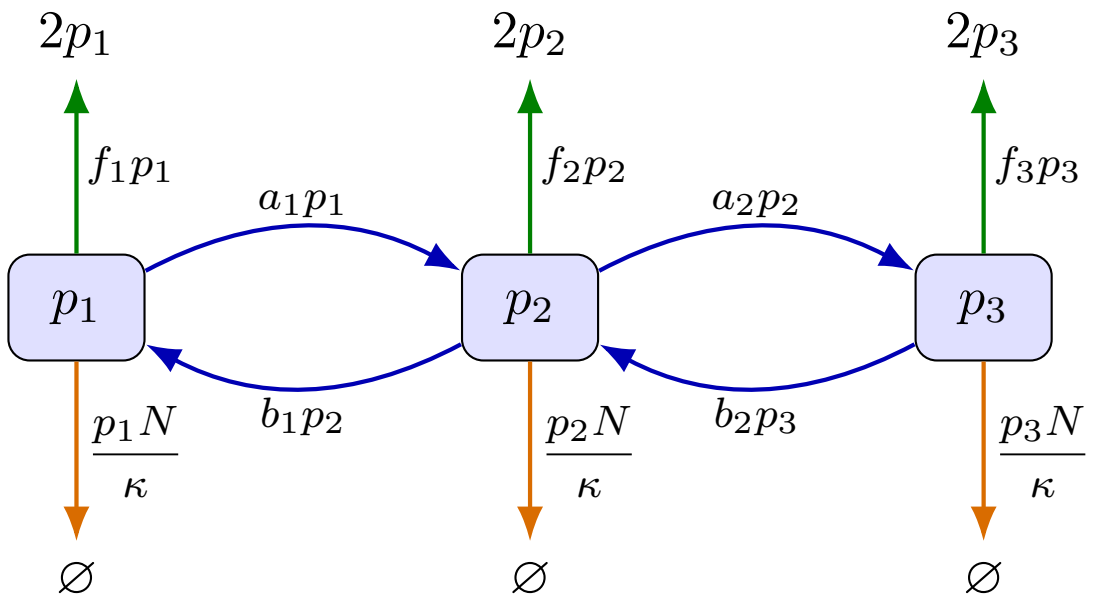
\beF[The phenotype-structured resistance model of Villa et al.\ and its
three-bin reaction network]
\centering
\begin{minipage}[t]{0.46\linewidth}
\centering
\adjustbox{max width=\linewidth}{%
\begin{tikzpicture}[>=Latex,
  sp/.style={draw,rounded corners,minimum height=7mm,minimum width=9mm,
             font=\small},
  lab/.style={font=\scriptsize,inner sep=1.5pt}]
\node[sp,fill=blue!12] (p1) at (0,0) {$p_1$};
\node[sp,fill=blue!12] (p2) at (3,0) {$p_2$};
\node[sp,fill=blue!12] (p3) at (6,0) {$p_3$};
\node[font=\small] (i1) at (0, 1.8) {$2p_1$};
\node[font=\small] (i2) at (3, 1.8) {$2p_2$};
\node[font=\small] (i3) at (6, 1.8) {$2p_3$};
\node[font=\small] (o1) at (0,-1.8) {$\varnothing$};
\node[font=\small] (o2) at (3,-1.8) {$\varnothing$};
\node[font=\small] (o3) at (6,-1.8) {$\varnothing$};
\draw[->,thick,draw=green!50!black] (p1)--node[right,lab]{$f_1p_1$}(i1);
\draw[->,thick,draw=green!50!black] (p2)--node[right,lab]{$f_2p_2$}(i2);
\draw[->,thick,draw=green!50!black] (p3)--node[right,lab]{$f_3p_3$}(i3);
\draw[->,thick,draw=orange!85!black] (p1)--node[right,lab]{$\dfrac{p_1N}{\kappa}$}(o1);
\draw[->,thick,draw=orange!85!black] (p2)--node[right,lab]{$\dfrac{p_2N}{\kappa}$}(o2);
\draw[->,thick,draw=orange!85!black] (p3)--node[right,lab]{$\dfrac{p_3N}{\kappa}$}(o3);
\draw[->,linarr] (p1) to[out=28,in=152]  node[above,lab]{$a_1p_1$} (p2);
\draw[->,linarr] (p2) to[out=-152,in=-28] node[below,lab]{$b_1p_2$} (p1);
\draw[->,linarr] (p2) to[out=28,in=152]  node[above,lab]{$a_2p_2$} (p3);
\draw[->,linarr] (p3) to[out=-152,in=-28] node[below,lab]{$b_2p_3$} (p2);
\end{tikzpicture}}

\smallskip
{\scriptsize Ten edges for the ten columns: three proliferation reactions, four
phenotype hops, three crowding removals. The displayed ten columns correspond to $f_i\geq0$. For signed net growth, use the additional linear removal columns specified in the text.}
\end{minipage}\hfill
\begin{minipage}[t]{0.51\linewidth}
\centering
{\scriptsize\textbf{Stoichiometric matrix and rates} of the three-bin
reading, $\dot x=\Gamma v(x)$, $x=(p_1,p_2,p_3)^\top$, $N=p_1+p_2+p_3$;
the two reversible hop pairs first, then the proliferation reactions and the crowding
removals.}

\smallskip
\adjustbox{max width=\linewidth}{$\scriptstyle
\Gamma=\begin{array}{r|rr|rr|rrr|rrr}
&a_1p_1&b_1p_2&a_2p_2&b_2p_3&f_1p_1&f_2p_2&f_3p_3
&\frac{p_1N}{\kappa}&\frac{p_2N}{\kappa}&\frac{p_3N}{\kappa}\\\hline
p_1&-1& 1& 0& 0& 1& 0& 0&-1& 0& 0\\
p_2& 1&-1&-1& 1& 0& 1& 0& 0&-1& 0\\
p_3& 0& 0& 1&-1& 0& 0& 1& 0& 0&-1
\end{array}$}

\smallskip
{\scriptsize On a mesh of width $h$ the hop coefficients are
$a_i=\beta/h^2+V_i^+/h$ and $b_i=\beta/h^2+V_{i+1}^-/h$: diffusion and
upwind drift have the same column and are combined in this discretization.
Separate columns should be retained for reaction-specific perturbations. The three crowding columns carry the
same factor $N/\kappa$, which is why it cancels from the normalized
distribution.}
\end{minipage}
\caption[The phenotype-structured resistance model of Villa et al.]{The
three-bin finite-volume approximation of the phenotype-structured resistance
model \eqref{eq:VillaPDE} of \cite{Villa2025}, for nonnegative net growth rates.
The phenotype classes are species and growth, transport and crowding are reactions.}\lbl{fig:villa}
\eeF
Assume the phenotype drift $V$, growth $f$, and diffusion $\beta$ in
\eqref{eq:VillaPDE} are prescribed independently of $N$ and $\kappa$,
and that the linear equation with the same boundary conditions admits a
unique nonnegative integrable solution with positive, locally integrable
mass for nonzero initial data.
Assume no mass crosses the phenotype boundary and that the growth integral
is finite at the times at which \eqref{eq:VillaTri} is used. For $N(0)>0$, write $q=p/N$ and
$\langle h\rangle_q=\int_\Omega hq\,\mathrm{d}x$. Then
\begin{equation}\label{eq:VillaTri}
 \begin{aligned}
 \partial_tq&=\beta(t) q_{xx}-\partial_x(Vq)
       +(f-\langle f\rangle_q)q,\\
 \dot N&=N\langle f\rangle_q-N^2/\kappa.
 \end{aligned}
\end{equation}
For identical $q(0,\cdot)$, the entire normalized phenotype distribution and
all its finite moments are independent of $\kappa$ and of the initial population
scale $N(0)$. More precisely, if $w$ solves the linear equation
obtained by omitting the crowding term, with $w(0,\cdot)=p(0,\cdot)$,
and $M(t)=\int_\Omega w(t,x)\,\mathrm{d}x$, then
\begin{equation}\label{eq:VillaLinear}
 p(t,x)=\frac{w(t,x)}{1+\kappa^{-1}\int_0^t M(r)\,\mathrm{d}r},
 \qquad q(t,x)=\frac{w(t,x)}{M(t)}.
\end{equation}
Apply Lemma~\ref{l:PhenotypeNormalization} with
$\mathcal L(t)w=\beta(t)w_{xx}-\partial_x(Vw)+fw$ and $c=1/\kappa$.
The boundary condition gives $g=\langle f\rangle_q$.
Equation \eqref{eq:PhenotypeLinear} is precisely \eqref{eq:VillaLinear}.
Normalized gene-expression distributions can inform phenotype drift and
selection independently of $\kappa$; estimating $\kappa$ requires information
on total population size. This insensitivity follows from triangularity after normalization.

In the treatment simulation of Villa et al., drug administration switches
when tumour size crosses specified thresholds. If the treatment schedule
$c(t)$ depends on $N(t)$ and $f=f(c(t),x)$ or $V=V(c(t),x)$, changing
$\kappa$ can change the switching times and hence $q$. The normalization identity \eqref{eq:VillaLinear}
applies to prescribed treatment schedules.
For $\Omega=\R$ take a quadratic growth profile and spatially constant
phenotype drift,
\begin{equation}\label{eq:gsetup}
 f(t,x)=a(t)-b(t)(x-X(t))^2,\qquad V(t,x)=v(t),
 \qquad b(t)\ge0.
\end{equation}
Gaussian initial data remain Gaussian. If $m(t)$ is the mean phenotype and
$s(t)$ its variance, the exact reduced system is
\begin{equation}\label{eq:Gauss}
 \begin{aligned}
 \dot s&=2\beta(t)-2b(t)s^2,\\
 \dot m&=v(t)-2b(t)(m-X(t))s,\\
 \dot N&=N\left[a(t)-b(t)(m-X(t))^2-b(t)s\right]-N^2/\kappa.
 \end{aligned}
\end{equation}
Villa et al.\ use this Gaussian solution to check their moment reduction.
The variance $s$ is independent of $a,v,X,\kappa$, and the pair $(m,s)$
is independent of $a,\kappa$. With $b,\beta>0$ constant,
\begin{equation}\label{eq:varlim}
 s(t)\longrightarrow \sqrt{\beta/b},
\end{equation}
for Gaussian initial data of positive finite variance (and for the
variance equation started at zero).

For general initial distributions, Villa et al.\ obtain a hierarchy of
normalized moments using generating functions and approximate it by finite
truncation or Gaussian closure. Their illustrative adaptive-treatment example
predicts earlier treatment failure in models retaining variance than in the
monomorphic model.

\subsection{Gaussian convergence, extinction and diffusion thresholds for positive diffusion}
\beT[Gaussian convergence, extinction and diffusion thresholds in Villa's quadratic-growth model][][GaussManyIntervals]
\label{p:GaussAttract}
\label{p:GaussPeriodic}
\label{p:GaussExt}
\label{p:GaussFourier}
\label{p:GaussPartition}
On $\R$, suppose $a,b,X,v$ in \eqref{eq:gsetup} and the diffusion coefficient $\beta$ are continuous,
$\mathcal T$-periodic, with $b(t),\beta(t)$ bounded below by positive
constants, and $\kappa>0$ constant. Let $p(0,\cdot)=p_0\ge0$ belong to
$L^1(\R)$ with $N(0)=\int p_0>0$. No moment assumptions on $p_0$ are required.
The following hold.

\begin{enumerate}
\item \textbf{Periodic Gaussian and convergence of normalized densities.} \label{it:GaussAttract}
\begin{enumerate}
\item The first two equations of \eqref{eq:Gauss}, have a unique periodic solution $(s_*(t),m_*(t))$ with $s_*(t)>0$.
Every solution with $s(0)\ge0$ converges exponentially to it.
Write
\[
 \phi_*(t,x)=\frac{1}{\sqrt{2\pi s_*(t)}}
       \exp\left(-\frac{(x-m_*(t))^2}{2s_*(t)}\right),\quad
 g_*(t)=a(t)-b(t)(m_*(t)-X(t))^2-b(t)s_*(t).
\]
\item Let $w,M$ be as in \eqref{eq:VillaLinear} and put
$G_*(t)=\int_0^t g_*(r)\,\mathrm{d}r$. There exist $A_*>0$ and $c>0$ such that
\begin{equation}\label{eq:GaussLinearAsymp}
 \int_{\R}(1+x^2)
 \left|e^{-G_*(t)}w(t,x)-A_*\phi_*(t,x)\right|\,\mathrm{d}x
 =O(e^{-ct}).
\end{equation}
In particular $M(t)=A_*e^{G_*(t)}(1+O(e^{-ct}))$, and
\begin{equation}\label{eq:GaussNormalizedAsymp}
 \int_{\R}(1+x^2)|q(t,x)-\phi_*(t,x)|\,\mathrm{d}x=O(e^{-ct}).
\end{equation}
The limiting periodic composition and its mean and variance are independent
of $p_0$, the uniform baseline $a(t)$, and $\kappa$.
\end{enumerate}

\item \textbf{Extinction, critical decay and periodic persistence.} \label{it:GaussPeriodic}
\begin{equation}\label{eq:GaussPeriodicThreshold}
 \lambda_{\rm per}=\frac1{\mathcal T}\int_0^{\mathcal T}
 [a(r)-b(r)(m_*(r)-X(r))^2-b(r)s_*(r)]\,\mathrm{d}r,
 \qquad h_*(t)=\exp(G_*(t)-\lambda_{\rm per}t).
\end{equation}
Here $h_*$ is positive and $\mathcal T$-periodic. Let
$\overline h=\mathcal T^{-1}\int_0^{\mathcal T}h_*(r)\,\mathrm{d}r$.
Then:
\begin{enumerate}
\item If $\lambda_{\rm per}<0$, the population satisfies
\[
 N(t)\sim \frac{A_*}{1+\kappa^{-1}\int_0^\infty M(r)\,\mathrm{d}r}
 h_*(t)e^{\lambda_{\rm per}t}.
\]
\item If $\lambda_{\rm per}=0$, put
$B_*(t)=\int_0^t(h_*(r)-\overline h)\,\mathrm{d}r$ and
\[
 t_*=\frac{\kappa}{A_*}+\int_0^\infty(M(r)/A_*-h_*(r))\,\mathrm{d}r.
\]
The function $B_*$ is periodic and
\begin{equation}\label{eq:GaussPeriodicCritical}
 N(t)=\frac{\kappa h_*(t)}{\overline h\,t+B_*(t)+t_*+O((1+t)e^{-ct})}
 \sim\frac{\kappa h_*(t)}{\overline h\,t}.
\end{equation}
In particular the coefficient of $1/t$ can oscillate periodically.
\item If $\lambda_{\rm per}>0$, every nonzero population converges to the
unique positive periodic density trajectory
$N_*(t)\phi_*(t,x)$ in weighted $L^1$, exponentially, where
\[
 N_*(t)=\frac{\kappa h_*(t)}{\displaystyle\int_0^\infty
       e^{-\lambda_{\rm per}r}h_*(t-r)\,\mathrm{d}r}.
\]
\end{enumerate}

\item \textbf{Constant coefficients.} \label{it:GaussExt}
Suppose now that $a,b,X,v,\beta$ are constant. Put
\[
 \lambda_*=a-\sqrt{b\beta}-\frac{v^2}{4\beta},\quad
 s_*=\sqrt{\beta/b},\quad m_*=X+\frac{v}{2\sqrt{b\beta}}.
\]
The normalized distribution converges exponentially in weighted $L^1$
(with weight $1+x^2$) to the Gaussian with mean $m_*$ and variance $s_*$.
The population tends to zero exponentially if $\lambda_*<0$, satisfies
$N(t)\sim\kappa/t$ if $\lambda_*=0$, and tends to
$\kappa\lambda_*$ if $\lambda_*>0$.
For $v\ne0$, the critical growth rate
$a_c(\beta)=\sqrt{b\beta}+v^2/(4\beta)$ has the unique minimum
\[
 \beta_{\rm opt}=\left(\frac{v^4}{4b}\right)^{1/3},\qquad
 a_{c,\min}=\frac{3}{2^{4/3}}(bv^2)^{1/3}.
\]
If $v\ne0$ and $a>a_{c,\min}$ there are exactly two positive diffusion thresholds,
with positive limiting population precisely between them. They are the
squares of the two positive roots of
$\sqrt b\,z^3-az^2+v^2/4=0$.
If $v=0$, positive limiting population is equivalent to $a>0$ and
$0<\beta<a^2/b$.

More precisely, let $M(t)$ be the mass of the linear solution in
\eqref{eq:VillaLinear}, let $H(t)=\log(M(t)/N(0))-\lambda_*t$, and
$H_\infty=\lim_{t\to\infty}H(t)$. When $\lambda_*<0$,
\[
 N(t)\sim \frac{N(0)e^{H_\infty}}
 {1+(N(0)/\kappa)\int_0^\infty e^{\lambda_*r+H(r)}\,\mathrm{d}r}
 e^{\lambda_*t}.
\]
At $\lambda_*=0$ there is an exact time-shift refinement
\begin{equation}\label{eq:GaussCriticalShift}
 N(t)=\frac{\kappa}{t+t_0+O((1+t)e^{-ct})},\qquad
 t_0=\frac{\kappa e^{-H_\infty}}{N(0)}
       +\int_0^\infty(e^{H(r)-H_\infty}-1)\,\mathrm{d}r,
\end{equation}
for some $c>0$. For Gaussian initial data, $H(t)$ agrees with
$\int_0^t[g(r)-\lambda_*] \,\mathrm{d}r$, with
$g=a-b(m-X)^2-bs$ as in \eqref{eq:Gauss}.

\item \textbf{Fourier formula and sinusoidal drift.} \label{it:GaussFourier}
Assume $b,\beta>0$ constant and $X$ continuously differentiable. Put
$u(t)=v(t)-X'(t)$, $\omega=2\pi/\mathcal T$, and write
$\widehat u_n=\mathcal T^{-1}\int_0^{\mathcal T}u(t)e^{-in\omega t}\,\mathrm{d}t$,
$\overline a=\mathcal T^{-1}\int_0^{\mathcal T}a(t)\,\mathrm{d}t$.
Then the principal growth exponent is
\begin{equation}\label{eq:GaussFourier}
 \lambda_{\rm per}=\overline a-a_c(\beta),\qquad
 a_c(\beta)=\sqrt{b\beta}+b\sum_{n\in\mathbb Z}
 \frac{|\widehat u_n|^2}{4b\beta+n^2\omega^2}.
\end{equation}
In particular the constant-drift threshold is recovered when $u$ is constant.

For $u(t)=A\cos(\omega t)$ with $A>0$, define
\[
 y=\frac{2\sqrt{b\beta}}{\omega},\qquad
 K=\frac{bA^2}{2\omega^3},\qquad L=\frac{\overline a}{\omega},\qquad
 F_K(y)=\frac y2+\frac K{1+y^2},\qquad K_0=\frac{4\sqrt3}{9}.
\]
Then the persistence region is exactly $F_K(y)<L$ for $y>0$;
$F_K(y)=L$ gives critical decay. The following table describes the shape
of the threshold function and its infimum over positive diffusion.

\smallskip
{\small\centering
\begin{tabular}{p{.18\linewidth}p{.34\linewidth}p{.35\linewidth}}
\toprule
Parameter & Shape of $F_K$ on $y>0$ & Infimum and optimal diffusion \\
\midrule
$K\leq K_0$ & Strictly increasing & $K$; approached as $y\downarrow0$ \\
$K_0<K<1$ & Local maximum at $y_-$ and local minimum at $y_+$
& $K$; approached as $y\downarrow0$ \\
$K=1$ & Same two extrema & $K$, attained at $y_+=1$ \\
$K>1$ & Same two extrema & $F_K(y_+)<K$, attained only at $y_+$ \\
\bottomrule
\end{tabular}\par}
\smallskip
Here $y_-<1/\sqrt3<y_+$ are the two positive solutions of
$(1+y^2)^2=4Ky$ when $K>K_0$. For $K>K_0$ and
\[
 \max\{K,F_K(y_+)\}<L<F_K(y_-),
\]
there are exactly three positive critical diffusion coefficients and two
disjoint open persistence intervals. At any other level $L$, including
tangencies, the complete classification is given by the sign of the cubic
\begin{equation}\label{eq:GaussHarmonicCubic}
 P_L(y)=y^3-2Ly^2+y+2(K-L):
 \quad P_L<0\ \Longleftrightarrow\ \lambda_{\rm per}>0,
 \qquad P_L=0\ \Longleftrightarrow\ \lambda_{\rm per}=0.
\end{equation}

\item \textbf{Finite and infinite Fourier spectra.} \label{it:GaussManyIntervals}
Under the hypotheses of part 4, for $u=v-X'$,
set
\[
 y=\frac{2\sqrt{b\beta}}{\omega},\qquad L=\frac{\overline a}{\omega},
 \qquad c_0=\frac{b|\widehat u_0|^2}{\omega^3},\qquad
 c_n=\frac{2b|\widehat u_n|^2}{\omega^3}\quad(n\geq1).
\]
For $y>0$ define
\begin{equation}\label{eq:GaussMultiHarmonic}
 F(y)=\frac y2+\frac{c_0}{y^2}+\sum_{n\geq1}\frac{c_n}{y^2+n^2}.
\end{equation}
Persistence occurs for $F(y)<L$, exponential extinction for $F(y)>L$,
and critical decay for $F(y)=L$.
\begin{enumerate}
\item If exactly $k$ positive Fourier frequencies
$n_1\omega,\ldots,n_k\omega$ occur, with $1\leq n_1<\cdots<n_k$,
the number of persistence intervals is at most $k+1$.
If $c_0=0$, there are at most $2k+1$ positive critical diffusion
coefficients; if $c_0>0$, there are at most $2k+2$.
These bounds on critical coefficients hold even when roots are counted
with multiplicity.
\item For every integer $k\geq1$ and every fixed $b,\omega>0$, there exist
constant $a,X$ and a smooth periodic drift with exactly $k$ positive
Fourier frequencies and zero mean, for which there are exactly $k+1$
persistence intervals and $2k+1$ simple positive critical diffusion
coefficients. The first interval has left endpoint zero.
One explicit choice is
\begin{equation}\label{eq:GaussManyConstruction}
 \begin{aligned}
 n_j&=256^{j-1},\quad j=1,\ldots,k,\\
 v(t)&=2\sqrt{\omega^3/b}\sum_{j=1}^k n_j^{3/2}\cos(n_j\omega t),\\
 a&=\omega\left(2\sum_{j=1}^k n_j+\frac1{128}\right).
 \end{aligned}
\end{equation}
\item Adding a sufficiently small nonzero constant to this drift gives
exactly $k+1$ persistence intervals, all bounded away from zero diffusion,
and exactly $2k+2$ simple positive critical diffusion coefficients.
It suffices to add a constant $\mu$ with $0<b\mu^2/\omega^3<2^{-22}$.
\item For arbitrary periodic drift, possibly with infinitely many nonzero
Fourier coefficients, the number of positive critical diffusion coefficients
and persistence intervals is finite. If $L\leq0$, there are none.
For $L>0$, put
\[
 B=4L^2,\qquad q=\frac{B}{B+1},\qquad
 S=\sum_{n\geq1}\frac{c_n}{n^4}.
\]
Choose any integer $m\geq2$ such that
\begin{equation}\label{eq:GaussGeneralBound}
 2\sqrt B\,S q^{m-2}<\left|\binom{3/2}{m}\right|.
\end{equation}
Then there are at most $m-1$ positive critical diffusion coefficients
if $c_0=0$, and at most $m$ if $c_0>0$, counted with multiplicity.
In both cases there are at most $\lfloor m/2\rfloor$ persistence intervals.
The same bounds hold if $S$ in \eqref{eq:GaussGeneralBound} is replaced
by $L(B+1)$. Such an integer $m$ always exists, so for fixed
$L=\overline a/\omega$ the number of persistence intervals is bounded
uniformly over all periodic drifts.
\item If $c_0=0$ and
\begin{equation}\label{eq:GaussMonotoneBound}
 \sum_{n\geq1}\frac{c_n}{n^3}\leq\frac{4\sqrt3}{9},
\end{equation}
then $F$ is strictly increasing on $y>0$. There is a unique positive
critical diffusion coefficient $\beta_c$ if
$L>\sum_{n\geq1}c_n/n^2$, and the persistence region is $(0,\beta_c)$.
Otherwise every positive diffusion coefficient gives exponential extinction.
\end{enumerate}
At each positive critical diffusion coefficient the population has the
periodic $1/t$ asymptotic in Theorem~\ref{t:GaussManyIntervals}, part~\ref{it:GaussPeriodic}.

\end{enumerate}
\eeT
\begin{proof}
\smallskip
\noindent\textit{Part 1 (subitems a--b).} Choose $0<s_-<s_+$ such that $2\beta(t)-2b(t)s_-^2>0$ and
$2\beta(t)-2b(t)s_+^2<0$ for every $t$. The variance equation has a forward
invariant absorbing interval $[s_-,s_+]$. Its period map has a fixed point
by continuity. The difference of any two solutions satisfies
\[
 (s-\widetilde s)'=-2b(t)(s+\widetilde s)(s-\widetilde s),
\]
so the positive periodic solution is unique and attracts all solutions
with nonnegative initial variance exponentially. With $s=s_*$, the mean
equation has a unique periodic solution because its homogeneous multiplier
over a period is $\exp(-2\int_0^{\mathcal T}bs_*)<1$.
For general $s$, the equation for $m-m_*$ has a uniformly negative linear
coefficient for large $t$ and an exponentially decaying forcing term.
This proves subitem (a), including boundedness of each mean trajectory.

For the linear equation, start with a unit point mass at $z\in\R$.
Let $s(t)$ solve the variance equation with $s(0)=0$, and let $m_0(t)$
solve the mean equation with $m_0(0)=0$. Define
\[
 E(t)=\exp\left(-2\int_0^t b(r)s(r)\,\mathrm{d}r\right),\qquad
 m_z(t)=m_0(t)+E(t)z.
\]
For $t>0$, denote by $\phi_z(t,x)$ the Gaussian density with mean $m_z(t)$
and variance $s(t)>0$. The linear equation has the point-source solution
$M_z(t)\phi_z(t,x)$, where
\[
 M_z(t)=\exp\left(\int_0^t
    [a-b(m_z-X)^2-bs](r)\,\mathrm{d}r\right).
\]
Indeed, substitution of the Gaussian into the linear PDE gives these
three equations, and $s(t)\to0$, $m_z(t)\to z$, $M_z(t)\to1$ as $t\downarrow0$.
The resulting kernel is positive and has total mass bounded by
$\exp(\int_0^t a(r)\,\mathrm{d}r)$. Superposition gives the linear solution
\begin{equation}\label{eq:GaussMixture}
 w(t,x)=\int_{\R}p_0(z)M_z(t)\phi_z(t,x)\,\mathrm{d}z.
\end{equation}
For instance, this representation follows first for compactly supported
initial data by substitution and uniqueness of the linear parabolic
problem, and then for arbitrary $L^1$ data by the mass bound and positive
linear evolution. Strong convergence to $p_0$ in $L^1$ as $t\downarrow0$ follows directly:
\eqref{eq:GaussMixture} is the convolution of the centered Gaussian of
variance $s(t)$ with the affine pushforward of $p_0(z)M_z(t)\,\mathrm{d}z$
under $z\mapsto m_0(t)+E(t)z$. By dominated convergence
$p_0M_z(t)\to p_0$ in $L^1$; also $m_0(t)\to0$, $E(t)\to1$ and
$s(t)\to0$. Strong continuity of translations and dilations in $L^1$
and the Gaussian approximate identity give the desired convergence. Uniqueness in the
nonnegative $L^1$ class follows from the usual comparison principle for
linear diffusion with a growth coefficient bounded above (the quadratic
term is a killing term).

Define
\[
 \begin{aligned}
 J(t)&=\int_0^t b(r)E(r)^2\,\mathrm{d}r,\\
 B(t)&=-2\int_0^t b(r)(m_0(r)-X(r))E(r)\,\mathrm{d}r,\\
 H_0(t)&=\int_0^t [a-b(m_0-X)^2-bs-g_*](r)\,\mathrm{d}r.
 \end{aligned}
\]
By subitem (a), $E(t)$ decays exponentially, and $J,B,H_0$ converge
exponentially to finite limits $J_\infty>0,B_\infty,H_{0,\infty}$.
Consequently
\[
 e^{-G_*(t)}M_z(t)=\exp(H_0(t)-J(t)z^2+B(t)z),\quad
 A_* = \int_{\R}p_0(z)
   e^{H_{0,\infty}-J_\infty z^2+B_\infty z}\,\mathrm{d}z>0.
\]
For large $t$, $J(t)\ge J_\infty/2$. The difference between the two
exponentials in this display is bounded by
$Ce^{-ct}(1+z^2)e^{-J_\infty z^2/2+C|z|}$, with constants adjusted
if necessary. The mean difference satisfies
$|m_z(t)-m_*(t)|\le Ce^{-ct}(1+|z|)$, and the variance difference is
$O(e^{-ct})$. On a compact positive variance interval, the weighted
$L^1$ norms with weight $1+x^2$ of the derivatives of a Gaussian with
respect to its mean and variance are bounded by $C(1+|m|^2)$.
This follows by differentiating its density and integrating the resulting
Gaussian times a polynomial. The mean-value estimate therefore bounds
$\int(1+x^2)|\phi_z-\phi_*|$ by $Ce^{-ct}(1+|z|^3)$, while the
weighted norm of $\phi_z$ is at most $C(1+z^2)$.
In \eqref{eq:GaussMixture}, multiplication by the Gaussian factor in $z$
makes every such polynomial bound bounded uniformly in $z$.
Integrating against $p_0\in L^1$ proves \eqref{eq:GaussLinearAsymp}.
Integration in $x$ and division by $M(t)$ give the two remaining assertions.

\smallskip
\noindent\textit{Part 2.} By Theorem~\ref{t:GaussManyIntervals}, part~\ref{it:GaussAttract},
$M(t)=A_*e^{\lambda_{\rm per}t}h_*(t)(1+O(e^{-ct}))$.
Use the exact formula \eqref{eq:VillaLinear} for $N$.
In the subcritical case the integral converges. At criticality the
difference $M/A_*-h_*$ is integrable with an exponentially small tail,
and $\int_0^t h_*=\overline h\,t+B_*(t)$. In the reciprocal formula the
numerator correction $1+O(e^{-ct})$ contributes at most
$O((1+t)e^{-ct})$ to the denominator in \eqref{eq:GaussPeriodicCritical}.
For positive $\lambda=\lambda_{\rm per}$, substitution $r=t-s$ in the
linear mass integral gives
\[
 e^{-\lambda t}\int_0^t M(s)\,\mathrm{d}s
 = A_*\int_0^\infty e^{-\lambda r}h_*(t-r)\,\mathrm{d}r+O(e^{-c't})
\]
for some $c'>0$: the discarded tail is exponentially small, and the
convolution of the two exponential errors is exponentially small at
any rate strictly below $\min(c,\lambda)$. Since $h_*$ is bounded above
and below by positive constants, division gives exponential convergence
to the stated $N_*$. Direct differentiation of the formula verifies
$N_*'=g_*N_*-N_*^2/\kappa$. Together with the Gaussian mean and variance
this gives a positive periodic density solution. Any other nonzero
nonnegative integrable periodic solution converges to it by the same
argument, so periodicity forces equality. The weighted density convergence
uses \eqref{eq:GaussNormalizedAsymp} and boundedness of $N$.

\smallskip
\noindent\textit{Part 3.} The periodic solution of Theorem~\ref{t:GaussManyIntervals}, part~\ref{it:GaussAttract} is constant,
with the displayed mean and variance, $g_*=\lambda_*$ and $h_*=1$.
Equation \eqref{eq:GaussLinearAsymp} gives
$A_*=N(0)e^{H_\infty}$ and $H(t)=H_\infty+O(e^{-ct})$.
Theorem~\ref{t:GaussManyIntervals}, part~\ref{it:GaussPeriodic} gives the three mass asymptotics;
$B_*=0$, $\overline h=1$ and $M/A_*=e^{H-H_\infty}$ at criticality,
so \eqref{eq:GaussPeriodicCritical} gives \eqref{eq:GaussCriticalShift}.
For Gaussian initial data $M'=gM$ gives the expression for $H$.
Differentiation of $a_c(\beta)$ gives its unique minimum for $v\ne0$;
its divergence at both endpoints of $(0,\infty)$ proves the two-threshold
assertion. Substitution $z=\sqrt\beta$ gives the cubic. When $v=0$,
$\lambda_*=a-\sqrt{b\beta}$ gives the stated one-sided condition.

\smallskip
\noindent\textit{Part 4.} The periodic variance is $s_*=\sqrt{\beta/b}$. Setting $d=m_*-X$ gives
$d'+2\sqrt{b\beta}\,d=u(t)$, so its Fourier coefficients are
$\widehat d_n=\widehat u_n/(2\sqrt{b\beta}+in\omega)$.
Parseval's identity applied to the mean squared displacement in
\eqref{eq:GaussPeriodicThreshold} yields \eqref{eq:GaussFourier}.
For the sinusoidal case the only nonzero Fourier coefficients of $u$ are
$\widehat u_{-1}=\widehat u_1=A/2$. Consequently $a_c(\beta)=\omega F_K(y)$.

Differentiation gives
$F_K'(y)=1/2-2Ky/(1+y^2)^2$. The function $y/(1+y^2)^2$ increases up to
$1/\sqrt3$ and decreases thereafter, with maximum $9/(16\sqrt3)$.
This proves the classification of the stationary points, including strict
monotonicity at $K=K_0$. Moreover,
\[
 F_K(y)-K=\frac{y(1+y^2-2Ky)}{2(1+y^2)}.
\]
The quadratic in the numerator is positive for $K<1$, vanishes at $y=1$
for $K=1$, and takes negative values for $K>1$. In the last case the unique
local minimum $y_+$ is therefore the global minimum. If $K>K_0$, the local
maximum exceeds both $K$ and $F_K(y_+)$, so the stated interval of levels
is nonempty. For every such level, strict monotonicity on the three
intervals separated by $y_-,y_+$ gives exactly three crossings.
Finally $2(1+y^2)(F_K(y)-L)=P_L(y)$ proves the sign classification;
$y\mapsto\beta=\omega^2y^2/(4b)$ is strictly increasing.

\smallskip
\noindent\textit{Part 5 (subitems a--e).} By \eqref{eq:GaussFourier}, $\lambda_{\rm per}=\omega(L-F(y))$.
The change of variables from $\beta>0$ to $y>0$ is strictly increasing.
Put $D(y)=\prod_{j=1}^k(y^2+n_j^2)$. For $c_0=0$, the sign of $F-L$
is the sign of the polynomial
\[
 P(y)=(y/2-L)D(y)+\sum_{j=1}^k c_{n_j}\frac{D(y)}{y^2+n_j^2},
\]
of degree $2k+1$. For $c_0>0$ the corresponding polynomial is
$y^2P(y)+c_0D(y)$, of degree $2k+3$, with positive constant term and
positive leading coefficient. In the first case, $r$ connected negative
intervals require at least $2r-1$ positive roots counted with multiplicity:
each interval has two endpoints except possibly the first, which can
start at zero. A root shared by two intervals has even multiplicity
at least two. In the second case both endpoints of every interval are
positive and finite, requiring at least $2r$ positive roots counted
with multiplicity. Also, the polynomial in the second case has at least
one negative root, since its degree is odd and its constant term is
positive. These degree bounds give subitem (a), including levels at which
critical roots are multiple.

For \eqref{eq:GaussManyConstruction}, $c_0=0$ and $c_{n_j}=2n_j^3$.
In particular $F(0)=2\sum_j n_j$ and $L=F(0)+1/128$. Subtracting
$F(0)$ gives
\begin{equation}\label{eq:GaussManyDifference}
 F(y)-F(0)=\frac y2-\sum_{i=1}^k\frac{2n_i y^2}{n_i^2+y^2}.
\end{equation}
At $y=n_j$, the $j$th term alone gives
$F(n_j)-F(0)\leq -n_j/2$. At the earlier point $z_j=n_j/16$,
the terms with $i<j$ have sum at most $2\sum_{i<j}n_i\leq 2n_j/255$.
For the terms with $i\geq j$, use
\[
 \sum_{i\geq j}\frac{2n_i z_j^2}{n_i^2+z_j^2}
 \leq 2z_j^2\sum_{i\geq j}\frac1{n_i}
 \leq \frac{2n_j}{255}.
\]
Consequently
\[
 F(z_j)-F(0)\geq n_j\left(\frac1{32}-\frac4{255}\right)
 >\frac1{128},
\]
since $n_j\geq1$. We have $0<z_1<n_1<z_2<n_2<\cdots<z_k<n_k$.
The sign of $F-L$ is negative at zero, positive at each $z_j$,
negative at each $n_j$, and positive for sufficiently large $y$.
Thus there are at least $2k+1$ distinct positive sign-changing roots.
The polynomial degree $2k+1$ proves that there are exactly this many
and that each is simple. The alternating signs give $k+1$ open
persistence intervals, proving subitem (b).

For subitem (c), take $y_0=1/128<z_1$. By
\eqref{eq:GaussManyDifference}, $F(y_0)-F(0)\leq 1/256$. Adding a
constant $\mu$ to $v$ adds $c_0/y^2$, with $c_0=b\mu^2/\omega^3$.
For $0<c_0<2^{-22}$, the added term at $y_0$ is less than $1/256$,
so the negative sign at $y_0$ is preserved. At each $n_j$ the added
term is at most $c_0<1/2$, preserving the negative sign there as well. The positive signs at the $z_j$ and at large $y$ are also
preserved, and the threshold function now tends to $+\infty$ at zero.
There are therefore at least $2k+2$ distinct positive sign-changing
roots. The degree bound and the negative root established in subitem (a)
prove that these are all the positive roots and are simple. This gives
$k+1$ bounded persistence intervals.

For subitem (d), Parseval's identity gives $\sum_{n\geq1}c_n<\infty$.
Since $F(y)\geq y/2>0$, positive roots of $F(y)=L$ require $L>0$
and satisfy $0<y\leq2L$. With $x=y^2$, set
\[
 G(x)=x(F(\sqrt x)-L)=\frac{x^{3/2}}2+c_0-Lx
                 +\sum_{n\geq1}\frac{c_n x}{x+n^2}.
\]
It is continuous at zero, with $G(0)=c_0$, and real analytic for $x>0$.
Termwise differentiation is justified by locally uniform convergence
of the series and its derivatives. For $m\geq2$,
\[
 \frac{(-1)^m G^{(m)}(x)}{m!}
 =\frac12\left|\binom{3/2}{m}\right|x^{3/2-m}
       -\sum_{n\geq1}\frac{c_n n^2}{(x+n^2)^{m+1}}.
\]
For $0<x\leq B$, multiplication of the sum by $x^{m-3/2}$ gives
\[
 \sum_{n\geq1} c_n
 \left(\frac{x}{x+n^2}\right)^{m-2}
 \frac{\sqrt x\,n^2}{(x+n^2)^3}
 \leq\sqrt B\,q^{m-2} S.
\]
Condition \eqref{eq:GaussGeneralBound} implies $(-1)^mG^{(m)}(x)>0$
throughout $(0,B]$. Such an $m$ exists since $q<1$ and the ratio of
successive $|\binom{3/2}{m}|$ tends to one.
Repeated application of Rolle's theorem gives at most $m$ zeros of
$G$ in $(0,B]$, counted with multiplicity. For $c_0=0$ the additional
zero $G(0)=0$ lowers the bound to $m-1$; continuity at zero suffices
for the first application of Rolle's theorem. Multiplication by $x>0$
and the smooth change $x=y^2$ preserve the multiplicities of positive roots.
As in subitem (a), $r$ persistence intervals require at least $2r-1$
positive roots counted with multiplicity when $c_0=0$, and at least $2r$
when $c_0>0$. Both cases yield $r\leq\lfloor m/2\rfloor$.

If at least one positive root $y$ exists, then
\[
 \sum_{n\geq1}\frac{c_n}{B+n^2}
 \leq\sum_{n\geq1}\frac{c_n}{y^2+n^2}\leq L,
 \qquad
 S\leq (B+1)\sum_{n\geq1}\frac{c_n}{B+n^2}\leq L(B+1),
\]
where $(B+n^2)/n^4\leq B+1$ for $n\geq1$.
This proves the drift-independent bound. In the absence of positive
roots, there is no persistence interval since $F(y)\to\infty$ as
$y\to\infty$.

For subitem (e), differentiation for $c_0=0$ gives
\[
 F'(y)=\frac12-\sum_{n\geq1}\frac{2c_n y}{(y^2+n^2)^2}
 \geq\frac12-\frac{9}{8\sqrt3}\sum_{n\geq1}\frac{c_n}{n^3}\geq0,
\]
using the maximum of $z/(1+z^2)^2$ computed in the proof of
Theorem~\ref{t:GaussManyIntervals}, part~\ref{it:GaussFourier}. Analyticity and $F(y)\to\infty$ imply
strict increase. Since $F(0)=\sum_{n\geq1}c_n/n^2$, the asserted
classification follows. The extinction and critical-decay statements
in all cases follow from Theorem~\ref{t:GaussManyIntervals}, part~\ref{it:GaussPeriodic}.
\end{proof}

\noindent\textbf{Parameter-space partitions.} The following tables summarize parts~\ref{it:GaussPeriodic} and~\ref{it:GaussExt} of Theorem~\ref{t:GaussManyIntervals}.

\smallskip
{\small\centering
\begin{tabular}{p{.17\linewidth}p{.37\linewidth}p{.34\linewidth}}
\toprule
Parameter region & Population size & Limiting density \\
\midrule
$\lambda_{\rm per}<0$ & Exponential extinction, with exponent
$\lambda_{\rm per}$ & Zero \\
$\lambda_{\rm per}=0$ & $N(t)\sim\kappa h_*(t)/(\overline h t)$ & Zero \\
$\lambda_{\rm per}>0$ & Exponential convergence to a positive periodic
population & Unique positive periodic density \\
\bottomrule
\end{tabular}\par}
\smallskip

For constant coefficients with $b,\beta>0$, write
$\lambda_*=a-\sqrt{b\beta}-v^2/(4\beta)$.
If $v\ne0$, set $a_{c,\min}=3(bv^2)^{1/3}/2^{4/3}$ and
$\beta_{\rm opt}=(v^4/(4b))^{1/3}$. When $a>a_{c,\min}$,
let $\beta_-<\beta_+$ denote the two positive solutions of
$a=\sqrt{b\beta}+v^2/(4\beta)$. The constant-coefficient partition is

\smallskip
{\small\centering
\begin{tabular}{p{.44\linewidth}p{.42\linewidth}}
\toprule
Parameter region & Sign of $\lambda_*$ \\
\midrule
$v\ne0$, $a<a_{c,\min}$ & Negative for all $\beta>0$ \\
$v\ne0$, $a=a_{c,\min}$ & Zero at $\beta_{\rm opt}$; negative elsewhere \\
$v\ne0$, $a>a_{c,\min}$ & Positive on $(\beta_-,\beta_+)$;
zero at the endpoints; negative outside \\
$v=0$, $a\leq0$ & Negative for all $\beta>0$ \\
$v=0$, $a>0$ & Positive on $(0,a^2/b)$; zero at $a^2/b$;
negative above it \\
\bottomrule
\end{tabular}\par}
\smallskip
In the positive region the limiting population is $\kappa\lambda_*$;
at criticality $N(t)\sim\kappa/t$. The two partitions for positive diffusion
are independent of $\kappa$ and of the initial density. For constant $b,\beta$ and periodic drift relative to the optimum,
Theorem~\ref{t:GaussManyIntervals} bounds the number of persistence intervals
in $\beta>0$, with the sharp bound $k+1$ for $k$ nonzero positive Fourier
frequencies. The
zero-diffusion case is treated in Theorem~\ref{t:GaussZero}.

For example, take $b=\omega=1$, $X=0$, $v(t)=2\cos t$ and
$a=81/40$. Then $K=2$, $L=81/40$, and
$F_K(0)=2<L$, $F_K(1/8)=1/16+128/65>L$,
$F_K(1)=3/2<L$, and $F_K(5)>L$. Hence the cubic has three distinct
positive roots, and increasing diffusion successively gives persistence,
extinction, persistence and extinction. Each positive root corresponds
to the critical periodic $1/t$ asymptotic of
Theorem~\ref{t:GaussManyIntervals}, part~\ref{it:GaussPeriodic}.

The bounds in part~\ref{it:GaussManyIntervals}(a)--(c) depend on the number of nonzero harmonics,
independently of their highest frequency. Subitem (d) of that part bounds the number of
persistence intervals even for an infinite Fourier spectrum. No bound
uniform in both the drift and $L$ exists, by the constructions in subitems (b) and (c).

\subsection{Extinction thresholds without phenotype diffusion}
\beT[Extinction, persistence and support-dependent thresholds in Villa's model without phenotype diffusion][][GaussZero]
\label{p:GaussZeroPeriodic}
\label{p:GaussZeroDiff}
Assume $\beta=0$ in \eqref{eq:VillaPDE}--\eqref{eq:gsetup} on $\R$, with
continuous $\mathcal T$-periodic coefficients, $b(t)>0$, $\kappa>0$ and
nonzero $p_0\geq0$ in $L^1(\R)$. Write $\overline h$ for the period
average of a periodic function $h$ and put
$D(t)=\int_0^t v(r)\,\mathrm{d}r$.
\begin{enumerate}
\item \textbf{Periodic coefficients.} \label{it:GaussZeroPeriodic}
\begin{enumerate}
\item If $\overline v\ne0$, then every population becomes extinct, with
\[
 \log N(t)\leq -\frac{b_{\min}\overline v^2}{12}t^3+O(t^2),
 \qquad b_{\min}=\min_{[0,\mathcal T]} b>0.
\]
\item If $\overline v=0$, define
\[
 \begin{aligned}
 Z(t)&=X(t)-D(t),\qquad z_* =\frac{\overline{bZ}}{\overline b},\\
 \lambda_{\rm max}&=\overline a-\overline{b(Z-z_*)^2},\\
 \lambda_0&=\mathop{\rm ess\,sup}_{z:\,p_0(z)>0}
       \{\lambda_{\rm max}-\overline b(z-z_*)^2\}.
 \end{aligned}
\]
If $\lambda_0\leq0$, then $N(t)\to0$ and
$t^{-1}\log N(t)\to\lambda_0$.
If $\lambda_0>0$, then $0<\liminf N(t)\leq\limsup N(t)<\infty$.
\item In subitem (b), suppose additionally that $p_0$ is continuous near $z_*$
and $p_0(z_*)>0$. Put
\[
 H(t,z)=\int_0^t\big[a(r)-b(r)(z-Z(r))^2
 -\lambda_{\rm max}+\overline b(z-z_*)^2\big] \,\mathrm{d}r,
 \qquad h_0(t)=e^{H(t,z_*)}.
\]
Then $h_0$ is positive and periodic, and the linear mass satisfies
\[
 M(t)\sim C_0 t^{-1/2} e^{\lambda_{\rm max}t}h_0(t),\qquad
 C_0=p_0(z_*)\sqrt{\pi/\overline b}.
\]
Consequently, for $\lambda_{\rm max}<0$,
$N(t)\sim M(t)/(1+\kappa^{-1}\int_0^\infty M)$; at equality,
\[
 N(t)\sim\frac{\kappa h_0(t)}{2\overline{h_0}t};
\]
and for $\lambda_{\rm max}>0$,
\[
 N(t)-\frac{\kappa h_0(t)}{\displaystyle\int_0^\infty
   e^{-\lambda_{\rm max}r}h_0(t-r)\,\mathrm{d}r}\longrightarrow0.
\]
The normalized measures $q(t,x)\,\mathrm{d}x$ concentrate at
$x=z_*+D(t)$, in the sense that their mass outside every fixed-radius
neighbourhood of this moving point tends to zero.
\end{enumerate}
If $b$ is constant and $X$ is continuously differentiable, the limit of
the positive-diffusion exponent in \eqref{eq:GaussFourier} is
$-\infty$ when $\overline v\ne0$ and $\lambda_{\rm max}$ when
$\overline v=0$. In the latter case it agrees with the zero-diffusion
exponent $\lambda_0$ precisely when $z_*$ belongs to the essential support
of $p_0$ (every neighbourhood of $z_*$ has positive initial mass).

\item \textbf{Constant coefficients.} \label{it:GaussZeroDiff}
Suppose in addition that $a,b,X,v$ are constant. Then:
\begin{enumerate}
\item If $v\ne0$, every population becomes extinct, with
$N(t)\leq N(0)\exp(at-bv^2t^3/12)$.
\item If $v=0$, put
\[
 \lambda_0=\mathop{\rm ess\,sup}_{z:\,p_0(z)>0}
       \{a-b(z-X)^2\}.
\]
If $\lambda_0>0$, then $N(t)\to\kappa\lambda_0$.
If $\lambda_0\leq0$, then $N(t)\to0$ and
$\lim_{t\to\infty}t^{-1}\log N(t)=\lambda_0$.
\item In the critical case $a=v=0$, if $p_0$ is continuous near $X$ and
$p_0(X)>0$, then $N(t)\sim\kappa/(2t)$.
\end{enumerate}

\end{enumerate}
\eeT
\begin{proof}
\smallskip
\noindent\textit{Part 1.} The characteristic formula and \eqref{eq:VillaLinear} give
\[
 M(t)=\int_{\R}p_0(z)\exp\left(\int_0^t
       [a(r)-b(r)(z+D(r)-X(r))^2]\,\mathrm{d}r\right)\mathrm{d}z.
\]
Write $D(r)-X(r)=\overline v r+W(r)$ with bounded periodic $W$.
Minimizing the unweighted integral of $(z+\overline v r+W(r))^2$
over $z$ gives the squared $L^2(0,t)$ norm of the centered function
$\overline v r+W(r)$. Its linear part has squared norm
$\overline v^2t^3/12$, the cross term is $O(t^2)$ and the remaining
term is $O(t)$. Multiplication by $b_{\min}$ and $N\leq M$ prove subitem (a).

For zero mean drift, the period average of the growth along a
characteristic is
$F(z)=\lambda_{\rm max}-\overline b(z-z_*)^2$.
The exponent in the mass integral equals $tF(z)+H(t,z)$, where $H$ is
periodic in $t$ and quadratic in $z$ with bounded coefficients. Thus
$|H(t,z)|\leq C(1+z^2)$. For all sufficiently large $t$, this Gaussian
bound gives a uniform integrable majorant for
$e^{t(F(z)-\lambda_0)+H(t,z)}p_0(z)$: indeed
$F(z)-\lambda_0\leq0$ on the initial support, and a fixed sufficiently
large multiple of $F(z)-\lambda_0$ absorbs the quadratic bound on $H$.
A bounded set of positive initial mass on which $F>\lambda_0-\varepsilon$
gives the corresponding lower exponential bound. It follows that
$t^{-1}\log M(t)\to\lambda_0$. When $\lambda_0\leq0$, dominated
convergence gives $M(t)\to0$, since the level set $F=0$ has zero Lebesgue
measure. The denominator in \eqref{eq:VillaLinear} is then bounded
above by a constant times $1+t$, giving the claimed exponent for $N$.

For $\lambda_0>0$, let $\mu_t$ be the probability measure in the
characteristic mass integral, with density
$p_0(z)e^{tF(z)+H(t,z)}/M(t)$. The preceding exponential bounds imply
$\mu_t\{F\leq\lambda_0-\varepsilon\}\to0$ for every $\varepsilon>0$.
They also imply $\int z^2\,\mathrm{d}\mu_t=O(1)$: outside a sufficiently
large fixed interval the quadratic loss dominates both the bounded
quadratic coefficients of $H$ and a lower exponential bound for $M$.
Hence $|(\log M)'|$ is bounded for large $t$. Periodicity gives
\[
 \frac{M(t+\mathcal T)}{M(t)}=\int e^{\mathcal T F(z)}\,\mathrm{d}\mu_t(z)
 \longrightarrow e^{\mathcal T\lambda_0}>1.
\]
Choose $1<r<e^{\mathcal T\lambda_0}$; eventually
$M(t+\mathcal T)\geq rM(t)$. Splitting $\int_0^tM$ into intervals of
length $\mathcal T$, boundedness of $(\log M)'$ and the resulting
geometric bound give $\int_0^tM=O(M(t))$ and $M(t)\to\infty$.
Equation \eqref{eq:VillaLinear} gives the positive lower bound for $N$.
Its upper bound follows from $N'\leq N(\max a-N/\kappa)$.

Under subitem (c), the Gaussian approximate identity in the characteristic
mass integral yields the displayed equivalent for $M$, uniformly in
the phase of $t$: $e^{H(t,z)}$ is uniformly continuous near $z_*$ and
has a uniform quadratic exponential bound away from it. The same
estimate gives concentration of $\mu_t$ at $z_*$. At criticality,
$\int_0^t r^{-1/2}h_0(r)\,\mathrm{d}r\sim2\overline{h_0}\sqrt t$,
by integration by parts of the bounded primitive of $h_0-\overline{h_0}$.
The supercritical asymptotic follows by dividing the integral in
\eqref{eq:VillaLinear} by $C_0t^{-1/2}e^{\lambda_{\rm max}t}$ and setting
$r=t-s$. The portion $s<t/2$ tends to zero exponentially after division;
on $s\geq t/2$ the factor $(t/s)^{1/2}$ is bounded and tends to one for
fixed $r$, so the exponential kernel yields the stated periodic limit.
The negative case follows by integrability of $M$.

Finally $\widehat u_0=\overline v$ in \eqref{eq:GaussFourier}. For zero
mean drift, $u=-Z'$ and $z_*=\overline Z$ when $b$ is constant. By
Parseval and dominated convergence over the nonzero Fourier modes,
\[
 \lim_{\beta\downarrow0}\lambda_{\rm per}
 =\overline a-b\sum_{n\ne0}|\widehat Z_n|^2
 =\overline a-b\overline{(Z-\overline Z)^2}=\lambda_{\rm max}.
\]
The equality criterion for $\lambda_0$ follows from the quadratic formula
for $F$. If $\widehat u_0\ne0$, its contribution $-\overline v^2/(4\beta)$
forces divergence to $-\infty$.

\smallskip
\noindent\textit{Part 2.} For constant coefficients the characteristic formula of
Theorem~\ref{t:GaussZero}, part~\ref{it:GaussZeroPeriodic} gives
\[
 M(t)=\int_{\R}p_0(z)\exp\{at-bt(z-X+vt/2)^2-bv^2t^3/12\}\,\mathrm{d}z.
\]
Since $N\leq M$, subitem (a) of part 2 follows. For $v=0$, the nonpositive-exponent
classification and the critical asymptotic in subitem (c) follow from
subitems (b) and (c) of part 1, with
$\lambda_{\rm max}=a$, $z_*=X$, $h_0=1$.
If $\lambda_0>0$, the logarithmic mass growth rate is $\lambda_0$.
Moreover $\log M(t)$ is convex by H\"older's inequality, so its derivative
converges to $\lambda_0$. Both $M(t)$ and its integral diverge;
l'H\^opital's rule in \eqref{eq:VillaLinear} yields $N(t)\to\kappa\lambda_0$.
\end{proof}

The constant-coefficient critical asymptotics $\kappa/t$ for positive diffusion and
$\kappa/(2t)$ for zero diffusion (with positive initial density at the
optimal phenotype) refer to their respective critical regimes. They do
not assert a discontinuity at fixed growth parameters as $\beta\downarrow0$.
\fi

\bibliographystyle{amsalpha}
\bibliography{../../GLVbook/basicFiles/ref}
\printboth
\end{document}